\documentclass[11pt,reqno]{amsart}

\usepackage[T1]{fontenc}
\usepackage[utf8]{inputenc}
\usepackage[english]{babel}
\usepackage{lmodern}
\usepackage{microtype}
\usepackage{indentfirst}
\usepackage{mathtools,amssymb,amsfonts}
\usepackage{booktabs,tabularx,longtable,array}
\usepackage{enumitem}
\usepackage{xcolor}
\usepackage{hyperref}
\usepackage{aliascnt}
\usepackage[nameinlink,capitalize,noabbrev]{cleveref}
\usepackage[a4paper,margin=30mm]{geometry}

\hypersetup{hidelinks,
 pdftitle={Normal subgroups of K-groups},
 pdfauthor={M. Ferrara and M. Trombetti}}
\setlist{topsep=4pt,itemsep=2pt,parsep=1pt}
\newtheorem{theorem}{Theorem}[section]
\newtheorem{mainthm}{Theorem}

\crefname{mainthm}{Theorem}{Theorems}

\newtheorem{maincor}[mainthm]{Corollary}
\crefname{maincor}{Corollary}{Corollaries}

\newaliascnt{proposition}{theorem}
\newtheorem{proposition}[proposition]{Proposition}
\aliascntresetthe{proposition}
\newaliascnt{lemma}{theorem}
\newtheorem{lemma}[lemma]{Lemma}
\aliascntresetthe{lemma}
\newaliascnt{corollary}{theorem}
\newtheorem{corollary}[corollary]{Corollary}
\aliascntresetthe{corollary}
\newaliascnt{problem}{theorem}

\aliascntresetthe{problem}
\newaliascnt{assertion}{theorem}

\aliascntresetthe{assertion}
\newaliascnt{criterion}{theorem}

\aliascntresetthe{criterion}
\theoremstyle{definition}
\newaliascnt{definition}{theorem}
\newtheorem{definition}[definition]{Definition}
\aliascntresetthe{definition}
\newaliascnt{example}{theorem}

\aliascntresetthe{example}
\theoremstyle{remark}
\newaliascnt{remark}{theorem}

\aliascntresetthe{remark}

\crefname{theorem}{Theorem}{Theorems}
\crefname{proposition}{Proposition}{Propositions}
\crefname{lemma}{Lemma}{Lemmas}
\crefname{corollary}{Corollary}{Corollaries}
\crefname{problem}{Problem}{Problems}
\crefname{assertion}{Assertion}{Assertions}
\crefname{criterion}{Criterion}{Criteria}
\crefname{definition}{Definition}{Definitions}
\crefname{example}{Example}{Examples}
\crefname{remark}{Remark}{Remarks}

\newcommand{\Aut}{\operatorname{Aut}}
\newcommand{\Out}{\operatorname{Out}}
\newcommand{\Inn}{\operatorname{Inn}}
\newcommand{\F}{\mathbb F}
\newcommand{\gen}[1]{\left\langle #1\right\rangle}
\newcommand{\semidirect}{\rtimes}

\newcommand{\fpr}{\operatorname{fpr}}

\newcommand{\PSL}{\operatorname{PSL}}
\newcommand{\PGL}{\operatorname{PGL}}
\newcommand{\PSU}{\operatorname{PSU}}
\newcommand{\PSp}{\operatorname{PSp}}
\newcommand{\POmega}{\operatorname{P\Omega}}
\newcommand{\Core}{\operatorname{Core}}

\newcommand{\gbinom}[2]{\genfrac{[}{]}{0pt}{}{#1}{#2}}

\title{Normal subgroups of $K$-groups}

\author[M. Ferrara]{Maria Ferrara}
\address{Dipartimento di Ingegneria, Facolt\`a di Ingegneria e Informatica, Universit\`a Pegaso, Napoli, Italy}
\email{maria.ferrara1@unipegaso.it}

\author[M. Trombetti]{Marco Trombetti}
\address{Dipartimento di Matematica e Applicazioni ``Renato Caccioppoli'', Universit\`a degli Studi di Napoli Federico II, Complesso Universitario Monte S. Angelo, Via Cintia, 80126 Napoli, Italy}
\email{marco.trombetti@unina.it}


\begin{document}

\begin{abstract}

A group is called a $K$-group if every subgroup has a complement in its subgroup lattice. We prove that every normal subgroup of a finite $K$-group is a $K$-group and that a finite group is a $K$-group if and only if all its characteristic subgroups have complements. Our proof develops a probabilistic method for complementing subgroups in semidirect products with a base that is a direct product of non-abelian finite simple groups. We also construct a countable locally finite soluble $K$-group of derived length three whose derived subgroup is not a $K$-group.
\end{abstract}

\maketitle

\setcounter{tocdepth}{1}
\tableofcontents

\section{Introduction}
A subgroup $H$ of a group $G$ is said to have a \emph{complement} in the subgroup lattice if there exists a subgroup $E$ of $G$ such that $H\cap E=\{1\}$ and $\gen{H,E}=G$. A group $G$ is a \emph{$K$-group} if every subgroup of $G$ has a complement. If~$H\trianglelefteq G$, a complement to $H$ is a subgroup $E$ such that $G=H\semidirect E$; a subgroup $E$ satisfying $HE=G$ is called a \emph{supplement} to $H$.

As noted in \cite[Chapter~3]{Schmidt1994} and in \cite{FerraraTrombetti2022}, not much is known about arbitrary $K$-groups. The class of $K$-groups is closed under homomorphic images, but not under taking subgroups: every finite symmetric group is a $K$-group (see \cite[(2.3)]{CostantiniZacher2004}), whereas a cyclic subgroup of order $p^2$, with~$p$ prime, is not a $K$-group. Zacher characterized finite soluble $K$-groups \cite{Zacher1953} (see also \cite[Theorem~3.1.12]{Schmidt1994}), and as a consequence obtained that every normal subgroup of a finite soluble $K$-group is itself a $K$-group (see \cite[Theorem~3.1.13]{Schmidt1994}). This raises two natural questions (see \cite[Chapter~3]{Schmidt1994}): whether the solubility hypothesis can be removed in the finite case, and whether the finiteness hypothesis can be removed in the soluble case. Our first two theorems answer these questions in the affirmative and in the negative, respectively.

\begin{mainthm}\label{thm:A}
Every normal subgroup of a finite $K$-group is a $K$-group.
\end{mainthm}

\begin{mainthm}\label{thm:B}
There exists a countable locally finite soluble $K$-group $G$ of derived
length $3$ such that $G'$ is metabelian and is not a $K$-group.
\end{mainthm}

Theorem~\ref{thm:B} is sharp with respect to the derived length (see Theorem~\ref{derivedlenght}). In the finite case, we also obtain a characterization in terms of characteristic subgroups.

\begin{maincor}\label{cor:C}
Let~$G$ be a finite group. Then the following conditions are equivalent:
\begin{enumerate}[label=\textup{(\roman*)}]
\item $G$ is a $K$-group;
\item every normal subgroup of $G$ has a complement in $G$;
\item every characteristic subgroup of $G$ has a complement in $G$.
\end{enumerate}
\end{maincor}

The equivalence of (ii) and (iii) is due independently to Dinerstein and Hofmann (see \cite[Theorem~6.1]{KappeKirtland2000} and \cite[Section~3.2, Exercise~5]{Schmidt1994}). The equivalence of (i) and (ii) for arbitrary soluble groups is a theorem of Napolitani and Emaldi (see \cite[Theorem~4.1]{FerraraTrombetti2022}, \cite{Emaldi1969,Napolitani1967}, and \cite[Theorem~3.1.14]{Schmidt1994}). Corollary~\ref{cor:C} also includes the theorem of Costantini and Zacher that every finite simple group is a $K$-group \cite{CostantiniZacher2004}.

The finiteness hypothesis in Corollary~\ref{cor:C} cannot be omitted. Indeed, Obraztsov \cite{Obraztsov1998} constructed an infinite simple torsion-free group $G$ in which any two non-trivial subgroups have non-trivial intersection. The only normal subgroups of $G$ are $\{1\}$ and $G$, but a non-trivial proper subgroup $H$ cannot have a complement: the intersection condition would force the complement to be $\{1\}$, which does not generate $G$ together with~$H$.

The work of Costantini and Zacher \cite{CostantiniZacher2004,CostantiniZacher2005} suggests first studying a direct product $A=S_1\times\cdots\times S_m$ of non-abelian finite simple groups. We prove that, if a group $Z$ acts on $A$ by automorphisms, every subgroup of $A$ has a complement in $A\rtimes Z$. Once this is established, Theorem~\ref{thm:A} and Corollary~\ref{cor:C} follow by induction, using the results of Costantini and Zacher on soluble normal subgroups.

The main difficulty is to prove the following assertion. Let $S$ be a non-abelian finite simple group, identified with its inner automorphism group, and let $S<X\leq\Aut(S)$. If $\{1\}\ne B\le J<S$ and $X=SN_X(J)$, we must find a subgroup $E$ of $X$ such that $E\cap J=\{1\}$ and $\gen{B,E}=X$. In particular $E$ supplements $S$ in $X$. Costantini, Lucchini and Nemmi \cite[Theorem~1]{CostantiniLucchiniNemmi2025} have proved that $S$ has an abelian supplement when $X/S$ is abelian. Here we need a supplement with the two additional properties just stated. For a suitable supplement $R$ and $1\ne b\in B$, we estimate separately the proportions of $s\in S$ for which $R^s\cap J\ne\{1\}$ and $\gen{b,R^s}\ne X$. If the sum is less than one, some conjugate of $R$ satisfies both requirements. This also explains why results on generation of finite simple groups and on the number of fixed points in permutation actions are useful in the proof.

The reduction to almost simple groups and the deductions of the main finite results occupy Sections~\ref{sec:semisimple}--\ref{sec:proof-A}. Section~\ref{sec:infinite-example} gives the independent construction proving Theorem~\ref{thm:B}, as well as the result for metabelian groups. Section~\ref{sec:local} establishes the counting lemmas. We apply these lemmas first to the alternating and sporadic groups in Section~\ref{sec:alt-sporadic}. Section~\ref{sec:lie-tools} gathers the elementary facts about finite fields, matrices and subspace actions needed in the remaining cases, together with the structural results about groups of Lie type which we take from the literature. We then treat the exceptional and classical families separately. The final section assembles the cases and completes the proof of the assertion above.

\section{Preliminaries}\label{sec:finite-reduction}

We follow the notation of Robinson \cite{Robinson1996} and Schmidt \cite{Schmidt1994}. For a positive integer $n$, let~$\pi(n)$ be the set of prime
divisors of $n$ and put~$\omega(n)=|\pi(n)|$. For a finite group $X$, write $\pi(X)=\pi(|X|)$.  Also, write~$d(X)$ for the least size of a generating set of $X$. 

We use the elementary inequalities
\begin{equation}\label{eq:odd-prime-count}
q+1\le3^{q/2}\quad(q\ge3),\qquad q+1\le3^{(q-1)/2}\quad(q\ge5\text{ odd}).
\end{equation}
The first holds at $q=3$ and remains true when the integer $q$ increases by one, since $(q+2)/(q+1)<\sqrt3$. The second holds at $q=5$ and remains true when $q$ increases by two. Thus an integer dividing a product of factors $q^a+1$, with the exponents summing to $m$, has at most $mq/2$ distinct odd prime divisors, or at most $m(q-1)/2$ for odd $q\ge5$: the product is at most $(q+1)^m$, and each odd prime is at least three.

We recall that complementation passes to quotients in the following sense. Let~$K\trianglelefteq G$, let~$\pi:G\to G/K$ be given by~$g\mapsto gK$, and let~$K\leq H\leq G$. If~$C$ complements $H$ in $G$, then $\gen{\pi(H),\pi(C)}=\pi(\gen{H,C})=G/K$. If~$\pi(h)=\pi(c)$ for~$h\in H$ and $c\in C$, then~$h^{-1}c\in K\leq H$, so $c\in H\cap C=\{1\}$. Thus $\pi(H)\cap\pi(C)=\{1\}$. In particular, homomorphic images of $K$-groups are $K$-groups, and if all normal subgroups of $G$ are complemented, the same is true of $G/K$.

We shall often use the modular law for subgroups (\cite[1.3.14]{Robinson1996}) in the form
$$X=S(H\cap X)\quad\text{if } S\le X\le G\text{ and }G=SH.$$
In particular, intersecting a supplement of a normal subgroup $S$ in $G$ with an intermediate group $X$ gives a supplement of $S$ in $X$, without changing the intersection with $S$.

The following conjugacy-class estimate will be used when passing from matrix groups to their projective images.

\begin{lemma}\label{lem:class-central-quotient}
Let $H$ be a finite group, $N\trianglelefteq H$, $Z\le Z(N)$ with $Z\trianglelefteq H$, and $a\in N$. Write $\bar a=aZ$. Then
$$|\bar a^{N/Z}|\ge \frac{|a^H|}{[H:N]|Z|}.$$
If $H=NC_H(a)$ and $az$ is not conjugate to $a$ in $N$ for every $1\ne z\in Z$, then $|\bar a^{N/Z}|=|a^H|$.
\end{lemma}
\begin{proof}
Since $N$ is normal in $H$, the $H$-class of $a$ is the union of at most $[H:N]$ conjugate $N$-classes, all of the same size. Thus $|a^N|\ge |a^H|/[H:N]$. The quotient map sends $a^N$ onto $\bar a^{N/Z}$ and each fibre has size at most $|Z|$. This proves the inequality. If $H=NC_H(a)$, then $a^N=a^H$. Under the second hypothesis no two distinct members of $a^N$ have the same image, since conjugating such a pair back to $a$ would give an element $az$ conjugate to $a$ with $1\ne z\in Z$. Thus the class sizes are equal.
\end{proof}

For a finite abelian group $A$ and a prime $r$, its $r$-rank is the dimension over $\mathbb F_r$ of $A[r]=\{a\in A:a^r=1\}$, viewed as an elementary abelian group (the trivial group has dimension zero). If this dimension is $k$, the number of subgroups of order $r$ in $A$ is $(r^k-1)/(r-1)$, since each has $r-1$ non-identity elements. By the structure theorem for finite abelian groups, $k$ is also the least number of generators of the Sylow $r$-subgroup of $A$. In particular, passing to a subgroup or a quotient of a finite abelian group cannot increase its $r$-rank.

$R(X)$ denotes the \emph{soluble radical} of $X$, that is, the
largest soluble normal subgroup of~$X$.  The following criterion is proved in \cite[Corollary~1.3, p.~240]{CostantiniZacher2005}: if~$X$ is a
finite $K$-group and $N\trianglelefteq {X}$, then
$$
N\text{ is a $K$-group}\quad\Longleftrightarrow\quad
 N/R(N)\text{ is a $K$-group}.
$$

Recall that every minimal normal subgroup of a finite group is a direct product of isomorphic simple groups (\cite[3.3.15]{Robinson1996}). In particular, if a non-trivial normal subgroup has trivial soluble radical, every minimal normal subgroup of the ambient group contained in it is a direct product of non-abelian simple groups. By \cite[3.3.16]{Robinson1996}, every normal subgroup of a direct product of non-abelian simple groups is the product of some of the direct factors. In particular these factors are precisely its minimal normal subgroups and are permuted by every automorphism.

To deal with subgroups of a direct product of simple groups, we shall use Scott's lemma (\cite[Lemma, p.~328]{Scott1980}). A subgroup
$U \leq S_1 \times \ldots \times S_m$ is called \emph{subdirect} if its
projection onto each factor $S_i$ is surjective. Given distinct indices $i_1,\ldots,i_t$ such that
$S_{i_1},\ldots,S_{i_t}$ are mutually isomorphic, a
\emph{full diagonal subgroup} of $S_{i_1} \times \ldots \times S_{i_t}$
is a subgroup of the form $\{(s,s^{\alpha_2},\ldots,s^{\alpha_t}) : s \in S_{i_1}\},$
where, for each $j=2,\ldots,t$, $\alpha_j : S_{i_1} \longrightarrow S_{i_j}$ is an isomorphism.

\begin{lemma}\label{lem:scott}
Let~$S_1,\ldots,S_m$ be non-abelian simple groups and let
$U\leq S_1\times\ldots\times S_m$. For~$1\leq i\leq m$, define
$$
\operatorname{pr}_i:S_1\times\ldots\times S_m\longrightarrow S_i,
\qquad \operatorname{pr}_i(s_1,\ldots,s_m)=s_i.
$$
If~$\operatorname{pr}_i(U)=S_i$ for every $i$, then the factors can be partitioned so that $U$ is the direct product of full diagonal subgroups on the parts of the partition.
\end{lemma}

\medskip

The core of a subgroup $M\leq G$ is
$\Core_G(M)=\bigcap_{g\in G}M^g$, the largest normal subgroup of $G$
contained in $M$. The following elementary observation will allow us to
work in a maximal subgroup instead of the whole group.

\begin{lemma}\label{lem:ss-coatom}
Let~$A\trianglelefteq G$, and let~$M$ be a maximal subgroup of $G$ with
$A\cap\Core_G(M)=\{1\}$. If every subgroup of $A\cap M$ has a complement
in $M$, then every subgroup of $A$ has a complement in $G$.
\end{lemma}
\begin{proof}
Let~$\{1\}\neq H\leq A$. The assumption on the core gives $g\in G$ with
$H\nleq M^g$. Conjugating the complementation property of $M$ by~$g$,
choose a complement $C$ of $H\cap M^g$ in $M^g$. Then~$H\cap C=\{1\}$ and
$M^g=\gen{H\cap M^g,C}\leq\gen{H,C}$. Since $H\nleq M^g$ and $M^g$
is maximal in $G$, we have $\gen{H,C}=G$. The case $H=\{1\}$ is immediate.
\end{proof}

The following elementary observation is useful when a complement is first found in a quotient.

\begin{lemma}\label{lem:lift-complement}
Let~$A\trianglelefteq G$ and $H\le G$. Suppose that $Y/A$ is a complement of $HA/A$ in $G/A$ and that $H\cap A$ has a complement $C$ in $Y$. Then $C$ is a complement of $H$ in $G$.
\end{lemma}
\begin{proof}
The quotient assumptions give $HA\cap Y=A$ and $\gen{HA,Y}=G$. Since $A\le Y$, these imply $H\cap Y=H\cap A$ and $\gen{H,Y}=G$. Hence $H\cap C=(H\cap A)\cap C=\{1\}$, and $Y=\gen{H\cap A,C}\le\gen{H,C}$. It follows that $\gen{H,C}=G$.
\end{proof}

\section{Reduction to almost simple groups}\label{sec:semisimple}

For a non-abelian simple group $S$, the inner automorphism group
$\Inn(S)$ is isomorphic to $S$, since $Z(S)=\{1\}$. We use this identification
and write $S\leq\Aut(S)$. A group $X$ with~$S\leq X\leq\Aut(S)$ is called
\emph{almost simple} with socle $S$: the socle (the subgroup generated
by all minimal normal subgroups) is indeed $S$. To see this, note that
$C_{\Aut(S)}(S)=\{1\}$, since an automorphism centralizing every inner
automorphism fixes every element of $S$. Any minimal normal subgroup
of $X$ different from $S$ would centralize $S$. The quotient
$\Out(S)=\Aut(S)/\Inn(S)$ is the outer automorphism group of $S$.

The theorem of Costantini and Zacher \cite{CostantiniZacher2004} settles the complementation problem in finite simple groups. In order to pass from a simple group to a direct product of simple groups on which another group acts, we shall need the following assertion concerning automorphisms. Notice that the subgroup $E$ in the assertion is allowed to be a complement of $S$ in $X$; the proof of the reduction does not require $E\cap S\ne\{1\}$.

\begin{definition}\label{def:normalizer-complement}
Let~$S\trianglelefteq X$. For brevity in the longer statements below, say that $(S,X)$ satisfies the
\emph{normalizer--complement condition} if, whenever $\{1\}\ne B\le J<S$
and $X=S N_X(J)$, there is a subgroup $E$ of $X$ such that
\begin{equation}\label{eq:normalizer-complement}
 E\cap J=\{1\},\qquad \gen{B,E}=X.
\end{equation}
Notice that $ES=X$ follows from the second equality, since $B\le S$.
\end{definition}

\begin{theorem}\label{thm:complete-local}
Let~$S$ be a non-abelian finite simple group and let~$S<X\leq\Aut(S)$.
If~$\{1\}\ne B\le J<S$ and $X=S N_X(J)$, then there exists a subgroup $E$
of $X$ such that $E\cap J=\{1\}$ and $\gen{B,E}=X$.
\end{theorem}
The proof of this theorem is completed in Section~\ref{sec:local-assembly}.

We let automorphisms act on the right, so $x^{\alpha\beta}=(x^\alpha)^\beta$. We first explain how to construct a subgroup of a semidirect product
from a subgroup acting on one factor. The construction uses only coset
representatives, projections and conjugation.

\begin{lemma}\label{lem:ss-schreier-induction}
Let~$A=S_1\times\ldots\times S_m$ be a direct product of non-abelian
simple groups, and let~$Z$ act on $A$ by automorphisms, transitively on
the factors. Put~$G=A\rtimes Z$, $V=N_Z(S_1)$, and define the
homomorphism $\rho:A\rtimes V\longrightarrow S_1\rtimes V, \rho(av)=\operatorname{pr}_1(a)v.$
Let~$U\leq S_1\rtimes V$ project onto $V$, and put~$K=U\cap S_1$.
Choose right coset representatives $r_i$ of $V$ in $Z$ such that
$r_1=1$ and $S_i=S_1^{r_i}$. There is a subgroup $D\leq G$ projecting
onto $Z$ with $D\cap A=\prod_{i=1}^m K^{r_i}, \rho(D\cap(A\rtimes V))=U.$
If~$U$ centralizes $S_1$ in $S_1\rtimes V$, then, under the
identifications $S_i\simeq S_1$ given by~$x\mapsto x^{r_i^{-1}}$,
conjugation by~$D$ acts on $A$ only by permuting the factors.
\end{lemma}
\begin{proof}
Let~$\pi:G\to Z$ be the natural projection. For~$z\in Z$ write
$r_i z=v_i(z)r_{j(i,z)}$, with~$v_i(z)\in V$. For fixed $z$ the map
$i\mapsto j(i,z)$ is a permutation. If~$g=az\in G$, with
$a=a_1\ldots a_m$ and $a_i\in S_i$, put $u_i(g)=\rho(r_i g r_{j(i,z)}^{-1}) =(r_i a_i r_i^{-1})v_i(z).$
The first expression is defined since $r_i z r_{j(i,z)}^{-1}\in V$;
the second follows by projecting $r_i a r_i^{-1}$ onto $S_1$.
For fixed $z$, the coordinates $a_i$ can be chosen independently;
thus $g\mapsto(u_i(g))_{i=1}^m$ is a bijection from $Az$ onto
$\prod_i S_1v_i(z)$.

Set $D=\{g\in G:u_i(g)\in U\text{ for every }i\}$. If~$\pi(g)=z$
and $j=j(i,z)$, the multiplication of coset representatives gives $u_i(gg')=u_i(g)u_j(g').$
Indeed $j(i,zz')=j(j(i,z),z')$ for~$z'=\pi(g')$, and the identity
follows by inserting $r_j^{-1}r_j$ and applying the homomorphism $\rho$.
It proves closure under products and, on taking $g'=g^{-1}$, closure
under inverses, since $i\mapsto j$ is a permutation. Hence $D\leq G$.

Since $U$ projects onto $V$, every set $S_1v_i(z)$ meets $U$; the
bijection above shows that $D$ meets every coset $Az$. For~$z=1$,
$u_i(a)=r_i a_i r_i^{-1}$, so $D\cap A=\prod_i K^{r_i}$. If~$z\in V$,
then~$j(1,z)=1$ and $u_1(g)=\rho(g)$. Again the bijection permits us
to prescribe any $u_1\in U$ over $z$ and to choose all the remaining
$u_i$ in $U$. This gives the asserted equality of images under $\rho$.

Finally assume $U$ centralizes $S_1$. For~$g\in D$ and $j=j(i,\pi(g))$,
conjugation by~$r_i g r_j^{-1}$ on $S_1$ agrees with that by its image
$u_i(g)$ under $\rho$, because the other direct factors centralize $S_1$.
It therefore fixes $S_1$ pointwise. Consequently $(s^{r_i})^g=s^{r_j}$
for every $s\in S_1$, as claimed.
\end{proof}

\begin{theorem}\label{thm:semisimple-complements}
If~$A$ is a direct product of finitely many non-abelian finite simple
groups and $Z$ acts on $A$ by automorphisms, then every subgroup of $A$
has a complement in $A\rtimes Z$.
\end{theorem}
\begin{proof}
Write $G=A\rtimes Z$ and $A=S_1\times\ldots\times S_m$. We argue by
induction on $m$, the case $m=0$ being immediate. The trivial subgroup
has complement $G$, so let~$\{1\}\neq H\leq A$.

First suppose $Z$ is transitive on the factors. We record a consequence
of the inductive hypothesis: if a proper subgroup $T<G$ contains a
complement of $A$ in $G$ and $T\cap A$ is subdirect in $A$, then every
subgroup of $A$ has a complement in $G$. In fact, choose a maximal
subgroup $M$ containing $T$ and let~$D_0\leq T$ be a complement of $A$.
Such a maximal subgroup exists even for infinite $Z$, since the index
$|G:T|$ is finite (indeed $AT=G$ and $A$ is finite).
Then~$M=(A\cap M)\rtimes D_0$. Since $A\cap M$ is proper and subdirect,
\Cref{lem:scott} shows that it is a direct product of fewer than $m$ non-abelian simple groups: if there were $m$ diagonal factors, each would be supported on a singleton, so $A\cap M=A$, a contradiction. Induction supplies the complements to all
subgroups of $A\cap M$ in $M$. Moreover, $A\cap\Core_G(M)$ is a normal
subgroup of $A$ invariant under $Z$, so it is either $\{1\}$ or $A$ by
transitivity and the description of normal subgroups of a direct
product of non-abelian simple groups. As $A\nleq M$, it is $\{1\}$.
Lemma~\ref{lem:ss-coatom} now gives the assertion.

We may thus assume that no such proper subgroup $T$ exists. Put
$N=\gen{H^z:z\in Z}$. If~$N=A$, then~$Z$ complements $H$. If~$N$ is
proper and subdirect, then~$NZ$ would be such a subgroup $T$.
Otherwise transitivity implies that all the projections of $N$ are
proper. Relabel the factors so that $\{1\}\neq B=\operatorname{pr}_1(H)\leq J=\operatorname{pr}_1(N)<S_1.$
Put~$V=N_Z(S_1)$, and let $\theta:S_1\rtimes V\to\Aut(S_1)$ be the
conjugation homomorphism given by $\theta(av):s\mapsto (av)^{-1}s(av)$ for~$a\in S_1$, $v\in V$ and $s\in S_1$ (with automorphisms acting on the right), and put~$X=\theta(S_1\rtimes V)$. Since $N=\gen{H^z:z\in Z}$ is $Z$-invariant and $V$ stabilizes $S_1$, for~$v\in V$ we have $\operatorname{pr}_1(N^v)=\operatorname{pr}_1(N)^v=J^v$. Thus $V$ normalizes $J$. Its image under $\theta$ normalizes $J$ as a subgroup of $\Inn(S_1)$, so $X=\theta(S_1)\theta(V)=S_1N_X(J)$.

If~$X=S_1$, take $U=\ker\theta$. This subgroup projects onto $V$,
centralizes $S_1$, and has trivial intersection with~$S_1$. By
Lemma~\ref{lem:ss-schreier-induction} there is a complement $D$ of $A$
acting only by permutations of the factors after identifying them
with~$S_1$. If~$m>1$, the subgroup of $A$ consisting of tuples with all
coordinates equal is a proper subdirect subgroup invariant under $D$;
its product with~$D$ contradicts the assumption on $T$. If~$m=1$,
$G=S_1\times D$. Since every finite simple group is a $K$-group
\cite{CostantiniZacher2004}, a complement $K$ of $H$ in $S_1$ gives the
complement $K\times D$ in $G$.

Assume $X>S_1$. By Theorem~\ref{thm:complete-local}, choose $E\leq X$ with~$E\cap J=\{1\}$ and
$\gen{B,E}=X$. The latter equality implies $ES_1=X$ since $B\leq S_1$.
Put~$W=S_1\rtimes V$ and $U=\theta^{-1}(E)$. Since $\theta|_{S_1}$ is the identification of $S_1$ with its inner automorphism group, $K=U\cap S_1=E\cap S_1$. Both $S_1U$ and $\gen{B,U}$ contain $\ker\theta$; moreover, $\theta(S_1U)=S_1E=X$ and $\theta(\gen{B,U})=\gen{B,E}=X$. Thus both subgroups are equal to $W$. In particular, $U$ projects onto $V$ under the map $av\mapsto v$.
Apply Lemma~\ref{lem:ss-schreier-induction} to obtain $D\leq G$ and
right coset representatives $r_i$ as in that lemma. Since $N$ is
$Z$-invariant, $\operatorname{pr}_i(N)=J^{r_i}$; since $J\cap K=\{1\}$, $H\cap D\leq\left(\prod_i J^{r_i}\right)\cap \left(\prod_i K^{r_i}\right)=\{1\}.$
Set $L=\gen{H,D}$. The projection onto $S_1\rtimes V$ of
$L\cap(A\rtimes V)$ contains both $B$ and $U$, so it is the whole
$S_1\rtimes V$. By taking elements whose $V$-component is trivial,
we obtain $\operatorname{pr}_1(L\cap A)=S_1$. Since $L$ projects onto
$Z$ and $L\cap A\trianglelefteq L$, transitivity gives
$\operatorname{pr}_i(L\cap A)=S_i$ for every $i$.

If~$K\neq\{1\}$, the subgroup $L\cap A$ contains $K^{r_i}$ in each factor
$S_i$. Its intersection with~$S_i$ is normal in $S_i$, because
conjugation on that factor by an element of $L\cap A$ agrees with
conjugation by its projection, and this projection is surjective.
Simplicity gives $S_i\leq L\cap A$ for every $i$, hence $L=G$.
If~$K=\{1\}$, then~$D$ complements $A$, and a proper subgroup $L<G$
would be a subgroup $T$ of the excluded kind. Thus $L=G$ in either
case and $D$ complements $H$.

Finally suppose $Z$ is not transitive. Write $A=A_1\times A_2$, where
$A_1$ is the product over one orbit and $A_2$ is the product over the
remaining orbits. Both are non-trivial $Z$-invariant direct products
of fewer than $m$ simple factors. Applying induction in
$G/A_1\simeq A_2\rtimes Z$ to $HA_1/A_1$, choose its complement $Y/A_1$.
Since $A_1\leq Y$, we have $Y=A_1\rtimes (Y\cap(A_2\rtimes Z))$.
Induction gives a complement $C$ of $H\cap A_1$ in $Y$, and
Lemma~\ref{lem:lift-complement} shows that $C$ complements $H$ in $G$.
\end{proof}

\section{Proof of Theorem A and Corollary C}\label{sec:proof-A}

We first deduce a closure property of $K$-groups from Theorem~\ref{thm:semisimple-complements}.

\begin{proposition}\label{prop:semisimple-by-K}
Let~$A$ be a direct product of finitely many non-abelian finite simple
 groups and let~$D$ be a $K$-group acting on $A$ by automorphisms.
Then~$A\rtimes D$ is a $K$-group.
\end{proposition}
\begin{proof}
Put~$G=A\rtimes D$ and let~$H\le G$. Since $G/A\simeq D$ is a $K$-group, there is a complement $Y/A$ of $HA/A$ in $G/A$. Now $Y=A\rtimes(Y\cap D)$, so Theorem~\ref{thm:semisimple-complements} gives a complement of $H\cap A$ in $Y$. By Lemma~\ref{lem:lift-complement}, it is a complement of $H$ in $G$.
\end{proof}

\begin{proof}[Proof of Theorem~\ref{thm:A}]
Let~$G$ be a finite $K$-group and $N\trianglelefteq G$. We argue by
induction on $|G|$, with the case $G=\{1\}$ being immediate. If~$N=\{1\}$ there
is nothing to prove. If~$R(N)\neq\{1\}$, then~$R(N)$ is characteristic in
$N$ and hence normal in $G$. The quotient $G/R(N)$ is a $K$-group,
so induction gives that $N/R(N)$ is a $K$-group. By
\cite[Corollary~1.3, p.~240]{CostantiniZacher2005}, so is $N$.

Assume therefore that $R(N)=\{1\}$. Choose a minimal normal subgroup $A$
of $G$ contained in $N$. It is a direct product of isomorphic simple
groups (\cite[3.3.15]{Robinson1996}); these are non-abelian, since otherwise
$A\leq R(N)$. As $G$ is a $K$-group, there is a complement $C$ to $A$
in $G$. Put~$D=N\cap C$. Then $G=A\rtimes C, N=A\rtimes D, D\simeq N/A.$
Since $N/A\trianglelefteq G/A$ and $G/A$ is a $K$-group of smaller
order, induction shows that $D$ is a $K$-group.
Proposition~\ref{prop:semisimple-by-K} now gives that $N$ is a $K$-group.
\end{proof}

\begin{proof}[Proof of Corollary~\ref{cor:C}]
The implications (i)$\Rightarrow$(ii)$\Rightarrow$(iii) follow from the definitions. Assume (iii). By the theorem of Dinerstein and Hofmann (\cite[Theorem~6.1]{KappeKirtland2000}), (ii) holds. We prove (i) from (ii) by induction on
$|G|$, starting with~$G=\{1\}$. By the observation at the beginning of Section~\ref{sec:finite-reduction}, (ii) passes to all quotients. In particular, every such
quotient has trivial Frattini subgroup. Indeed, the Frattini subgroup
$\Phi(G)$ is the intersection of the maximal subgroups of $G$. It is
normal, and if~$C<G$, then~$C$ lies in a maximal subgroup, which also
contains $\Phi(G)$; thus $\gen{C,\Phi(G)}<G$. A complement to
$\Phi(G)$ can therefore exist only if~$\Phi(G)=\{1\}$.

If~$R(G)\neq\{1\}$, induction gives that $G/R(G)$ is a $K$-group. Write $F_i(R(G))$ for the terms of the ascending Fitting series of
$R(G)$: $F_0(R(G))=\{1\}$, and $F_{i+1}(R(G))/F_i(R(G))$ is the Fitting
subgroup (the largest nilpotent normal subgroup) of $R(G)/F_i(R(G))$.
Each term is characteristic in $R(G)$ and normal in $G$, so
$\Phi(G/F_i(R(G)))=\{1\}$ for every $i$. The criterion in
\cite[Corollary~1.2, p.~240]{CostantiniZacher2005} yields that $G$ is a
$K$-group.

If~$R(G)=\{1\}$, choose a minimal normal subgroup $A$ of $G$. As in
\cite[3.3.15]{Robinson1996}, $A$ is a direct product of isomorphic
simple groups, which must be non-abelian. By hypothesis $G=A\rtimes D$
for a complement $D$ to $A$, and induction gives that $D\simeq G/A$ is a
$K$-group. Proposition~\ref{prop:semisimple-by-K} completes the proof.
\end{proof}

Applying Theorem~\ref{thm:A} successively along a subnormal series gives the following consequence.

\begin{corollary}\label{cor:normal-series}
Every subnormal subgroup of a finite $K$-group, and every quotient of
such a subgroup, is a $K$-group.
\end{corollary}
\begin{proof}
Let~$H$ be subnormal in a finite $K$-group $G$. Choose a series
$H=G_n\trianglelefteq G_{n-1}\trianglelefteq\ldots\trianglelefteq G_0=G$.
Repeated application of Theorem~\ref{thm:A} gives that $H$ is a
$K$-group. The assertion about its quotients follows from closure of
$K$-groups under homomorphic images.
\end{proof}

\section{An infinite soluble counterexample}\label{sec:infinite-example}
We now turn to the second of the questions raised in the introduction. The finite soluble case suggests looking for a split extension of an abelian group by a metabelian $K$-group. The action must make the abelian normal subgroup minimal in the whole group, but must allow a non-complemented subgroup after restriction to the derived group. The following construction gives both properties by means of functions of finitely many variables.

\begin{proof}[Proof of Theorem~\ref{thm:B}]
For each positive integer $i$, let~$H_i\simeq S_3$, with generators $r_i,s_i$ satisfying $r_i^3=s_i^2=1$ and $s_i r_i s_i=r_i^{-1}$. Put~$L_i=\gen{r_i}$ and $T_i=\gen{s_i}$. Let~$H=\bigoplus_{i\ge1}H_i$, $L=\bigoplus_{i\ge1}L_i$ and $T=\bigoplus_{i\ge1}T_i$, where the direct sums consist of tuples having only finitely many non-identity coordinates. Thus $H=L\semidirect T$ and $H'=L$, since $H_i'=L_i$ for all $i$.

We first show that $H$ is a $K$-group. Let~$Y\trianglelefteq H$, put~$A=Y\cap L$, and let~$I$ be the set of indices at which some element of $A$ has a non-identity coordinate. If~$a\in A$ has a non-identity $i$th coordinate, then~$[a,s_i]$ is a non-identity element of $A\cap L_i$, so $L_i\le A$. Consequently $A=L_I=\bigoplus_{i\in I}L_i$. If~$lt\in Y$, with~$l\in L$ and $t\in T$, and the $i$th coordinate of $t$ is $s_i$, then~$[L_i,lt]=L_i\le A$. Hence $t\in T_I=\bigoplus_{i\in I}T_i$. For~$j\notin I$, the commutator $[lt,s_j]$ belongs to $A\cap L_j=\{1\}$, and so the $j$th coordinate of $l$ is trivial. Thus $l\in L_I\le Y$, and $t\in Y\cap T_I$. It follows that $Y=L_I\semidirect P$, where~$P=Y\cap T_I$. The elementary abelian $2$-group $T_I$ can be regarded as a vector space over $\F_2$, so there exists a subgroup $U$ such that $T_I=P\times U$. The subgroup $U\times\bigoplus_{i\notin I}H_i$ intersects $Y$ trivially and its product with~$Y$ is $H$. Therefore every normal subgroup of the soluble group $H$ has a complement, and $H$ is a $K$-group by the Napolitani--Emaldi criterion (see \cite[Theorem~4.1]{FerraraTrombetti2022}).

Put~$k=\F_7$ and $\zeta=2\in k$, an element of order three in $k^\times$. Let~$\Omega$ be the set of all sequences $\epsilon=(\epsilon_i)_{i\ge1}$ with~$\epsilon_i\in\{1,-1\}$. Let~$V$ be the additive group of all functions $\Omega\to k$ which depend on only finitely many coordinates, with pointwise addition and scalar multiplication. Write $V_n$ for the functions depending only on the first $n$ coordinates. Then~$V=\bigcup_{n\ge1}V_n$, and $V_n$ has dimension $2^n$ over $k$: a basis is given by the characteristic functions of the $2^n$ sets defined by prescribing the first $n$ signs. Here a characteristic function is one on the given set and zero elsewhere. For each $i$, let~$\epsilon^{(i)}$ denote the sequence obtained by reversing just the $i$th sign of $\epsilon$. Define linear transformations of $V$ by
$$
(r_i f)(\epsilon)=\zeta^{\epsilon_i} f(\epsilon),\qquad
(s_i f)(\epsilon)=f(\epsilon^{(i)}).
$$
The transformations preserve the property of depending on finitely many coordinates. They satisfy $r_i^3=s_i^2=1$ and $s_i r_i s_i=r_i^{-1}$ by the displayed formulas, and transformations with distinct indices commute since reversing one sign does not change any other sign. Thus they define an action of $H$ on $V$ by automorphisms. The subgroup $\prod_{i=1}^n H_i$ preserves $V_n$.

We show that $V$ has no non-trivial proper $H$-invariant subgroup. Such a subgroup is a $k$-subspace because $k$ is a prime field. Suppose that it contains $0\ne f\in V_n$, and choose $\alpha\in\Omega$ with~$f(\alpha)\ne0$. For any $m\ge n$ and each $i\le m$, the linear map
$$
\frac{r_i-\zeta^{-\alpha_i}1_V}{\zeta^{\alpha_i}-\zeta^{-\alpha_i}}
$$
(where~$1_V$ denotes the identity map) multiplies the value at $\epsilon$ by one if~$\epsilon_i=\alpha_i$ and by zero otherwise. The denominator is non-zero since $\zeta$ has order three. The $H$-invariant subspace is invariant under these linear combinations of $r_i$ and $1_V$. Applying their product to $f$ gives $f(\alpha)$ times the characteristic function of the set of sequences whose first $m$ signs are those of $\alpha$ (on this set $f$ is constant because $m\ge n$). Reversing any subset of the first $m$ signs using the $s_i$ shows that the subspace contains every basis function of $V_m$. Since $m\ge n$ was arbitrary, the subspace equals $V$.

The action of $H$ is faithful. Indeed, write $h=lt$, where~$l=\prod_i r_i^{a_i}$, with only finitely many $a_i\ne0$ and $0\le a_i<3$, and $t\in T$. The image of the constant function $1$ under $h$ has value $\prod_i\zeta^{a_i\epsilon_i}$ at $\epsilon$. If~$h$ acts trivially, this product is always one. Reversing just the $i$th sign yields $\zeta^{2a_i}=1$, whence $a_i=0$. Thus $h=t$. If the $i$th coordinate of $t$ is non-trivial, $t$ does not fix the characteristic function of the set $\epsilon_i=1$. Hence $t=1$ as well.

Let~$G=V\semidirect H$. This is a countably infinite locally finite group: it is the ascending union of the finite groups $V_n\semidirect\prod_{i=1}^n H_i$, and their orders are unbounded. It is soluble as $V$ is abelian and $H$ is metabelian. To see that $G$ is a $K$-group, let~$X\trianglelefteq G$. The subgroup $X\cap V$ is $H$-invariant and so is either $\{1\}$ or $V$. In the first case $[X,V]\le X\cap V=\{1\}$, whence $X\le C_G(V)=V$ by faithfulness of the action; thus $X=\{1\}$. In the second case $X=V\semidirect Y$, where~$Y=X\cap H\trianglelefteq H$. A complement $C$ of $Y$ in $H$ satisfies $XC=G$ and $X\cap C=Y\cap C=\{1\}$. Applying the Napolitani--Emaldi criterion again gives that $G$ is a $K$-group.

The transformation $r_1-1_V$ acts by multiplication by the function $\epsilon\mapsto\zeta^{\epsilon_1}-1$, which has no zero values. Its inverse is multiplication by a function depending only on the first coordinate, so this transformation is surjective on $V$. It follows that $[V,L]=[V,H]=V$. Since $H'=L$ and $L$ is abelian, we have $G'=V\semidirect L$, $G''=V$ and $G'''=\{1\}$. In particular $G$ has derived length three.

Finally, put~$N=G'$ and let~$W=\{f\in V:f(1,1,\ldots)=0\}$. Evaluation at the all-positive sequence is a surjective linear map $V\to k$, so $W$ has codimension one. The action of each $r_i$ multiplies the value at that sequence by~$\zeta$, hence $W$ is $L$-invariant and is normal in $N$. On the other hand $V$ has no one-dimensional $L$-invariant subspace: if~$0\ne f\in V_n$, choose $i>n$ and $\epsilon$ such that $f(\epsilon)\ne0$. Then $f(\epsilon^{(i)})=f(\epsilon)$, whereas the two multipliers for~$r_i$ at these sequences are distinct. Hence $r_i f$ cannot be a scalar multiple of $f$.

If~$C$ were a complement of $W$ in $N$, we would have $N=WC$ and $W\cap C=\{1\}$. In particular $V=W\oplus(C\cap V)$: writing $v=wc$ for~$v\in V$ gives $c=w^{-1}v\in C\cap V$, and the sum is direct because $W\cap C=\{1\}$. Thus $C\cap V$ is one-dimensional over $k$. Also the natural projection $N\to L$ maps $C$ onto $L$, since $W$ lies in its kernel. The subgroup $C\cap V$ is normalized by~$C$, and conjugation by an element of $C$ on $V$ is the action of its projection in $L$, since $V$ is abelian. Hence $C\cap V$ is an $L$-invariant one-dimensional subspace of $V$, a contradiction. This shows that $N$ is not a $K$-group and completes the proof.
\end{proof}

{
\begin{theorem}\label{derivedlenght}
Every normal subgroup of a metabelian $K$-group is a $K$-group.
\end{theorem}

\begin{proof}
Let~$G$ be a metabelian $K$-group and let~$N\trianglelefteq G$.
Put~$A=G'$ and $B=G/A$, so that both $A$ and $B$ are abelian.
Since $B$ is an abelian $K$-group, every subgroup of $B$ is a direct factor. By \cite[3.3.13]{Robinson1996}, $B$ is a direct sum of groups of prime order. In particular $B$ is periodic and, by \cite[3.3.12]{Robinson1996}, every subgroup of $B$ is a $K$-group.

Conjugation by $G$ on $A$ induces an action of $B$, since $A$ is abelian. Let $U$ be a $B$-invariant subgroup of $A$. Then $U\trianglelefteq G$, so $U$ has a complement $C$ in $G$. We have $A=U\times(A\cap C)$. Moreover, $A\cap C$ is normalized by $C$ and centralized by $U$, and hence is normal in $G=UC$. Thus every $B$-invariant subgroup of $A$ has a $B$-invariant direct complement in $A$. Regarding $A$ as an abelian group with operators $B$, we may apply \cite[3.3.13]{Robinson1996}: $A$ is a direct sum of minimal non-zero $B$-invariant subgroups. Equivalently, it is a completely reducible module over the group ring $\mathbb Z[B]$ (the ring of finite integral linear combinations of elements of $B$).

We next show that $A$ remains completely reducible when the action is restricted to any subgroup $B_0$ of $B$. It suffices to do this for a simple $\mathbb Z[B]$-module. Since $B$ is abelian, the group ring is commutative and such a module is isomorphic to $F=\mathbb Z[B]/\mathfrak m$ for a maximal ideal $\mathfrak m$. Let $\pi:\mathbb Z[B]\to F$ be the natural map and put $R=\pi(\mathbb Z[B_0])$. We show that $R$ is a field.

Take $0\ne r\in R$. Its inverse in $F$ is a finite integral linear combination of elements $\pi(b)$, $b\in B$. These elements have finite order and commute. The finitely many occurring in the combination therefore generate a finite subgroup $Q$ of $F^\times$. The element $r^{-1}$ lies in the image of the group ring $R[Q]$ in $F$. Since $R[Q]$ is a free $R$-module with basis $Q$, multiplication by a preimage of $r^{-1}$ satisfies its monic characteristic polynomial by the Cayley--Hamilton theorem. Applying the polynomial identity to $1$ and mapping to $F$, we obtain
$$ (r^{-1})^n+a_{n-1}(r^{-1})^{n-1}+\cdots+a_0=0,\qquad a_i\in R. $$
Multiplication by $r^{n-1}$ gives $r^{-1}\in R$, as required. Now $F$ is a vector space over $R$; a basis expresses it as a direct sum of one-dimensional $R$-spaces, which are simple $\mathbb Z[B_0]$-modules because the image of $\mathbb Z[B_0]$ is $R$. This proves the assertion without assuming that any of the modules is finite-dimensional over a prime field.

Put~$V=N\cap A$ and choose a complement $T$ of $V$ in $G$ (notice
that $V\trianglelefteq G$).  Then~$N=V\semidirect D, D=N\cap T.$
Since $D\simeq N/V\simeq NA/A\leq B$, the group $D$ is an abelian
$K$-group.  Its action on $V$ is induced by the action of its image
$NA/A$ on $A$.  By the preceding argument, $A$ is completely reducible as a group with operators $NA/A$. Its invariant subgroup $V$ is also completely reducible, by \cite[3.3.12]{Robinson1996}. Thus $V$ is a completely reducible $\mathbb Z[D]$-module.

Let~$M\trianglelefteq N$.  Since $M\cap V$ is $D$-invariant, there
is a $D$-invariant subgroup $U$ of $V$ such that $V=(M\cap V)\times U.$
Let~$q:N\to D$ be the natural epimorphism and choose a complement
$E$ of $q(M)$ in $D$.  Put~$L=U\semidirect E\leq N$.  If~$x\in M\cap L$,
then~$q(x)\in q(M)\cap E=\{1\}$, so $x\in(M\cap V)\cap U=\{1\}$.  Hence
$M\cap L=\{1\}$.  Moreover, $ML$ is a subgroup of $N$ since $M$ is
normal in $N$, and $V=(M\cap V)U\leq ML, q(ML)=q(M)E=D.$
Thus $ML=N$, and $L$ is a complement of $M$ in $N$.

We have proved that every normal subgroup of the soluble group $N$
has a complement.  The Napolitani--Emaldi criterion
\cite[Theorem~4.1]{FerraraTrombetti2022} now implies that $N$ is a
$K$-group.
\end{proof}

Together with Theorem~\ref{thm:B}, this shows that derived length
three is the smallest possible derived length of a soluble $K$-group
having a normal subgroup that is not a $K$-group.
\par}

\section{The probabilistic method for complementation}\label{sec:local}
The use of generation by two elements in the study of finite simple groups goes back to the question of Steinberg, answered by Guralnick and Kantor \cite{GuralnickKantor2000}. More recent results concern the number of elements that can be coupled with a given element to generate an almost simple group (see \cite{BGK2008,BurnessGuralnickHarper2021}). In our situation, generation alone does not suffice: the subgroup we use must also have trivial intersection with another given subgroup. We recall the elementary counting argument that allows us to combine these two requirements.

For a non-empty finite set $T$ and a condition $\mathcal E(t)$ on $t\in T$, write
$\Pr_{t\in T}(\mathcal E(t))=|\{t\in T:\mathcal E(t)\}|/|T|$. All probabilities below are proportions in finite sets.

\smallskip

Let~$G$ act on a finite set $\Omega$. For~$g\in G$, put $\fpr(g,\Omega)=|\operatorname{Fix}_\Omega(g)|/|\Omega|$, where $\operatorname{Fix}_\Omega(g)$ is the set of points fixed by $g$. This is the fixed-point ratio of $g$. In the action on the left cosets of $H\le G$, the coset $xH$ is fixed by $g$ if and only if $g^x\in H$. Consequently
$$\fpr(g,G/H)=\Pr_{x\in G}(g^x\in H)=\frac{|g^G\cap H|}{|g^G|}\le\frac{|C_G(g)|}{[G:H]}.$$
Indeed, each conjugate of $g$ occurs as $g^x$ for exactly $|C_G(g)|$ elements $x\in G$, and $|g^G\cap H|\le |H|$.
An action is transitive if it has just one orbit. A transitive action with point stabilizer $H$ is equivalent to the action on the left cosets of $H$ (the left-action version of \cite[1.6.6--1.6.7]{Robinson1996}). A transitive action on a set with at least two points is primitive if it preserves no partition other than the partition into singletons and the partition with one part; otherwise it is imprimitive. It is $2$-transitive if it is transitive on the ordered pairs of distinct points. By \cite[7.2.3]{Robinson1996}, the coset action on $G/H$, with $H<G$, is primitive precisely when $H$ is maximal: to apply that result to an action with kernel, pass to $G/\bigcap_{g\in G}H^g$, in which the image of $H$ is maximal precisely when $H$ is maximal in $G$. In particular the action of a simple group on the cosets of a proper subgroup is faithful.

The permutation character $\chi_H=1_H^G$ counts the fixed cosets (see \cite[Section~8.4]{Robinson1996}); in particular
$$\chi_H(1)=[G:H],\qquad \chi_H(g)=\frac{|C_G(g)|\,|g^G\cap H|}{|H|},\qquad \fpr(g,G/H)=\frac{\chi_H(g)}{\chi_H(1)}.$$
If $N_G(H)=H$, then $\chi_H(g)$ counts the conjugates of $H$ containing $g$. In the character tables the labels $rA,rB,\ldots$ distinguish classes of order $r$; power maps and class fusions describe powers and subgroup inclusions.

\begin{lemma}\label{lem:fixed-cosets-subgroups}
Let $G$ be a finite group and let $P,H\le G$. Let $P_1,\ldots,P_v$ represent the $H$-conjugacy classes of the $G$-conjugates of $P$ contained in $H$. Then the number of left cosets of $H$ fixed by all elements of $P$ is
$$\sum_{i=1}^v\frac{|N_G(P)|}{|N_H(P_i)|}.$$
If $P\le H$ and all the $G$-conjugates of $P$ contained in $H$ are conjugate in $H$, this number is $[N_G(P):N_H(P)]$. In particular this holds when $P\le H$ is a Sylow subgroup of $G$. If $N_G(H)=H$, the number of fixed cosets is the number of conjugates of $H$ containing $P$.
\end{lemma}
\begin{proof}
Choose $g_i\in G$ with $P^{g_i}=P_i$. The coset $gH$ is fixed by all of $P$ if and only if $P^g\le H$. The set of $g$ for which $P^g$ is conjugate to $P_i$ in $H$ is $N_G(P)g_iH$, since $P^g=P^{g_i h}$ if and only if $g(g_i h)^{-1}\in N_G(P)$. Its cardinality is $|N_G(P)|\,|H|/|N_H(P_i)|$, by the product formula for subgroups and $N_G(P)^{g_i}=N_G(P_i)$. Divide by $|H|$ and sum over $i$. If $P$ is a Sylow subgroup of $G$ contained in $H$, its conjugates in $H$ are Sylow subgroups of $H$. The last assertion follows from the bijection $gH\mapsto gHg^{-1}$ when $N_G(H)=H$.
\end{proof}

\begin{lemma}\label{lem:normal-subgroup-orbits}
Let $G$ act transitively on a finite set $\Lambda$, let $H\trianglelefteq G$, and let $\lambda\in\Lambda$. The number of $H$-orbits is $c=[G:HG_\lambda]$, where $G_\lambda$ is the stabilizer of $\lambda$. All these orbits have equal size. In particular, if $G=HL$ for a subgroup $L\le G$, the action of $H$ on $G/L$ is equivalent to its action on $H/(H\cap L)$, and $\fpr(h,G/L)=\fpr(h,H/(H\cap L))$ for every $h\in H$. For $g\in G$, the proportion of points in any one of these orbits which are fixed by $g$ is at most $c\fpr(g,\Lambda)$.
\end{lemma}
\begin{proof}
Identify $\Lambda$ with the left cosets of $G_\lambda$. The points $gG_\lambda$ and $g'G_\lambda$ lie in the same $H$-orbit precisely when $g'\in HgG_\lambda=gHG_\lambda$. Thus the orbits correspond to the left cosets of $HG_\lambda$. They have equal size because $G$ permutes them transitively. When $G=HL$, there is just one $H$-orbit on $G/L$ and the stabilizer in $H$ of the coset $L$ is $H\cap L$. The orbit--stabilizer theorem in the form just recalled proves the assertion about the two actions. Each orbit has $|\Lambda|/c$ points and contains at most as many fixed points of $g$ as $\Lambda$ does. This proves the bound.
\end{proof}

For $S\trianglelefteq G$, $C\le G$ and $b\in S$, put
$$\eta_{b,S}^G(C)=\Pr_{s\in S}(\gen{b,C^s}<G).$$
We write $\eta_b^G(C)$ or $\eta_b(C)$ when the omitted groups are clear. For each subgroup $L$ of prime order in a finite group, let $z_L$ denote any generator of $L$. Its fixed points in any group action are precisely the points fixed by $L$, independently of the choice of generator.

The following lemma combines two elementary counting arguments. The first is also used for regular orbits of cyclic groups (see \cite[Lemma~2.4]{GuestSpiga2017}). The second, which generalizes the maximal-subgroup estimate for a cyclic subgroup (see \cite[Lemma~3.17(i)]{BurnessGuralnickHarper2021}), allows us to test generation in a subgroup $SD$ of $G$.

\begin{lemma}\label{lem:local-counting}
Let~$G$ be a finite group, $S\trianglelefteq G$, $C\le G$ with $SC=G$, and put $K=C\cap S$. Suppose that $\{1\}\ne B\le J<S$, take $1\ne b\in B$, and let $M_J$ be a maximal subgroup of $S$ containing $J$. Then the following hold.
\begin{enumerate}[label=\textup{(\roman*)}]
\item We have
$$\Pr_{s\in S}(K^s\cap J\ne\{1\})\le \sum_{\substack{L\le K\\ |L|\text{ prime}}}\fpr(z_L,S/M_J).$$
If $K$ is cyclic and every prime-order element of $S$ has fixed-point ratio at most $c$ on $S/M_J$, the sum is at most $c\omega(|K|)$.
\item For any $b\in S$ and $D\le G$, put $Y=SD$. Independently of the hypotheses on $C,B,J$ and $M_J$, we have
$$\eta_{b,S}^Y(D)\le\sum_{M\in\mathcal M_Y(D)}\fpr(b,Y/M),$$
where $\mathcal M_Y(D)$ is the set of maximal subgroups of $Y$ containing $D$.
\item For every $D\le C$, the proportion of $s\in S$ such that $C^s\cap J=\{1\}$ and $\gen{B,C^s}=G$ is at least
$$1-\eta_{b,S}^{SD}(D)-\Pr_{s\in S}(K^s\cap J\ne\{1\}).$$
In particular, one may replace the last probability by the sum in (i). If $K$ has $m$ subgroups of prime order and every prime-order element of $S$ has fixed-point ratio at most $c$ on $S/M_J$, the conclusion follows whenever $\eta_{b,S}^{SD}(D)+cm<1$.
\item If $C=\gen{x}$, put $a=[G:S]$. Then $K=\gen{x^a}$ and $x^G=x^S$. If
$$\eta_{b,S}^G(C)+\sum_{r\in\pi(K)}\fpr(z_r,S/M_J)<1,$$
where $z_r$ generates the unique subgroup of order $r$ in $K$, some $S$-conjugate of $C$ has trivial intersection with $J$ and generates $G$ together with $B$. In particular, if every element of prime order has fixed-point ratio at most $c$ on $S/M_J$, it suffices that $\eta_{b,S}^G(C)+c\omega(|K|)<1$. Since $K\le S$, this holds in particular if $\eta_{b,S}^G(C)<1/2$ and $2c\omega(|S|)\le1$.
\item If $|K|$ is prime and $\gen{b,K^s}=S$ for some $s\in S$, then $C^s\cap J=\{1\}$ and $\gen{B,C^s}=G$.
\end{enumerate}
\end{lemma}
\begin{proof}
If $K^s\cap J\ne\{1\}$, then $L^s\le J$ for some subgroup $L$ of $K$ of prime order, by Cauchy's theorem. Summing the probabilities $\Pr_{s\in S}(z_L^s\in M_J)$ gives (i).

For (ii), if $\gen{b,D^s}<Y$, some $M\in\mathcal M_Y(D)$ contains $b^{s^{-1}}$. Since $D\le M$ and $Y=SD$, we have $Y=SM$. By Lemma~\ref{lem:normal-subgroup-orbits}, $Y/M$ and $S/(S\cap M)$ are equivalent as $S$-sets. The coset formula gives $\Pr_{s\in S}(b^{s^{-1}}\in M)=\fpr(b,S/(S\cap M))=\fpr(b,Y/M)$. Summing over all the maximal subgroups containing $D$ proves (ii).

If $\gen{b,D^s}=SD$, then $\gen{B,C^s}$ contains both $S$ and $C^s$, hence is $G$. Moreover, $C^s\cap J=K^s\cap J$. Subtracting the proportions for which either condition fails proves (iii).

If $C=\gen{x}$, the order of $xS$ is $a$, so $K=\gen{x^a}$; also $G=\gen{x}S$ gives $x^G=x^S$. As $K$ is cyclic, (iv) follows from (i) and (iii) with $D=C$.

Finally, under the hypotheses of (v), $K^s\cap J\ne\{1\}$ would give $K^s\le J$ and hence $S=\gen{b,K^s}\le J$, a contradiction. The generation assertion follows as in (iii).
\end{proof}

An existence theorem for generating pairs does not by itself ensure that the chosen supplement avoids $J$. We therefore use the generation estimates for the actual elements or subgroups appearing in the construction, rather than only the existence conclusion of a generation theorem.

\subsection{Enlarging a supplement of a smaller group}
The next two lemmas use only finite abelian groups. They give a supplement with a bound on the number of its prime-order subgroups in a specified normal subgroup. The $p$-rank of a finite abelian group is the minimum number of generators of its Sylow $p$-subgroup, or equivalently the dimension over $\mathbb F_p$ of its subgroup of elements of order dividing $p$.

\begin{lemma}\label{lem:small-invariant-lift}
Let $L$ be a finite abelian $p$-group, let $H\le L$ be invariant under an automorphism $\alpha$ of $L$, and suppose that $\alpha^{p^a u}=1$, where $a\ge0$ and $u$ is a positive integer prime to $p$. If $\alpha^{p^a}$ induces the identity on $L/H$ and $L/H$ can be generated by $\ell$ elements, then there exists an $\alpha$-invariant subgroup $L_0\le L$ such that $L=L_0H$ and $L_0$ can be generated by at most $\ell p^a$ elements.
\end{lemma}
\begin{proof}
Put $\beta=\alpha^{p^a}$. For $t\in L$ the product $t\beta(t)\ldots\beta^{u-1}(t)$ belongs to $C_L(\beta)=\{v\in L:\beta(v)=v\}$, since $L$ is abelian and $\beta^u=1$. Its image in $L/H$ is $(tH)^u$. Taking $u$th powers is a bijection of $L/H$, so $C_L(\beta)H=L$. Choose $t_1,\ldots,t_\ell$ in $C_L(\beta)$ whose images generate $L/H$. The subgroup generated by the $\alpha^j(t_i)$, for $1\le i\le\ell$ and $0\le j<p^a$, maps onto $L/H$ and is $\alpha$-invariant because $\alpha^{p^a}(t_i)=t_i$.
\end{proof}

\begin{lemma}\label{lem:abelian-enlargement}
Let~$S\le N$ be normal subgroups of a finite group $G$, and suppose that $G=N\gen{x}$ and $|G:N|=d$. Put~$z=x^d$. Suppose that $L\le N$ is an abelian subgroup normalized by~$x$, that $N=SL$ and that $z$ centralizes $L$. Put~$R=\gen{x,L}$. Then~$RS=G$, $R\cap N=L\gen{z}$, and $K=R\cap S=(L\gen{z})\cap S$ is abelian. If~$z\in S$, then~$K=(L\cap S)\gen{z}$. If~$L$ is a $p$-group, for a prime $p$, the part of $K$ of order prime to $p$ is cyclic and its order divides the order of $z$.

In particular, suppose that $N/S$ is a $p$-group and that $A$ is an abelian subgroup of $N$, normalized by~$x$, with~$N=SA$ and $z\in A$. Let $k$ be the $p$-rank of $A\cap S$ and $v$ the number of primes other than $p$ dividing $|z|$. Then $L$ may be taken to be the Sylow $p$-subgroup of $A$, and the number of prime-order subgroups of $K$ is at most $(p^k-1)/(p-1)+v$.

Moreover, write $d=p^au$ with $p\nmid u$, and suppose that $N/S$ can be generated by $\ell$ elements and that conjugation by $x^{p^a}$ induces the identity on $N/S$. Then $L$ may instead be chosen so that the same bound holds with $k$ replaced by $\min(k,\ell p^a+1)$.
\end{lemma}
\begin{proof}
As $x$ normalizes $L$, we have $R=L\gen{x}$, and $lx^i\in N$ if and only if $d\mid i$. Thus $R\cap N=L\gen{z}$, which is abelian since $[L,z]=\{1\}$. Also $RS$ contains $LS=N$ and $x$, so $RS=G$. Intersecting with $S$ proves the assertions concerning $K$. If $L$ is a $p$-group, the subgroup of $L\gen{z}$ of order prime to $p$ is the corresponding subgroup of $\gen{z}$.

Now suppose $A$ is as in the second paragraph. Its Sylow $p$-subgroup $L$ is characteristic in $A$, maps onto $N/S$ and centralizes $z$. Since $K\le A\cap S$, its subgroup of elements of order dividing $p$ has at most $p^k$ elements. Each subgroup of order $p$ has $p-1$ non-identity elements, and two distinct such subgroups intersect trivially. Hence there are at most $(p^k-1)/(p-1)$ of them. For the other primes there is at most one subgroup of each order, by the first part.

For the improved bound let $\alpha$ be conjugation by $x$ on $L$. Then $\alpha^d=1$ since $x^d\in A$, and the quotient $L/(L\cap S)\simeq N/S$ satisfies the hypotheses of Lemma~\ref{lem:small-invariant-lift}. We obtain an $x$-invariant subgroup $L_0\le L$ generated by at most $\ell p^a$ elements with $SL_0=N$. Taking $R=\gen{x,L_0}$, its intersection with $N$ is $L_0\gen{z}$. The Sylow $p$-subgroup of this abelian group is generated by at most $\ell p^a+1$ elements, since the $p$-part of $\gen{z}$ is cyclic. The $p$-rank of a subgroup of a finite abelian group is at most that of the group, by inclusion of the subgroups of elements of order dividing $p$. As $K\le A\cap S$, the improved bound follows. The part of $K$ of order prime to $p$ is unchanged.
\end{proof}

\subsection{Consequences for almost simple groups}
Suppose now that $S$ is non-abelian finite simple and let~$H_1,\ldots,H_k$ represent the conjugacy classes of its maximal subgroups. For~$b,t\in S$, part (ii) of Lemma~\ref{lem:local-counting}, with~$G=S$ and $D=\gen{t}$, gives
$$
\Pr_{s\in S}(\gen{b,t^s}<S)\le\sum_{i=1}^k\frac{\chi_{H_i}(t)\chi_{H_i}(b)}{\chi_{H_i}(1)}.
$$
Indeed, there are $\chi_{H_i}(t)$ members of the $i$th class containing $t$, and each contributes the fixed-point ratio $\chi_{H_i}(b)/\chi_{H_i}(1)$. Now suppose that $S<X\le\Aut(S)$, that $C$ supplements $S$ in $X$, and that $P=C\cap S$ has prime order. Given $\{1\}\ne B\le J<S$, take $1\ne b\in B$ and a generator $t$ of $P$. If the displayed sum is less than one, part (v) of the lemma gives an $S$-conjugate of $C$ with trivial intersection with~$J$ that generates $X$ together with~$B$.

In applying Lemma~\ref{lem:local-counting} to almost simple groups it suffices to take $b$ of prime order and to check the intersection bound for maximal subgroups of $S$ containing $J$.

\begin{lemma}\label{sa:lem:unique-maximal-mate}
Let $S$ be a non-abelian finite simple group and let $\{1\}\ne P<S$ be contained in a unique maximal subgroup $H$ of $S$. For every $1\ne b\in S$,
$$\Pr_{s\in S}(\gen{b,P^s}\ne S)=\fpr(b,S/H)<1.$$
In particular there exists $s\in S$ such that $\gen{b,P^s}=S$.
\end{lemma}
\begin{proof}
The subgroup $P^s$ is contained in the unique maximal subgroup $H^s$. Hence $\gen{b,P^s}\ne S$ if and only if $b\in H^s$. The proportion of such $s$ is $\fpr(b,S/H)$, by the coset formula above. The action on $S/H$ is faithful by simplicity, so $b$ does not fix every coset.
\end{proof}

\subsection{Supplements obtained from normalizers}
We collect here the group-theoretic constructions of supplements with a prescribed intersection or a bound on its prime-order subgroups. We use the Frattini argument (\cite[5.2.14]{Robinson1996}) and Hall's theorem for finite soluble groups.

\begin{lemma}\label{lem:sylow-normalizer-quotient}
Let $G$ be a finite group, let $A\trianglelefteq G$ and let $P$ be a Sylow $r$-subgroup of $G$. Then $N_{G/A}(PA/A)=AN_G(P)/A$. In particular $|N_G(P)|=|N_A(P)|\,|N_{G/A}(PA/A)|$. If $A\le C_G(P)$, the first factor is $|A|$.
\end{lemma}
\begin{proof}
Let $V$ be the inverse image of $N_{G/A}(PA/A)$ in $G$. Then $PA\trianglelefteq V$ and $P$ is a Sylow $r$-subgroup of $PA$. By the Frattini argument, $V=PA N_V(P)=AN_G(P)$: indeed $N_G(P)\le V$ and $P\le N_G(P)$. Apply the quotient map to obtain the first formula. Its restriction to $N_G(P)$ has kernel $N_A(P)$, giving the second formula.
\end{proof}

\begin{lemma}\label{rev:lem:sylow-prime-centralizer}
Let~$S$ be a normal subgroup of a finite group $X$ and let~$P$ be a Sylow $r$-subgroup of $S$ of prime order $r$. If~$C_S(P)=P$ and $|N_S(P)|=r(r-1)$, then~$R=C_X(P)$ satisfies $RS=X$ and $R\cap S=P$.
\end{lemma}
\begin{proof}
The conjugation homomorphism $N_S(P)\to\Aut(P)$ is onto, since its kernel is $P$ and its image has order $r-1$. Hence $N_X(P)=N_S(P)C_X(P)$. By the Frattini argument $X=SN_X(P)=SC_X(P)$; also $C_X(P)\cap S=C_S(P)=P$.
\end{proof}

The following application of Hall's theorem will be used for normalizers of Sylow subgroups as well as of cyclic subgroups. A Hall $\Pi$-subgroup of a finite group is a subgroup whose order has all its prime divisors in $\Pi$ and whose index has no prime divisor in $\Pi$.

\begin{lemma}\label{lem:sylow-hall-supplement}
Let $S\trianglelefteq X$ be finite groups and let $P\le S$ with $X=SN_X(P)$. Suppose that $N_S(P)/P$ and $X/S$ are soluble. Let $\Pi$ be a set of primes containing all prime divisors of $|X/S|$. Then there is a subgroup $R$ of $N_X(P)$ containing $P$ such that $RS=X$, $R/P$ is a Hall $\Pi$-subgroup of $N_X(P)/P$, and $(R\cap S)/P$ is a Hall $\Pi$-subgroup of $N_S(P)/P$.

If all prime divisors of $|P|$ belong to $\Pi$, then $R$ and $R\cap S$ are Hall $\Pi$-subgroups of $N_X(P)$ and $N_S(P)$ respectively, and $R\cap S$ contains every normal $\Pi$-subgroup of $N_S(P)$. In particular, if $P$ is a Sylow $r$-subgroup of $S$, $N_S(P)$ and $X/S$ are soluble and $r\in\Pi$, this last assertion applies by the Frattini argument.
\end{lemma}
\begin{proof}
Write $N=N_X(P)/P$ and $H=N_S(P)/P$. We have $H\trianglelefteq N$ and $N/H\simeq X/S$. Hence $N$ is soluble. By Hall's theorem \cite[9.1.7]{Robinson1996}, $N$ has a Hall $\Pi$-subgroup $L$. The index $[N:LH]$ divides both $[N:L]$ and $[N:H]$, which are relatively prime, so $LH=N$. Also $[H:L\cap H]=[N:L]$, and $L\cap H$ is a Hall $\Pi$-subgroup of $H$. The inverse image $R$ of $L$ in $N_X(P)$ therefore has all the required properties. If $P$ is a $\Pi$-group, taking inverse images preserves the Hall $\Pi$-property. For a normal $\Pi$-subgroup $A$ of $N_S(P)$, the product $A(R\cap S)$ is a $\Pi$-subgroup of $N_S(P)$ containing its Hall $\Pi$-subgroup $R\cap S$. The two must be equal, so $A\le R\cap S$.
\end{proof}

The following elementary observation is useful when the intersection of a supplement with $S$ is not cyclic.

\begin{lemma}\label{lem:prime-subgroups-quotient}
Let~$K$ be a finite group and let~$A$ be a normal subgroup of $K$. For every prime $r$, let~$n_r(H)$ denote the number of subgroups of order $r$ in a finite group $H$. Then
$$n_r(K)\le n_r(A)+|A|n_r(K/A).$$
In particular, if~$A$ and $K/A$ are cyclic, then $K$ has at most $\omega(|A|)+|A|\omega(|K:A|)$ subgroups of prime order, where~$\omega(m)$ is the number of distinct prime divisors of $m$.
\end{lemma}
\begin{proof}
Let~$L\le K$ have order $r$ and not be contained in $A$. Then $L\cap A=\{1\}$, so the quotient map induces an isomorphism of $L$ onto a subgroup $\overline L$ of order $r$ in $K/A$. Fix a generator $\overline x$ of $\overline L$. Each subgroup $L$ mapping onto $\overline L$ contains exactly one element mapping to $\overline x$, and this element generates $L$. There are at most $|A|$ choices, since the inverse image of $\overline x$ is a coset of $A$. Summing over the subgroups $\overline L$ proves the inequality. The last assertion follows by summing over the primes, since a finite cyclic group has exactly one subgroup of each order dividing its order.
\end{proof}

\section{Alternating and sporadic groups}\label{sec:alt-sporadic}

\subsection{Alternating groups}
By \cite[Theorem~5.2.1]{GLS1998}, $\Aut(A_n)=S_n$ for $n\ge5$, $n\ne6$, while $A_6\simeq\PSL_2(9)$ and $\Aut(A_6)\simeq\operatorname{P\Gamma L}_2(9)$. In the small degrees we construct supplements with small cyclic intersections with $A_n$. For $n\ge9$ we use a long cycle and a disjoint transposition, choosing the cycle so that its cyclic subgroup avoids the given maximal subgroup.

\begin{proposition}\label{sa:prop:alternating}
Let~$S=A_n$, where~$n\ge5$, and let~$S<X\leq\Aut(S)$. If~$\{1\}\ne B\le J<S$ and $X=SN_X(J)$, then there exists $E\le X$ such that $E\cap J=\{1\}$ and $\gen{B,E}=X$.
\end{proposition}
\begin{proof}
Choose a prime-order element $b\in B$. We first dispose of the small degrees.

\par\medskip\indent\textbf{Claim 1.} \textit{The assertion holds if $n=6$.}

Identify $S$ with $\PSL_2(9)$. In the projective action on $\mathbb P^1(\mathbb F_9)$, choose a generator $\nu$ of $\mathbb F_9^*$ and let~$\delta:x\mapsto\nu x$ and $\phi:x\mapsto x^3$. The subgroup $H=\gen{\delta,\phi}$ maps onto $\Out(S)$ and $H\cap S=K=\gen{\delta^2}\simeq C_4$. For every $S<X\leq\Aut(S)$ we therefore have a supplement $R=H\cap X$ with~$R\cap S=K$.

Let~$w$ generate $K$. In the notation of \cite[Section~11.5-3, proof of (c)]{BreuerProbGen2012}, the unique class of elements of order four in $A_6$ has non-generation probability $29/45$ with an involution (there are $45$ involutions). Conjugating both generators by $s^{-1}$ shows that the same probability is obtained by fixing $b$ and varying $w^s$. For the other prime orders we use the five permutation characters $\chi_i$ of the maximal-subgroup actions listed in the proof of (a) of that section; see also \cite{AtlasA6}. Their values at elements of orders two, three, four and five are as follows (the two classes of order three and of order five are kept separate):
$$
\begin{array}{c|rrrrrr}
\chi_i(1)&2A&3A&3B&4A&5A&5B\\\hline
6&2&3&0&0&1&1\\
6&2&0&3&0&1&1\\
10&2&1&1&2&0&0\\
15&3&3&0&1&0&0\\
15&3&0&3&1&0&0
\end{array}
$$
The labels in the first row indicate the conjugacy classes at which the characters are evaluated. As explained in Section~\ref{sec:local}, $\chi_i(w)$ is the number of conjugates of the corresponding maximal subgroup containing $w$, and $\chi_i(b)/\chi_i(1)$ is the proportion of conjugates of $b$ lying in one such subgroup. Thus Lemma~\ref{lem:local-counting}\textup{(ii)} bounds the probability of non-generation by $2/10+3/15=2/5$ for elements of order three, and by zero for elements of order five. For all prime-order $b$, the probability is therefore at most $29/45$. The unique involution $z$ of $K$ determines whether $K^s$ meets $J$ non-trivially. If $M<S$ is maximal with $J\le M$, the same table gives $\fpr(z,S/M)\le1/3$. The sum of the two bad probabilities is at most $29/45+1/3=44/45<1$. Lemma~\ref{lem:local-counting}\textup{(iii)} proves Claim 1.

\par\medskip\indent\textbf{Claim 2.} \textit{The assertion holds if $n\in\{5,7,8\}$.}

In these three degrees $X=S_n$.

For~$n=5$, there is a $3$-cycle $c$ with~$\gen{b,c}=A_5$. If~$b=(1\ 2)(3\ 4)$ take $c=(1\ 3\ 5)$; if~$b=(1\ 2\ 3)$ take $c=(3\ 4\ 5)$, after relabelling. In either case the generated group is transitive and its order is divisible by~$15$. If~$b$ has order five, any $3$-cycle gives the same divisibility. The maximal-subgroup orders of $A_5$ are $12,10,6$, so generation follows.

For~$n=5$, let $d$ be the transposition on the two letters outside the support of $c$. Then $R=\gen{c,d}$ supplements $S$ and $R\cap S=\gen{c}$ has prime order. Apply Lemma~\ref{lem:local-counting}\textup{(v)}.

For~$n=7,8$, identify seven letters with $\mathbb F_7$, put $P=\gen{t}$ where $t:x\mapsto x+1$, and let $u:x\mapsto-x$ (both fix the eighth letter when $n=8$). Then $utu^{-1}=t^{-1}$, and $u$ is a product of three transpositions. Hence $R=\gen{P,u}$ supplements $S$, has order $14$, and $R\cap S=P$. It suffices to find $s\in S$ with $\gen{b,P^s}=S$, by Lemma~\ref{lem:local-counting}\textup{(v)}. For~$n=7$, this follows from \cite[Section~11.5-4(a)]{BreuerProbGen2012}: the sum of the proportions of the class of any non-identity element lying in the maximal subgroups containing a fixed element of order seven is at most $2/5$. The two classes of $7$-cycles consist of generators of conjugate Sylow $7$-subgroups, so the bound applies to our subgroup $P$. It remains to consider $n=8$.

For $n=8$, the maximal subgroups of order divisible by seven have indices $8,15,15$ (see \cite[entry $A_8$]{Atlas1985} and the \href{https://www.math.rwth-aachen.de/~Thomas.Breuer/ctbllib/ctbltoc/data/A8.html}{Character Table Library}). Under the isomorphism $A_8\simeq\operatorname{GL}_4(2)$, the last two actions are on the non-zero vectors and on the hyperplanes, respectively. Their permutation characters coincide, since a matrix and its inverse transpose have fixed spaces of the same dimension. Write $\chi_8,\chi_{15}$ for the two characters. The first counts fixed letters and the second has value $2^{\dim C_V(b)}-1$ on $b$, where $V=\F_2^4$. Thus $\chi_8(t)=\chi_{15}(t)=1$, and the permutation-character bound in Section~\ref{sec:local} is $\chi_8(b)/8+2\chi_{15}(b)/15$. For the prime-order cycle types its values are bounded as follows:
$$
\begin{array}{c|rrrrrr}
\text{cycle type}&2^2&2^4&3&3^2&5&7\\\hline
\chi_8&4&0&5&2&3&1\\
\chi_{15}&3&7&0&3&0&1
\end{array}
$$
The values of $\chi_{15}$ are those in \cite[Table~5]{BasheerMoori2021}, with the class labels of the ATLAS: $2A,2B$ have cycle types $2^4,2^2$, and $3A,3B$ have types $3,3^2$, respectively. In every case the bound is at most $14/15$. Lemma~\ref{lem:local-counting}\textup{(v)} proves Claim 2.

Assume henceforth that $n\ge9$; then $X=S_n$. Since $J$ is a non-trivial proper subgroup of the simple group $S$, the normalizer $N_X(J)$ is proper in $X$. Also $X=SN_X(J)$ implies $N_X(J)\not\le S$. Take a maximal subgroup $M$ of $X$ containing $N_X(J)$, so that $b\in J\le M$ and $M\not\le S$.
Write $\Omega=\{1,\ldots,n\}$, and set $m=n-2$ if $n$ is odd and $m=n-3$ if $n$ is even. In both cases $m$ is odd and $m>n/2$. For a permutation $g$ its support is the set of points it moves.

\par\medskip\indent\textbf{Claim 3.} \textit{We can choose a set $F$ of size $n-m$ and a transposition $x=(u\ v)$ on $F$ satisfying the following conditions: if $n$ is odd, $F^b\ne F$; if $n$ is even, $F=\{w,u,v\}$, where $w^b\in\{u,v\}$ and $\{u^b,v^b\}\not\subseteq F$. For any such choice and any $m$-cycle $d$ on $\Omega\setminus F$, we have $\gen{b,dx}=S_n$ and $\gen{dx}\cap A_n=\gen d$.}

If $n$ is odd and $b$ has odd prime order, choose a moved point $u$ and put $v=u^b$; then $v^b\notin\{u,v\}$. If $b$ is an involution, choose $u,v$ from distinct transpositions of $b$ (there are at least two because $b$ is even). Take $F=\{u,v\}$. If $n$ is even and $b$ has odd prime order, choose a moved point $w$, put $u=w^b$ and $z=u^b$, and choose $v$ outside $\{w,u,z\}$. If $b$ is an involution, choose two of its transpositions $(w\ u)$ and $(v\ z)$. In both even-degree cases take $F=\{w,u,v\}$. These choices satisfy the stated conditions.

Put $H=\gen{b,dx}$. Because $m$ is odd and $d,x$ commute, $(dx)^2=d^2$ generates $\gen d$, and $x=d^{-1}(dx)\in H$. The orbits of $\gen{dx}$ are $\Omega\setminus F$, $\{u,v\}$ and, in even degree, $\{w\}$. In odd degree $b$ joins the first two orbits; in even degree it joins the singleton to $\{u,v\}$ and joins $\{u,v\}$ to $\Omega\setminus F$. Hence $H$ is transitive.

Suppose $H$ preserves a partition of $\Omega$ into blocks of common size $k$, where $1<k\le n/2$. Each block meeting $F$ is fixed setwise by $d$, because it meets its image under $d$. Such a block cannot meet $\Omega\setminus F$, since it would then contain the whole orbit of size $m>n/2$. Thus $F$ is a union of blocks and $k$ divides $|F|$. In odd degree this forces $k=2$, contrary to $k\mid n$. In even degree it forces $k=3$ and $F$ is a block. But $w^b\in F\cap F^b$ and one of $u^b,v^b$ lies outside $F$, so $F^b$ is neither equal to nor disjoint from $F$, a contradiction. Therefore $H$ is primitive. A primitive group containing a transposition is the symmetric group: form the graph on $\Omega$ whose edges are the supports of the $H$-conjugates of $x$. The components give an $H$-invariant partition, and some component has at least two points; hence the graph is connected. Along any path, conjugating successive edge transpositions gives the transposition interchanging the endpoints. Thus the edge transpositions generate $S_n$ and belong to $H$. Finally $dx$ is odd, so $\gen{dx}\cap A_n=\gen{(dx)^2}=\gen d$. This proves Claim 3.

\par\medskip\indent\textbf{Claim 4.} \textit{If $M$ is intransitive or imprimitive, we can make the choices in Claim 3 so that $\gen d\cap M=\{1\}$.}

First suppose $M$ is intransitive. Choose one orbit $\Delta$ of $M$; both $\Delta$ and its complement are non-empty unions of $\gen b$-orbits. We choose $F$ so that neither $\Delta$ nor its complement is contained in $F$. For odd $n$ use the choice in Claim 3: a pair from one odd cycle leaves another point of that cycle outside $F$, and a pair from two transpositions leaves their partners outside $F$. For even $n$ and $b$ of odd order, choose $w,u,z$ as in Claim 3. They lie on the same side of the partition $\{\Delta,\Omega\setminus\Delta\}$. Choose $v$ in the other side if it has at least two points; if it is a singleton, choose $v$ on the first side outside $\{w,u,z\}$, possible because $n\ge9$. For even $n$ and $b$ an involution, choose $(w\ u)$ in a side of size greater than two and then another transposition $(v\ z)$ of $b$. Such a first transposition exists because there are two sides, $n\ge9$, and at least two transpositions. If the second transposition is on the first side then $z$ remains outside $F$ and the other side is disjoint from $F$; otherwise $z$ remains on the other side and the first has a point besides $w,u$. Thus $I=\Delta\setminus F$ is a non-empty proper subset of $\Omega\setminus F$, preserved by the pointwise stabilizer of $F$ in $M$.

If $M$ is transitive and imprimitive, use any choice in Claim 3 and take a non-trivial system of blocks for $M$. In odd degree the block size divides the odd integer $n$ and is at least three, so $F$ is not a union of blocks. In even degree $F$ could be a union of blocks only if it were a block of size three; this is excluded by the conditions on $b$ in Claim 3. Choose a block $Q$ meeting $F$ but not contained in it. The set $I=Q\setminus F$ is non-empty and has size at most $n/2<m$. Any element of $M$ fixing $F$ pointwise fixes a point of $Q$, so preserves $Q$ and $I$.

In both cases choose the cyclic ordering of $d$ so that all points of $I$ are consecutive. If $d^j\in M$ then $d^j$ fixes $F$ pointwise and preserves $I$. It therefore fixes the unique point of $I$ whose predecessor under $d$ is outside $I$. As a non-identity power of an $m$-cycle fixes no point of its support, $d^j=1$. This proves Claim 4.

\par\medskip\indent\textbf{Claim 5.} \textit{If $M$ is primitive, every choice of $F$ in Claim 3 admits an $m$-cycle $d$ on $\Omega\setminus F$ with $\gen d\cap M=\{1\}$.}

Let $M_{(F)}=\{g\in M:f^g=f\text{ for all }f\in F\}$. There are $(m-1)!$ cycles of length $m$ on the complement of $F$. If $\gen d\cap M\ne\{1\}$, it contains the unique subgroup of order $r$ in $\gen d$ for some prime $r\mid m$, and consequently $d^{m/r}\in M_{(F)}$. Put $j=m/r$. In the symmetric group on $\Omega\setminus F$, the elements with $j$ disjoint $r$-cycles form a single conjugacy class of size $m!/(r^j j!)$: the centralizer of such an element consists of permutations of the $j$ cycles and independent powers of them. The map $d\mapsto d^j$ from the $m$-cycles to this class commutes with conjugation, and its image is non-empty, hence is the entire class. The fibres have the same size, namely $(m-1)!/(m!/(r^j j!))=r^{j-1}(j-1)!$. As there are at most $|M_{(F)}|$ possible images belonging to $M_{(F)}$, the proportion of cycles whose cyclic subgroup meets $M$ non-trivially is at most
$$
 |M_{(F)}|\rho(m),\qquad
 \rho(m)=\sum_{\substack{r\mid m\\r\text{ prime}}}
 \frac{r^{m/r-1}(m/r-1)!}{(m-1)!}.
$$
We show that this bound is strictly less than one, without enumerating the primitive groups of small degree. Since $M<S_n$ and $M\not\le A_n$, it does not contain $A_n$. By Mar\'oti's order bound \cite[Lemma~3.2 and Corollary~1.2]{Maroti2002}, $|M|\le95040^{n/12}< (8/3)^n<3^n$; here $95040<(8/3)^{12}$. Moreover, by \cite[Lemma~3.3(i)]{Maroti2002}, if $|M|>2^n$ then $M$ is $2$-transitive. Because $M$ is transitive and $F$ contains at least two points, the orbit-stabilizer formula gives $|M_{(F)}|\le |M|/n$, with the sharper bound $|M|/(n(n-1))$ if $M$ is $2$-transitive (apply the formula to an ordered pair of distinct points).

For $9\le n\le12$ we use $|M_{(F)}|\le L_n$, where
$$L_n=\max\left\{\frac{2^n}{n},\frac{(8/3)^n}{n(n-1)}\right\};$$
indeed the first bound applies if $|M|\le2^n$ and the second otherwise. For $13\le n\le18$ use $L_n=3^n/n$. The entries of the following table are $1000 L_n\rho(m)$ rounded up to integers. To make the substitutions explicit, the row indexed by $m$ specifies the length of the cycle, and the values of $\rho(m)$ are given immediately below.
$$
\begin{array}{c|rrrrrrrrrr}
 n&9&10&11&12&13&14&15&16&17&18\\\hline
 m&7&7&9&9&11&11&13&13&15&15\\
 \text{bound}&132&281&197&438&34&95&2&6&174&493
\end{array}
$$
Here $\rho(7)=1/720$, $\rho(9)=18/8!=1/2240$, $\rho(11)=1/10!$, $\rho(13)=1/12!$ and $\rho(15)=(3^4\cdot4!+5^2\cdot2!)/14!$. For example, when $n=12$, the two bounds for $1000 L_n\rho(9)$ are $1000\cdot2^{12}/(12\cdot2240)$ and $1000(8/3)^{12}/(12\cdot11\cdot2240)$, both at most $438$. Each entry is less than $1000$.

For $n\ge19$, we have $m\ge17$. Put $k=\lfloor m/3\rfloor$. For each prime divisor $r$ of the odd integer $m$, the integer $j=m/r$ lies between one and $k$, and the corresponding summand in $\rho(m)$ is $(m/j)^j j!/m!$. The sequence $(m/j)^j j!$ increases for $1\le j\le k$, since the ratio of successive terms is $m(j/(j+1))^j>m/3>1$, using $(1+1/j)^j<3$. There are at most $m/3$ prime divisors of $m$, because the integers $m/r$ are distinct. As $n\le m+3$ and $m<n$, we obtain
$$
 |M_{(F)}|\rho(m)\le\frac{3^n}{n}\rho(m)
 <A(m):=\frac{3^{m+3}(m/k)^k k!}{3m!}.
$$
Define $A(m)$ by the same formula also for even $m\ge17$. Since $\lfloor(m+3)/3\rfloor=k+1$, cancellation gives
$$
 \frac{A(m+3)}{A(m)}=\frac{27}{(m+1)(m+2)}
 \left(\frac{(m+3)k}{m(k+1)}\right)^k<1,
$$
where the power is at most one by $3k\le m$. Substitution of $(m,k)=(17,5),(18,6),(19,6)$ gives, respectively, $A(17)<1/5$, $A(18)<1/3$ and $A(19)<1/10$. Induction in steps of three proves $A(m)<1$ for every $m\ge17$. Thus in all degrees strictly fewer than $(m-1)!$ of the cycles have non-trivial intersection with $M$, proving Claim 5.

Choose $d,x$ by Claims 3 and 4 or Claims 3 and 5, according as $M$ is intransitive or imprimitive, or primitive. Put $E=\gen{dx}$. As $J\le M\cap A_n$, we have $E\cap J=\gen d\cap J\le\gen d\cap M=\{1\}$, while $\gen{B,E}\ge\gen{b,dx}=S_n=X$. This completes the proof.
\end{proof}

\subsection{Sporadic groups}
By the description of the automorphism groups of the sporadic groups in \cite[Theorem~1.1 and Table~1]{Lyons2011} (see also \cite[Tables~5.3.a--z]{GLS1998}), the outer group is either trivial or cyclic of order two. It is non-trivial precisely for the twelve groups in the table. Since $S<X\le\Aut(S)$, only these groups occur and necessarily $X=\Aut(S)$. We aim to find a supplement $R$ with $R\cap S$ of prime order so that generation with a non-identity element of $B$ already forces trivial intersection with $J$, by Lemma~\ref{lem:local-counting}\textup{(v)}.

Put $P=R\cap S$. In Table~\ref{sa:tab:sporadic}, $D_{2p}$ denotes the dihedral group of order $2p$, generated by two involutions in the indicated outer class whose product has order $p$. In the cyclic case $R$ is generated by an element of the indicated outer class. The group names link to the corresponding online ATLAS entries \cite{Atlas1985}. The last column gives the source for the generation assertion; for the dihedral groups it also gives the source of the class multiplication coefficient.
\begin{table}[ht]
\centering
\small
\setlength{\tabcolsep}{4pt}
\renewcommand{\arraystretch}{1.1}
\begin{tabularx}{\textwidth}{@{}lclcX@{}}
\toprule
$S$ (ATLAS) & \shortstack{Generator of $P$:\\order or class} & $R$ & \shortstack{Outer class\\in $X$} & Source \\
\midrule
\href{https://brauer.maths.qmul.ac.uk/Atlas/v3/spor/M12/}{$M_{12}$} & $11A$ & $D_{22}$ & $2C$ & \cite[Lemma~2(i)]{RevinZavarnitsine2025} \\
\href{https://brauer.maths.qmul.ac.uk/Atlas/v3/spor/M22/}{$M_{22}$} & $11A$ & $D_{22}$ & $2C$ & \cite[Lemma~2(i)]{RevinZavarnitsine2025} \\
\href{https://brauer.maths.qmul.ac.uk/Atlas/v3/spor/J2/}{$J_2$} & $7A$ & $D_{14}$ & $2C$ & \cite[Lemma~2(i)]{RevinZavarnitsine2025} \\
\href{https://brauer.maths.qmul.ac.uk/Atlas/v3/spor/J3/}{$J_3$} & $19A$ & $D_{38}$ & $2B$ & \cite[Lemma~2(i)]{RevinZavarnitsine2025} \\
\href{https://brauer.maths.qmul.ac.uk/Atlas/v3/spor/ON/}{$O'N$} & $31A$ & $D_{62}$ & $2B$ & \cite[Lemma~2(i)]{RevinZavarnitsine2025} \\
\href{https://brauer.maths.qmul.ac.uk/Atlas/v3/spor/HS/}{$HS$} & $11A$ & $D_{22}$ & $2D$ & \cite[Lemma~2(i)]{RevinZavarnitsine2025} \\
\href{https://brauer.maths.qmul.ac.uk/Atlas/v3/spor/HN/}{$HN$} & $19A$ & $D_{38}$ & $2C$ & \cite[Lemma~2(i)]{RevinZavarnitsine2025} \\
\href{https://brauer.maths.qmul.ac.uk/Atlas/v3/spor/McL/}{$McL$} & $11A$ or $11B$ & $C_{22}$ & $22A$ or $22B$ & \cite{GaniefMoori1997} \\
\href{https://brauer.maths.qmul.ac.uk/Atlas/v3/spor/He/}{$He$} & $7$ & $C_{14}$ & $14C$ & \cite[Theorem~3.4]{DarafshehMoghani2004} \\
\href{https://brauer.maths.qmul.ac.uk/Atlas/v3/spor/Suz/}{$Suz$} & $11A$ & $C_{22}$ & $22A$ & \cite{AshrafiMoghani2002} \\
\href{https://brauer.maths.qmul.ac.uk/Atlas/v3/spor/F22/}{$Fi_{22}$} & $11A$ & $D_{22}$ & $2F$ & \cite[proof of Proposition~2]{RevinZavarnitsine2025}; \cite{GaniefMooriFi221997} \\
\href{https://brauer.maths.qmul.ac.uk/Atlas/v3/spor/F24/}{$Fi'_{24}$} & $23$ & $C_{46}$ & $46A$ & \cite[Section~11.4-3]{BreuerProbGen2012} \\
\bottomrule
\end{tabularx}
\caption{Supplements in the twelve extensions of sporadic simple groups. The outer classes are classes in $X=S{:}2$.}\label{sa:tab:sporadic}
\end{table}

\begin{proposition}\label{sa:prop:sporadic}
Let~$S$ be a sporadic simple group and let~$S<X\leq\Aut(S)$. If~$\{1\}\ne B\le J<S$ and $X=SN_X(J)$, then there exists $E\le X$ such that $E\cap J=\{1\}$ and $\gen{B,E}=X$.
\end{proposition}
\begin{proof}
Fix $\{1\}\ne B\leq J<S$ with~$X=S N_X(J)$ and choose an element $b\in B$ of prime order.

We first treat the groups in the first eleven rows. For conjugacy classes $C,D,F$ of $X$, and $f\in F$, let $m(C,D,F)=|\{(c,d)\in C\times D:cd=f\}|$. This number does not depend on $f$, since conjugation gives bijections between the corresponding sets of pairs.

For the first seven rows, \cite[Lemma~2(i)]{RevinZavarnitsine2025} asserts that a Sylow $p$-subgroup of $S$ has order $p$, that $m(2Y,2Y,pA)>0$ for the indicated class $2Y$, and that for each $b\in S\setminus\{1\}$ there exists $t\in S$ of order $p$ with $\gen{b,t}=S$. For $Fi_{22}$, the coefficient $m(2F,2F,11A)=11$ is given in \cite[proof of Proposition~2]{RevinZavarnitsine2025}, and the corresponding generation result for the class $11A$ is in \cite{GaniefMooriFi221997}. In each of these eight rows choose $u,v\in 2Y$ with $uv\in pA$ (for $Fi_{22}$ take $p=11$ and $2Y=2F$). Then $R=\gen{u,v}$ is dihedral of order $2p$: the relation $u(uv)u^{-1}=(uv)^{-1}$ and $|uv|=p$ show that the elements of $R$ are the powers of $uv$ and their products with $u$. Since $u,v\notin S$ and $uv\in S$, we have $RS=X$ and $P=R\cap S=\gen{uv}$. For the first seven rows Sylow conjugacy shows that $\gen{t}$ is conjugate in $S$ to $P$. For $Fi_{22}$ use the generation assertion for $11A$ directly. Thus in either case there is $s\in S$ with $\gen{b,P^s}=S$.

For $McL,He,Suz$ choose $y$ in the outer class in the table. Put $R=\gen y$ and $P=\gen{y^2}$; then $RS=X$ and $R\cap S=P$, of prime order. The results of \cite{GaniefMoori1997}, \cite[Theorem~3.4]{DarafshehMoghani2004} and \cite{AshrafiMoghani2002}, respectively, assert that each non-identity $b\in S$ generates $S$ together with some element of order $p$ (for $He$ every class of elements of order at least four has this property). For $McL$ and $Suz$, the orders in the ATLAS entries show that $11$ divides $|S|$ only once, so Sylow conjugacy gives $\gen{b,P^s}=S$ for some $s\in S$. For $He$, apply the result to the $S$-class of $y^2$ itself: it has order seven, and therefore there exists $s\in S$ such that $\gen{b,(y^2)^s}=S$. This gives the same conclusion for $He$.

In all eleven cases $R$ supplements $S$, $|R\cap S|$ is prime and $\gen{b,P^s}=S$ for some $s\in S$. Thus Lemma~\ref{lem:local-counting}\textup{(v)} shows that $E=R^s$ has the required properties.

It remains to treat $S=Fi'_{24}$ and $X=Fi'_{24}.2$.  Take $y\in46A$,
$R=\gen{y}$ and $P=\gen{y^2}\simeq C_{23}$.  The ATLAS class table at
\url{https://brauer.maths.qmul.ac.uk/Atlas/v3/spor/F24/} records that the
square of an element of class $46A$ has order $23$ and lies in $S$. Since $23$ occurs to the first power in $|S|$, $P$ is a Sylow $23$-subgroup, so its conjugacy class as a subgroup does not depend on which order-$23$ element generates it.  Since $y\in C_X(y)\setminus S$, we have
$X=SC_X(y)$ and hence $y^X=y^S$.

Breuer's published calculation (\href{https://www.math.rwth-aachen.de/~Thomas.Breuer/ctbllib/doc2/chap11.html}{Chapter 11, Section 11.4-3, the entry for~$Fi'_{24}.2$ and $46A$}; see \cite{BreuerProbGen2012}) gives $566/5481$ as an upper bound for the proportion of conjugates of $y$ which fail to generate $X$ with any prescribed non-identity element. The calculation sums the fixed-point ratios on the coset spaces of the two maximal subgroups containing $y$, each with multiplicity one, of types $Fi_{23}\times C_2$ and $2^{12}.M_{24}$. Since $y^X=y^S$, the proportion of $s\in S$ with~$\gen{b,y^s}\ne X$ is at most $566/5481$.
Let $M$ be a maximal subgroup of $S$ containing $J$. The action of $S$ on its cosets of $M$ is faithful and primitive, since $S$ is simple and $M$ is maximal. Proposition~3.1 of \cite{BurnessGuralnick2022}, applied to $y^2$ of order $23$, gives $\fpr(y^2,S/M)\le1/24$; the sole exception in that proposition concerns an outer involution of $M_{22}$. Since $P$ has prime order, $P^s\cap M\ne\{1\}$ if and only if $(y^2)^s\in M$. Thus the proportion of $s\in S$ for which either $\gen{b,y^s}\ne X$ or $P^s\le M$ is at most $566/5481+1/24<1$.
Choose $s$ outside these two sets.  Then
$\gen{B,R^s}\geq\gen{b,y^s}=X$, while $R^s\cap J=(R^s\cap S)\cap J=P^s\cap J=\{1\}.$
Also $R^sS=X$ and $R^s\cap S=P^s\neq\{1\}$, completing the proof.
\end{proof}

\section{Groups of Lie type: notation and common tools}\label{sec:lie-tools}

The first subsections define the classical matrix groups and give the finite-field and linear-algebra calculations used in counting invariant subspaces and determining centralizers. The last two subsections specify the maximal-subgroup estimates and the results on algebraic groups used to choose elements in cosets of field and graph automorphisms. By the classification, the non-abelian finite simple groups, other than the alternating and sporadic groups, belong to the classical or exceptional families of Lie type. We use the notation of \cite{Robinson1996} for general group theory, and that of \cite[Chapter~2]{KleidmanLiebeck1990} and \cite[Sections~2.2 and~2.5]{HarperMonograph2021} for the classical groups. The latter are obtained from groups of invertible matrices preserving a form, or from the special linear groups, by passing to the appropriate central quotient. The exceptional families are used through their orders, automorphism groups and subgroup data in the cited references; we do not need to construct all of them.

\subsection{Finite fields and classical matrix groups}\label{sec:finite-field-tools}
\subsubsection{Finite fields}
We first recall the elementary facts about finite fields that will be used. If $q=p^f$, with $p$ prime, then $\mathbb F_q$ denotes the field of order $q$, and its multiplicative group $\mathbb F_q^\times$ is cyclic of order $q-1$. The field $\mathbb F_{q^d}$ contains a unique subfield of order $q$, and is a vector space of dimension $d$ over that subfield. More generally the subfields of $\mathbb F_{p^a}$ are precisely the fields $\mathbb F_{p^b}$ with $b\mid a$. If $\alpha\in\overline{\mathbb F}_p$, then $[\mathbb F_{p^b}(\alpha):\mathbb F_{p^b}]$ is the least positive integer $j$ with $\alpha\in\mathbb F_{p^{bj}}$. The automorphisms of $\mathbb F_{q^d}$ fixing $\mathbb F_q$ form a cyclic group of order $d$, generated by $v\mapsto v^q$.

For $L=\mathbb F_{q^d}$ and $K=\mathbb F_q$, the trace and norm are the maps
$$\operatorname{Tr}_{L/K}(v)=\sum_{i=0}^{d-1}v^{q^i},\qquad N_{L/K}(v)=\prod_{i=0}^{d-1}v^{q^i}.$$
Their values belong to $K$, since the $q$-power map permutes the terms. The trace is a surjective $K$-linear map, and the norm maps $L^\times$ onto $K^\times$ as a group homomorphism (\cite[Theorems~2.23 and~2.28]{LidlNiederreiter1997}). The bilinear form $(u,v)\mapsto\operatorname{Tr}_{L/K}(uv)$ is non-degenerate, since for $u\ne0$ the products $uv$ run through $L$. On $L^\times$ the norm is the power map $v\mapsto v^{(q^d-1)/(q-1)}$, and its kernel has order $(q^d-1)/(q-1)$ by the first isomorphism theorem.

For a linear transformation $A$ on a finite-dimensional space, its characteristic polynomial is $\det(tI-A)$ and its minimal polynomial is the monic polynomial of least degree annihilating $A$.

For $a\in L^\times$, multiplication by $a$ is an invertible $K$-linear transformation $M_a$ of $L$. The map $a\mapsto M_a$ is an injective homomorphism. Its determinant is $N_{L/K}(a)$: over the algebraic closure, the eigenvalues of $M_a$ are $a,a^q,\ldots,a^{q^{d-1}}$, counted with repetitions. To see this, if $a$ has degree $c$ over $K$, multiplication by $a$ on $K(a)$ has minimal and characteristic polynomial $\prod_{i=0}^{c-1}(t-a^{q^i})$. A basis of $L$ over $K(a)$ gives $d/c$ copies of this transformation. This also proves that $M_a$ is irreducible on $L$ precisely when $K(a)=L$.

We shall also use the independence of the automorphisms of a finite field $L=\mathbb F_{p^a}$ as functions $L\to L$ with coefficients in $L$. Indeed, these automorphisms are the maps $v\mapsto v^{p^i}$ for $0\le i<a$. A linear relation between them would give a polynomial of degree at most $p^{a-1}$ vanishing at all $p^a$ elements of $L$, so every coefficient is zero.

\begin{lemma}\label{lem:field-multiplication-characteristic}
Let $L$ be a finite field, let $\sigma$ be an automorphism of $L$ of order $l$ and let $K$ be its fixed field. For $a\in L^\times$, let $A$ be the $K$-linear map $v\mapsto a\sigma(v)$ on $L$. Then
\begin{equation}\label{eq:field-multiplication-power}
 A^l=cI,\qquad c=N_{L/K}(a)=a\sigma(a)\ldots\sigma^{l-1}(a).
\end{equation}
Both the minimal and the characteristic polynomial of $A$ over $K$ are $t^l-c$.
\end{lemma}
\begin{proof}
We have $[L:K]=l$ and $A^i(v)=a_i\sigma^i(v)$, where $a_0=1$ and $a_i=a\sigma(a)\ldots\sigma^{i-1}(a)$ for $i\ge1$. In particular $A^l=cI$. The distinct field automorphisms $1,\sigma,\ldots,\sigma^{l-1}$ are linearly independent as functions over $L$, by the polynomial argument above. Since all the $a_i$ are non-zero, no non-zero polynomial of degree less than $l$ annihilates $A$. Its minimal polynomial is therefore $t^l-c$. Its characteristic polynomial is monic of degree $l$ and divisible by the minimal polynomial, so it is the same polynomial. This proof includes the case where the characteristic divides $l$.
\end{proof}

The same calculation gives the following count, used for both unitary and orthogonal groups. No information about their maximal subgroups is needed here.

\begin{lemma}\label{lem:norm-one-prime-subgroups}
Let $q$ be a prime power, let $m=rh$, where $r$ is an odd prime, and put $L=\mathbb F_{q^{2m}}$, $E=\mathbb F_{q^{2h}}$. Let $T$ be the group of multiplications $M_a$ on $L$ with $a^{q^m+1}=1$, and let $u$ be a generator of the group of field automorphisms of $L$ fixing $E$. If $Z\le C_T(u)$ and $H=T\gen{u}$, then the number of subgroups of order $r$ of $H/Z$ not contained in $T/Z$ is
$$\frac{q^m+1}{q^h+1}<q^{m-h}.$$
\end{lemma}
\begin{proof}
The group $T$ is cyclic of order $q^m+1$. The group $\gen{u}$ has order $r$ and intersects $T$ trivially, since a field automorphism fixes $1\in L$ and no non-identity multiplication does. Hence $H=T\rtimes\gen{u}$ and $H/T$ has order $r$. In particular $Z$ is central in $H$. We identify $T$ with its group of multipliers. The elements of $T$ fixed by $u$ are precisely the multipliers in $E$ of order dividing $q^h+1$, since $q^m\equiv q^h\pmod{q^{2h}-1}$. The relative norm $N_{L/E}$ on $T$ is the power map with exponent
$$\frac{q^{2m}-1}{q^{2h}-1}=\frac{q^m+1}{q^h+1}\frac{q^m-1}{q^h-1}.$$
The second factor on the right is congruent to one modulo $q^h+1$: it is the sum of $r$ consecutive powers of $q^h$, and $r$ is odd. By cyclicity the norm therefore maps $T$ onto $C_T(u)$, with kernel of order $(q^m+1)/(q^h+1)$.
Each subgroup of order $r$ outside $T/Z$ has exactly one generator whose image in $H/T$ is $uT$. Its representatives are the elements $M_a u$ for which $N_{L/E}(a)\in Z$, by \eqref{eq:field-multiplication-power}. There are $|Z|(q^m+1)/(q^h+1)$ choices for $a$, and each element of $H/Z$ has $|Z|$ such representatives. This gives the stated number. The inequality follows from $q^m+1<q^{m-h}(q^h+1)$.
\end{proof}

For a prime $r$ not dividing $q$, write $\operatorname{ord}_r(q)$ for the least positive integer $d$ such that $q^d\equiv1\pmod r$. A non-identity eigenvalue of order $r$ in the algebraic closure of $\mathbb F_q$ has degree $d$ over $\mathbb F_q$: it belongs to $\mathbb F_{q^i}$ precisely when $r\mid q^i-1$. We will prescribe such orders in order to prescribe the dimensions of invariant summands.

To choose elements with a specified degree over a finite field, we use the following terminology. For $j\ge1$, the cyclotomic polynomial $\Phi_j(t)$ is the monic polynomial whose complex roots are the roots of unity of order exactly $j$. Its coefficients are integers and $t^a-1=\prod_{j\mid a}\Phi_j(t)$. In the group order formulas we use the values of these polynomials at $q$; for example $\Phi_4(q)=q^2+1$, $\Phi_6(q)=q^2-q+1$ and $\Phi_{12}(q)=q^4-q^2+1$. For $q>1$ and $e>1$, a prime $r$ dividing $q^e-1$ is a \emph{primitive prime divisor} of $q^e-1$ if it divides none of $q^i-1$ for $1\le i<e$; equivalently, $\operatorname{ord}_r(q)=e$. In particular, an eigenvalue of order $r$ has degree $e$ over $\mathbb F_q$, by the preceding observation. If $q=p^f$, the stronger requirement $\operatorname{ord}_r(p)=fe$ excludes an eigenvalue of order $r$ in any field $\mathbb F_{p^j}$ with $j<fe$.

We use Zsigmondy's theorem in the form of \cite[Theorem~3]{Roitman1997}.

\begin{lemma}\label{sa:lem:bang-zsigmondy}
Let~$q,e>1$ be integers. Then~$q^e-1$ has a prime divisor $r$ with $\operatorname{ord}_r(q)=e$ except
in the following two cases:
$$
(q,e)=(2,6),
 \qquad\text{or}\qquad
 e=2\text{ and }q+1\text{ is a power of }2.
$$
\end{lemma}

\subsubsection{Linear groups}
Let $V$ be the vector space on which the classical matrix group acts (its natural module). We use the words line, plane and hyperplane for subspaces of dimension one, dimension two and codimension one, respectively. The stabilizer of $U\le V$ is the subgroup of all transformations $g$ with $U^g=U$. In the projective groups the scalar transformations act trivially on subspaces, so these stabilizers are also well defined in the quotient. A reducible subgroup is one leaving a non-zero proper subspace invariant; otherwise it is called irreducible. Whenever we write a direct sum $V=V_1\oplus\ldots\oplus V_t$ preserved by a transformation, the word block refers to its restriction to one of the summands. In particular, a block diagonal matrix is the matrix of such a transformation in bases of the summands. The subgroup preserving each of two complementary subspaces of dimensions $a,c$ in $\operatorname{GL}_{a+c}(q)$ is isomorphic, by restriction, to $\operatorname{GL}_a(q)\times\operatorname{GL}_c(q)$. Write $\operatorname{GL}_n(q)$ for the group of all invertible $n\times n$ matrices over $\mathbb F_q$, and $\operatorname{SL}_n(q)$ for its subgroup of matrices of determinant one. The scalar matrices in the latter group are $aI$ with $a^n=1$, and form its centre. Factoring out the scalar matrices gives the projective special linear group $\PSL_n(q)$; factoring out all the scalar matrices in $\operatorname{GL}_n(q)$ gives $\PGL_n(q)$. More generally a projective image of a matrix group is its image in the corresponding projective general linear group. The symbols $\PSU_n(q)$ and $\PSp_{2m}(q)$ similarly denote the projective images of the special unitary and symplectic groups defined below. The Lie types of the linear and unitary families are $A_{n-1}$ and ${}^2A_{n-1}$; those of the symplectic and odd-dimensional orthogonal families are $C_m$ and $B_m$.

Let $V=\mathbb F_q^n$ and $V^*=\operatorname{Hom}_{\mathbb F_q}(V,\mathbb F_q)$. For a subspace $U\le V$, put $U^0=\{\ell\in V^*: \ell(U)=0\}$. This gives a bijection from the $j$-dimensional subspaces of $V$ to the $(n-j)$-dimensional subspaces of $V^*$: the inverse takes the common kernel in $V$ of the functionals in the subspace of $V^*$. A matrix $A$ acts on $V^*$ by $\ell\mapsto\ell\circ A^{-1}$, with matrix $(A^{-1})^{\mathrm T}$ in the dual basis. Thus $A(U)=U$ if and only if $U^0$ is invariant under this latter matrix. Inverse transpose preserves the order of the projective element and the dimensions of its eigenspaces over the algebraic closure. It sends a subgroup to an isomorphic subgroup and preserves its order and its numbers of subgroups of prime order. Consequently, in counting invariant subspaces for these matrices (or for all elements of such a subgroup), it suffices to treat dimensions $j\le n/2$, using inverse transpose for larger dimensions. In particular the fixed-point ratios on subspaces of codimension one can be estimated by the same bounds as those on subspaces of dimension one. For a single matrix, the number of invariant one-dimensional subspaces and that of invariant subspaces of codimension one are equal, since $A$ and $A^{\mathrm T}$ have equal eigenspace dimensions for every eigenvalue and inverting a matrix does not change its invariant subspaces.

\subsubsection{Unitary and symplectic groups}
The unitary and symplectic groups are groups of linear transformations preserving forms, as follows. On a vector space $V$ over $\mathbb F_{q^2}$ a hermitian form is a map $h:V\times V\to\mathbb F_{q^2}$, additive in each variable, with $h(av,bw)=ab^q h(v,w)$ and $h(w,v)=h(v,w)^q$. It is non-degenerate if $h(v,w)=0$ for every $w\in V$ implies $v=0$. For example, the form on $\mathbb F_{q^2}^n$ given by $h(v,w)=\sum_{i=1}^n v_iw_i^q$ is non-degenerate; every non-degenerate hermitian form in dimension $n$ over $\mathbb F_{q^2}$ has this form in a suitable basis (\cite[Chapter~10]{Taylor1992}). The group $\operatorname{GU}_n(q)$ consists of the invertible linear maps $g$ with $h(gv,gw)=h(v,w)$; its subgroup of determinant one is $\operatorname{SU}_n(q)$. Here $n$ denotes the dimension over $\mathbb F_{q^2}$. The determinant of an isometry satisfies $\det(g)^{q+1}=1$, by taking determinants in the matrix equation expressing preservation of $h$. The scalar matrices preserving $h$ are precisely $aI$ with $a^{q+1}=1$. They have determinant $a^n$, so the centre of $\operatorname{SU}_n(q)$ consists of the scalar matrices with $a^{q+1}=a^n=1$. We use $\operatorname{PGU}_n(q)$ for the image of the full unitary group modulo its scalars.

The symplectic group $\operatorname{Sp}_{2m}(q)$ is defined in the same way using a non-degenerate bilinear form $h$ over $\mathbb F_q$ with $h(v,v)=0$ for all $v$ (an alternating form). In dimension $2m$ such a form can be written as $h((x,y),(x^\prime,y^\prime))=\sum_{i=1}^m(x_i y_i^\prime-y_i x_i^\prime)$, where $x,y,x^\prime,y^\prime\in\mathbb F_q^m$. The group $\operatorname{GSp}(V)$ consists of the invertible linear maps $g$ such that $h(gv,gw)=\mu(g)h(v,w)$ for all $v,w\in V$, for a scalar $\mu(g)\in\mathbb F_q^*$. These maps are called similitudes and $\mu$ is a homomorphism, with kernel $\operatorname{Sp}(V)$. It is onto: choose a basis of paired vectors for the alternating form and multiply one vector of each pair by the same non-zero scalar, fixing the other. The image of $\operatorname{GSp}(V)$ modulo scalar matrices is denoted by $\operatorname{PGSp}(V)$. If $q$ is odd, its subgroup $\operatorname{PSp}(V)$ has index two, since $\mu(aI)=a^2$ and an element has a scalar multiple in $\operatorname{Sp}(V)$ precisely when its multiplier is a square. Such a space has even dimension $2m$: a non-zero vector $u$ can be paired with a vector $v$ with $h(u,v)=1$, giving a non-degenerate plane, and the argument continues on its orthogonal complement. In either case put $U^\perp=\{v\in V:h(v,u)=0\text{ for all }u\in U\}$. The subspace $U\cap U^\perp$ is the radical of the restricted form. A subspace $U$ is non-degenerate if this radical is zero; in that case $V=U\oplus U^\perp$, since $\dim U^\perp=\dim V-\dim U$. It is totally isotropic if $h(u,w)=0$ for all $u,w\in U$, that is, $U\le U^\perp$. An isometry stabilizing $U$ also stabilizes $U^\perp$ and their intersection. We use these descriptions when counting subspaces fixed by a transformation (see \cite[Chapter~2]{KleidmanLiebeck1990}). We use Witt's extension theorem (\cite[Theorem~7.4]{Taylor1992}): in the cases considered here with non-degenerate bilinear or hermitian form (or non-degenerate polar form for a quadratic form), an isometry between two subspaces extends to an isometry of the whole space. The subspaces themselves need not be non-degenerate.

\subsubsection{Orthogonal groups}
For the orthogonal groups we use quadratic forms. A quadratic form on $V$ is a map $Q:V\to\mathbb F_q$ such that $Q(av)=a^2Q(v)$ and such that
$B(v,w)=Q(v+w)-Q(v)-Q(w)$ is bilinear. The form $B$ is called the polar form. If $q$ is odd, $Q(v)=B(v,v)/2$; in characteristic two this identity is unavailable and it is essential to preserve $Q$ itself. For the even-dimensional orthogonal groups let $V=\mathbb F_q^{2m}$ and take $Q$ with non-degenerate polar form. We also use odd-dimensional non-degenerate quadratic spaces when $q$ is odd. A subspace is totally singular if~$Q$
vanishes on it. A one-dimensional subspace $U$ is non-singular if $Q(u)\ne0$ for every $u\in U\setminus\{0\}$. Put $U^\perp=\{v\in V:B(v,u)=0\text{ for all }u\in U\}$. The Witt index is the maximum dimension of a totally singular subspace. The signs $+$ and $-$ correspond to Witt indices $m$ and
$m-1$, respectively. The group $\operatorname{O}_{2m}^{\varepsilon}(q)$
consists of the linear transformations preserving $Q$. In odd
characteristic $\operatorname{SO}_{2m}^{\varepsilon}(q)$ is its
subgroup of determinant one; in even characteristic the corresponding
subgroup is the kernel of the Dickson invariant (the parity of
$\operatorname{rank}(1-g)$). In the ranks considered here,
$\Omega_{2m}^{\varepsilon}(q)$ is the derived subgroup of the full
orthogonal group, and $\POmega_{2m}^{\varepsilon}(q)$ is its projective
image. These simple groups have Lie types $D_m$ (plus type) and ${}^2D_m$ (minus type). In odd dimension $2m+1$ and odd characteristic, the analogous derived group $\Omega_{2m+1}(q)$ has trivial centre and is the simple group of type $B_m$ in the ranks used below.
A similitude is an invertible linear map $g$ for which $Q(gv)=cQ(v)$ for all $v\in V$, for some fixed $c\in\mathbb F_q^\times$. An isometry is a linear map preserving the given form; for $Q$ these maps are exactly the elements of $O(V)$. A semilinear isometry with scalar automorphism $\sigma$ satisfies $Q(gv)=\sigma(Q(v))$.

For any $w$ with $Q(w)\ne0$, define $r_w(v)=v-B(v,w)w/Q(w)$ for $v\in V$. Substitution in $Q(v+aw)=Q(v)+aB(v,w)+a^2Q(w)$ shows that $r_w$ preserves $Q$. It fixes $w^\perp$ pointwise and $\operatorname{rank}(I-r_w)=1$. If $q$ is odd, it sends $w$ to $-w$ and has determinant $-1$; if $q$ is even, it fixes $w$ and has non-trivial Dickson invariant. We call $r_w$ the reflection in $w$.

For odd $q$ we need only the homomorphism $\theta:SO(V)\to\mathbb F_q^\times/(\mathbb F_q^\times)^2$, called the spinor norm. Its target has order two and its kernel is $\Omega(V)$ in the dimensions under consideration (\cite[Theorems~11.50--11.51]{Taylor1992}). The product of two reflections $r_vr_w$ has spinor norm the square class of $Q(v)Q(w)$ (\cite[Definition~3.4]{HoltRoneyDougal2010}; the two factors $B(v,v)=2Q(v)$ and $B(w,w)=2Q(w)$ differ from these values by an overall square). We use two matrix tests from \cite[Lemma~3.5(1)]{HoltRoneyDougal2010}. For $g\in SO(V)$ with no eigenvalue $-1$, $\theta(g)$ is the square class of $\det((I+g)/2)$. For an involution $g\in SO(V)$, write $E=\ker(g+I)$ and let $F_E$ be the matrix of the polar form on a basis of $E$. The eigenspaces for $1$ and $-1$ are perpendicular (since $B(gu,gv)=B(u,v)$) and non-degenerate. The determinant test in the cited lemma reduces to $\theta(g)=\det(F_E)(\mathbb F_q^\times)^2$, since $(I+g)/2$ is the identity on the fixed space. The determinant changes only by a square under change of basis. Both tests give unchanged values when a transformation is extended by the identity on a perpendicular summand.

We also need the elementary structure of the orthogonal group on a two-dimensional non-degenerate space. By \cite[Theorem~11.4]{Taylor1992}, it is $C\rtimes\gen{j}$, where $C$ is cyclic of order $q-\varepsilon$, $j$ has order two and $jcj^{-1}=c^{-1}$ for every $c\in C$. In plus type the maps in $C$ are $(x,y)\mapsto(ax,a^{-1}y)$ and $j$ interchanges the coordinates in the model $Q(x,y)=xy$. In minus type the space is $\mathbb F_{q^2}$ with $Q(v)=v^{q+1}$, the maps in $C$ are multiplication by the elements of norm one, and $j:v\mapsto v^q$. In both cases $j$ has a one-dimensional fixed space and $\operatorname{rank}(I-j)=1$. Thus, in odd characteristic it has determinant $-1$, and in even characteristic it has non-trivial Dickson invariant. These properties still hold on extension by the identity. More generally, the elements outside $C$ are $cj$; conjugation by a member $t$ of $C$ replaces $c$ by $ct^{\pm2}$, so the odd-order component of $c$ can always be removed by such a conjugation. This description replaces separate constructions on two-dimensional orthogonal summands.

The structural facts about these groups, including the
central quotients and their automorphisms, are given in
\cite[Section~2.5]{KleidmanLiebeck1990} and
\cite[Sections~5.2--5.3]{HarperMonograph2021}.

\subsection{Counting subspaces of a vector space}
For a vector space of dimension $d$ over $\mathbb F_q$, let $\gbinom{d}{j}_q$ denote the number of its subspaces of dimension $j$ (also written $[d,j]_q$). For $0\le j\le d$,
$$\gbinom{d}{j}_q=\prod_{i=0}^{j-1}\frac{q^{d-i}-1}{q^{j-i}-1}.$$
Indeed, the number of ordered linearly independent $j$-tuples is $\prod_{i=0}^{j-1}(q^d-q^i)$; each $j$-dimensional subspace has $\prod_{i=0}^{j-1}(q^j-q^i)$ ordered bases. The empty product is one, and we set the coefficient equal to zero for $j<0$ or $j>d$.
For $0\le j\le d$ the product may also be written as
\begin{equation}\label{eq:subspace-product}
\gbinom{d}{j}_q=q^{j(d-j)}\prod_{i=1}^{j}\frac{1-q^{-(d-j+i)}}{1-q^{-i}}.
\end{equation}
Each factor in the product is at least one, and at most $(1-q^{-1})^{-1}$. Hence
\begin{equation}\label{eq:subspace-bounds}
q^{j(d-j)}\le\gbinom{d}{j}_q\le(q/(q-1))^j q^{j(d-j)}.
\end{equation}
For $q>2$ a second upper bound is useful:
\begin{equation}\label{eq:subspace-sharp-bound}
\gbinom{d}{j}_q\le\frac{q-1}{q-2}q^{j(d-j)}.
\end{equation}
Indeed, the product of the denominators in \eqref{eq:subspace-product} is at least $1-\sum_{i=1}^j q^{-i}\ge1-1/(q-1)$, by successive multiplication of the factors $1-q^{-i}$.

\subsection{Automorphisms of the classical groups}\label{subsec:classical-automorphisms}
For a non-abelian simple group $S$, we identify $S$ with its inner
automorphism group. For groups of Lie type, the theorem on automorphisms in \cite[Theorems~2.5.1 and~2.5.12]{GLS1998} gives the decomposition into inner, diagonal, field and graph automorphisms. In particular every intermediate subgroup $X$ is the inverse image of a subgroup of $\Out(S)$ under the map $\Aut(S)\to\Out(S)$, $a\mapsto aS$. Write $\operatorname{Inndiag}(S)$ for the group of inner and diagonal automorphisms supplied by this theorem, and $\operatorname{Outdiag}(S)=\operatorname{Inndiag}(S)/S$ for its image in $\Out(S)$. In the usual algebraic realization, $\operatorname{Inndiag}(S)$ is the group of fixed points of the defining endomorphism of the corresponding adjoint algebraic group; we recall the necessary algebraic terminology below. For instance, for $S=\PSL_n(q)$ this group is $\PGL_n(q)$: the map $[A]\mapsto\det(A)(\mathbb F_q^*)^n$ from $\PGL_n(q)$ onto $\mathbb F_q^*/(\mathbb F_q^*)^n$ has kernel $S$ (changing the scalar representative changes the determinant by an $n$-th power). Consequently the diagonal quotient is cyclic of order $(n,q-1)$. In this case the field map is $[A]\mapsto[(a_{ij}^p)]$, where $A=(a_{ij})$ and $q=p^f$, and for $n\ge3$ the graph map is $[A]\mapsto[(A^{-1})^{\mathrm T}]$. The automorphism theorem cited above asserts that these maps and the inner-diagonal group generate all automorphisms. In a matrix realization, field automorphisms arise by applying a field automorphism to the entries. More generally, a semilinear map
with field part $\sigma$ is an additive bijection $h$ satisfying
$h(av)=\sigma(a)h(v)$ for all scalars $a$ and vectors $v$. In a space with a bilinear form $b$, such a map is a semilinear similitude if $b(h(v),h(w))=c\sigma(b(v,w))$ for some non-zero scalar $c$ and all $v,w$.
Thus a semilinear map with field part of order $e$ has linear $e$-th
power. Graph automorphisms arise from symmetries of the Dynkin diagram,
the diagram describing the simple roots of the algebraic group. For
$D_m$ with~$m\ge5$ the diagram has an involution interchanging its
last two nodes. The diagram of $D_4$ has three terminal nodes adjacent
to the same central node; their permutations form a group isomorphic
to $S_3$. An automorphism induced by a three-cycle of these nodes is
called triality. Number the three terminal nodes $1,3,4$ and the central node $2$. We choose the standard triality automorphism $\tau$ corresponding to the permutation $(1\ 3\ 4)$ of the terminal nodes; the existence of this automorphism is part of the automorphism theorem \cite[Theorem~2.5.12]{GLS1998} (see also \cite[Section~5.2]{HarperMonograph2021}). For the split group $\POmega_8^+(q)$ it is an outer
automorphism of order three and is not induced by a semilinear
similitude on the natural eight-dimensional space. In the twisted
orthogonal group the field and graph directions need not be
independent. For even-dimensional orthogonal groups the normal forms for $X=S\gen{x}$ with cyclic $X/S$ are given by \cite[Proposition~5.2.15 and Table~5.1]{HarperMonograph2021}. The corresponding forms for linear and unitary groups are in \cite[Proposition~6.2.6 and Table~6.1]{HarperMonograph2021}. In the non-cyclic case we use the quotient by the inner-diagonal group and check how the chosen lifts of its generators act on the intersection with $S$. Neither a direct-product structure nor the existence of a complement in $\Aut(S)$ follows from these normal forms.

If $\Out(S)/\Delta=F\times\Gamma$, where $\Delta=\operatorname{Outdiag}(S)$, $F$ is the field automorphism group and $\Gamma$ is the group of diagram automorphisms, we denote the two natural homomorphisms $\Out(S)\to F$ and $\Out(S)\to\Gamma$ by $\rho_F$ and $\rho_\Gamma$. The same notation is used for the projections of $F\times\Gamma$ onto its factors. The field group for an untwisted group over $\mathbb F_{p^f}$ is generated by the map raising the coordinates to the $p$th power. In the twisted cases in which the quotient by $\Delta$ is cyclic and the graph and field automorphisms are not independent, we specify that cyclic quotient instead of assuming this product description. In particular, if $H=X/S$ in the displayed product situation, the order $e$ of its image $\rho_F(H)$ divides $f$, and $q=q_0^e$ with $q_0=p^{f/e}$.

We shall repeatedly use the following elementary description of the subgroups of a direct product of cyclic groups $D\times F$, where $|D|=2$. If $H\le D\times F$ and $F_0$ is its projection on $F$, then either $H\cap D=\{1\}$, in which case $H$ is the graph of a homomorphism $F_0\to D$ and is cyclic, or $D\le H$, in which case $H=D\times F_0$. Indeed, in the first case every element $v\in F_0$ has a unique lift $(d,v)\in H$, and the assignment $v\mapsto d$ is a homomorphism. In the second case, multiplying any lift by an element of $D$ gives $(1,v)\in H$. A non-trivial homomorphism $F_0\to D$ exists only if $|F_0|$ is even, and the product $D\times F_0$ is non-cyclic precisely when $|F_0|$ is even.

\subsection{Eigenvalues and orders of linear and unitary matrices}\label{subsec:matrix-orders}
A matrix is called semisimple if it is diagonalizable over the algebraic closure of the field. A matrix of order prime to $p$, the characteristic, is semisimple, since its minimal polynomial divides $t^a-1$ with $p\nmid a$, which has no repeated roots. A matrix of $p$-power order is unipotent, that is, it has all eigenvalues equal to one, since $t^{p^j}-1=(t-1)^{p^j}$ in characteristic $p$. Conversely a diagonalizable matrix over the algebraic closure of a finite field has order prime to $p$, and a unipotent matrix has $p$-power order. If a matrix $A$ represents a projective element of order $r$ prime to $p$, then $A^r$ is a scalar matrix of order prime to $p$, so $A$ is semisimple. A lift or preimage of a projective element means a matrix representing it. The dimension of an eigenspace is unchanged by multiplying $A$ by a scalar, although the eigenvalue may change. In particular we use $\nu(A)$ for the codimension of the largest eigenspace over the algebraic closure; this is well defined for a projective matrix. A transvection is a linear map $1+N$ with $N\ne0$, $N^2=0$ and $\operatorname{rank}N=1$; the invariant subspaces of $1+tN$ for $t\ne0$ are precisely the subspaces $U$ with $N(U)\le U$. In a general linear or unitary group we call a matrix regular semisimple when its eigenvalues over the algebraic closure are all distinct, and regular unipotent when its Jordan form has a single block with eigenvalue one.

Let $A$ be an invertible matrix over a finite field of characteristic $p$, and write $|A|=p^b c$ with $(p,c)=1$. By Bezout's identity, $A$ is the product of two commuting powers of $A$, one of order $p^b$ and the other of order $c$: choose integers $i,j$ with $ip^b+jc=1$, and use $A^{jc}$ and $A^{ip^b}$. The first is unipotent and the second is semisimple. They are called the unipotent and semisimple parts. If the semisimple part has distinct eigenvalues, its commuting unipotent part is the identity: each one-dimensional eigenspace is invariant under that part, which acts on it as the identity. More generally the order of the semisimple part is the least common multiple of the orders of its eigenvalues, since it is diagonalizable.

For matrices over $\mathbb F_q$, the eigenvalues of the semisimple part are permuted by $\lambda\mapsto\lambda^q$ since its characteristic polynomial has coefficients in $\mathbb F_q$. In a unitary group over $\mathbb F_{q^2}$ they are permuted by $\lambda\mapsto\lambda^{-q}$. Indeed, if $H$ is the matrix of the hermitian form, then $A^{\mathrm T}H A^{(q)}=H$, with $A^{(q)}$ obtained by raising every entry to its $q$th power. Thus $A^{(q)}$ is similar to $(A^{-1})^{\mathrm T}$, and the multisets of eigenvalues $\{\lambda^q\}$ and $\{\lambda^{-1}\}$ coincide. The same argument applies to the semisimple part, a power of $A$.

In the linear case let $a_1,\ldots,a_v$ be the lengths of the orbits of the distinct eigenvalues under the $q$-power map; in the unitary case use the $(-q)$-power map. Repeat each orbit length according to the multiplicity of its eigenvalues. The resulting integers sum to $n$, the dimension. In an orbit of length $a$ the eigenvalues satisfy $\lambda^{q^a-1}=1$ in the linear case and $\lambda^{q^a-(-1)^a}=1$ in the unitary case. Consequently the prime-to-$p$ part of $|A|$ divides the least common multiple of the $q^{a_i}-1$, or the least common multiple of the $q^{a_i}-(-1)^{a_i}$, respectively. If $p$ divides $|A|$, an eigenvalue of the semisimple part is repeated, so the partition $(a_1,\ldots,a_v)$ has a repeated part. The converse is not required. These order bounds apply also to the projective image because its order divides $|A|$. In particular the prime-to-$p$ part is less than $q^n$ in the linear case and at most $(q+1)^n$ in the unitary case, by multiplying the displayed factors and using $q^a+1\le(q+1)^a$.

\subsection{Cyclic multiplication groups}
We use the multiplicative groups of finite fields to construct abelian subgroups of classical matrix groups.

The following construction gives cyclic subgroups of prescribed orders in the classical matrix groups. Multiplication by~$a\in\mathbb F_{q^d}^{\times}$ on
$\mathbb F_{q^d}$ gives a cyclic group of order $q^d-1$. Acting on $V$ and its dual $V^*$ by the multiplication matrix and its inverse transpose gives an
orthogonal action of plus type in dimension $2d$; the
quadratic form on this space is $Q(v,\ell)=\ell(v)$. The corresponding
negative block is obtained from the cyclic norm-one group $\{a\in\mathbb F_{q^{2d}}^{\times}:a^{q^d+1}=1\},$
of order $q^d+1$. Multiplication by such an element preserves the
quadratic form $v\mapsto\operatorname{Tr}_{\mathbb F_{q^d}/\mathbb F_q}
(v^{q^d+1})$ on the $2d$-dimensional space. Indeed, $Q(av)=Q(v)$ when $a^{q^d+1}=1$. Its polar form is $B(v,w)=\operatorname{Tr}_{\mathbb F_{q^{2d}}/\mathbb F_q}(v w^{q^d})$, since the trace from $\mathbb F_{q^{2d}}$ to $\mathbb F_q$ is the trace from $\mathbb F_{q^d}$ to $\mathbb F_q$ of $z+z^{q^d}$ (expand the two sums of powers). It is non-degenerate by the trace-pairing argument above. The number of zeros of $Q$, including zero, is $1+(q^{d-1}-1)(q^d+1)$: the trace from $\mathbb F_{q^d}$ has a kernel of size $q^{d-1}$, and each of its non-zero elements has exactly $q^d+1$ preimages under the norm. This number is $q^{2d-1}-(q-1)q^{d-1}$. A split quadratic form in dimension $2d$ has $q^{2d-1}+(q-1)q^{d-1}$ zeros, since in coordinates it is $\sum_{i=1}^d x_i y_i$ and for each non-zero $(x_i)$ there are $q^{d-1}$ choices of $(y_i)$ giving zero. By the two types of even-dimensional non-degenerate quadratic forms over finite fields (\cite[Chapter~11]{Taylor1992}), the norm construction has negative type, with Witt index $d-1$.
Taking orthogonal direct sums (denoted by~$\perp$) gives the products
of cyclic multiplication groups used below, before taking the relevant central
quotients. In the literature these abelian groups are described as tori. A cyclic multiplication group acting irreducibly on the specified summand is often called a Singer torus; we shall usually refer to the multiplication group itself.

\subsection{Invariant subspaces and centralizers of matrices}\label{subsec:invariant-matrices}

We first describe the invariant subspaces of a linear transformation in terms of its minimal polynomial. The same decomposition describes its commuting endomorphisms.

\begin{lemma}\label{lem:primary-decomposition}
Let $V$ be a finite-dimensional vector space over a field $K$ and let $A$ be a linear transformation of $V$ with minimal polynomial $f=\prod_{i=1}^v f_i^{e_i}$, where the $f_i$ are distinct monic irreducible polynomials. Put $V_i=\ker f_i(A)^{e_i}$. Then $V=V_1\oplus\ldots\oplus V_v$. Every $A$-invariant subspace $U$ is the direct sum of its intersections with the $V_i$, and every endomorphism commuting with $A$ preserves each $V_i$. If all the $e_i$ are one, each $V_i$ is a vector space over the field $K_i=K[t]/(f_i)$, with $g+(f_i)$ acting as $g(A)|_{V_i}$. In this case the $A$-invariant subspaces are exactly the sums of $K_i$-subspaces of the $V_i$, and the commuting endomorphisms are exactly the direct sums of $K_i$-linear endomorphisms of the $V_i$.
\end{lemma}
\begin{proof}
For each $i$, the polynomial Chinese remainder theorem gives $p_i\in K[t]$ congruent to one modulo $f_i^{e_i}$ and to zero modulo every $f_j^{e_j}$ with $j\ne i$. Modulo $f$ we have $\sum_i p_i=1$, $p_i^2=p_i$ and $p_i p_j=0$ for $i\ne j$. Evaluating at $A$ gives projections with sum $I$ and pairwise zero products. Also $f_i(A)^{e_i}p_i(A)=0$, and $p_i(A)$ acts as the identity on $V_i$. Hence its image is $V_i$ and the asserted direct sum follows. If $U$ is $A$-invariant, it is invariant under every $p_i(A)$, so $U=\bigoplus_i(U\cap V_i)$. A map commuting with $A$ commutes with the projections and therefore preserves the summands.

If $e_i=1$, then $f_i(A)$ vanishes on $V_i$, so the indicated action of $K_i$ is well defined and makes $V_i$ a $K_i$-space. Since the action of $K_i$ consists precisely of restrictions of polynomials in $A$, an $A$-invariant subspace of $V_i$ is a $K_i$-subspace. A linear map on $V_i$ commutes with $A|_{V_i}$ if and only if it is $K_i$-linear. The converses follow by taking direct sums.
\end{proof}

The preceding lemma is the usual primary decomposition (see also \cite[Sections~1--3]{Fripertinger2011}). For a nilpotent map $N$, a Jordan block of size $i$ has a basis $v_1,\ldots,v_i$ such that $Nv_1=0$ and $Nv_j=v_{j-1}$ for $2\le j\le i$. The Jordan form theorem gives a direct sum of such blocks. If $A$ is unipotent, then $N=A-I$ is nilpotent by the Cayley--Hamilton theorem, and the invariant subspaces of $A$ and $N$ coincide.

\begin{lemma}\label{lem:cyclic-linear-map}
Let $V$ have dimension $n>0$ over a field $K$, and let $A$ be a linear transformation of $V$ whose minimal polynomial equals its characteristic polynomial $f(t)$. Then there is a vector $v$ for which $v,Av,\ldots,A^{n-1}v$ is a basis. Every linear transformation commuting with $A$ is a polynomial in $A$. If $f=\prod_i f_i^{e_i}$ with the $f_i$ distinct monic irreducible polynomials, then $A$ has exactly $\prod_i(e_i+1)\le2^n$ invariant subspaces, including $0$ and $V$.
\end{lemma}
\begin{proof}
The existence of the indicated basis is the cyclic-vector theorem (see \cite[Section~7.2, p.~237, Corollary (b)]{HoffmanKunze1971}). A map commuting with $A$ is determined by its value on $v$, which is $g(A)v$ for a polynomial $g$ of degree less than $n$. Therefore the map equals $g(A)$ on the basis and on $V$.

Identify $V$ with $K[t]/(f)$ by sending the residue class of $g$ to $g(A)v$. Invariant subspaces correspond to ideals containing $(f)$ in $K[t]$. Each such ideal is generated by a unique monic divisor of $f$, by polynomial division. Thus the number is $\prod_i(e_i+1)\le2^n$, since $e_i+1\le2^{e_i}$ and $\sum_i e_i\deg f_i=n$.
\end{proof}

\begin{lemma}\label{lem:invariant-subspaces-semisimple}
Let~$A$ be a semisimple invertible linear transformation of an $n$-dimensional space over $\mathbb F_q$. Suppose that the distinct monic irreducible factors of its minimal polynomial are $f_1,\ldots,f_v$, of degrees $d_1,\ldots,d_v$. Put $V_i=\ker f_i(A)$ and $c_i=\dim_{\mathbb F_q}(V_i)/d_i$. Then the number of $A$-invariant subspaces of dimension $j$ is
$$\sum_{\substack{0\le j_i\le c_i\\\sum_i d_i j_i=j}}\prod_i\gbinom{c_i}{j_i}_{q^{d_i}}.$$
If $h$ is the largest dimension of an eigenspace of $A$ over the algebraic closure, the proportion of subspaces of dimension $j$ fixed by $A$ is at most
\begin{equation}\label{eq:linear-invariant-count}
 \binom nj (q/(q-1))^j q^{-j(n-j-h+1)}.
\end{equation}
\end{lemma}
\begin{proof}
The minimal polynomial has no repeated irreducible factor, since $A$ is diagonalizable. By Lemma~\ref{lem:primary-decomposition}, the invariant subspaces are exactly the sums of subspaces of the $V_i$ over the fields $K_i=\mathbb F_q[t]/(f_i)$. Each $V_i$ has dimension $c_i$ over $K_i$, a field of order $q^{d_i}$, so there are $\gbinom{c_i}{j_i}_{q^{d_i}}$ choices of a summand of dimension $d_i j_i$ over $\mathbb F_q$. This proves the formula (compare \cite[p.~408 and Section~3, Example~1 (p.~410)]{Fripertinger2011}). After extending scalars to the algebraic closure, the $d_i$ distinct roots of $f_i$ each have an eigenspace of dimension $c_i$: on a $K_i$-basis, $A$ acts as $c_i$ copies of multiplication by $t+(f_i)$. Thus $h=\max_i c_i$.
There are at most $\binom nj$ tuples in the sum: choose an ordered $\mathbb F_q$-basis of every $V_i$ and assign to $(j_1,\ldots,j_v)$ the subset consisting of the first $d_i j_i$ vectors of each basis. Using \eqref{eq:subspace-bounds} with field size $q^{d_i}$, the product of the upper bounds is at most $(q/(q-1))^j q^{j(h-1)}$, since $\sum_i j_i\le j$ and $\sum_i d_i j_i(c_i-j_i)\le j(h-1)$. Finally $\gbinom{n}{j}_q\ge q^{j(n-j)}$ by \eqref{eq:subspace-bounds}. Dividing by this lower bound proves \eqref{eq:linear-invariant-count}.
\end{proof}

\begin{lemma}\label{lem:nilpotent-subspaces}
Let $N$ be a linear map on a finite-dimensional vector space $V$ over $\mathbb F_q$, with $N^r=0$ for some positive integer $r$. Let $a_i=\dim\ker N^i-\dim\ker N^{i-1}$ for $1\le i\le r$. For integers $b_1\ge\cdots\ge b_r\ge b_{r+1}=0$ with $0\le b_i\le a_i$, the number of $N$-invariant subspaces $U$ such that
$$\dim\ker (N|_U)^i-\dim\ker (N|_U)^{i-1}=b_i\qquad(1\le i\le r)$$
is
\begin{equation}\label{eq:nilpotent-count}
 \prod_{i=1}^r q^{b_{i+1}(a_i-b_i)}\gbinom{a_i-b_{i+1}}{b_i-b_{i+1}}_q.
\end{equation}
In particular $\dim U=\sum_i b_i$. If $q>2$, this number is at most
$$\left(\frac{q-1}{q-2}\right)^r q^{\sum_i b_i(a_i-b_i)}.$$
\end{lemma}
\begin{proof}
The count is the nilpotent case of Birkhoff's formula (see \cite[Lemma~4.2 and Section~4.2.1]{EickOBrien1999}). We give a direct proof by induction on $r$. If $r=1$, then $N=0$ and the assertion is the formula for the number of $b_1$-dimensional subspaces of $V$.

Suppose $r>1$ and put $W=N(U)$. For every $i\ge1$ we have $a_i=\dim(\ker N\cap N^{i-1}V)$ by the rank--nullity theorem applied to $N$ on $N^{i-1}V$; the analogous equality holds for $b_i$ on $U$. In particular the sequence of dimensions for the restriction of $N$ to $NV$ is $a_2,\ldots,a_r$, and the sequence for its restriction to $W$ is $b_2,\ldots,b_r$. By induction the number of choices of $W$ is the product in \eqref{eq:nilpotent-count} over $2\le i\le r$.

Fix such a $W$. Every possible $U$ satisfies $W\le U\le N^{-1}(W)$. Put $E=N^{-1}(W)/W$. The map
$$\phi:E\longrightarrow W/NW,\qquad v+W\longmapsto Nv+NW$$
is well defined and onto, since $W\le NV$. Its kernel is $(\ker N+W)/W$, of dimension $a_1-b_2$, and the target has dimension $b_2$. We must count subspaces $U/W$ of dimension $b_1$ mapping onto $W/NW$. Conversely any such subspace gives an invariant $U$ with $NU=W$: indeed $NU\le W$, $NW\le NU$, and $NU+NW=W$. The dimensions for $N$ on $U$ are then $b_1,\ldots,b_r$ because $\dim U-\dim NU=b_1$ and the subsequent dimensions are those for $N$ on $W$.

First choose the intersection $D=(U/W)\cap\ker\phi$, of dimension $b_1-b_2$. There are $\gbinom{a_1-b_2}{b_1-b_2}_q$ choices. Modulo $D$, the subspace $U/W$ becomes a complement to $(\ker\phi)/D$ in $E/D$. Fixing one complement identifies all complements with linear maps from a $b_2$-dimensional space into an $(a_1-b_1)$-dimensional space: the complements are the sets of sums of each vector of the fixed complement and its image under the linear map. There are $q^{b_2(a_1-b_1)}$ such maps. Multiplying by the number of choices of $D$ and then of $W$ gives \eqref{eq:nilpotent-count}.

The equality $\dim U=\sum_i b_i$ follows by telescoping the dimensions of the kernels. The final estimate follows from \eqref{eq:subspace-sharp-bound}, since $b_{i+1}(a_i-b_i)+(b_i-b_{i+1})(a_i-b_i)=b_i(a_i-b_i)$.
\end{proof}

The following elementary comparison will be used in dimension eight. As above, $[n,j]_q$ is the number of $j$-dimensional subspaces of an $n$-dimensional space over $\mathbb F_q$; it is zero for $j<0$ or $j>n$.

\begin{lemma}\label{lem:eight-dimensional-invariant-counts}
Let $V$ be an eight-dimensional vector space over $\mathbb F_q$, with $q\ge4$, and let $A\in\operatorname{GL}(V)$. Suppose that one of the following holds\textnormal:
\begin{enumerate}[label=\textup{(\roman*)}]
\item $A$ is diagonalizable with two distinct eigenvalues in $\mathbb F_q$ of multiplicity four each;
\item $A$ is diagonalizable over the algebraic closure, with three distinct eigenvalues of multiplicities $4,2,2$;
\item $A$ has unipotent Jordan form $J_2^4$ or $J_3^2\oplus J_1^2$, where $J_i$ is a Jordan block of size $i$ with eigenvalue one.
\end{enumerate}
Then the number of $A$-invariant subspaces of dimension $j$ is at most $D_j=\sum_{i=0}^j[4,i]_q[4,j-i]_q$. In particular, for $j=1,2,3,4$ the respective bounds are $2[4,1]_q$, $2q^6$, $4q^7$, $3q^8$, with strict inequalities for the last three.
\end{lemma}
\begin{proof}
It suffices to treat $j\le4$: taking annihilators in the dual space gives a bijection with invariant subspaces of dimension $8-j$ for the transpose map, whose Jordan form has the same type. Also $D_j=D_{8-j}$ by $[4,i]_q=[4,4-i]_q$.

In (i), every invariant subspace is the direct sum of its intersections with the two eigenspaces, by primary decomposition, giving $D_j$. In (ii) the eigenvalue of multiplicity four belongs to $\mathbb F_q$. The other two eigenspaces either are defined over $\mathbb F_q$ or give one four-dimensional primary component. In both cases every invariant subspace is the direct sum of a subspace of the four-dimensional eigenspace and a subspace of its four-dimensional invariant complement. Counting all such sums, without imposing invariance on the second summand, gives the same upper bound $D_j$.

In (iii), put $a=[4,1]_q=[4,3]_q$, $b=[4,2]_q$, $c=[3,1]_q$ and $d=[2,1]_q$. Applying Lemma~\ref{lem:nilpotent-subspaces} to $A-I$, the sequences of kernel-dimension increments are $(4,4)$ and $(4,2,2)$ respectively. The counts, together with the bounds $D_j$, are
\begin{center}
\begin{tabular}{c|c|c|c}
$j$ & $J_2^4$ & $J_3^2\oplus J_1^2$ & $D_j$\\\hline
1 & $a$ & $a$ & $2a$\\
2 & $b+q^3a$ & $b+q^3d$ & $2b+a^2$\\
3 & $a+q^2ac$ & $a+q^2cd+q^4d$ & $2a+2ab$\\
4 & $1+qac+q^4b$ & $1+qcd+q^4+q^3cd$ & $2+2a^2+b^2$
\end{tabular}
\end{center}
For example, for the second Jordan form and $j=4$ the possible increments for the restricted nilpotent map are $(4,0,0),(3,1,0),(2,2,0),(2,1,1)$, yielding the four terms in the table. The other entries follow by summing the same formula over the non-increasing sequences with sum $j$.

Here $a=q^3+q^2+q+1$, $c=q^2+q+1$, $d=q+1$, and $b=(q^2+1)c$. Thus $a-d=q^2d$, $a\ge q^3$, $a\ge qc$, $b\ge q^2c$ and $b\ge q^4$. These inequalities show that the second column is bounded by the last. For the third column, $d\le a$ gives the comparison for $j=2$; for $j=3$, $q^2c(a-d)=q^4cd\ge q^4d$. For $j=4$, $q+cd\le qb$ since $qb-q-cd=(q^3-1)c-q>0$. Hence $q^4+q^3cd\le q^4b$, so the third column is bounded by the second as well.

Finally $D_2/q^6$, $D_3/q^7$ and $D_4/q^8$ are polynomials in $1/q$ with non-negative coefficients. At $q=4$, $a=85$ and $b=357$, giving respectively $D_2=7939<2\cdot4^6$, $D_3=60860<4\cdot4^7$, $D_4=141901<3\cdot4^8$. This proves the bounds for every $q\ge4$.
\end{proof}

The preceding decomposition also determines centralizers in general linear groups. We record the facts needed for our class-size estimates.

\begin{lemma}\label{lem:matrix-centralizers}
Let $V$ be a vector space of finite dimension over $\mathbb F_q$ and let $A\in\operatorname{GL}(V)$.
\begin{enumerate}[label=\textup{(\roman*)}]
\item If $A$ is diagonalizable over the algebraic closure, let $f_i$ be the distinct irreducible factors of its minimal polynomial, of degrees $d_i$, and let $\dim_{\mathbb F_q}\ker f_i(A)=d_i c_i$. Then $C_{\operatorname{GL}(V)}(A)$ is isomorphic to $\prod_i\operatorname{GL}_{c_i}(q^{d_i})$. The vector space of all endomorphisms commuting with $A$ has dimension $\sum_i d_i c_i^2$ over $\mathbb F_q$.
\item If $A=I+N$ with $N$ nilpotent, let $a_i=\dim\ker N^i-\dim\ker N^{i-1}$ for $i\ge1$. The vector space of endomorphisms commuting with $A$ has dimension $\sum_i a_i^2$. If all Jordan blocks of $N$ have the same size $d$ and there are $c$ of them, then
$$|C_{\operatorname{GL}(V)}(A)|=q^{(d-1)c^2}|\operatorname{GL}_c(q)|.$$
\end{enumerate}
\end{lemma}
\begin{proof}
In (i), Lemma~\ref{lem:primary-decomposition} identifies the commuting endomorphisms with the direct product of the full matrix rings of degrees $c_i$ over the fields $\mathbb F_q[t]/(f_i)$. The $i$th ring has dimension $d_i c_i^2$ over $\mathbb F_q$, and an endomorphism is invertible exactly when every component is invertible. This proves both assertions.

In (ii) write $V$ as a direct sum of Jordan blocks, with sizes $d_1,\ldots,d_c$. A linear map commuting with $N$ is specified independently by the maps from each block to each block which commute with the restrictions of $N$. A map from a block of size $d_j$ to one of size $d_k$ is determined by the image of a last basis vector, since its successive images under $N$ give the rest of the block. The chosen image must be killed by $N^{d_j}$, and every such image gives a map. The space of choices has dimension $\min(d_j,d_k)$. Summing over the ordered pairs of blocks gives $\sum_{j,k}\min(d_j,d_k)=\sum_i a_i^2$, since $a_i$ counts the blocks of size at least $i$.

When every block has size $d$, the images of their $c$ last basis vectors have $dc^2$ freely chosen scalar coefficients. They determine the induced map on $V/NV$, which has dimension $c$. The commuting endomorphism $T$ is invertible exactly when this induced map is invertible. Indeed, if $V=T(V)+NV$, applying $N$ and using $TN=NT$ gives $NV\le T(V)+N^2V$. Repetition gives $V=T(V)+N^dV=T(V)$, which implies invertibility. There are $|\operatorname{GL}_c(q)|$ choices for the induced map and $q^{(d-1)c^2}$ choices of the remaining coefficients. This proves the formula.
\end{proof}

\begin{lemma}\label{lem:linear-distinguished-block}
Let $V=\mathbb F_q^n$ and $A\in\operatorname{GL}(V)$. Suppose that the characteristic polynomial of $A$ has just one repeated root $\lambda$ over the algebraic closure, of multiplicity two, and that $n>2$. Let $x$ be an automorphism of $\operatorname{PGL}(V)$ which fixes $[A]$ and is a product of conjugations by projective matrices, field automorphisms and inverse transpose. Then $\lambda\in\mathbb F_q$ and
$$U=\ker(A-\lambda I)^2,\qquad W=\operatorname{im}(A-\lambda I)^2$$
give a decomposition $V=U\oplus W$ with $\dim U=2$. The automorphism $x$ normalizes the projective images of the following three subgroups: $\operatorname{GL}(U)\times\operatorname{GL}(W)$, the scalar group $\{tI_U\oplus I_W:t\in\mathbb F_q^*\}$, and the group $I_U\times C_{\operatorname{GL}(W)}(A|_W)$. The last two images centralize $[A]$, and the centralizer on $W$ is a product of cyclic multiplicative groups of finite fields, with determinant map onto $\mathbb F_q^*$.
\end{lemma}
\begin{proof}
The unique repeated root is fixed by the $q$-power map, so lies in $\mathbb F_q$. By the primary decomposition, $A-\lambda I$ is nilpotent on its two-dimensional primary summand and invertible on the other summands. This gives the asserted kernel and image. The three subgroups in the statement are unchanged if $A$ is multiplied by a scalar, since the distinguished root is multiplied by the same scalar.

Conjugation by an invertible matrix transports the decomposition and the three subgroups to those belonging to the conjugate of $A$. Applying a field automorphism to the entries has the same property: it sends $\lambda$ to its field conjugate and transports the kernels, images and commuting matrices. For inverse transpose, use the dual space $V^*$ and the action $\ell\mapsto\ell\circ A^{-1}$. Its distinguished eigenvalue is $\lambda^{-1}$ and its two summands are the annihilators of $W$ and $U$, respectively. Indeed, relative to a basis of $U$ followed by a basis of $W$, the dual matrix has the two inverse-transpose blocks, with the same multiplicities of the inverted eigenvalues. The three subgroups are therefore transported to their counterparts on the dual decomposition, which is identified with the coordinate space using the dual of the original coordinate basis. In particular inverse transpose sends the relative scalars to the relative scalars on the distinguished summand, and sends the centralizer on the other summand to the corresponding centralizer there. The assertion follows for any product of these operations since $x$ fixes the projective class of the matrix itself, not just its conjugacy class.

The centralizer on $W$ is the product of the multiplicative groups of the fields corresponding to the distinct irreducible factors of the characteristic polynomial of $A|_W$, by Lemma~\ref{lem:matrix-centralizers}(i), since all its roots are simple. Its determinant is the product of the field norms, each of which is onto $\mathbb F_q^*$. The relative scalars and this centralizer commute with $A$ by their definitions. This proves the lemma.
\end{proof}

\subsection{Symplectic and orthogonal groups: centralizers and subspace orbits}

The description of the centralizer of a symplectic matrix with distinct eigenvalues is a special case of the formula of Wall (see \cite[Section~2.6, Case B]{Wall1963} and \cite[formula (3.3)]{Vinroot2020}). We give a proof which also determines the centralizer in the group of similitudes and its invariance under automorphisms. If $f(t)$ is monic of degree $a$ with $f(0)\ne0$, its reciprocal polynomial is $t^a f(t^{-1})/f(0)$; its roots are the inverses of those of $f$, with their multiplicities. A polynomial is self-reciprocal if it equals its reciprocal.

\begin{lemma}\label{lem:finite-symplectic-centralizer}
Let $V$ be a non-zero symplectic space over $\mathbb F_q$, with $q$ odd, let $A\in\operatorname{Sp}(V)$ have distinct eigenvalues over the algebraic closure, and let $T$ be the image of $C_{\operatorname{GSp}(V)}(A)$ in $\operatorname{PGSp}(V)$. Then $T$ is abelian and $T\operatorname{PSp}(V)=\operatorname{PGSp}(V)$. Moreover, $T\cap\operatorname{PSp}(V)$ is the image of $C_{\operatorname{Sp}(V)}(A)$. The latter centralizer is a direct product of cyclic groups as follows: each pair of distinct reciprocal irreducible factors of the characteristic polynomial, of degree $d$, gives a factor of order $q^d-1$, and each irreducible factor equal to its reciprocal, of degree $2d$, gives a factor of order $q^d+1$. If a semilinear similitude induces an automorphism of $\operatorname{PGSp}(V)$ fixing the image of $A$, it normalizes $T$.
\end{lemma}
\begin{proof}
Put $D=\mathbb F_q[A]$, the algebra of polynomials in $A$. Since the characteristic polynomial has distinct roots, it is also the minimal polynomial. By Lemma~\ref{lem:cyclic-linear-map}, the linear maps commuting with $A$ form $D$, and the Chinese remainder theorem identifies $D$ with a direct product of fields, one for each irreducible factor of the polynomial.

For a linear map $u$, its adjoint $u^*$ relative to the alternating form $h$ is determined by $h(uv,w)=h(v,u^*w)$. It exists and is unique by non-degeneracy. Direct substitution gives $(uv)^*=v^*u^*$ and $(u^*)^*=u$. Since $A$ preserves $h$, $A^*=A^{-1}$. Thus the adjoint restricts to an automorphism of the commutative algebra $D$ of order dividing two. It interchanges the fields associated to reciprocal factors, since it sends $A$ to $A^{-1}$. Also $u\in D^\times$ is a similitude with multiplier $c$ if and only if $u^*u=cI$, where $D^\times$ is the group of invertible elements of $D$.

On two exchanged fields of order $q^d$, use the isomorphism furnished by the adjoint to identify the fields. Then the adjoint exchanges the coordinates, so the solutions of $u^*u=cI$ are the pairs $(a,c/a)$ with $a\in\mathbb F_{q^d}^*$. In particular the solutions for $c=1$ form a cyclic group of order $q^d-1$. On a field corresponding to a self-reciprocal factor the adjoint cannot be the identity: otherwise the image of $A$ there would equal its inverse, giving an eigenvalue $1$ or $-1$. Indeed, if $v,w$ are eigenvectors with eigenvalues $\lambda,\mu$, then $h(v,w)=h(Av,Aw)=\lambda\mu h(v,w)$. Thus an eigenspace for $1$ or $-1$ would pair to zero with every other eigenspace. Since the eigenvalues are distinct and the form is non-degenerate, that eigenspace would be non-degenerate and one-dimensional, which is impossible for an alternating form. Neither eigenvalue occurs. The adjoint therefore has order two on this field. The field has even degree $2d$ and the adjoint is the $q^d$-power map. Here $u^*u=c$ is a norm equation in $\mathbb F_{q^{2d}}$ over $\mathbb F_{q^d}$; the norm is onto and its kernel is cyclic of order $q^d+1$.

These independent equations have a solution for each $c\in\mathbb F_q^*$, and for $c=1$ give precisely the direct product in the statement. In particular $C_{\operatorname{GSp}(V)}(A)$ is abelian and its multiplier map is onto. Its image $T$ therefore supplements $\operatorname{PSp}(V)$, and the elements of $T$ in $\operatorname{PSp}(V)$ have representatives with square multiplier. Rescaling any such representative gives a member of $C_{\operatorname{Sp}(V)}(A)$.

Finally, let $x$ be a semilinear similitude as in the statement. Conjugation by $x$ sends the linear similitude group onto itself: it applies the field part of $x$ to the multiplier. It sends $A$ to a scalar multiple of $A$ because it fixes the projective image of $A$. The centralizer of a matrix is unchanged by multiplying it by a non-zero scalar. Consequently $x$ normalizes $C_{\operatorname{GSp}(V)}(A)$ and its image $T$.
\end{proof}

For later use, consider a cycle of length $a$ on the unordered pairs $\{\lambda,\lambda^{-1}\}$ of distinct reciprocal eigenvalues under the $q_0$-power map. Put $\epsilon=1$ if after $a$ steps an eigenvalue returns to itself, and $\epsilon=-1$ if it returns to its inverse. For $q=q_0^e$, the $q$-power map splits the cycle into $g=(a,e)$ cycles of length $a/g$: on the positions numbered modulo $a$ it adds $e$. On returning to the initial pair it has made $e/g$ circuits of the original cycle, so the sign is $\epsilon^{e/g}$. If this sign is positive, there are two reciprocal irreducible factors of degree $a/g$; if it is negative, there is one self-reciprocal factor of degree $2a/g$. By the lemma, the corresponding part of the centralizer in the symplectic group is thus
\begin{equation}\label{eq:signed-cycle-factors}
(C_{q^{a/g}-\epsilon^{e/g}})^g,\qquad g=(a,e).
\end{equation}

For the orthogonal groups in odd characteristic, the following observation determines the part of a cyclic multiplication subgroup which belongs to $\Omega$. It avoids an appeal to the spin group or to a theorem about algebraic groups.

\begin{lemma}\label{lem:spinor-multiplication}
Let $q$ be odd and $d\ge1$. On $L\oplus L^*$, where $L=\mathbb F_{q^d}$ and $Q(v,\ell)=\ell(v)$, consider the cyclic group of order $q^d-1$ acting by multiplication by $a\in L^\times$ and by its inverse transpose on $L^*$. On $D=\mathbb F_{q^{2d}}$ with quadratic form $Q(v)=\operatorname{Tr}_{\mathbb F_{q^d}/\mathbb F_q}(v^{q^d+1})$, consider the cyclic norm-one multiplication group of order $q^d+1$. Both groups lie in the special orthogonal group, and their intersections with the kernel of the spinor norm have index two. In particular their unique involutions are outside that kernel precisely when the group order is twice an odd integer.

Suppose $T=C_1\times\cdots\times C_l$ is a product of such cyclic groups on perpendicular summands of a non-degenerate quadratic space $V$ of dimension at least eight. Then $T\cap\Omega(V)$ is the kernel of the product of their homomorphisms onto $C_2$. If some $C_i$ has order twice an odd integer, the Sylow $2$-subgroup of $T\cap\Omega(V)$ projects isomorphically onto the product of the Sylow $2$-subgroups of the remaining factors. In particular its $2$-rank (the dimension of the quotient by its subgroup of squares over $\mathbb F_2$), and that of any quotient of it, is at most $l-1$.
\end{lemma}
\begin{proof}
In the first construction the determinants of the two matrices are inverse, and $Q$ is preserved. By \cite[Lemma~3.5(3)]{HoltRoneyDougal2010}, a matrix preserving the two complementary totally singular subspaces belongs to the kernel of the spinor norm if and only if its determinant on the first summand is a square. The determinant of multiplication by $a$ on $L$ is $N_{L/\mathbb F_q}(a)$, which runs through $\mathbb F_q^\times$. This gives the first assertion for this group, including $d=1$.

In the second construction put $E=\mathbb F_{q^d}$ and $\bar t=t^{q^d}$. Let $t$ generate $D^\times$ and set $a=t/\bar t$, a generator of the norm-one group. Its multiplication matrix $A$ has determinant $N_{D/\mathbb F_q}(a)=1$ and preserves $Q$. Since $|a|=q^d+1\ge4$, it has no eigenvalue $-1$: multiplication by $a+1\ne0$ is invertible. The determinant rule for the spinor norm reduces the calculation to the square class of $N_{D/\mathbb F_q}(1+a)$, because $2^{2d}$ is a square. But
$$N_{D/E}(1+a)=\frac{(t+\bar t)^2}{t\bar t},$$
where $t+\bar t\ne0$ because $a\ne-1$. Taking norms to $\mathbb F_q$ gives a square divided by $N_{D/\mathbb F_q}(t)$, a generator of $\mathbb F_q^\times$. The determinant is therefore a non-square. This proves that the homomorphism is onto for the second group too. In either cyclic group the involution is the generator to the power half the group order, proving the assertion about involutions.

For the product, the spinor norm of each element supported on one summand has the same value after extension by the identity: this holds for the cyclic generators by the determinant rule when $-1$ is absent, and by the involution rule in the exceptional positive factor of order two. The homomorphism property then gives the product formula. If the Sylow $2$-subgroup of one factor has order two, the equation that the product of the images be trivial uniquely determines its coordinate from the other coordinates. Projection onto the remaining factors is consequently an isomorphism on the Sylow $2$-subgroup of the kernel. A product of $l-1$ cyclic $2$-groups is generated by at most $l-1$ elements, as is every quotient. This proves the rank assertion.
\end{proof}

\begin{lemma}\label{lem:quadratic-vector-count}
Let $Q$ be a quadratic form on a vector space $V$ of dimension $n$ over $\mathbb F_q$, and suppose that its polar form $B$ is non-degenerate. If $n\ge4$, then for each $t\in\mathbb F_q$ there are at least $(q-1)q^{n-2}$ non-zero vectors $v$ with $Q(v)=t$. If $q$ is odd and $n\ge1$, the number of vectors of any prescribed value, including zero when $t=0$, is at most $2q^{n-1}$.
\end{lemma}
\begin{proof}
First, every two-dimensional space with non-degenerate polar form represents every non-zero value of the field (compare \cite[Lemma~11.1 and Theorem~11.2]{Taylor1992}). If $q$ is odd, choose an orthogonal basis, so that its form is $ax^2+by^2$ with $ab\ne0$. For any $t$, the two sets $\{ax^2:x\in\mathbb F_q\}$ and $\{t-by^2:y\in\mathbb F_q\}$ each have $(q+1)/2$ members, and hence intersect. If $q$ is even, choose a vector $w$ with $Q(w)\ne0$ (otherwise the polar form is zero). The squaring map on $\mathbb F_q$ is bijective, so scalar multiples of $w$ represent every value.

When $n\ge4$, choose two perpendicular two-dimensional subspaces on which the polar form is non-degenerate. In odd characteristic this is done by taking the first four members of an orthogonal basis. Such a basis is obtained successively by choosing a vector $w$ with $Q(w)\ne0$ and passing to its perpendicular complement. In even characteristic choose vectors $v,w$ with $B(v,w)=1$, giving a non-degenerate two-dimensional subspace, and repeat on its perpendicular complement. Choose vectors in the two subspaces of values $1$ and $-1$. Their sum is a non-zero vector $e$ with $Q(e)=0$. Choose $f$ with $B(e,f)=1$ and replace it by $f-Q(f)e$; then $Q(f)=0$ and $B(e,f)=1$. Thus $V=\gen{e,f}\oplus W$ with $W=\gen{e,f}^\perp$, and $Q(xe+yf+w)=xy+Q(w)$. For every $x\in\mathbb F_q^\times$ and $w\in W$ there is exactly one $y$ with $xy+Q(w)=t$. This proves the lower bound. For the upper bound in odd characteristic, use an orthogonal basis of $V$ and fix the first $n-1$ coordinates. The equation for the last coordinate is quadratic with non-zero leading coefficient, and so has at most two solutions.
\end{proof}

\begin{lemma}\label{lem:orthogonal-orbits}
Let $V$ be a non-degenerate quadratic space over $\mathbb F_q$ of dimension at least eight, with non-degenerate polar form if $q$ is even. On an orbit of $O(V)$ consisting of subspaces with non-degenerate polar form of dimension at most $\dim V/2$, the subgroup $\Omega(V)$ is transitive. On an orbit of totally singular subspaces it is transitive except possibly when $V$ has even dimension $2m$ and plus type and the subspaces have dimension $m$. In that case there are at most two $\Omega(V)$-orbits. If $q$ is even, $\Omega(V)$ is also transitive on each $O(V)$-orbit of non-singular lines.
\end{lemma}
\begin{proof}
Put $G=O(V)$ and $N=\Omega(V)$. For a subspace $U$, let $G_U$ be its stabilizer in $G$. By Lemma~\ref{lem:normal-subgroup-orbits}, the number of $N$-orbits in the $G$-orbit of $U$ is $[G:NG_U]$. We shall therefore exhibit elements of $G_U$ with prescribed images in $G/N$.

If $q$ is even, any stabilizer containing a reflection $r_w$ maps onto $G/N$, because the Dickson invariant of $r_w$ is non-trivial and $|G:N|=2$ (\cite[Theorems~11.43 and~11.51]{Taylor1992}). If $q$ is odd, then $|G:SO(V)|=|SO(V):N|=2$. It suffices to find in $G_U$ both an element of determinant $-1$ and one of determinant one with non-trivial spinor norm.

Suppose first that the polar form on $U$ is non-degenerate and $\dim U\le\dim V/2$. Then $V=U\perp U^\perp$ and $\dim U^\perp\ge4$. Choose a non-singular vector $w\in U^\perp$; such a vector exists since otherwise the polar form on $U^\perp$ would be zero. The map $r_w$ fixes $U$ pointwise. If $q$ is odd, Lemma~\ref{lem:quadratic-vector-count} gives vectors $v_1,v_2\in U^\perp$ with $Q(v_1)=1$ and $Q(v_2)$ a non-square. The product $r_{v_1}r_{v_2}$ fixes $U$ pointwise, has determinant one and non-trivial spinor norm. Together with $r_w$ it gives $NG_U=G$.

Now suppose $U$ is totally singular of dimension $k>0$. It is contained in the sum of $k$ mutually perpendicular planes $\gen{u_i,v_i}$ with $Q(u_i)=Q(v_i)=0$, $B(u_i,v_i)=1$ and $U=\gen{u_1,\ldots,u_k}$. For completeness, start with a basis $u_1,\ldots,u_k$ of $U$. Non-degeneracy of $B$ gives a vector $v$ with $B(u_1,v)=1$ and $B(u_i,v)=0$ for $i>1$. Replacing $v$ by $v-Q(v)u_1$ makes it singular and does not change these polar products. The plane spanned by $u_1$ and the new vector is non-degenerate, and the remaining $u_i$ belong to its perpendicular complement. Induction gives the stated planes. Write $W$ for their common perpendicular complement.

If $W\ne0$, it contains a non-singular vector $w$ by non-degeneracy, so $r_w\in G_U$. If $q$ is odd, choose a non-square $a\in\mathbb F_q^\times$. The product of the reflections in $u_1+v_1$ and $u_1+av_1$ has non-trivial spinor norm, since the two vectors have values $1$ and $a$. Each reflection interchanges the two lines $\gen{u_1}$ and $\gen{v_1}$ (substitute in the reflection formula), and fixes the perpendicular complement of their span. Their product therefore stabilizes $U$. Thus $NG_U=G$ whenever $W\ne0$. If $W=0$, then $V$ has plus type and $k=\dim V/2$. In even characteristic the index $[G:NG_U]$ is at most two because $|G:N|=2$. In odd characteristic the same bound follows from the element just constructed in $SO(V)\cap G_U$ with non-trivial spinor norm. The zero subspace has a singleton orbit.

Finally, if $q$ is even and $U=\gen{w}$ is a non-singular line, then $r_w$ fixes $U$ and lies outside $N$. Hence $NG_U=G$ in this case as well.
\end{proof}

\subsection{Counting fixed subspaces by group actions}
The preceding formulas count invariant subspaces of a given dimension. When a group preserves a form, we often need the fraction of fixed subspaces of a particular kind, rather than all subspaces of that dimension. The following argument uses only the action of a point stabilizer; the information about the form is needed only to estimate an orbit size.

\begin{lemma}\label{lem:fixed-subspace-orbit}
Let $G\le\operatorname{GL}(V)$, where $V$ is a finite-dimensional vector space over $\mathbb F_q$. Let $\mathcal U$ be a $G$-orbit of subspaces of dimension $a>0$, and let $\Lambda$ be a $G$-orbit of non-zero vectors meeting a member of $\mathcal U$. Let $A\in G$, put $e=|\{v\in\Lambda:Av\in\mathbb F_qv\}|$, and suppose that whenever $v\in\Lambda$ and $Av\notin\mathbb F_qv$, the orbit of $Av$ under the stabilizer $G_v$ has at least $L>0$ elements. Then the proportion of members $U$ of $\mathcal U$ with $AU=U$ is at most
$$\frac{e}{|\Lambda|}+\frac{q^a}{L}.$$
\end{lemma}
\begin{proof}
Let $b=|U\cap\Lambda|>0$, independent of $U\in\mathcal U$, and let $c$ be the number of members of $\mathcal U$ containing a given $v\in\Lambda$, independent of $v$. Counting the pairs $(U,v)$ with $v\in U\cap\Lambda$ gives $b|\mathcal U|=c|\Lambda|$.

For a fixed $v$ with $Av\notin\mathbb F_qv$, put $\Delta=(Av)^{G_v}$. The stabilizer $G_v$ permutes the $c$ subspaces containing $v$ and acts transitively on $\Delta$. Hence the number $d$ of those subspaces containing $w$ is independent of $w\in\Delta$. Counting pairs $(U,w)$ with $v\in U$ and $w\in U\cap\Delta$ gives $d|\Delta|\le c(q^a-q)$, since no vector in $\Delta$ belongs to $\mathbb F_qv$. In particular at most $c(q^a-q)/L$ subspaces containing $v$ also contain $Av$.

Let $f$ be the number of members fixed by $A$. Counting pairs $(U,v)$ with $AU=U$ gives $bf\le ec+(|\Lambda|-e)c(q^a-q)/L$, because $AU=U$ implies $Av\in U$. Division by $b|\mathcal U|=c|\Lambda|$ gives the slightly stronger bound $f/|\mathcal U|\le e/|\Lambda|+(q^a-q)/L$, and hence the assertion.
\end{proof}

\begin{lemma}\label{rev:lem:quadratic-subspace-count}
Let $Q$ be a quadratic form on a vector space $V$ of dimension $N\ge9$ over $\mathbb F_q$, with non-degenerate polar form, and let $A\in O(V)=\{g\in\operatorname{GL}(V):Q(gv)=Q(v)\text{ for all }v\in V\}$. Let~$\mathcal U$ be an orbit of the full orthogonal group $O(V)$ on the subspaces of dimension $a>0$. Choose a value $t$ of $Q$ on a non-zero vector of a member of $\mathcal U$, and put $e_t=|\{v\in V\setminus\{0\}:Q(v)=t, Av\in\F_q v\}|$. Then the proportion of members $U$ of $\mathcal U$ with~$AU=U$ is at most
$$\frac{e_t}{(q-1)q^{N-2}}+\frac{q^a}{(q-1)q^{N-3}}.$$
If~$\mathcal U$ splits into $c$ orbits under the normal subgroup $\Omega(V)$, the same bound multiplied by~$c$ holds on each such orbit.
\end{lemma}
\begin{proof}
We apply Witt's extension theorem (\cite[Theorem~7.4]{Taylor1992}) and Lemma~\ref{lem:quadratic-vector-count}.

Put $\Lambda=\{v\in V\setminus\{0\}:Q(v)=t\}$. By Witt's theorem this is a single $O(V)$-orbit; it meets a member of $\mathcal U$ by hypothesis. Its size is at least $(q-1)q^{N-2}$. To apply Lemma~\ref{lem:fixed-subspace-orbit}, we bound the size of the orbit of $Av$ under $O(V)_v$. If~$v,w=Av$ are independent, Witt's theorem identifies the orbit of $w$ under $O(V)_v$ with the independent vectors $w'$ having $Q(w')=Q(w)$ and the same polar product with~$v$. If~$q$ is odd and $v$ is non-singular, the coefficient of $v$ in $w'$ is determined by the polar product, and the non-zero perpendicular component has prescribed norm in dimension $N-1$. There are at least $(q-1)q^{N-3}$ choices. Otherwise choose $v'$ with polar product one with~$v$ (if~$q$ is odd, $v$ is singular; if~$q$ is even the polar form is non-degenerate). The span of $v,v'$ is non-degenerate. In the expression $w'=\alpha v+\beta v'+w_0$ with~$w_0$ perpendicular to that span, $\beta$ is determined, and for each of the $q$ choices of $\alpha$ the norm of $w_0$ is prescribed. Taking $w_0\ne0$ gives at least $q(q-1)q^{N-4}$ independent vectors. Thus in either case the orbit has size at least $(q-1)q^{N-3}$. The first assertion now follows from Lemma~\ref{lem:fixed-subspace-orbit}, with $L=(q-1)q^{N-3}$. The second follows from Lemma~\ref{lem:normal-subgroup-orbits}.
\end{proof}

\subsection{Counting subspaces in unitary groups}\label{subsec:unitary-counts}
For later use we give the counts for a hermitian form. They depend only on the dimension and the field, not on the element whose fixed subspaces will be counted.

\begin{lemma}\label{rev:lem:unitary-subspace-counts}
Let $V$ be a non-degenerate hermitian space of dimension $n$ over $\mathbb F_{q^2}$. For $1\le j\le n/2$, the numbers of non-degenerate and totally isotropic subspaces of dimension $j$ are, respectively,
\begin{equation}\label{eq:unitary-subspace-exact}
 \frac{|\operatorname{GU}_n(q)|}{|\operatorname{GU}_j(q)||\operatorname{GU}_{n-j}(q)|},\qquad
 \prod_{i=0}^{j-1}\frac{(q^{n-2i}-(-1)^n)(q^{n-2i-1}-(-1)^{n-1})}{q^{2(j-i)}-1}.
\end{equation}
Each set is a single orbit under $\operatorname{SU}_n(q)$ and under its projective image. The first number lies between $q^{2j(n-j)}/8$ and $8q^{2j(n-j)}$, and the second lies between $q^{j(2n-3j)}/2$ and $4q^{j(2n-3j)}$. Both lower bounds are at least $q^{2n-3}/2$ if $n\ge5$ and $q\ge4$. For $j=1$ the numbers, in the same order, are $q^{n-1}(q^n-(-1)^n)/(q+1)$ and $(q^n-(-1)^n)(q^{n-1}-(-1)^{n-1})/(q^2-1)$.
\end{lemma}
\begin{proof}
If $U$ is non-degenerate, $V=U\oplus U^\perp$. Choose bases of $U$ and $U^\perp$ in which their forms have identity matrix, using the description in Subsection~\ref{sec:finite-field-tools}. Mapping such a basis of $V$ to any other gives a unitary transformation. Thus the full unitary group is transitive, and the stabilizer is the direct product in the denominator of the first formula. Its determinant map is onto the group of scalars of norm one, since multiplying a vector of the chosen basis by any such scalar, while fixing the other basis vectors, gives a member of the stabilizer with that determinant.

For a totally isotropic subspace $U$ with basis $u_1,\ldots,u_j$, non-degeneracy gives $v$ such that $h(u_1,v)=1$ and $h(u_i,v)=0$ for $i>1$. Choose $c\in\mathbb F_{q^2}$ with $c+c^q=h(v,v)$, using surjectivity of the trace, and replace $v$ by $v-cu_1$. Its norm is now zero, and the other pairings are unchanged. The span of $u_1,v$ is non-degenerate, and the remaining $u_i$ belong to its perpendicular complement. Continuing gives $j$ pairs with matrix $\left(\begin{smallmatrix}0&1\\1&0\end{smallmatrix}\right)$, mutually perpendicular, and a non-degenerate complement of dimension $n-2j$. On that complement choose a basis with identity matrix for the form. Mapping one such basis of the whole space to another proves transitivity on the totally isotropic subspaces, without an application of Witt's extension theorem. On the first pair the map $u_1\mapsto a u_1$, $v\mapsto a^{-q}v$, with the identity on the other summands, preserves $U$ and has determinant $a^{1-q}$. These determinants run through all scalars of norm one. In both cases the full unitary group is the product of the special unitary group and the stabilizer, so the special unitary group has the same orbit. Scalars fix every subspace, proving the claim about the projective image.

Let $a_d$ be the number of vectors of norm zero, including zero, in dimension $d$. In a basis with identity matrix for the form, the last coordinate can be chosen in one way if the preceding coordinates have norm zero, and in $q+1$ ways otherwise, by the field norm formula. Consequently $a_1=1$ and $a_d=a_{d-1}+(q+1)(q^{2d-2}-a_{d-1})$. Induction gives $a_d-1=(q^d-(-1)^d)(q^{d-1}-(-1)^{d-1})$. To extend an ordered basis of a totally isotropic $i$-space $W$ by one vector, choose a non-zero norm-zero vector of $W^\perp/W$, a non-degenerate hermitian space of dimension $n-2i$. This quotient has the form induced by $h$, because $W$ pairs to zero with $W^\perp$, and the radical of the restriction to $W^\perp$ is $W$. Every choice has $q^{2i}$ preimages. Thus the number of ordered bases of all the totally isotropic $j$-spaces is $\prod_{i=0}^{j-1}q^{2i}(a_{n-2i}-1)$. Division by $\prod_{i=0}^{j-1}(q^{2j}-q^{2i})$ gives the second formula in \eqref{eq:unitary-subspace-exact}. In particular the norm-zero line count is $(a_n-1)/(q^2-1)$; subtracting it from $(q^{2n}-1)/(q^2-1)$ gives the non-degenerate line count stated above.

For the estimates, the order formula $|\operatorname{GU}_d(q)|=q^{d^2}\prod_{i=1}^d(1-(-q)^{-i})$ is standard (\cite[Chapter~10]{Taylor1992}); the product lies between $1/2$ and $2$ for $q\ge2$. Indeed, its even-exponent factors have product at least $1-\sum_{i\ge1}q^{-2i}>1/2$, and the odd-exponent factors have product at most $\exp(\sum_{i\ge1}q^{-(2i-1)})<2$. Thus the first ratio has the asserted bounds. In the second product the leading power is $q^{j(2n-3j)}$. After dividing by this power, the numerator has distinct consecutive exponents from $n-2j+1$ to $n$ and its factors have product between $1/2$ and $2$ by the same argument. The denominator is $\prod_{i=1}^j(1-q^{-2i})$, between $1/2$ and $1$. This gives the second pair of bounds. Compare also \cite[(22) and the proof of Lemma~5.13]{BurnessGuralnick2022}, where sharper bounds are given in the primitive-action range.

Finally $2j(n-j)\ge2n-2$. Also $j(2n-3j)\ge2n-3$ for $n\ge5$: this quadratic in $j$ is concave, so it suffices to check $j=1$ and $j=\lfloor n/2\rfloor$ (for $n=5$ the latter gives $8\ge7$; for $n\ge6$ the real endpoint $n/2$ already gives $n^2/4\ge2n-3$). The asserted common lower bound follows since $q\ge4$.
\end{proof}
\subsection{Maximal subgroups and fixed-point estimates}\label{subsec:subspace-maximals}
For a non-abelian finite simple group $S$ and a maximal subgroup $M$,
the action on $S/M$ is faithful and primitive, as explained in Section~\ref{sec:local}.
Thus the prime-order fixed-point-ratio estimates in
\cite[Theorem~1 and Table~6]{BurnessGuralnick2022} apply to these actions;
the exceptional actions in that theorem must be checked before using
$1/(r+1)$ for an element of order $r$. For a maximal subgroup of a simple classical group, we use the terminology of \cite[Definition~1]{BurnessFPR2007I}. A subspace action is the coset action for the stabilizer of a proper non-zero subspace: any subspace in the linear case, and a totally isotropic (totally singular in the orthogonal case) or non-degenerate subspace in the groups preserving a form. For orthogonal groups in characteristic two, stabilizers of non-singular lines are included, and for symplectic groups in characteristic two, the actions on cosets of orthogonal subgroups are also included. All other maximal-subgroup coset actions are called non-subspace actions. Their estimates are given separately in the references, for instance \cite[Sections~4.1--4.2]{HarperMonograph2021}.

\begin{lemma}\label{lem:reducible-form-maximal}
Let $V$ be a finite-dimensional vector space over a finite field and let $G\le\operatorname{GL}(V)$ be irreducible on $V$. Suppose $G$ preserves a non-degenerate alternating or hermitian form, or a quadratic form whose polar form is non-degenerate. Let $H$ be a maximal subgroup of $G$ leaving invariant a non-zero proper subspace of $V$. Then $H$ is the stabilizer in $G$ of a non-zero proper subspace $W$ of one of the following kinds:
\begin{enumerate}[label=\textup{(\roman*)}]
\item $W$ is non-degenerate for the given form (for a quadratic form, for its polar form), and $\dim W\le\dim V/2$;
\item $W$ is totally isotropic for the alternating or hermitian form, or totally singular for the quadratic form;
\item the form is quadratic in characteristic two, and $W$ is a non-singular line.
\end{enumerate}
\end{lemma}
\begin{proof}
Take a non-zero proper $H$-invariant subspace $U$, and write $U^\perp$ for its perpendicular subspace, taken with respect to the given form or the polar form. As $H$ preserves the form, it stabilizes both $U^\perp$ and $R=U\cap U^\perp$. If $R=0$, then $V=U\oplus U^\perp$, by non-degeneracy, and we take the smaller of these subspaces. This gives (i).

If $R\ne0$, the alternating or hermitian form vanishes on all pairs of elements of $R$. In odd characteristic the quadratic form also vanishes there, since $B(v,v)=2Q(v)$. Hence we may take $W=R$ in these cases. For a quadratic form in characteristic two, $B|_{R\times R}=0$, so $Q(v+w)=Q(v)+Q(w)$ for $v,w\in R$ and $Q(av)=a^2Q(v)$. The square map is an automorphism of the finite field, so $v\mapsto Q(v)^{1/2}$ is a linear functional on $R$. Its kernel is $H$-invariant. If the kernel is non-zero, it is a totally singular subspace and gives (ii); otherwise $R$ has dimension one and is non-singular, giving (iii).

In every case $H\le G_W<G$, where the strict inclusion follows from irreducibility. Maximality gives $H=G_W$.
\end{proof}

For a simple classical group $S$ obtained by factoring its natural irreducible matrix group by a central subgroup of scalars, the inverse image of a maximal subgroup is maximal. The scalars stabilize all subspaces. Thus the lemma applies to any maximal subgroup of $S$ whose inverse image is reducible; the requisite irreducibility of the natural matrix groups is standard (\cite[Chapter~2]{KleidmanLiebeck1990}). The result does not classify the irreducible maximal subgroups. In odd-dimensional orthogonal groups we use it only in odd characteristic, and in even characteristic the stabilizers of quadratic forms in symplectic groups must be treated separately as explained above.

\subsection{Elements obtained over a smaller field}\label{sec:shintani}
We now isolate the facts about algebraic groups that are needed when the finite-field constructions alone do not suffice. An algebraic matrix group is a group given by polynomial equations over an algebraically closed field, with its algebraic topology (closed sets given by polynomial equations). Its identity component, denoted by $\mathbf H^\circ$ for a group $\mathbf H$, is the connected component containing the identity. A central isogeny is a surjective algebraic homomorphism with finite central kernel (on algebraic points). We use the adjoint and simply connected versions of a simple algebraic group only through this homomorphism and the identification of their finite images with the groups in the automorphism theorem. For these facts see \cite[Sections~1.1--1.4 and~2.2--2.4]{DigneMichel2020} and \cite[Section~2.5]{HarperMonograph2021}.

An algebraic torus is a group isomorphic, as an algebraic group, to a direct product of copies of the multiplicative group of the algebraically closed field. Maximal refers to inclusion among such subgroups. The finite subgroup of a maximal torus $\mathbf T$ fixed by a defining map $F$ is denoted by $\mathbf T^F$ when $F$ preserves $\mathbf T$. It is abelian, and is called a rational torus in the references. For example, the groups constructed from multiplication in finite fields above arise in this way from diagonal matrices in an eigenbasis. For an algebraic group the term regular semisimple means that the identity component of the centralizer of the semisimple element is a maximal torus; the two descriptions agree for the general linear group. Thus in this case an algebraic group automorphism fixing the element normalizes this torus. This last assertion follows because it normalizes the centralizer and preserves the identity component. We distinguish this assertion about algebraic automorphisms from assertions about finite normalizers.

For the adjoint groups defining the simple groups $G_2(q)$, ${}^3D_4(q)$ and $E_7(q)$ with $q>2$, we shall use Corollary~1.5 of \cite{Baykalov2024}: if $\mathbf T$ is an $F$-stable maximal torus and $T=\mathbf T^F\cap S$, then $C_{\mathbf G}(T)^\circ=\mathbf T$, and $N_S(T)=N_{\mathbf G}(\mathbf T)\cap S$ (see also Lemma~1.3 there). In particular, if $T$ is cyclic, every generator $t$ of $T$ is regular semisimple, since $C_{\mathbf G}(t)=C_{\mathbf G}(T)$. If a semisimple element $z$ is algebraically conjugate to such a generator, its connected centralizer is likewise a maximal torus. If $F(z)=z$, this torus is $F$-stable; every field or graph automorphism, possibly followed by an inner automorphism, fixing $z$ preserves it, since such maps preserve centralizers and their identity components. This gives a torus normalized by an element $x$ whenever $z$ is a power of $x$ and $x$ acts on $\mathbf G$ in this way.

In the exceptional and triality cases we also need the standard normalizer quotient $W=N_{\mathbf G}(\mathbf T)/\mathbf T$ (the Weyl group). The character group of $\mathbf T$ is the free abelian group of homomorphisms of algebraic groups $\mathbf T\to\overline{\mathbb F}_p^\times$. Conjugation induces an action of $W$ on this group. In the terminology of the references, the roots are the non-trivial characters of the action of $\mathbf T$ on the Lie algebra (tangent space at the identity of $\mathbf G$). Each root space is the subspace on which $t\in\mathbf T$ acts by multiplication by the corresponding character evaluated at $t$. The roots generate the root lattice; the simple roots are a basis of that lattice with respect to which the non-zero coefficients of each root have the same sign. The number of simple roots is the rank of the root system. The diagram of their mutual relations is the Dynkin diagram used in the description of graph automorphisms. The root subgroups are additive one-parameter subgroups $x_\alpha(t)$, with $u x_\alpha(t)u^{-1}=x_\alpha(\alpha(u)t)$ for $u\in\mathbf T$; a root element is a conjugate of $x_\alpha(t)$ with $t\ne0$. In a special linear group these are the matrices $I+tE_{ij}$ for $i\ne j$, where $E_{ij}$ has entry one in position $(i,j)$ and all other entries zero. For these definitions and the root subgroup relations see \cite[Sections~23.1--23.2]{MalleTesterman2011}. We use the finite normalizer and centralizer data from the references rather than identify the algebraic quotient with a finite normalizer without justification. In the classical groups parabolic subgroups are stabilizers of chains of subspaces (totally isotropic or totally singular when a form is preserved); in exceptional groups their indices are taken from the cited tables.

\subsubsection{Correspondence of conjugacy classes}
We use the following results of Harper \cite[Theorem~2.1, Lemma~2.2, Remark~2.3 and Corollary~2.17]{Harper2021}. They allow us to choose an element of a prescribed conjugacy class without constructing its matrix over the larger field. We state only the facts needed in our proofs.

Let~$\mathbf G$ be a connected algebraic group over $\overline{\mathbb F}_p$, and let $F,\sigma$ be commuting Steinberg endomorphisms (surjective algebraic endomorphisms with finite fixed-point groups). Write $\mathbf G^F=\{u\in\mathbf G:F(u)=u\}$. By Harper's theorem the classes in the coset $\mathbf G^F\bar\sigma$ under $\mathbf G^F$ correspond bijectively to the classes in $\mathbf G^\sigma\bar F$ under $\mathbf G^\sigma$, with isomorphic centralizers in the respective fixed-point groups. Here the bars denote restrictions to these finite groups. For~$g\in\mathbf G^F$, the representative corresponding to $g\bar\sigma$ is $y^{-1}\bar F$, where
$$g=h^{-1}\sigma(h),\qquad y=F(h)h^{-1}\in\mathbf G^\sigma.$$
Such an $h$ exists by the theorem of Lang and Steinberg (\cite[Theorem~3.1.1 and Corollary~3.1.2]{HarperMonograph2021}). To see that $y\in\mathbf G^\sigma$, note that $\sigma(h)=hg$ and $F(g)=g$. Thus
$$\sigma(y)=F(hg)(hg)^{-1}=F(h)gg^{-1}h^{-1}=y.$$
For $F=\sigma^e$ put $G=\mathbf G^F$ and $G_0=\mathbf G^\sigma$, and take $c$ of order $e$ acting on $G$ by $\sigma$. The element $x=gc$ of the semidirect product has
$$x^e=g\sigma(g)\ldots\sigma^{e-1}(g)=h^{-1}F(h)=h^{-1}yh.$$
Consequently $|x|=e|y|$. The centralizer isomorphism $C_G(x)\simeq C_{G_0}(y)$ is the special case of the cited correspondence in which $\bar F$ is trivial. Here we use the class of $y$ as representative, as in \cite[Definition~3.1.3 and Theorem~3.1.4]{HarperMonograph2021}; it is the inverse of Harper's representative in the general correspondence (\cite[Lemma~2.20]{Harper2021}). In a projective group or an image of the semidirect product the relevant order must be taken in that image. If $F$ is not a power of $\sigma$, the corresponding representative need not be in $\mathbf G^\sigma$ itself; we use the order and subgroup results of \cite[Theorem~2.8 and Lemma~2.16]{Harper2021} with the corrections in the author's errata (items~3 and~9--10). In the orthogonal cases the required pairs of maps are given in \cite[Section~5.4, Tables~5.3 and~5.5 and Propositions~5.4.7 and~5.4.19]{HarperMonograph2021}.

Conjugacy over the algebraic closure does not determine a finite conjugacy class or its image in the diagonal quotient. For the choice of outer classes in the linear and unitary groups we use \cite[Theorem~3.2 and Corollary~3.3]{Harper2021} with the corrections to Table~2 and the theorem and its proof in items~14--18 of the errata. In particular, the theorem concerns conjugacy under the full outer automorphism groups. When applying the estimates of Burness and Guest, we use the finite class specified by their construction, with the choice of outer class justified by the corrected theorem, not by comparing determinants of matrices conjugate only over the algebraic closure. 

\subsubsection{Abelian subgroups and supplements}
The subgroup used to enlarge a cyclic supplement can be transported by a calculation in abstract groups. In the following lemma $H^F$ denotes the subgroup of fixed elements of an endomorphism $F$ of a group $H$.

\begin{lemma}
\label{rev:lem:shintani-torus-transport}
Let $H$ be a group, let $\sigma$ be an endomorphism of $H$, let $F=\sigma^e$ with $e>1$, and put $G=H^F$. Suppose $h\in H$ satisfies $g=h^{-1}\sigma(h)\in G$, and put $y=F(h)h^{-1}$. Let $T_0\le H$ be abelian with $\sigma(T_0)=T_0$ and $y\in T_0$. Put $T=h^{-1}T_0h$ and let $x=gc$ in the semidirect product $G\rtimes\gen{c}$, where $c$ has order $e$ and acts on $G$ by $\sigma$ (that is, $cuc^{-1}=\sigma(u)$ for $u\in G$). Then $F(T)=T$, the map $v\mapsto g\sigma(v)g^{-1}$ sends $T$ onto $T$, $x$ normalizes $T^F$, and $x^e\in T^F$. Conjugation by $h$ gives an isomorphism $T^F\simeq T_0^F$ and carries the action of $x$ on $T^F$ to that of $\sigma$ on $T_0^F$.

Moreover, let $\pi:\widehat H\to H$ be a surjective homomorphism, let $\widehat F$ be an endomorphism of $\widehat H$ with $\pi\widehat F=F\pi$, and suppose that $\widehat T_0=\pi^{-1}(T_0)$ is abelian. If $\widehat h$ is a lift of $h$, then conjugation by $\widehat h$ maps $\pi^{-1}(T)^{\widehat F}$ isomorphically onto $\widehat T_0^{\widehat F}$.
\end{lemma}
\begin{proof}
The restriction of $\sigma$ to $G$ is an automorphism since its $e$th power is the identity on $G$. For $v\in T_0$, the equality $F(h)=yh$ gives $hF(h^{-1}vh)h^{-1}=y^{-1}F(v)y=F(v)$. As $F(T_0)=T_0$, this proves $F(T)=T$ and the assertion about the fixed subgroups. The equality $\sigma(h)=hg$ gives $hg\sigma(h^{-1}vh)g^{-1}h^{-1}=\sigma(v)$, so conjugation by $h$ carries the action of $x$ to that of $\sigma$ as asserted. Finally the product $g\sigma(g)\ldots\sigma^{e-1}(g)$ is $h^{-1}F(h)=h^{-1}yh$. This is $x^e$, and it belongs both to $T$ and to $G$.

For the last assertion, $\pi^{-1}(T)=\widehat h^{-1}\widehat T_0\widehat h$. Since $\pi(\widehat h\widehat F(\widehat h)^{-1})=y^{-1}$, the element $\widehat h\widehat F(\widehat h)^{-1}$ belongs to $\widehat T_0$. It centralizes $\widehat F(v)$ for $v\in\widehat T_0$, as $\widehat F(v)\in\widehat T_0$ and $\widehat T_0$ is abelian. Therefore $\widehat h\widehat F(\widehat h^{-1}v\widehat h)\widehat h^{-1}=\widehat F(v)$, which proves the assertion about fixed subgroups.
\end{proof}

In the applications take $H=\mathbf G$ and $T_0=\mathbf T_0$, a $\sigma$-stable maximal torus containing the element $y$ in the correspondence of conjugacy classes. The group $\mathbf T=h^{-1}\mathbf T_0h$ is again a maximal torus, and the lemma gives its required finite subgroup $\mathbf T^F$. In the orthogonal application take for $\pi$ the central isogeny from the algebraic special orthogonal group to the adjoint group; the inverse images of maximal tori are maximal tori and hence abelian. The second assertion identifies their fixed-point groups by conjugation in the special orthogonal group, so the cyclic factors and the dimensions of the invariant summands on the natural space are unchanged. This works also when $y$ has repeated eigenvalues.

The next lemma shows that every rational maximal torus maps onto the diagonal quotient. It is an application of the theorem of Lang and Steinberg already used above.

\begin{lemma}
\label{rev:lem:d-rational-torus}
Let $\pi:\widehat{\mathbf G}\to\mathbf G$ be a central isogeny of connected semisimple algebraic groups, and let~$\widehat F,F$ be Steinberg endomorphisms with~$\pi\widehat F=F\pi$. Put~$G=\mathbf G^F$ and $S=\pi(\widehat{\mathbf G}^{\widehat F})$. If~$\mathbf T$ is an $F$-stable maximal torus and $T=\mathbf T^F$, then~$TS=G$.

In particular this applies when $\mathbf G$ is adjoint and $\widehat{\mathbf G}$ is simply connected, so that $G=\operatorname{Inndiag}(S)$ for the simple groups considered here. For $S=\POmega^\varepsilon_{2m}(q)$ with~$m\ge4$ and $q$ odd, if~$\widetilde T$ denotes the rational maximal torus in the special orthogonal group above $\mathbf T$, then~$T\cap S$ is the projective image of $\widetilde T\cap\Omega^\varepsilon_{2m}(q)$.
\end{lemma}
\begin{proof}
Write $Z=\ker\pi$, a finite central subgroup. We use the standard fact that the inverse image of a maximal torus under a central isogeny is a maximal torus (see \cite[Sections~2.2--2.4]{DigneMichel2020} and \cite[Section~2.5]{HarperMonograph2021}). The inverse image
$\widehat{\mathbf T}$ of $\mathbf T$ is an $\widehat F$-stable maximal
torus containing $Z$.

Let~$g\in G$ and choose a lift $\widehat g\in\widehat{\mathbf G}$.
As $F(g)=g$, the element $c=\widehat g^{-1}\widehat F(\widehat g)$
belongs to $Z$. The restriction of $\widehat F$ to $\widehat{\mathbf T}$ is a surjective endomorphism with finitely many fixed points, since the torus is $\widehat F$-stable. The torus is connected, so the theorem of Lang and Steinberg (\cite[Theorem~21.7]{MalleTesterman2011}) gives $\widehat t\in\widehat{\mathbf T}$ with $\widehat t^{-1}\widehat F(\widehat t)=c$. Thus $t=\pi(\widehat t)$
belongs to $T$, and
$$
\widehat F(\widehat g\widehat t^{-1})
 =\widehat g c(\widehat t c)^{-1}=\widehat g\widehat t^{-1}.
$$
It follows that $gt^{-1}\in S$, proving $G=ST$. For the orthogonal assertion, the inverse
image of $\mathbf T$ under the central isogeny from the special
orthogonal algebraic group is also a maximal torus. An element of
$T\cap S$ has a lift in $\Omega$ belonging to this inverse image,
and thus to $\widetilde T$. Conversely the projective image of
$\widetilde T\cap\Omega$ lies in $T\cap S$.
\end{proof}

\section{Exceptional groups}\label{sec:exceptional-first}
Write $q=p^f$. The structure of the outer automorphism groups of the exceptional simple groups is given in \cite[Theorem~2.5.12]{GLS1998}; for the explicit structures and their generators see \cite[Table~2 and Lemmas~3.10, 3.12]{BurnessGuralnickHarper2021}. Their Proposition~3.15 lists the cyclic outer images up to conjugacy. Thus we can use the representatives in that proposition when $X/S$ is cyclic, and the same table identifies the non-cyclic quotients that require separate constructions. The Tits group is considered separately.

For all the exceptional groups we shall use the following uniform estimate. If $S$ is one of the simple groups in the table, $M<S$ and $1\ne z\in S$, then $\fpr(z,S/M)\le1/d_S(q)$ by \cite[Theorem~1 and Table~1, p.~394]{LawtherLiebeckSeitz2002}. The action is faithful by simplicity and is transitive, so both hypotheses of that theorem are satisfied.
\begin{equation}\label{eq:exceptional-fpr-denominators}
\begin{array}{c|c}
 S&d_S(q)\\ \hline
 E_8(q)&q^8(q^4-1)\\
 E_7(q),\ {}^2E_6(q)&q^6-q^3+1\\
 E_6(q),\ F_4(q),\ {}^3D_4(q)&q^4-q^2+1\\
 {}^2F_4(q)'&q^4\\
 G_2(q)\ (q\ne2,4),\ {}^2G_2(q)\ (q>3)&q^2-q+1\\
 G_2(4)&52/7\\
 {}^2B_2(q)&(q^2+1)/(q^{2/\ell}+1)
\end{array}
\end{equation}
Here $\ell$ is the least prime divisor of $f$ for the Suzuki groups. In particular $d_S(q)>q$ in the Suzuki case: $\ell\ge3$ and $q\ge8$ give $q^{2/\ell}\le q/2$, whence $q(q^{2/\ell}+1)\le q^2$. If a supplement $R$ has a cyclic intersection $K=R\cap S$, Lemma~\ref{lem:local-counting}(i) bounds the probability that a conjugate of $K$ meets $J$ non-trivially by $\omega(|K|)/d_S(q)$. For a non-cyclic $K$ the same argument gives the number of its prime-order subgroups divided by $d_S(q)$. We use sharper estimates from Theorem~2 of the same reference only when this bound is insufficient.

\subsection{Suzuki and Ree groups}
For the Suzuki and Ree groups, Sylow normalizers and Hall subgroups give supplements with an intersection whose prime-order subgroups can be counted.

\begin{proposition}
\label{sa:prop:suzuki-ree-prime-kernel}
Let~$\{1\}\neq B\leq J<S$, $X=S N_X(J)$ and $S\leq X\leq\Aut(S)$, where~$S$ is one of
$$
{}^2B_2(2^f),\qquad {}^2G_2(3^f),\qquad {}^2F_4(2^f),
 \qquad f\ge3\text{ odd}.
$$
Then there exists a subgroup $E\le X$ such that $E\cap J=\{1\}$ and $\gen{B,E}=X$.
\end{proposition}
\begin{proof}
Write $q=p_0^f$ and put~$a=4,6,12$ in the three cases, respectively. By Lemma~\ref{sa:lem:bang-zsigmondy}, choose a prime $r$ with~$\operatorname{ord}_r(p_0)=af$. Thus $\operatorname{ord}_r(q)=a$ and $r>af$. Let~$T$ be the cyclic torus whose order is the factor divisible by~$r$ in the corresponding row:
$$
\begin{array}{c|c|c}
 S& |T| & \text{order of torus normalizer modulo }T\\ \hline
 {}^2B_2(q)& q\pm\sqrt{2q}+1&4\\
 {}^2G_2(q)& q\pm\sqrt{3q}+1&6\\
 {}^2F_4(q)& q^2\pm\sqrt{2q^3}+q\pm\sqrt{2q}+1&12 .
\end{array}
$$
The two signs in the last row agree. By the group order formulas, a Sylow $r$-subgroup $P$ of $S$ is contained in $T$: the relevant cyclotomic factor is respectively $\Phi_4(q)$, $\Phi_6(q)$ or $\Phi_{12}(q)$, and only one of its two torus factors is divisible by~$r$ (their difference is prime to $r$).

The maximal-overgroup classification in \cite[Propositions~7.1--7.2]{BBGTV2024}, applied to the simple group $S$, shows that $H=N_S(T)$ is the unique maximal subgroup containing $P$. Indeed for every prime divisor $j$ of $f$ the congruence $(q^{1/j})^{a/2}\equiv-1\pmod r$ is impossible, since squaring would contradict $\operatorname{ord}_r(p_0)=af$. These are exactly the relevant subfield-exclusion conditions. In the large Ree case $q=8$ the extra maximal subgroups $\PGL_2(13)$ do not contain $P$, since the relevant primes are $37,109$. The uniqueness is for the full Sylow subgroup, which is all that is needed here.

Since $P$ is characteristic in the cyclic group $T$, $H$ normalizes $P$. The normalizer $N_S(P)$ is proper by simplicity, so maximality gives $N_S(P)=H$. The group $H$ is soluble, since $T$ is cyclic and $H/T$ has order $4$, $6$ or $12$. The quotient $X/S$ is cyclic of odd order dividing $f$, by the outer automorphism group description cited above. Apply Lemma~\ref{lem:sylow-hall-supplement} with $\Pi$ the set of odd primes. We obtain $R\le N_X(P)$ with $RS=X$ and $T\le K=R\cap S$, since $T$ is normal of odd order in $H$. The index $[K:T]$ is one in the Suzuki case and three in the Ree cases.

Choose a prime-order element $b\in B$ and a maximal subgroup $M<S$ containing $J$. By Lemma~\ref{sa:lem:unique-maximal-mate}, the proportion of $s$ with $\gen{b,P^s}\ne S$ is $\fpr(b,S/H)$. Apply Lemma~\ref{lem:local-counting}(i),(iii) with $C=R$ and $D=P$. The total probability of failure is at most
$$
\fpr(b,S/H)+\sum_{L\le K,\ |L|\text{ prime}}\fpr(z_L,S/M),
$$
where $z_L$ generates $L$. By \eqref{eq:exceptional-fpr-denominators}, each ratio is at most $c(q)$, where we take $c(q)=1/q$ for the Suzuki groups, $c(q)=1/(q^2-q+1)$ for the small Ree groups and $c(q)=1/q^4$ for the large Ree groups.

In the Suzuki case $K=T$ and $|T|<2q$, hence the total probability is at most $(1+\omega(|T|))/q<1$, since $2^{q-1}>2q>|T|$ for $q\ge8$. In the Ree cases $K/T$ has order at most three, so Lemma~\ref{lem:prime-subgroups-quotient} bounds the number of prime-order subgroups of $K$ by $\omega(|T|)+|T|$. Thus the total probability is at most $(1+\omega(|T|)+|T|)c(q)\le(1+2|T|)c(q)$. In the small Ree case $|T|<2q$ and $1+4q<q^2-q+1$ for~$q\ge27$; in the large Ree case $|T|<2q^2$ and $1+4q^2<q^4$ for~$q\ge8$. In every case the bound is strictly less than one. A conjugate $E=R^s$ outside the two bad events satisfies the required conditions.
\end{proof}

\subsection{Cyclic extensions of exceptional groups}
For a cyclic supplement $R=\gen{x}$ of $S$, the number of prime-order subgroups of $R\cap S$ is at most $\omega(|S|)$. Thus, except for a few small groups, the order of the particular element used in the generation theorem is immaterial. The next proposition deals with all the indicated cyclic extensions at once.

\begin{proposition}\label{prop:exceptional-cyclic-uniform}
Let $S$ be one of $G_2(q)$ with $q\ge8$, ${}^3D_4(q)$ with $q\ge3$, $F_4(q)$, $E_6(q)$, ${}^2E_6(q)$, $E_7(q)$ or $E_8(q)$, where $q$ is a prime power. Let $S<X\le\Aut(S)$ with $X/S$ cyclic. If $\{1\}\ne B\le J<S$, then there exists $E\le X$ with $ES=X$, $E\cap J=\{1\}$ and $\gen{B,E}=X$. For the two types $G_2$ and ${}^3D_4$ we can also require $E\cap S\ne\{1\}$.
\end{proposition}
\begin{proof}
By Proposition~3.15 of \cite{BurnessGuralnickHarper2021}, the cyclic subgroups of $\Out(S)$ have the representatives considered in the following table. In each row the indicated proofs construct an element $x$ with $S\gen{x}=X$ and give a bound strictly less than $1/2$ for the probability of $\gen{b,x^s}\ne X$ for every prime-order $b\in S$. The probability is taken over $s\in S$ (the $X$-class of $x$ is its $S$-class).
\begin{center}
\begin{tabular}{ll}
$S$ & Results of \cite{BurnessGuralnickHarper2021} \\\hline
$G_2(q)$ & Propositions 4.2, 4.3 \\
${}^3D_4(q)$ & Propositions 9.1, 9.2, 9.9 \\
$F_4(q)$ & Propositions 8.2, 8.3, 8.6 \\
$E_6(q),{}^2E_6(q)$ & Propositions 7.1, 7.4, 7.7, 7.12, 7.13 \\
$E_7(q)$ & Propositions 6.1, 6.3, 6.4 \\
$E_8(q)$ & Theorem 5.2
\end{tabular}
\end{center}
For $F_4(q)$, the field construction in Section~8.1 when $q_0=2$ uses an element of order $17$ in the smaller group; the isolated value $7$ in the proof of Proposition~8.2 is inconsistent with that construction. At $q=4$ the final calculation there uses the correct order $17$. For $q\ge8$ the relevant bound is $17(25+\log_2\log_2 q)/(q^4-q^2+1)<1/2$: use $\log_2\log_2q\le q$ and $34(25+q)\le(34\cdot33/8)q<q(q^3-q)$. At $q=2$ Proposition~8.6 gives the stronger bound $3/13$. For $G_2(q)$ and ${}^3D_4(q)$ the constructed element has non-trivial power $x^{|X:S|}$ in $S$ (see the constructions in Sections~4 and~9 of that reference).

Put $R=\gen{x}$ and $K=R\cap S$. Choose a prime-order element $b\in B$ and a maximal subgroup $M<S$ containing $J$. By Lemma~\ref{lem:local-counting}(iv) and the fixed-point-ratio bounds in \eqref{eq:exceptional-fpr-denominators}, it suffices to show $2\omega(|K|)\le d_S(q)$. Since $K\le S$, we can use $\omega(|K|)\le\omega(|S|)$. If $p$ is the characteristic, the primes other than $p$ dividing $|S|$ divide the products below, by the order formulas (see \cite[Table~9.2]{CravenOliverSemeraro2017}). In the fourth row $\varepsilon=1$ for $E_6(q)$ and $\varepsilon=-1$ for ${}^2E_6(q)$.
\begin{center}
\begin{tabular}{lll}
$S$ & Product & Upper bound for $\omega(|S|)$ \\\hline
$G_2(q)$ & $(q^2-1)(q^6-1)$ & $1+8\log_2 q$ \\
${}^3D_4(q)$ & $(q^8+q^4+1)(q^6-1)(q^2-1)$ & $2+16\log_2 q$ \\
$F_4(q)$ & $\prod_{i=2,6,8,12}(q^i-1)$ & $1+28\log_2 q$ \\
$E_6^\varepsilon(q)$ & $\prod_{i=2,5,6,8,9,12}(q^i-\varepsilon^i)$ & $7+42\log_2 q$ \\
$E_7(q)$ & $\prod_{i=2,6,8,10,12,14,18}(q^i-1)$ & $1+70\log_2 q$ \\
$E_8(q)$ & $\prod_{i=2,8,12,14,18,20,24,30}(q^i-1)$ & $1+128\log_2 q$
\end{tabular}
\end{center}
Indeed $\omega(n)\le\log_2 n$; in the second row $q^8+q^4+1<2q^8$, and in the fourth row each factor is less than $2q^i$. For the other rows each factor is less than $q^i$. Take the weaker denominator $q^4-q^2+1$ for both signs of type $E_6$. The ratio of each upper bound to its denominator decreases on the ranges in the next table: dividing numerator and denominator by the leading power $q^k$ of the denominator, the numerator has the form $(a+b\log_2 q)/q^k$, which decreases for $q\ge3$, $k\ge2$ (differentiate), and the denominator increases. The following comparisons at the first values of $q$ prove the required inequality throughout those ranges.
\begin{center}
\begin{tabular}{lcc}
$S$ & Range & Upper bound at first value $<d_S(q)/2$ \\\hline
$G_2(q)$ & $q\ge8$ & $25<57/2$ \\
${}^3D_4(q)$ & $q\ge3$ & $34<73/2$ \\
$F_4(q)$ & $q\ge4$ & $57<241/2$ \\
$E_6(q),{}^2E_6(q)$ & $q\ge4$ & $91<241/2$ \\
$E_7(q)$ & $q\ge3$ & $141<703/2$ \\
$E_8(q)$ & $q\ge4$ & $257<4^8(4^4-1)/2$
\end{tabular}
\end{center}
Here $\log_2 3<2$. The remaining possibilities are as follows. For $E_6(3)$ and ${}^2E_6(3)$ the prime divisors of the product in the first table are, respectively, $2,5,7,11,13,41,73,757$ and $2,5,7,13,19,37,41,61,73$. Including the characteristic gives $\omega(|S|)\le10<73/2$. For ${}^2E_6(2)$ the product has prime divisors $3,5,7,11,13,17,19$, giving $\omega(|S|)\le8<57/2$. For $E_6(2)$ the graph extension uses an element of order $26$ (Section~7.4 of \cite{BurnessGuralnickHarper2021}), so $|K|=13$ and $\omega(|K|)=1<13/2$. For $F_4(2)$ the graph extension has $|K|=13$ and $d_S(2)=13$; again $\omega(|K|)=1<13/2$. There is no proper outer extension of $F_4(3)$, $E_7(2)$, $E_8(2)$ or $E_8(3)$. This proves the proposition, with $E$ a conjugate of $R$.
\end{proof}

\subsection{Exceptional groups of type $E_7$}
The estimates proved by Burness, Guralnick and Harper for cyclic extensions of $E_7(q)$ can be used without repeating their analysis of maximal subgroups. The only additional argument is needed when the outer quotient is not cyclic.

\begin{proposition}\label{ns:cor:e7-all-outer-images}
Let~$S=E_7(q)$ and $S<X\leq\Aut(S)$. If~$\{1\}\ne B\le J<S$ and $X=SN_X(J)$, then there exists $E\le X$ with~$E\cap J=\{1\}$ and $\gen{B,E}=X$.
\end{proposition}
\begin{proof}
\emph{Case 1: $X/S$ is cyclic.} Apply Proposition~\ref{prop:exceptional-cyclic-uniform}.

\emph{Case 2: $X/S$ is not cyclic.} Then~$q$ is odd and $X/S$ is a non-cyclic subgroup of $\gen{\delta}\times\gen{\phi}$, where~$\delta$ is the non-trivial diagonal class and $\phi$ is the standard field automorphism, identified here with its outer class. By the description of subgroups of $C_2\times C_f$ in Subsection~\ref{subsec:classical-automorphisms}, $X/S=\gen{\delta,\phi^u}$, where $\phi^u$ generates its non-trivial image in the field automorphism group. 
Write $e=f/u$, where~$q=p^f$. Put~$q_0=p^u$, $Y=S\gen{\phi^u}$, and $\Delta(q)=q^6-q^3+1$. Work in the adjoint algebraic group $\mathbf G$ of type $E_7$, with standard Frobenius maps $F_0$ and $F_q=F_0^e$. By \cite[Lemma~6.2 and Propositions~6.3--6.4]{BurnessGuralnickHarper2021}, choose the pure-field test element $x\in S\phi^u$ with Shintani image $y^2$, where $|y|=(q_0+1)\Delta(q_0)$.
For every prime-order $b\in S$, the same result gives
$\Pr_s(\gen{b,x^s}\ne Y)<1/q$; the conjugates can be taken under $S$ since $Y=S\gen{x}$. The element $k=x^e\in S$ is algebraically conjugate to $y^2$ by Shintani descent, and $1<|k|<2q_0^7$.

Put $S_0=E_7(q_0)$ and $G_0=\operatorname{Inndiag}(S_0)$. The construction preceding Proposition~6.3 in \cite{BurnessGuralnickHarper2021} gives $y\in G_0\setminus S_0$ and $C_{G_0}(y^2)=\gen{y}$. The element $y^2$ has order prime to $p$, so it belongs to an $F_0$-stable maximal torus $\mathbf T_0$ (\cite[Proposition~26.6]{MalleTesterman2011}). Since $\mathbf T_0^{F_0}\cap S_0$ is abelian and contains $y^2$, it lies in $C_{G_0}(y^2)\cap S_0=\gen{y^2}$. Thus $y^2$ generates this finite torus of $S_0$. By Corollary~1.5 of \cite{Baykalov2024}, as explained in Section~\ref{sec:shintani}, $y^2$ is regular semisimple. The same holds for its algebraic conjugate $k$. Consequently $\mathbf T=C_{\mathbf G}(k)^\circ$ is an $F_q$-stable maximal torus normalized by $x$, since $x$ centralizes $k$.

By Lemma~\ref{rev:lem:d-rational-torus}, $T=\mathbf T^{F_q}$ maps onto $\operatorname{Inndiag}(S)/S$. Apply Lemma~\ref{lem:abelian-enlargement} with~$G=X$, $N=\operatorname{Inndiag}(S)$, $A=T$ and $p=2$. It gives a supplement $R=\gen{x,T_2}$ of $S$ where $T_2$ is the Sylow $2$-subgroup of $T$. Since $\mathbf T$ is a product of seven multiplicative groups, its subgroup of elements of order dividing two has at most $2^7$ elements. Therefore $T\cap S$ has $2$-rank at most seven and $K=R\cap S$ has at most $127+\omega(|k|)\le128+7\log_2q_0\le128+7q$ subgroups of prime order.
Choose a prime-order $b\in B$ and a maximal subgroup $M<S$ containing $J$. By \eqref{eq:exceptional-fpr-denominators} and Lemma~\ref{lem:local-counting}(i), $\Pr_s(K^s\cap J\ne\{1\})\le\frac{128+7q}{\Delta(q)}<\frac12,$
since $q\ge9$, $\Delta(q)>q^5>256+14q$. The sum of the two bad probabilities is less than $1/2+1/q<1$. Lemma~\ref{lem:local-counting}(iii), applied with $C=R$ and $D=\gen{x}$, gives the required conjugate of $R$.
\end{proof}
\subsection{Groups of type $G_2$ and ${}^3D_4$}
For the exceptional groups we use the same principle as for the classical
groups: a subgroup that maps onto the outer quotient must be chosen
so that a generation estimate and a bound on non-trivial intersections
apply to the very same subgroup. Some estimates needed for triality
in dimension eight are also established here, before the general
orthogonal treatment in Section~\ref{sec:orthogonal-extensions}.
For types $G_2$ and ${}^3D_4$ we use cyclic subgroups obtained from the Shintani correspondence and estimate the contributions of their prime divisors.

\begin{proposition}
\label{sa:prop:g2-3d4-complete}
Let
$$
S=G_2(q),\quad q\geq3,
 \qquad\text{or}\qquad
 S={}^3D_4(q),\quad q\geq2,
$$
let~$S<X\leq\Aut(S)$, and suppose that $\{1\}\neq B\leq J<S, X=S N_X(J).$
Then there is a subgroup $E\leq X$ such that $ES=X, \{1\}\neq E\cap S, E\cap J=\{1\}, \gen{B,E}=X.$

\end{proposition}
\begin{proof}
Choose $b\in B$ of prime order and a maximal subgroup $M<S$ containing $J$. Put $D=d_S(q)$ as in \eqref{eq:exceptional-fpr-denominators}, so that $\fpr(z,S/M)\le1/D$ for every $1\ne z\in S$. In particular, for a cyclic subgroup $K\le S$ the proportion of $s\in S$ for which $K^s\cap J\ne\{1\}$ is at most $\omega(|K|)/D$, by Lemma~\ref{lem:local-counting}\textup{(i)}. We shall use this bound together with the generation estimates in \cite{BurnessGuralnickHarper2021}.

\par\medskip\indent\textbf{Claim 1.} \textit{The assertion holds for $G_2(3)$ and $G_2(4)$.}

In both cases $X=\Aut(S)$ and $[X:S]=2$. Choose an element $x$ of the class $14A$ of $X$ in the ATLAS (\cite{Atlas1985}; see the online tables for \href{https://brauer.maths.qmul.ac.uk/Atlas/v3/exc/G23/}{$G_2(3)$} and \href{https://brauer.maths.qmul.ac.uk/Atlas/v3/exc/G24/}{$G_2(4)$}). Then $x\notin S$, $|C_X(x)|=14$, and $R=\gen{x}$ is a supplement of $S$ with $P=R\cap S=\gen{x^2}$ of order seven. In fact $P$ is a Sylow $7$-subgroup of both $S$ and $X$.

Every maximal subgroup $H$ of $X$ containing $x$ is self-normalizing: otherwise it is normal. In that case $H\cap S$ is normal in $S$ and is proper, hence trivial. This gives $[H,S]=\{1\}$, contradicting $C_X(S)=\{1\}$ and $x\in H$. As $C_X(x)=\gen{x}$, each $H$-class in $x^X\cap H$ contributes $|H|/14$ elements. The permutation-character formula of Section~\ref{sec:local} shows that the number of conjugates of $H$ containing $x$ is exactly the number of these classes. The number containing $P$ is $[N_X(P):N_H(P)]$ by Lemma~\ref{lem:fixed-cosets-subgroups}, and this also bounds the number containing $x$ since $P=\gen{x^2}$.

The list for \href{https://www.math.rwth-aachen.de/~Thomas.Breuer/ctbllib/ctbltoc/data/G2(3).html}{$G_2(3)$} gives $|N_S(P)|=42$. For $G_2(4)$ the ATLAS gives just one class of elements of order seven, with centralizer of order $21$. Thus all six generators of $P$ are conjugate under $N_S(P)$, giving $|N_S(P)|=126$. By the Frattini argument $|N_X(P)|=84,252$, respectively.

The maximal-subgroup lists in the Character Table Library for \href{https://www.math.rwth-aachen.de/~Thomas.Breuer/ctbllib/ctbltoc/data/G2(3).2.html}{$G_2(3).2$} and \href{https://www.math.rwth-aachen.de/~Thomas.Breuer/ctbllib/ctbltoc/data/G2(4).2.html}{$G_2(4).2$} give the following representatives, excluding $S$, whose orders are divisible by seven. The last column bounds the number of their conjugates containing $x$.
$$
\begin{array}{c|l|c}
 q&H&\text{number}\\\hline
 3&(L_2(8){:}3)\times C_2&1\\
 3&2^3.L_3(2){:}2&2\\
 3&L_2(13){:}2&3\\\hline
 4&J_2{:}2&1\\
 4&3.L_3(4).2^2&2\\
 4&C_2\times(U_3(3){:}2)&1\\
 4&L_2(13){:}2&3
\end{array}
$$
The entries follow as follows. In the first row $H$ contains $(7{:}6)\times C_2$ (see the \href{https://www.math.rwth-aachen.de/~Thomas.Breuer/ctbllib/ctbltoc/data/L2(8).3.html}{list for $L_2(8){:}3$}), so $|N_H(P)|\ge84$ and at most one conjugate contains $P$. In the second row, $H/A\simeq L_3(2){:}2$ for a normal elementary abelian subgroup $A$ of order eight. The quotient has Sylow $7$-normalizer of order $42$ by \cite{CTblLibL32outer}. Lemma~\ref{lem:sylow-normalizer-quotient} gives $|N_H(P)|\ge42$, and the index in $N_X(P)$ is at most two.

In the fifth row $H/Z\simeq L_3(4).2^2$ for a normal subgroup $Z$ of order three. The quotient contains $L_3(4).2_1$ (see the \href{https://www.math.rwth-aachen.de/~Thomas.Breuer/ctbllib/doc2/chap2.html}{Character Table Library, Section~2.6-5}), with Sylow $7$-normalizer of order $42$ by its \href{https://www.math.rwth-aachen.de/~Thomas.Breuer/ctbllib/ctbltoc/data/L3(4).2_1.html}{maximal-subgroup list}. Also $Z$ centralizes $P$ because $|P|=7$ and $|\Aut(Z)|=2$. Hence $|N_H(P)|\ge3\cdot42=126$ and at most two conjugates contain $P$.

For the remaining rows we count classes of elements. The online ATLAS tables for \href{https://brauer.maths.qmul.ac.uk/Atlas/v3/spor/J2/}{$J_2{:}2$} and \href{https://brauer.maths.qmul.ac.uk/Atlas/v3/lin/L213/}{$L_2(13){:}2$} give one and three classes of order $14$, respectively. In $C_2\times(U_3(3){:}2)$, an element of order $14$ with centralizer of order $14$ must have non-trivial first component and second component of order seven. Otherwise its second component has order $14$ and the centralizer in the product has order at least $28$. In $U_3(3){:}2$ all elements of order seven are conjugate, since it contains $L_3(2){:}2$ whose Sylow $7$-normalizer is $7{:}6$ (\cite{CTblLibU33outer,CTblLibL32outer}). This gives the entry one. Summing the last column yields at most six and seven maximal subgroups containing $x$, respectively.

For every such maximal subgroup $H$, $X=SH$, so the action on $X/H$ restricts to the action of $S$ on $S/(S\cap H)$. The latter is faithful and transitive since $S$ is simple and $H$ is proper. By the fixed-point-ratio bound at the start of the proof and Lemma~\ref{lem:local-counting}\textup{(ii)}, we obtain $\eta_b(R)\le6/7$ for $q=3$ and $\eta_b(R)\le49/52$ for $q=4$.
For $q=3,4$, respectively, the ATLAS gives $|C_S(x^2)|=7,21$, and the maximal-subgroup lists of $S$ give $[S:M]\ge351,416$ (see the \href{https://www.math.rwth-aachen.de/~Thomas.Breuer/ctbllib/ctbltoc/data/G2(4).html}{list for $G_2(4)$} as well as that for $G_2(3)$ above). Hence
$$\fpr(x^2,S/M)=\frac{|(x^2)^S\cap M|}{|(x^2)^S|}\le\frac{|C_S(x^2)|}{[S:M]}\le\begin{cases}7/351&q=3,\\21/416&q=4.\end{cases}$$
The sum of the probabilities of non-generation and non-trivial intersection with $J$ is at most $6/7+7/351<1$ and $49/52+21/416=413/416<1$, respectively. Lemma~\ref{lem:local-counting}\textup{(iv)} completes Claim 1.

\par\medskip\indent\textbf{Claim 2.} \textit{The assertion holds for ${}^3D_4(2)$.}

Here $[X:S]=3$. Let $P$ be a Sylow $13$-subgroup of $S$. The maximal-subgroup list in \href{https://brauer.maths.qmul.ac.uk/Atlas/v3/exc/TD42/}{the online ATLAS for ${}^3D_4(2)$} \cite{Atlas1985} shows that the normalizer of $P$ has order $52$ and is the unique maximal subgroup of $S$ containing $P$: the only maximal-subgroup order divisible by $13$ is $52$, and a subgroup of that order has a unique Sylow $13$-subgroup. The quotient $X/S$ has order three and $N_S(P)$ is soluble of order $52$. By Lemma~\ref{lem:sylow-hall-supplement} with $\Pi=\{3,13\}$, there is a supplement $R$ with $R\cap S=P$, because the odd part of $52$ is $13$. Lemma~\ref{sa:lem:unique-maximal-mate} gives $s\in S$ with $\gen{b,P^s}=S$, and Lemma~\ref{lem:local-counting}\textup{(v)} gives the required conclusion.

\par\medskip\indent\textbf{Claim 3.} \textit{The assertion holds in all the remaining cases.}

The outer groups of these two types are cyclic. For $G_2(q)$ the remaining cases have $q\ge8$, since $G_2(5)$ and $G_2(7)$ have no outer automorphisms. For ${}^3D_4(q)$ the remaining cases have $q\ge3$. Proposition~\ref{prop:exceptional-cyclic-uniform} gives the assertion, including $E\cap S\ne\{1\}$.
\end{proof}

\subsection{The Tits group}\label{ns:sec:tits-closure}
The small group ${}^2F_4(2)'$ admits a particularly short argument using the normalizer of a Sylow subgroup. 
We use the data of \cite[pp.~74--75]{Atlas1985} (\href{https://brauer.maths.qmul.ac.uk/Atlas/v3/group/TF42/}{online ATLAS, maximal subgroups and conjugacy classes}), together with the separate maximal-subgroup and Sylow-normalizer lists for~$S$ and $\Aut(S)$ in \cite{CTblLibTitsSimple,CTblLibTits}.

\begin{proposition}\label{ns:prop:tits-closed}
Let~$S={}^2F_4(2)'$ and $X=\Aut(S)={}^2F_4(2)$. If~$\{1\}\ne B\le J<S$, then there exists $E\le X$ with~$E\cap J=\{1\}$ and $\gen{B,E}=X$.
\end{proposition}
\begin{proof}
The order of $S$ is $17971200=2^{11}3^35^2\cdot13$. For a Sylow $13$-subgroup $P$, the published normalizer data give $K=N_S(P)\simeq 13{:}6$, the faithful semidirect product of $P$ by a cyclic group of order six. By Sylow's theorem $R=N_X(P)$ satisfies $RS=X$ and $R\cap S=K$, so $|R|=156$. The maximal-subgroup list of $X$ contains a subgroup $13{:}12$ of order $156$ whose Sylow $13$-subgroup is normal. After conjugation that subgroup normalizes $P$, so equals $R$. In particular $R$ is maximal in $X$.

Let~$1\ne b\in B$ have prime order and let~$M$ be a maximal subgroup of $S$ containing $J$. For uniform $s\in S$, failure of $\gen{b,R^s}=X$ is equivalent to $b\in K^s$. The centralizer orders of prime-order elements of $S$ in the ATLAS are at most $10240$, so $|b^S|\ge1755$ and the probability of failure is at most $78/1755<1/20$.

Write $K=P\rtimes\gen{h}$ with~$|h|=6$. For each $1\le i<6$, conjugation by~$P$ is transitive on $Ph^i$, because $h^i$ fixes no non-identity element of $P$. Thus $K$ has thirteen involutions, thirteen subgroups of order three and one subgroup of order thirteen. The involutions are conjugate to $h^3$, which centralizes $h^2$ of order three, so belong to class $2B$ of $S$ (the other involution class $2A$ has centralizer of order $10240$, not divisible by three). The elements of order three belong to the unique class $3A$. The centralizer orders of $2B$, $3A$ and the classes of order thirteen are respectively $1536$, $108$ and $13$.

We claim that the proportions $\fpr(z,S/M)$ for elements $z$ of these three kinds are at most $1/30$, $1/100$ and $1/100$, respectively. For order thirteen the elementary bound $\fpr(z,S/M)\le |C_S(z)|/[S:M]\le13/1600<1/100$ suffices. For the four smallest indices the permutation characters are given in \cite[p.~74]{Atlas1985}, and the following table sums their values on the two relevant classes from p.~75. A character denoted by~$624ab$, for instance, is the sum of the two characters $624a$ and $624b$. As explained in Section~\ref{sec:local}, these sums count fixed cosets, and division by the index gives the required proportions.
$$
\begin{array}{c|l|rr}
[S:M]&\text{permutation character}&2B&3A\\\hline
1600&1a+351a+624ab&48&7\\
1755&1a+78a+351a+650a+675a&27&0\\
2304&1a+27ab+351a+624ab+650a&64&9\\
2925&1a+351a+624ab+650a+675a&61&9
\end{array}
$$
Both classes of maximal subgroups of index $1600$ have the indicated permutation character. All four rows satisfy the claimed bounds.

At index $12480$ the two maximal-subgroup classes have representatives isomorphic to $\Aut(A_6)$, whose involution classes have centralizers of orders $32,48,40$ by \cite{AtlasA6}. Thus each such subgroup contains $1440/32+1440/48+1440/40=111$ involutions. The proportion for~$2B$ is at most $111/11700<1/30$, since $|2B|=17971200/1536=11700$ (here $|2B|$ denotes the class size). At index $14976$ the maximal subgroup is $5^2{:}4A_4$ (the notation $4A_4$ denotes an extension of a normal cyclic group of order four by~$A_4$). In this quotient of order $48$, an involution has image either the identity or one of the three involutions of $A_4$. There are at most $3+3\cdot4=15$ such involutions, so in the full subgroup there are at most $25\cdot15=375$ involutions: none lies in the normal subgroup of order $25$. Hence the proportion for~$2B$ is at most $375/11700<1/30$. For~$3A$ at both remaining indices the centralizer bound gives at most $108/12480<1/100$. This proves the claim for every maximal subgroup.

By Lemma~\ref{lem:local-counting}, the sum of the two failure probabilities is less than $13/30+13/100+1/100+1/20=187/300<1$, as required.
\end{proof}

\subsection{Exceptional groups of type $E_6$}

For~$\varepsilon\in\{+1,-1\}$ write
$$
E_6^{+}(q)=E_6(q),\qquad E_6^{-}(q)={}^2E_6(q),
 \qquad \Psi_\varepsilon(q)=q^6+\varepsilon q^3+1,
$$
and put
$\Delta_+(q)=q^4-q^2+1, \Delta_-(q)=q^6-q^3+1.$

The cyclic and non-cyclic outer quotients of these groups require different constructions. In the latter case we use the normalizer of an abelian subgroup of the inner-diagonal group.

\begin{proposition}\label{rev:prop:e6-all-cyclic}
Let~$S=E_6^\varepsilon(q)$, where~$E_6^+(q)=E_6(q)$ and $E_6^-(q)={}^2E_6(q)$, and let~$S<X\le\Aut(S)$. If~$\{1\}\ne B\le J<S$ and $X=SN_X(J)$, then there exists $E\le X$ such that $E\cap J=\{1\}$ and $\gen{B,E}=X$.
\end{proposition}
\begin{proof}
\par\medskip\indent\textbf{Claim 1.} \textit{The assertion holds when $X/S$ is cyclic.}

Apply Proposition~\ref{prop:exceptional-cyclic-uniform}.

\par\medskip\indent\textbf{Claim 2.} \textit{The assertion holds when $X/S$ is not cyclic.}

Put~$d=(3,q-\varepsilon)$ and $\Psi_\varepsilon(q)=q^6+\varepsilon q^3+1$. Choose the cyclic rational torus $T$ of order $\Psi_\varepsilon(q)$ in the inner-diagonal group, with~$K_0=T\cap S$ of order $\Psi_\varepsilon(q)/d$. We use the regular semisimple torus in the construction preceding Proposition~7.3 of \cite{BurnessGuralnickHarper2021}; the connected centralizer of the cube of a generator is the algebraic torus. Its rational normalizer modulo the torus is cyclic of order nine, by \cite[Table~1]{GaltStaroletov2019}; for the twisted case use the correspondence of twisted and ordinary Weyl classes described in \cite[p.~499]{BurnessThomas2023}. The $\operatorname{Inndiag}(S)$-class of $T$ is its $S$-class, since $T$ maps onto the diagonal quotient. The class is invariant under field and graph automorphisms: the former induce the identity on the Weyl group, and the latter induce conjugation by the longest element, which is fixed by the graph automorphism. This preserves the rational torus class for either sign. Thus $N=N_X(T)$ satisfies $NS=X$.

Let~$b\in B$ have prime order and let~$M<S$ be maximal with~$J\le M$. Set $\Delta_+(q)=q^4-q^2+1$ and $\Delta_-(q)=\Psi_-(q)$. Equation~(18) of \cite{BurnessGuralnickHarper2021} bounds every non-trivial fixed-point ratio on $S/M$ by~$1/\Delta_\varepsilon(q)$. By Lemma~6.15 of \cite{BurnessHarper2020UDN}, a generator of $K_0$ lies in exactly one maximal subgroup of $S$. Consequently, for any supplement $R\le N$ containing $K_0$, the probability that $\gen{b,R^s}\ne X$ is at most $1/\Delta_\varepsilon(q)$: generation of $S$ with~$b$ and $K_0^s$ suffices.

First suppose $d=3$. Take $R=N$ and $K=R\cap S$. The quotient $K/K_0$ embeds in the cyclic group of order nine. By Lemma~\ref{lem:prime-subgroups-quotient}, $K$ has at most $|K_0|+\omega(|K_0|)$ subgroups of prime order. For the minus sign, the sum of the two bad probabilities is at most $\frac{1+|K_0|+\omega(|K_0|)}{3|K_0|}<1,$
where the strict inequality follows from $|K_0|\ge19$ and $\omega(|K_0|)\le |K_0|-1$.
For the plus sign, $q\ge4$ and the characteristic is not three. All prime-order elements of $K$ are semisimple. Theorem~2 and Tables~2, 3 and~7.1A of \cite{LawtherLiebeckSeitz2002} give a bound of $1/[q(q^3-1)(q^2-1)]$ (the non-parabolic estimate $2q^{-12}$ is smaller). The sum of the two probabilities is at most $\frac{|K_0|+\omega(|K_0|)}{q(q^3-1)(q^2-1)}+\frac{1}{q^4-q^2+1}<1.$
Indeed $|K_0|<(7/20)q^6$, $\omega(|K_0|)\le6\log_2q\le3q$, and the first denominator exceeds $(9/10)q^6$.

It remains to consider $d=1$. The twisted outer automorphism group is then cyclic. In the untwisted case, writing $q=p^f$, the outer group is $C_f\times C_2$; if~$p\ne3$ and $d=1$, then~$p\equiv-1\pmod3$ and $f$ is odd, so it too is cyclic. Thus $q=3^f$, $f$ is even and $T=K_0\le S$. The group $N/T$ is soluble, being an extension of a subgroup of $C_9$ by~$X/S$. If~$3\nmid|X:S|$, take the inverse image $R$ in $N$ of a Hall $3'$-subgroup of $N/T$. Its image in $X/S$ is all of $X/S$, and $R\cap S=T$. Now $q\ge9$, so the sum of the bad probabilities is at most
$\frac{1+\omega(|T|)}{q^4-q^2+1}\le \frac{2+6\log_2q}{q^4-q^2+1}<1.$

Finally suppose $3\mid|X:S|$. Then~$6\mid f$ and $q\ge729$. Write $Q=3^{f/2}$. Choose primitive prime divisors $r$ of $3^{9f}-1$ and $r'$ of $3^{9f/2}-1$ by Zsigmondy's theorem. They are distinct, both greater than $f$, and both divide $|T|$; more precisely $r\mid\Psi_-(Q)$ and $r'\mid\Psi_+(Q)$, since their orders modulo $Q$ are respectively eighteen and nine. In particular $r'\ge19$. Let~$\pi$ consist of the prime divisors of $|X:S|$ together with~$r$. Since $N$ is soluble (its normal subgroup $T$ and its quotient $N/T$ are soluble), a Hall $\pi$-subgroup $R$ exists and satisfies $RS=X$. Put~$T_\pi=R\cap T$ and $K=R\cap S$. We have $|T_\pi|\le |T|/r'\le |T|/19, K/T_\pi\le C_9,$
and $T_\pi$ contains a Sylow $r$-subgroup $P$ of $S$ by the order formula for~$S$ (the index of $T_\pi$ in $K$ divides nine). In particular $K\ne\{1\}$.

We bound generation using $P$. The only maximal subgroup classes in $S$ which can contain $P$ are the extension-field class of type $L_3(q^3).3$ and the twisted subfield class of type ${}^2E_6(Q)$: use the list in the proof of Proposition~7.6 of \cite{BBGTV2024} and Tables~2 and~9 of \cite{Craven2023}. The exceptional almost-simple cases of that proposition require $r=19$, whereas $r\ge9f+1$. An untwisted proper subfield of prime index $\ell$ has no order factor divisible by~$r$, since the order of $3$ modulo $r$ is $9f$ and its order factors have exponents at most $12f/\ell<9f$. The twisted subfield at index two must be retained. Each of the two displayed types has one $S$-class (the diagonal parameter is one).

Let~$z$ generate the unique subgroup of order $r$ in $P$. The centralizer calculation in the proof of \cite[Lemma~2.3(vi)]{MoretoTiep2008}, using their Lemma~2.2, gives $|C_S(z)|=\Phi_9(q)=|T|$ for a primitive prime divisor $r$ of $3^{9f}-1$; here $r\ge 9f+1\ge55$, and the diagonal quotient is trivial. Since $z\in P\le T$ and $T$ is abelian, $C_S(z)=T$. Every element of $N_S(P)$ normalizes $\gen{z}$, hence also $C_S(z)=C_S(\gen{z})=T$. Conversely $P$ is the unique Sylow $r$-subgroup of $T$, so $N_S(T)\le N_S(P)$. Consequently $N_S(P)=N_S(T)$ and $|N_S(P)|=9|T|$.

The unique maximal subgroup containing $T$ also contains $N_S(T)=N_S(P)$, since the normalizer of $T$ preserves that subgroup. By Lemma~\ref{lem:fixed-cosets-subgroups}, this gives just one conjugate of the extension-field subgroup containing $P$. For a twisted subfield subgroup $H$ containing $P$, the same formula gives $[N_S(P):N_H(P)]$ conjugates. By Sylow conjugacy, we can choose a cyclic torus of order $\Psi_-(Q)$ in $H$ containing $P$; it is contained in $N_H(P)$. Thus $|N_H(P)|\ge\Psi_-(Q)$. Since $\Psi_+(q)=\Psi_+(Q)\Psi_-(Q)$, the total number of maximal overgroups of $P$ is at most $1+9\Psi_+(Q)$. Consequently
$$
\Pr_s(\gen{b,R^s}\ne X)\le
 \frac{1+9(q^3+q^{3/2}+1)}{q^4-q^2+1}\le \frac{56}{q}<\frac14.
$$

To bound avoidance, note that every prime-order element of $K$ outside $T_\pi$ has order three, and is not a root element. Indeed, let $w$ be the Weyl element defining $T$. Its characteristic polynomial on the rational vector space spanned by the roots is $\Phi_9$ (the order-nine torus in Table~1 of \cite{GaltStaroletov2019}). The quotient $N_S(T)/T$ identifies with the centralizer of $w$ in the Weyl group, which is cyclic of order nine and is therefore generated by $w$. The image of an element of order three outside $T_\pi$ is $w^3$ or $w^6$: it has order three, since $T\cap K=T_\pi$. Neither power has a non-zero fixed vector on this rational space. Thus it permutes the 72 root spaces of the algebraic Lie algebra in 24 cycles of length three. On each cycle the fixed space has dimension at most one, so on the adjoint Lie algebra the fixed-space dimension is at most $24+6=30$. A non-trivial root element fixes at least the 36 positive root spaces, after conjugating to the highest-root subgroup, which is central in the maximal unipotent subgroup. This proves the assertion. For such non-root unipotent elements and for semisimple prime-order elements, Theorem~2 and Tables~2, 3 and~7.1A of \cite{LawtherLiebeckSeitz2002} give the common bound $2/[q^4(q^2-1)]$ on every maximal-subgroup action: the non-parabolic bound for unipotent elements is $2q^{-6}$ and the parabolic non-root bound is at most $1/[q^4(q^2-1)]$. Lemma~\ref{lem:prime-subgroups-quotient} applied to $T_\pi\trianglelefteq K$ gives at most $|T_\pi|+\omega(|T_\pi|)\le2|T_\pi|$ subgroups of prime order. Hence $\Pr_s(K^s\cap M\ne\{1\})\le \frac{4|T|}{19q^4(q^2-1)}<\frac14 \; (q\ge729).$
In all cases the sum of the two bad probabilities is less than one. The union bound gives the required conjugate of $R$.
\end{proof}
\section{Symplectic and odd-dimensional orthogonal groups}\label{sec:bc-first}
In odd characteristic the inner-diagonal quotient has order two. We first treat the extensions contained in the inner-diagonal group, and then those involving field automorphisms. In characteristic two the odd-dimensional orthogonal groups are isomorphic to the corresponding symplectic groups; the additional automorphisms in dimension four are treated separately.
\subsection{Odd characteristic}
For $q=p^f$ odd, $\Out(S)\simeq C_2\times C_f$ for the symplectic and odd-dimensional orthogonal groups considered here. For $q$ even it is cyclic, of order $f$ for symplectic rank at least three and $2f$ in rank two ($q>2$). These descriptions follow from \cite[Theorem~2.5.12]{GLS1998}; the diagonal, field and graph--field representatives are given in \cite[Section~2.2 and Table~3]{Harper2017UniformSpread}. The exceptional group $\operatorname{Sp}_4(2)^{\prime}\simeq A_6$ has already been treated. The estimates for generation in simple groups due to Breuer, Guralnick and Kantor can also be used for diagonal extensions. The point is to choose a cyclic supplement containing one of their original elements, rather than to replace that element by a power and then repeat the analysis of its maximal overgroups. We first apply the fixed-subspace estimates of Section~\ref{sec:lie-tools} to bound the probability that a prime-order subgroup of such a supplement meets a given maximal subgroup. The same estimate will be useful for field automorphisms below.

\begin{lemma}\label{rev:lem:bc-large-eigenspace-bound}
Let~$S=\PSp_{2m}(q)$ with~$m\ge5$ and $q\ge3$, or $S=\Omega_{2m+1}(q)$ with~$m\ge4$ and $q$ odd. Let~$z\in S$ have odd prime order different from the characteristic of $\F_q$, and suppose that every eigenspace of its order-preserving lift on the natural module, over an algebraic closure of $\F_q$, has dimension at most $m$. Then for every maximal subgroup $M<S$,
$$
\fpr(z,S/M)\le\begin{cases}2q^{1-m}&S=\PSp_{2m}(q),\\4q^{1-m}&S=\Omega_{2m+1}(q).\end{cases}
$$
\end{lemma}
\begin{proof}
\leavevmode In the symplectic case the order-preserving lift exists and is unique: in even characteristic the centre is trivial, and in odd characteristic the two lifts differ by the central involution, so exactly one has odd order. In the orthogonal case we use the given matrix in $\Omega$. Denote the lift again by~$z$ and the natural space by~$V$, of dimension $N$. In the orthogonal case $q$ is odd. For a maximal subgroup stabilizing a non-zero proper subspace, Lemma~\ref{lem:reducible-form-maximal} gives a totally isotropic (in the orthogonal case, totally singular) or non-degenerate subspace of dimension $a\le m$ whose stabilizer is that subgroup.

In even characteristic there is also the possibility of a maximal subgroup preserving a quadratic form whose polar form is the given alternating form. For this action, the set of quadratic forms with the given polar form is obtained by adding the squares of all linear functionals to one such quadratic form: the difference of two forms has zero polar form, and its unique square root is a linear functional. Thus if~$z$ fixes any such form, the set of all forms fixed by~$z$ has at most $q^m$ elements, since the fixed functionals form a space of dimension at most $m$. The two orbits of forms have sizes $q^m(q^m+1)/2$ and $q^m(q^m-1)/2$: they consist of the forms of each Witt index, by the classification of quadratic forms over finite fields, and these indices follow by dividing the order of $\operatorname{Sp}_{2m}(q)$ by those of the corresponding full orthogonal groups (see \cite{Taylor1992}). The fixed-point ratio is therefore at most $2/(q^m-1)<2q^{1-m}$. This covers the orthogonal stabilizers in the terminology of the subspace subgroups of \cite{Harper2017UniformSpread}.

For maximal subgroups not of the preceding kinds we use \cite[Proposition~3.2(iii) and Tables~5--6]{Harper2017UniformSpread}. Here $\nu(z)$, the codimension of the largest eigenspace, is at least $m$. In type $C$ the parameter $\ell$ in that estimate is at most two, and the bound is at most $(2q+2)^{1/2-\ell/(2m)}q^{-2(m-\ell)+3/2-3/(2m)} \le 2q^{6-2m-3/(2m)}\le2q^{1-m}.$
In type $B$ we have $\ell=1$, and the bound is at most $(4q+4)^{1/2}q^{-m+1/2}<3q^{1-m}$. 

It remains to count invariant subspaces. In the orthogonal case $V$ has odd dimension $2m+1\ge9$, so Lemma~\ref{lem:orthogonal-orbits} identifies the orbits of the full orthogonal group with those of $\Omega(V)$.

The rational eigenspaces of $z$, of dimensions $d_i\le m$, contain $\sum_i(q^{d_i}-1)$ non-zero vectors. Since $(q^d-1)/d$ is increasing in $d$, the sum is at most $2(q^m-1)$ in type $C$ and $3q^m$ in type $B$. In the latter case apply Lemma~\ref{rev:lem:quadratic-subspace-count}, with $N=2m+1$ and $a\le m$, to obtain
$$\frac{3q^m}{(q-1)q^{2m-1}}+\frac{q^m}{(q-1)q^{2m-2}}\le3q^{1-m}<4q^{1-m}.$$

In type $C$ write $h$ for the alternating form. The symplectic group is transitive on non-zero vectors: given $v\ne0$, choose $u$ with $h(v,u)=1$ and complete this pair to a basis of paired vectors by induction on its perpendicular complement. The linear map between any two such bases preserves $h$.

Fix $v\ne0$. Let $w,w'$ be independent of $v$ and satisfy $h(v,w)=h(v,w')=c$. If $c\ne0$, the pairs $(v,c^{-1}w)$ and $(v,c^{-1}w')$ can each be completed to a basis of paired vectors as above. If $c=0$, choose $u$ with $h(v,u)=1$ and $h(w,u)=0$; the two independent linear equations are solvable by non-degeneracy. Then $w$ lies in $\gen{v,u}^\perp$, where it can be paired with another vector and extended to a basis. Do the same for $w'$. In either case the resulting linear map of bases fixes $v$, preserves $h$ and sends $w$ to $w'$. Thus, for $zv\notin\mathbb F_qv$, the orbit of $zv$ under $\operatorname{Sp}(V)_v$ consists exactly of the vectors $w$ independent of $v$ with $h(v,w)=h(v,zv)$. This equation has $q^{2m-1}$ solutions, of which at most $q$ belong to $\mathbb F_qv$.

There are at most $2(q^m-1)$ non-zero rational eigenvectors, as shown above. Applying Lemma~\ref{lem:fixed-subspace-orbit} with $|\Lambda|=q^{2m}-1$ gives the bound $2q^{-m}+q^a/(q^{2m-1}-q)<2q^{1-m}$, since $a\le m$, $q\ge3$ and $m\ge5$.
\end{proof}

The smallest odd-characteristic symplectic group requires separate generation data; we use the class of elements of order five.

\begin{proposition}
\label{sa:prop:psp43-exact-computation}
Let~$S=\PSp_4(3)$ and $X=\Aut(S)$. There exists a cyclic subgroup $R$ of $X$ such that $RS=X$, $P=R\cap S$ has order five, and, for every prime-order element $b$ of $S$, there exists $u\in S$ such that $\gen{b,P^u}=S$.
\end{proposition}
\begin{proof}
The group $S$ is isomorphic to $\PSU_4(2)$ and $|\Aut(S):S|=2$. The standard generators $c,d$ of $\Aut(S)$ in the online ATLAS \cite{AtlasU42} have orders two and nine, with~$|cd|=10$. Since $d\in S$ and $\gen{c,d}=\Aut(S)$, we have $c\notin S$ and $cd\notin S$. Thus $R=\gen{cd}$ supplements $S$ and has intersection $P=\gen{(cd)^2}$ of order five.

It remains to show that $P$ has the asserted generation property. Let~$t$ generate $P$. The complete list of primitive permutation characters of $S$, given in \cite[Section~11.5-23]{BreuerProbGen2012}, has degrees $27,36,40,40,45$. By the coset-counting formula explained in Section~\ref{sec:local}, its value at $t$ counts the conjugates of the corresponding maximal subgroup containing $P$. The values at the unique class $5A$ are $2,1,0,0,0$, respectively. Write $\chi_{27},\chi_{36}$ for the first two characters. The permutation-character formula in Section~\ref{sec:local} gives $\Pr_{u\in S}(\gen{b,P^u}<S)\leq \frac{2\chi_{27}(b)}{27}+\frac{\chi_{36}(b)}{36}.$
For completeness, the entries needed from the cited table and the resulting bounds are
$$
\begin{array}{c|rrrrrrr}
 b&2A&2B&3A&3B&3C&3D&5A\\ \hline
 \chi_{27}(b)&3&7&0&0&9&0&2\\
 \chi_{36}(b)&12&8&0&0&6&3&1\\
 \text{bound}&5/9&20/27&0&0&5/6&1/12&19/108
\end{array}
$$
All the bounds are less than one, and the listed classes exhaust the prime-order elements of $S$.
\end{proof}

\begin{proposition}\label{sa:prop:bc-innerdiag}
Let~$q$ be odd and let~$S=\PSp_{2m}(q)$ with~$m\ge2$, or $S=\Omega_{2m+1}(q)$ with~$m\ge3$. If $S<X\le\operatorname{Inndiag}(S)$ and $\{1\}\ne B\le J<S$, then there is a subgroup $E\le X$ with~$E\cap J=\{1\}$ and $\gen{B,E}=X$.
\end{proposition}
\begin{proof}
The index of $S$ in its inner-diagonal group is two; hence $X$ is that group. Choose a prime-order element $b\in B$ and a maximal subgroup $M<S$ containing $J$. We construct a cyclic subgroup $R$ supplementing $S$ and write $K=R\cap S$. By Lemma~\ref{lem:local-counting}, it suffices to find an element $y\in K$ with
$$\Pr_{u\in S}(\gen{b,y^u}<S)+\sum_{r\in\pi(K)}\fpr(z_r,S/M)<1,$$
where $z_r$ has order $r$ in $K$. In particular we may use the generation estimates of \cite{BGK2008} in $S$. For the prime orders used below the bound $1/(r+1)$ follows from \cite[Theorem~1 and Propositions~5.16, 5.21]{BurnessGuralnick2022}, except for the two orthogonal involution cases over $\F_3$ discussed explicitly below. We also use $4/(3q)$ from \cite[Theorem~1 and Table~1]{LiebeckSaxl1991} where indicated.

\par\medskip\indent\textbf{Claim 1.} \textit{The assertion holds for the symplectic groups.}

We first describe the construction of $R$ on a non-degenerate summand of dimension $2d$. Identify this summand with~$L=\F_{q^{2d}}$. For~$c\in L^\times$ with~$c^{q^d}=-c$, the form $(v,w)\mapsto\operatorname{Tr}_{L/\F_q}(cvw^{q^d})$ is alternating (apply the $q^d$-power map inside the trace) and non-degenerate by the non-degeneracy of the field trace pairing. All non-degenerate alternating forms of a given dimension are isometric, by the construction of a basis of paired vectors. Fix a generator $\alpha$ of $\F_q^\times$. Choose $\lambda$ generating the subgroup of $L^\times$ of order $(q-1)(q^d+1)$ and with~$\lambda^{q^d+1}=\alpha$. This is possible because the displayed power map sends the cyclic subgroup onto $\F_q^\times$ and every generator of a cyclic quotient lifts to a generator (choose an exponent in the required residue class modulo the quotient order, avoiding zero modulo the other prime divisors of the group order, by the Chinese remainder theorem). Multiplication by~$\lambda$ is a similitude with multiplier $\alpha$. Its square, divided by the scalar $\alpha$, is multiplication by~$w=\lambda^{1-q^d}$, of order $\frac{q^d+1}{\gcd(q^d+1,1+q+\ldots+q^{d-1})}.$
The denominator divides two, since it divides both $q^d-1$ and $q^d+1$; it is one for odd $d$ and two for even $d$. For even $d$, $q^d+1\equiv2\pmod8$, so $-w$ generates the cyclic group of order $q^d+1$. Every generator of that group acts irreducibly: $q^d+1$ does not divide $q^j-1$ for~$0<j<2d$ (for~$j>d$, reduce $q^j-1$ modulo $q^d+1$ to $-q^{j-d}-1$). The same cyclic group consists of all multiplications of norm one from $L$ to $\F_{q^d}$. Conversely an irreducible symplectic element of order $q^d+1$ has this description: its generated matrix algebra is $L$, and the adjoint involution on it is the $q^d$-power map, since it sends the given generator to its inverse. Any invariant alternating form is then of the trace form above, by writing its linear functional at $w=1$ using the non-degenerate trace pairing. Thus the construction can be performed on the blocks of the elements in the cited generation results.

For~$2\le m\le4$, except $(m,q)=(2,3),(3,5),(3,7)$, use a single block with~$d=m$. The projective image $g$ of multiplication by~$\lambda$ belongs to $\operatorname{PGSp}_{2m}(q)\setminus S$ since its multiplier is non-square. Put~$R=\gen{g}$; then~$K=\gen{g^2}$ is the image of the full cyclic group of norm-one multiplications, of order $(q^m+1)/2$. It contains the projective image of the element of order $q^m+1$ in \cite[Proposition~5.12]{BGK2008}, giving $\eta_b(R)<1/3$. The maximal-subgroup estimates in the linear symplectic group descend to its quotient: inverse images of maximal subgroups contain the centre, and generation modulo the centre is all that is needed here.

For~$m\ge5$, use two perpendicular summands with~$d=\gcd(2,m)$ and $h=m-d$. Use multiplier $\alpha$ on both, and let~$g$ be the projective image of their direct sum. Again $g\notin S$ and $K=\gen{g^2}$. The square is represented by~$(w_d,w_h)$ as above. If~$d,h$ are even, multiply both by~$-1$ to obtain full generators of the two norm-one groups without changing the projective image. If~$d=1$ and $h$ is even, then for~$q\equiv3\pmod4$ the same operation preserves the order $q+1$ of $w_d$ and makes $-w_h$ a full generator. For~$q\equiv1\pmod4$ use instead $(-w_d^2,-w_h^2)$: $w_d^2$ generates the odd-order subgroup of index two and $w_h^2$ has the same odd order as $w_h$. These pairs represent elements of $K$ having the block orders and hence the order $\operatorname{lcm}(q^d+1,q^h+1)$ before projection as in \cite[Proposition~5.10]{BGK2008}. In particular $\eta_b(R)<1/3$. The primes of $|K|$ divide $(q^d+1)(q^h+1)$; when both exponents are even, $|K|$ is odd.

For these groups with invariant summands of dimensions $2d$ and $2h$, consider first the primes dividing $q^d+1$. For~$q=3,5,7,9$ and $d=1$, the sum of their bounds $1/(r+1)$ is at most $1/3,7/12,1/3,1/2$, respectively; for~$d=2$, only the odd primes $5,13,5,41$, respectively, occur. For~$q\ge11$, the number of primes is at most $\log_2(q+1)$ for~$d=1$, or $2\log_5(q+1)$ for~$d=2$ (all odd prime divisors of $q^2+1$ are at least five). Both bounds multiplied by~$4/(3q)$ are less than $7/12$: they decrease for~$q\ge11$, by differentiation, and the inequality holds at eleven. The Liebeck--Saxl exceptions do not occur in this range. For every remaining prime $r$, the order-$r$ lift is the identity on the small block, and all eigenvalues on the large block have order $r$. They occur in reciprocal pairs with equal multiplicities, so each multiplicity is at most $h$. The fixed small block has dimension $2d\le m$. Lemma~\ref{rev:lem:bc-large-eigenspace-bound} bounds its contribution by~$2q^{1-m}$. There are at most $\log_3(q^h+1)\le h\log_3q+1$ remaining primes. For~$q=3$ their total is at most $2m/3^{m-1}\le10/81$, which together with the small-block contribution is less than $2/3$. For~$q\ge5$, use $\log_3 q\le(q-1)/2$ to bound their total by~$m/q^{m-2}\le5/125<1/12$ (the bounds decrease with~$q$ and $m$). Again the total is less than $2/3$.

The single-block groups with~$m\le4$ also have intersection probability less than $2/3$. For~$q\ge19$ and $m\le3$, the number of primes of $(q^m+1)/2$ is at most $1+3\log_3 q$, allowing one even prime; thus $4(1+3\log_3 q)/(3q)<2/3$ (the function decreases for~$q\ge19$, and the inequality at nineteen follows from $19^4<3^{11}$). For~$m=4$, the odd primes of $(q^4+1)/2$ are congruent to one modulo eight, hence at least seventeen, and for~$q\ge5$ the bound is at most $16\log_{17}q/(3q)<2/3$, decreasing from $q=5$. The remaining orders are small. The distinct primes are listed here; the sum of $1/(r+1)$ is less than $2/3$ in every entry (the largest sum is $1/3+1/4+1/38$).
$$
\begin{array}{c|rrrrrrr}
 q&3&5&7&9&11&13&17\\\hline
 m=2&5&13&5&41&61&5,17&5,29\\
 m=3&2,7&-&-&5,73&2,3,37&7,157&3,7,13
\end{array}
$$

For~$m=4,q=3$ the only prime is $41$. The excluded $m=3,q=5,7$ are treated next; for~$m=2,q=3$ we use Proposition~\ref{sa:prop:psp43-exact-computation} directly. In the latter case the generation condition implies $P^u\cap J=\{1\}$ because $P^u$ has prime order and $b\in J$.

For~$m=3,q=5,7$ use the direct sum of the actions on the two summands with~$d=1,h=2$. In this case $w_d,w_h$ have relatively prime orders $q+1,(q^2+1)/2$. Thus the projective cyclic subgroup $K$ is the image of the full product of the two norm-one groups: the product has order $(q+1)(q^2+1)$ and the quotient by the simultaneous central involution has half that order, exactly the order of the image of $\gen{(w_d,w_h)}$ (this latter group does not contain the simultaneous involution). By the choice of element in \cite[p.~767]{GuralnickKantor2000}, there is an element on such irreducible two- and four-dimensional summands contained in just one maximal subgroup, the stabilizer of the two-space. This is the element used in \cite[after Proposition~5.12]{BGK2008}; we use its original block description rather than the inconsistent printed exponent there. Since it belongs to $K$, the generation-failure probability is at most $4/(3q)$ by the fixed-point-ratio estimate used there. For~$q=5$ the primes of $|K|$ are $2,3,13$, and for~$q=7$ they are $2,5$. Thus the two sums of bad probabilities are at most $1/3+1/4+1/14+4/15<1$ and $1/3+1/6+4/21<1$, respectively. This completes the symplectic case.

\par\medskip\indent\textbf{Claim 2.} \textit{The assertion holds for the odd-dimensional orthogonal groups.}

In $SO_{2m+1}(q)$ choose a non-degenerate summand of dimension $2m$ and minus type (Witt index $m-1$), together with its perpendicular one-space. On the first summand there is a cyclic group of isometries of order $q^m+1$ acting irreducibly, whose generator is outside $\Omega_{2m+1}(q)$; see \cite[Lemma~4.1(ii) and Definition~4.3]{Harper2017UniformSpread}. Extend its generator $g$ by the identity on the one-space. For~$q>3$ its square is precisely of the type and order $(q^m+1)/2$ required by \cite[Proposition~5.20]{BGK2008}. Thus $R=\gen{g}$ has $K=\gen{g^2}$ and $\eta_b(R)<1/3$. For~$q=3$ and even $m\ge4$ the same construction gives $\eta_b(R)\le1/3$ by \cite[Proposition~5.7]{BGK2008}.

For~$m=3,q>3$ the estimates for the single-block symplectic groups apply to the same kernel order (for~$q=5,7$ the prime sets are $\{3,7\}$ and $\{2,43\}$, giving sums less than $2/3$). For~$m\ge4$, every odd prime divisor $r$ of $(q^m+1)/2$ supplies an element acting on the large block with eigenvalues of order $r$, in reciprocal pairs, and on the one-space trivially. The eigenspace hypothesis of Lemma~\ref{rev:lem:bc-large-eigenspace-bound} holds. There are at most $m\log_3q$ such primes. If~$q\ge5$, their total contribution is at most $4m\log_3q/q^{m-1}\le 2m/q^{m-2}\le8/25<1/3$. Any involution contributes at most $1/3$, so the total is less than $2/3$. If~$q=3$ and $m$ is even the order of $K$ is odd, and the total is at most $4m/3^{m-1}\le16/27<2/3$.

Suppose now that $q=3$ and $m\ge5$ is odd. Take the element $s$ of \cite[Proposition~5.19(b)]{BGK2008}: on a non-degenerate three-dimensional subspace it acts as an element $v$ of order three with an indecomposable natural module, and on its perpendicular minus-type space of dimension $2m-2$ as a generator of a cyclic group of order $(3^{m-1}+1)/2$. On the first space take $v^2$, and on the second take a generator of the full cyclic group of order $3^{m-1}+1$ whose square generates the group used by~$s$. Such a generator exists by the cyclic quotient argument above; its square can be chosen to be the indicated component of $s$ since that component generates the odd-order subgroup. Their direct sum $g$ is outside $S$ (the first component has odd order and the second has non-square spinor norm). We have $g^2=s$, and $R=\gen{g}$ has $K=\gen{s}$ of order $3(3^{m-1}+1)/2$. The cited proposition gives $\eta_b(R)<1/3$. The prime three contributes at most $1/4$. The other primes are odd, at most $m-1$ in number since $(3^{m-1}+1)/2<3^{m-1}$, and their eigenspaces have dimension at most $m$ as before (the fixed space has dimension three). Their total is at most $4(m-1)/3^{m-1}\le16/81$. The sum is less than $2/3$.

Finally for~$S=\Omega_7(3)$ use the single-block construction, with~$|g|=28$ and $|g^2|=14$. The calculation of Breuer \cite[Section~11.5-11]{BreuerProbGen2012} gives maximum failure probability $155/351$ for an element of order fourteen in $S$. The two exceptional involution bounds in \cite[Proposition~5.21]{BurnessGuralnick2022} are $1/3+20/(27\cdot26)=127/351$ and $1/3+2/(3\cdot28)=5/14$ in this group; the bound for order seven is $1/8$. Thus the sum of the two bad probabilities is at most $155/351+127/351+1/8<1$. In every case Lemma~\ref{lem:local-counting} gives a conjugate $E=R^u$ satisfying the conclusion.
\end{proof}

\subsection{Field automorphisms in odd-characteristic types $B$ and $C$}
We now consider the extensions whose image in the group of field automorphisms is non-trivial. The cases where this image is trivial have been treated above. We first deal with symplectic groups of rank two, for which the subgroup orders can be estimated separately, and then treat all the remaining ranks.

\paragraph{Rank two: cyclic quotients involving diagonal and field automorphisms.}

We first consider extensions in rank two involving field automorphisms, allowing diagonal automorphisms as well.

\begin{proposition}
\label{ns:prop:c2-cyclic-mixed-rank-two}
Let~$q=p^f$ be odd, $S=\PSp_4(q)$ and $S<X\leq\Aut(S)$. Suppose
that the projection of $X/S$ to the field factor is non-trivial. Then for
all $\{1\}\neq B\leq J<S$ with~$X=SN_X(J)$ there is $E\leq X$ such that $ES=X, \{1\}\neq E\cap S, E\cap J=\{1\}, \gen{B,E}=X.$
If~$X/S$ is generated by a pure field element or by a mixed element
whose image in the field automorphism group has even order, $E$ may be taken cyclic.
\end{proposition}
\begin{proof}
Write $H=X/S\leq C_2\times C_f$. Let~$e>1$ be the order of its field
projection and put~$q_0=p^{f/e}$. By the description of subgroups of $C_2\times C_f$ in Subsection~\ref{subsec:classical-automorphisms}, if the projection is injective, $H$ is generated by either the pure field class or a mixed class with field component of order $e$ (with $e$ even in the mixed case). Otherwise $H=C_2\times C_e$, and we use the pure field class in this product. Denote the selected class by~$\bar\theta$ and
put~$Y=S\gen\theta$.

Use the element $x\in S\theta$ of \cite[Definition~4.3 and Table~10]{Harper2017UniformSpread}.
Its $e$-th power $k$ is algebraically conjugate to the projective class
of $A_4$ (pure field) or $C_4$ (mixed), in the notation of that paper.
Consequently $|k|=n=(q_0^2+1)/2$ in the pure field case and $|k|=2n$
in the mixed case. Here $n$ is odd and $n>1$. The odd part of $k$ is
regular semisimple on the four-dimensional natural module: the four
eigenvalues of $A_4$ are distinct, and the same is true of its odd part,
whose eigenvalues have order $n$ (the order of $q_0$ modulo $n$ is four,
since $q_0^2=-1\pmod n$ and $n>2$). For~$C_4$ this follows also from
$C_4^{q_0-1}=A_4$.

If~$X=Y$, put~$R=\gen x$, so $K=R\cap S=\gen k$. If~$H$ is a product, $k\in S$ and a lift $A\in\operatorname{Sp}_4(q)$ has distinct eigenvalues (its image over the algebraic closure is that of $A_4$, so its eigenvalues differ from those of $A_4$ by a common scalar). Let $T$ be the image of $C_{\operatorname{GSp}_4(q)}(A)$ in $\operatorname{PGSp}_4(q)=\operatorname{Inndiag}(S)$. Since $x$ centralizes $k$ and is induced by a semilinear similitude, Lemma~\ref{lem:finite-symplectic-centralizer} gives $TS=\operatorname{Inndiag}(S)$ and shows that $x$ normalizes $T$, and hence its Sylow $2$-subgroup $T_2$. Lemma~\ref{lem:abelian-enlargement}, with~$N=\operatorname{Inndiag}(S)$, $A=T$ and $p=2$, gives $R=\gen{x,T_2}$ and $K=R\cap S=(T_2\cap S)\gen{k}$.
In both
constructions $RS=X$ and $K\neq\{1\}$. In the product construction $K$ is
abelian, its odd part is $\gen k$, and its $2$-rank is at most two.
In all cases the number of prime-order subgroups of $K$ is at most
$3+\omega(n)$.

Choose a prime-order element $b\in B$ and a maximal subgroup $M_J<S$
containing $J$. A generating pair $b,x^s$ for~$Y$ implies that $b,R^s$
generate $X$. By \cite[Proposition~4.6, Table~11, and the proof of
Proposition~4.22]{Harper2017UniformSpread}, the non-generation probability
for~$b,x^s$ is bounded, in the non-graph-field case, by
$$
G(q,q_0,e)=\frac{4(q_0^2+1)(3+\omega(e))}{q(q-1)}
             +\frac{q}{q^2-1}+\frac1q+\frac1{q^2-1}.
$$
Here the factor $\omega(e)$ bounds the number of subfield types. For
$q\geq64$ the bound is less than $1/2$ by the calculation in the proof
of Proposition~4.22; for~$q=49$, where~$e=2$, it is $299/784<1/2$.
For~$q\geq49$ the general fixed-point-ratio bound in
\cite[Theorem~1 and Table~1]{LiebeckSaxl1991} gives $\Pr_{s\in S}(K^s\cap J\ne\{1\})\leq \frac4{3q}(3+\omega(n)) \leq \frac4{3q}(3+\log_3(q+1))<\frac12.$
For the last inequality, $\log_3(q+1)\leq q/4$ for~$q\geq49$
(the inequality at $49$ and monotonicity of the difference suffice),
and $1/3+4/q<1/2$. This proves the assertion in these fields.

It remains to consider $q=9,25,27$. For the first two fields $e=2$,
$n=5,13$ respectively. The odd-order element has four distinct eigenvalues;
the two irreducible $2$-dimensional invariant summands over $\F_q$ each have a pair of eigenvalues $\lambda,\lambda^{-1}$, since $q\equiv-1\pmod n$. Eigenvectors of eigenvalues $\lambda,\mu$ pair to zero under the alternating form unless $\lambda\mu=1$. The form on the whole space is non-degenerate, so both summands are non-degenerate and perpendicular. It fixes no totally isotropic line or
plane. Thus for an element $z$ of order $n$ in $K$, the parabolic
fixed-point ratios vanish, and all other fixed-point ratios are at
most $4/(q(q-1))$ by \cite[Proposition~3.6]{Harper2017UniformSpread}.
In the product construction, the two distinct self-reciprocal factors of degree two give $C_{\operatorname{Sp}_4(q)}(A)$ of order $(q+1)^2$ by Lemma~\ref{lem:finite-symplectic-centralizer}, so its image in $S$ has order $(q+1)^2/2$ and has $2$-part
of order two. Thus $K$ has at most one involution in these fields,
also in the cyclic constructions. For an involution the non-subspace
bound is $q/(q^2-1)$ by the same proposition. In the two parabolic
actions the bound $(q+1)/(q^2+1)$ holds: a lift with square $I$ has
two non-degenerate eigenspaces of dimension two, and fixes $2(q+1)$
lines and $(q+1)^2$ two-dimensional totally isotropic subspaces; a lift with square $-I$
has two totally isotropic eigenspaces of dimension two (since $q$ is a
square), and fixes $2(q+1)$ lines and $q+3$ two-dimensional totally isotropic subspaces.
Both actions have degree $(q+1)(q^2+1)$. The trivial or scalar lifts are
excluded. Hence, for~$q=9,25$,
$\Pr_{s\in S}(K^s\cap J\ne\{1\})\leq\frac{q+1}{q^2+1}+\frac4{q(q-1)}.$

For~$q=9$ we refine the generation bound. In Table~11 of
\cite{Harper2017UniformSpread}, the type $GL_2(9).2$ cannot contain
$x$: otherwise its order-five power would belong to the linear part
of that stabilizer of two two-dimensional totally isotropic subspaces. In that part the
two summands, on which the matrices are a matrix and its inverse transpose, have repeated eigenvalues for an element of order five,
since $9\equiv-1\pmod5$, contrary to the four distinct eigenvalues above.
The irreducible primitive $SL_2(9)$ row is absent in characteristic
three by the odd-characteristic list in
\cite[Tables~8.12--8.14]{BrayHoltRoneyDougal2013} (the twisted-cubic
representation requires characteristic at least five). The
$Sp_2(q^2)$ row is absent since $e$ is even. There are at most ten
$GU_2(9)$ overgroups, two subfield overgroups and one $Sp_2(9)\wr S_2$
overgroup. Proposition~3.6 of Harper gives $\eta_b^Y(\gen{x})\leq 12\frac4{9\cdot8}+\frac9{80} =\frac{187}{240}.$
Consequently the sum of the two bad probabilities is at most
$187/240+10/82+1/18<1$.
For~$q=25$ no exclusion of the $GL_2$ or $SL_2$ types is needed:
Table~11 gives at most $3\cdot26+2$ overgroups of those types,
$GU_2$ and subfield types combined, and one wreath-product overgroup.
Thus the corresponding sum is at most $(3\cdot26+2)\frac4{25\cdot24}+\frac{25}{624} +\frac{26}{626}+\frac4{25\cdot24}<1.$
For~$q=27$, $e=3$ and $q_0=3$. The chosen pure field norm has order
five in the projective group. Choose its lift of odd order in the symplectic group; the eigenvalues of this lift form a single orbit under the $27$-power map, since $27$ has order four modulo five. The centralizer in the symplectic group has order $q^2+1$ by Lemma~\ref{lem:finite-symplectic-centralizer}. Its image in $S$ has odd order, so even in the
product construction $K$ has order five. Its parabolic fixed-point
ratios vanish. By Table~11 and Proposition~3.6, the total is at most
$G(27,3,3)+4/(27\cdot26)<1$.

In every case the sum of the avoidance probability for the actual
kernel $K$ and the non-generation probability for~$b,x^s$ is less
than one. Choose a common good $s\in S$ and set $E=R^s$. The outer
image of $E$ is $H$, its kernel is $K^s\neq\{1\}$, and $K^s\cap J=\{1\}$.
As $\gen{b,E}$ contains $Y=\gen{b,x^s}$ and maps onto $H$, it equals
$X$. This proves the proposition.
\end{proof}

For the higher ranks we compare the generation bounds for the original field representatives with the intersection bounds for the enlarged supplement.

\begin{proposition}
\label{ns:prop:bc-odd-field-projection-closed}
Let~$q=p^f$ be odd, let
$$
S=\Omega_{2m+1}(q),\quad m\geq3,
 \qquad\text{or}\qquad
 S=\PSp_{2m}(q),\quad m\geq2,
$$
and let~$S<X\leq\Aut(S)$.  If the image of $X/S$ in the field factor is
non-trivial, then for every pair of subgroups $\{1\}\ne B\le J<S$ with $X=SN_X(J)$ there exists a subgroup $E\le X$ with $E\cap J=\{1\}$ and $\gen{B,E}=X$.
\end{proposition}

\begin{proof}
If~$S=\PSp_4(q)$, apply Proposition~\ref{ns:prop:c2-cyclic-mixed-rank-two}. Assume henceforth that $m\geq3$. Write $H=X/S\leq C_2\times C_f$, with diagonal generator $\delta$, and let~$e>1$ be the order of its image in the field automorphism group. Put~$q=q_0^e$ and $h=m-1$. Fix $\{1\}\ne B\leq J<S$ with~$X=S N_X(J)$, a prime-order element $b\in B$, and a maximal subgroup $M_J<S$ containing $J$.

\par\medskip\indent\textbf{Claim 1.} \textit{There is a supplement $R$ whose intersection $K$ with $S$ is abelian, with cyclic odd part and the bounds below on its prime-order subgroups.}

If~$H$ is cyclic, take a generator of $H$ with non-trivial image in the field automorphism group (pure field or mixed), and choose the element $x$ of its coset constructed in \cite[Table~10]{Harper2017UniformSpread}. Set $Y=X$, $R=\gen x$ and $k=x^{|H|}$. Otherwise $H$ is the product of the diagonal factor and the image in the field automorphism group, and $e$ is even. Take the pure-field element $x$ of the same table in the cyclic extension $Y=\gen{S,x}$ and put~$k=x^e$. We describe an enlargement $R$ in this case.

In type $B$, the natural-module norm of the pure-field element is conjugate over the algebraic closure to $[A_2,A_{2h},1]^2$ or $[A_2,B_{2h},1]^2$ in the notation of Harper. Its small two-dimensional non-degenerate block $U$ is distinguished by the orders of its eigenvalues: $(q_0+1)/2$, as opposed to $(q_0^h-(-1)^m)/2$ on the large block and $1$ on the fixed line. These are distinct for the present parameters. Since $x$ centralizes $k$, its semilinear action preserves $U$. Let~$T=\operatorname{SO}(U)$, acting trivially on $U^\perp$. This is a cyclic group, normalized by~$x$. Its spinor norm is onto by Lemma~\ref{lem:spinor-multiplication} with $d=1$. Thus the Sylow $2$-subgroup $T_2$ maps onto the diagonal factor.

In type $C$, the pure-field norm has distinct eigenvalues (the blocks $A_2,A_{2h}$ or $A_2,B_{2h}$ in Harper's notation; see \cite[Lemma~4.4 and Table~10]{Harper2017UniformSpread}). Choose a lift $A\in\operatorname{Sp}_{2m}(q)$ of $k$; its eigenvalues are still distinct. Let $T$ be the image of $C_{\operatorname{GSp}_{2m}(q)}(A)$ in $\operatorname{PGSp}_{2m}(q)$. By Lemma~\ref{lem:finite-symplectic-centralizer}, $T$ is abelian, is normalized by $x$, contains $k$, and maps onto the diagonal factor of order two. Its Sylow $2$-subgroup $T_2$ therefore also maps onto this factor.

In either product case $[T_2,k]=\{1\}$. Apply Lemma~\ref{lem:abelian-enlargement}, with~$N=\operatorname{Inndiag}(S)$ and $L=T_2$, to obtain $R=\gen{x,T_2}$, $RS=X$ and $K=R\cap S=(T_2\cap S)\gen{k}$. In the cyclic case $K=\gen{k}$. All these kernels are non-trivial: the large block of the norm has order divisible by an odd prime dividing $q_0^h-(-1)^m$ (for~$h$ even the integer $q_0^h+1$ is $2$ modulo $8$; for~$h$ odd the quotient $(q_0^h-1)/(q_0-1)$ is odd and greater than one). The powers needed to pass from the norm to $k$ remove at most the extra diagonal factor of order two.

The odd part of $K$ is cyclic, with primes among the divisors of $q_0^2-1$ and $q_0^h-(-1)^m$. This follows from the orders of the blocks in Table~10, including the similitude multipliers in the mixed cases. In type $B$ the product kernel has $2$-rank at most two. In type $C$ it has $2$-rank at most $e+1$: the eigenvalues of the two blocks give a cycle of length one and a cycle of length $h$ on the pairs of reciprocal eigenvalues under the $q_0$-power map, by \cite[Lemma~4.4]{Harper2017UniformSpread}. Over $\mathbb F_q$, the latter gives $(h,e)\le e$ cyclic factors and the former gives a single cyclic factor, by the calculation following Lemma~\ref{lem:finite-symplectic-centralizer}. To use that calculation we may take the eigenvalues of the matrices over the smaller field: the lift $A$ differs over the algebraic closure from the given symplectic matrix by a sign and a change of basis, and multiplying all eigenvalues by $-1$ preserves the reciprocal pairs and their field orbits. Taking the central quotient does not increase the number of generators of its abelian $2$-part. For~$e=2$ this improves to two: in the negative large-cycle case ($h$ even), its two new negative factors have order $q^{h/2}+1$, whose $2$-parts have order two, since $q\equiv1\pmod8$. Quotienting by the central involution removes a generator of the $2$-part, since that involution is not a square in either factor. In the positive large-cycle case ($h$ odd), the large cycle remains a single positive cycle, giving at most two factors in total. Consequently the number of involutions in any of our kernels is bounded by
$$
I(e)=\begin{cases}1&e\text{ odd},\\3&e=2,\\2^{e+1}-1&e\geq4\text{ even}.\end{cases}
$$
Here a product with odd $e$ is cyclic and has already been treated by the cyclic construction.

\par\medskip\indent\textbf{Claim 2.} \textit{The probability that $\gen{b,R^s}\ne X$ is less than $1/3$.}

For the original elements, the estimates in the proofs of \cite[Propositions~4.20--4.21]{Harper2017UniformSpread} give $\Pr_s(\gen{b,x^s}\ne Y)<1/4$ in type $C$ and $<1/3$ in type $B$, including the special computations there for~$\PSp_6(9)$ and $\Omega_7(9)$. The conjugacy class may be sampled by~$s\in S$, since $Y=S\gen{x}$. By Lemma~\ref{lem:local-counting}(iii), it suffices to combine this bound with an avoidance bound for $K$. In particular the generation-bad set for $R$ has proportion less than $1/3$.

\par\medskip\indent\textbf{Claim 3.} \textit{The probability that $K^s\cap J\ne\{1\}$ is at most $2/3$.}

By the general fixed-point-ratio bound of \cite{LiebeckSaxl1991}, every prime-order element $z\in S$ satisfies $\operatorname{fpr}(z,S/M_J)\leq4/(3q)$ in the present range $q\geq9$. Each prime divisor of the odd part of $K$ supplies just one subgroup of that order. Write $\omega_{\rm odd}(a)$ for the number of distinct odd prime divisors of $a$. The contribution from involutions and primes dividing $q_0^2-1$ is at most $\lambda_1=\frac4{3q}(I(e)+\omega_{\rm odd}(q_0^2-1)) \leq\frac{124}{243}.$
For the inequality, $\omega_{\rm odd}(q_0^2-1)\leq q_0-3$: this is clear for~$q_0=3$, and for~$q_0\geq5$ follows from $3^{q_0-2}>q_0^2-1$. For fixed $e\geq2$, the expression $4(I(e)+q_0-3)/(3q_0^e)$ decreases for~$q_0\geq3$; for even $e\geq4$ it decreases as $e$ increases by two. The maximum is therefore at $q_0=3,e=4$ (the cases $e=2$ and odd $e\geq3$ are smaller).

For~$m\geq5$ we use a stronger bound on the remaining prime-order elements $z$, with order $r$ dividing $q_0^h-(-1)^m$ but not $q_0^2-1$. The odd-order lift of $z$ is the identity on the small non-degenerate block (including the fixed line in type $B$), of dimension two or three. On the large block of dimension $2h$ all eigenvalues have order $r$, and their multiplicities are at most $h$. Indeed in the negative cycle the eigenvalues lie in a Frobenius orbit over the field of size $q_0$ before taking powers; in the positive cycle they lie in a pair of reciprocal orbits. Taking the $r$-part gives the corresponding orbit of primitive $r$th roots, with equal multiplicities in each orbit. Since $r\nmid q_0^2-1$, each such orbit has length at least three. In particular no algebraic eigenspace on the whole natural module has dimension greater than $h$.

By Lemma~\ref{rev:lem:bc-large-eigenspace-bound}, for every maximal subgroup $M<S$ we have $\fpr(z,S/M)\le4q^{1-m}\le q^{-(m-3)}$, since $q\ge9$.

The number of these primes is at most $h\log_3q_0+1$, so for~$m\geq5$ their total contribution is at most $\lambda_2\leq\frac{(m-1)\log_3q_0+1}{q^{m-3}}\leq\frac5{81}.$
The last expression is maximal at $m=5,q_0=3,e=2$, by monotonicity in each parameter. We obtain $\lambda_1+\lambda_2+1/3\leq220/243<1$.

If~$m=3,4$, we instead apply $4/(3q)$ to every prime-order subgroup. For~$q_0=3$ there is exactly one possible odd prime from the large block ($5$ or $13$) and none from the small block; thus the avoidance contribution is bounded by~$16/27$ for~$e=2$, $128/243$ for even $e\geq4$, and $8/81$ for odd $e\geq3$. If~$q_0\geq5$, the number of prime-order subgroups is at most $I(e)+q_0-3+3\log_3q_0+1\leq I(e)+(5q_0-7)/2$, using $\log_3q_0\leq(q_0-1)/2$. The resulting avoidance bound is at most $2(5q_0-1)/(3q_0^2)\leq48/75<2/3$: the maximum over $e$ is at $e=2$, since for even $e\geq4$ the numerator grows by at most a factor four at each step of two, and the ratio at $e=4$ is already smaller than at $e=2$; odd $e\geq3$ give smaller values as well. In all these small ranks the sum of the generation and avoidance bounds is strictly less than one.

Choose $s\in S$ outside both bad sets, using the union bound of Lemma~\ref{lem:local-counting}. Then~$E=R^s$ satisfies the required conditions. In particular this proof uses the original Shintani element for the generation estimate, and the intersection $R\cap S$ for the avoidance estimate.
\end{proof}

\subsection{Even-characteristic symplectic groups}
Here we use the field-automorphism generation estimates, together with a separate analysis of rank two and the small field cases.

\begin{proposition}\label{sa:prop:bc-even-pure-field-complete}
Let~$q=2^f$ and $S=\PSp_{2m}(q)$ be simple. Let $S<X\le S\semidirect\gen{\varphi}$, where~$\varphi$ is the standard field automorphism, and suppose either $m\ge3$, $(m,q)\ne(3,4)$, or $m=2$, $q\ge32$. If~$\{1\}\ne B\le J<S$, there exists $E\le X$ such that $E\cap J=\{1\}$ and $\gen{B,E}=X$.
\end{proposition}
\begin{proof}
Choose a prime-order element $b\in B$ and a maximal subgroup $M<S$ containing $J$. Write $X=S\gen{\theta}$, where~$\theta$ is a power of the standard field automorphism, $e=|\theta|>1$ and $q=q_0^e$. We take precisely the element $x$ of Table~10 in \cite{Harper2017UniformSpread}, with the Shintani image specified there. Put~$R=\gen{x}$ and $K=\gen{x^e}$; thus $RS=X$ and $K=R\cap S$. The centre is trivial in characteristic two, so $x^e$ is conjugate over the algebraic closure to the Shintani image. The class of $x$ under $X$ is its class under $S$, since $X=S\gen{x}$. The estimates in the proofs of Propositions~4.20 and~4.22 of that paper give $\eta_b(R)<1/2$ in precisely the parameter ranges of the statement. In particular we use the refined estimates of Proposition~4.20 for~$(m,q)=(3,8),(4,4)$.

For~$m\ge3$, put~$h=m-1$. The Shintani image has two perpendicular non-degenerate blocks, of dimensions two and $2h$, with respective orders $q_0+1$ and $q_0^h-(-1)^m$. Thus $|K|=\operatorname{lcm}(q_0+1,q_0^h-(-1)^m)$. Here the large block for odd $m$ is multiplication of order $q_0^h+1$ on a field of degree $2h$; for even $m$ it is multiplication of order $q_0^h-1$ on a field of degree $h$ and the inverse transpose on its dual. These are Harper's $A_{2h}$ and $B_{2h}$ of Definition~4.3. We bound the probability of non-trivial intersection using Lemma~\ref{lem:local-counting}. Every prime divisor $r$ of $|K|$ is odd, and its contribution is at most $1/(r+1)$ by \cite[Theorem~1 and Proposition~5.16]{BurnessGuralnick2022}, since $q\ge4$ and the exceptions there do not occur. We can also use $4/(3q)$ in the range $q\ge16$ by \cite[Theorem~1 and Table~1]{LiebeckSaxl1991}.

For~$m=3,4$ and $q_0=2$, the prime sets are $\{3,5\}$ and $\{3,7\}$, respectively, and their contributions sum to at most $5/12$ and $3/8$. If~$q_0\ge4$, then~$q\ge q_0^2\ge16$, and the number of primes is at most $m\log_3(q_0+1)$, since $|K|\le(q_0+1)^m$. The intersection probability is at most $\frac{16\log_3(q_0+1)}{3q_0^2}<\frac12.$
The expression decreases for~$q_0\ge4$ by differentiation, and the inequality at four is equivalent to $5^2<3^3$.

For~$m\ge5$, first consider primes dividing $q_0+1$. If~$q_0=2$, there is just the prime three, contributing at most $1/4$. Otherwise the sum of their contributions is at most $4\log_3(q_0+1)/(3q_0^2)<1/4$, since $\log_3(q_0+1)<q_0-1$ for~$q_0\ge4$ and $4(q_0-1)/(3q_0^2)\le1/4$. For each of the other primes $r$, the subgroup of order $r$ acts trivially on the two-dimensional summand and with eigenvalues of order $r$ in reciprocal pairs on the large summand. In particular every eigenspace has dimension at most $m$; this remains true after conjugation over the algebraic closure from the Shintani image to $x^e$, and passage to the order-$r$ subgroup. Lemma~\ref{rev:lem:bc-large-eigenspace-bound} bounds each contribution by~$2q^{1-m}$. There are at most $h\log_3q_0+1\le (m-1)(q_0-1)+1\le m q_0$ such primes. Their sum is bounded by $2m/q^{m-3/2}\le10/4^{7/2}<1/4$, where we use $q_0\le\sqrt q$ and monotonicity in $q$ and $m$. The full intersection probability is therefore strictly less than $1/2$.

Finally for~$m=2$ and $q\ge32$, the Shintani image is an irreducible element of order $q_0^2+1$ (the $A_4$ of the cited Table~10). If~$q_0=2$, the order of $K$ is five and its contribution is at most $1/6$. Otherwise every prime divisor is congruent to one modulo four and at least five; there are at most $2\log_5(q_0+1)$ such primes. The intersection probability is at most $8\log_5(q_0+1)/(3q_0^2)\le1/6$, by monotonicity for~$q_0\ge4$. Hence in all cases the sum of the failure probabilities for generation and intersection is strictly less than one. Lemma~\ref{lem:local-counting} gives the required conjugate of $R$.
\end{proof}

The two rank-two fields of orders eight and sixteen require separate estimates for the representatives of field automorphisms.

\begin{proposition}
\label{sa:prop:bc-even-rank-two-small-field}
Let~$S=\PSp_4(q), q\in\{8,16\},$
and let $S<X\leq S\semidirect\gen{\varphi}$
be an intermediate group with non-trivial field outer image.  Then, for every $\{1\}\neq B\leq J<S, X=S N_X(J),$
there exists a subgroup $E\leq X$ such that $ES=X, \{1\}\neq E\cap S, E\cap J=\{1\}, \gen{B,E}=X.$
\end{proposition}
\begin{proof}
Choose $1\neq b\in B$ of prime order and a maximal subgroup $M<S$ with
$J\leq M$.  Let~$\theta$ generate $X/S$, put~$e=|\theta|$, and write
$q=q_0^e$.  Thus
\begin{equation*}
(q,e,q_0)\in\{(8,3,2),(16,4,2),(16,2,4)\}.
 \tag{\textup{RF-1}}
\end{equation*}

In the field-automorphism row of
\cite[Table~10]{Harper2017UniformSpread}, choose the element
$x=t\theta\in S\theta$ whose Shintani image is $A_4\in Sp_4(q_0)$.
By \cite[Definition~4.3]{Harper2017UniformSpread}, $A_4$ has order
$q_0^2+1$.  The defining formula for the Shintani map
\cite[Theorem~2.2]{Harper2017UniformSpread} shows that $x^e$ is conjugate
to $A_4$.  Put $R=\gen{x}, K=R\cap S=\gen{x^e}.$
Since $xS$ has order $e$, one has $RS=X$ and
\begin{equation*}
|K|=q_0^2+1=
 \begin{cases}
  5,&(q,e,q_0)=(8,3,2)\text{ or }(16,4,2),\\
  17,&(q,e,q_0)=(16,2,4).
 \end{cases}
 \tag{\textup{RF-2}}
\end{equation*}
In particular, $K$ has prime order.  Moreover $R^X=R^S$, so the
non-generation probability for the $X$-class of $x$ is exactly
$\eta_b^X(R)$, as in
Lemma~\ref{lem:local-counting}\textup{(iv)}.

We now bound this probability directly from the maximal-overgroup list in
\cite[Table~11]{Harper2017UniformSpread}.  Every maximal overgroup $H$ of
$x$ satisfies $X=SH$, because $xS$ generates $X/S$; hence
$\fpr(b,X/H)=\fpr(b,S/(H\cap S))$.
The fixed-point-ratio estimates used below are
\cite[Proposition~3.6]{Harper2017UniformSpread}.  For the unique
orthogonal overgroup we use
\cite[Theorem~1 and Proposition~5.16]{BurnessGuralnick2022}: since
$q\in\{8,16\}$, none of the exceptional symplectic subspace rows applies,
and therefore its fixed-point ratio at the prime-order element $b$ is at
most $1/(|b|+1)\leq1/3$.

Suppose first that $(q,e,q_0)=(8,3,2)$.  The possible maximal overgroups of
$x$, counted with the multiplicities in Table~11, are: one subgroup of
type $Sp_2(8^2)$, three subfield subgroups of type $Sp_4(2)$, five Suzuki
subgroups of type $Sz(8)$, and one orthogonal subgroup.  Consequently
\begin{equation*}
\begin{aligned}
 \eta_b^X(R)
 &\leq \frac8{8^2-1}
       +3\frac4{8(8-1)}
       +5\frac1{8^2}
       +\frac13\\
 &=\frac{3035}{4032}.
 \end{aligned}
 \tag{\textup{RF-3}}
\end{equation*}
Let~$1\neq z\in K$.  By
\cite[Theorem~1, Lemma~4.13 and Proposition~5.16]{BurnessGuralnick2022},
for every maximal subgroup $M<S$, $\fpr(z,S/M)\leq\frac1{5+1}=\frac16.$
Thus
\begin{equation*}
\eta_b^X(R)+\fpr(z,S/M)
 \leq\frac{3035}{4032}+\frac16
 =\frac{3707}{4032}<1.
 \tag{\textup{RF-4}}
\end{equation*}

Next suppose that $(q,e,q_0)=(16,4,2)$.  Table~11 gives one subgroup of
type $Sp_2(16)\wr S_2$, five subfield subgroups of type $Sp_4(4)$, and
one orthogonal subgroup.  There is no Suzuki subgroup because $16$ is not
of the form $2^{2a+1}$.  Hence
\begin{equation*}
\eta_b^X(R)
 \leq \frac{16}{16^2-1}
       +5\frac4{16(16-1)}
       +\frac13
 =\frac{163}{340}.
 \tag{\textup{RF-5}}
\end{equation*}
Here $|K|=5$, and therefore
\begin{equation*}
\eta_b^X(R)+\fpr(z,S/M)
 \leq\frac{163}{340}+\frac16
 =\frac{659}{1020}<1.
 \tag{\textup{RF-6}}
\end{equation*}

Finally suppose that $(q,e,q_0)=(16,2,4)$.  The corresponding list consists
of one subgroup of type $Sp_2(16)\wr S_2$, two subfield subgroups of type
$Sp_4(4)$, and one orthogonal subgroup.  Therefore
\begin{equation*}
\eta_b^X(R)
 \leq \frac{16}{16^2-1}
       +2\frac4{16(16-1)}
       +\frac13
 =\frac{73}{170}.
 \tag{\textup{RF-7}}
\end{equation*}
Now $|K|=17$, so the order-sensitive fixed-point-ratio bound gives
\begin{equation*}
\eta_b^X(R)+\fpr(z,S/M)
 \leq\frac{73}{170}+\frac1{18}
 =\frac{371}{765}<1.
 \tag{\textup{RF-8}}
\end{equation*}

In all three cases the strict hypothesis of
Lemma~\ref{lem:local-counting}\textup{(iv)} holds.  Hence an
$S$-conjugate $E=R^s$ satisfies $ES=X, \{1\}\neq E\cap S, E\cap J=\{1\}, \gen{B,E}=X,$
as required.
\end{proof}

In rank two the outer group in characteristic two also contains a graph--field direction; we now treat extensions not contained in the field subgroup.

\begin{proposition}
\label{sa:prop:bc-even-rank-two-graph-field-complete}
Let~$S=\PSp_4(q), q=2^f>2,$
and let~$S<X\leq\Aut(S)$ be such that $X/S$ is generated by a
graph--field automorphism.  Then, for every $\{1\}\neq B\leq J<S, X=S N_X(J),$
there exists a subgroup $E\leq X$ such that $ES=X, \{1\}\neq E\cap S, E\cap J=\{1\}, \gen{B,E}=X.$
Thus every non-simple rank-two graph--field row in even characteristic satisfies the required conclusion.
\end{proposition}
\begin{proof}
Choose $1\neq b\in B$ of prime order and a maximal subgroup $M<S$ with
$J\leq M$.  In the notation of
\cite[Section~2.2.2]{Harper2017UniformSpread}, write $\Out(S)=\gen{\rho S}\simeq C_{2f}, \rho^2=\varphi,$
and choose a generator $\theta=\rho^j$ for~$X/S$, with~$j$ odd.  Put~$|\theta S|=2e, q=q_0^e.$
The graph--field row of
\cite[Definition~4.3 and Table~10]{Harper2017UniformSpread} chooses an
element $x=t\theta\in S\theta$ whose Shintani image is $A_4^\ell$ of
prime order $r$, where~$r$ is a primitive prime divisor of $q_0^4-1$.
In particular, $r\mid q_0^2+1, r\geq5.$
By \cite[Proposition~2.6]{Harper2017UniformSpread}, $x^{2e}$ is conjugate
to $A_4^\ell$.  Hence, with~$R=\gen{x}, K=R\cap S,$
we have
\begin{equation*}
RS=X,\qquad K=\gen{x^{2e}}\simeq C_r.
\tag{\textup{GF-1}}
\end{equation*}
Moreover $x$ normalizes $R$ and $X=\gen{S,x}$, so $R^X=R^S$.
Thus Harper's element failure probability is exactly
$\eta_b^X(R)$.  If~$1\neq z\in K$, then \cite[Theorem~1 and Table~6]{BurnessGuralnick2022}, with the symplectic
exceptions described in \cite[Proposition~5.16]{BurnessGuralnick2022}, gives, for every maximal
subgroup $M<S$,
\begin{equation*}
\fpr(z,S/M)\leq\frac1{r+1}\leq\frac16.
\tag{\textup{GF-2}}
\end{equation*}
Indeed, $z$ is odd semisimple, whereas all exceptional symplectic rows in
that proposition have characteristic order or occur over $\F_2$.
It remains to prove
\begin{equation*}
\eta_b^X(R)<\frac56.
\tag{\textup{GF-3}}
\end{equation*}
We do this uniformly, with exact endpoint counts for~$q=4,8$.

\par\medskip\indent\textbf{Claim 1.} \textit{The assertion holds when $\theta$ has order two.}

Suppose first that $\theta$ is an involution.  Then~$e=1$, $q_0=q$ and
$f$ is odd, so $q\geq8$.  The refined graph--field estimate in the proof
of \cite[Proposition~4.22(iii)]{Harper2017UniformSpread} gives
$$
\eta_b^X(R)
 \leq
 \frac{8(q+\sqrt{2q}+1)}{q^2(q-1)}+\frac1{q^2}
 <\frac{18}{q^2}\leq\frac9{32}.
$$
Consequently
\begin{equation*}
\eta_b^X(R)+\fpr(z,S/M)
 <\frac9{32}+\frac16=\frac{43}{96}<1.
\tag{\textup{GF-4}}
\end{equation*}

\par\medskip\indent\textbf{Claim 2.} \textit{The assertion holds when $\theta$ has order greater than two and $q\ge32$.}

Now assume that $\theta$ is not an involution.  If~$q\geq32$, the proof
of \cite[Proposition~4.22(i)]{Harper2017UniformSpread} gives $\eta_b^X(R)<\frac12,$
and hence the joint sum is less than $2/3$.  If~$q=16$, the genuine
graph--field outer image has order eight, so $(e,q_0)=(4,2)$.  The explicit estimate preceding the final simplification in the proof of
\cite[Proposition~4.22(i)]{Harper2017UniformSpread} is
$$
\eta_b^X(R)
 \leq\frac{20(q_0+\sqrt{2q_0}+1)}{q(q-1)}
 =\frac{100}{16\cdot15}=\frac5{12},
$$
so
\begin{equation*}
\eta_b^X(R)+\fpr(z,S/M)
 \leq\frac5{12}+\frac16=\frac7{12}<1.
\tag{\textup{GF-5}}
\end{equation*}

\par\medskip\indent\textbf{Claim 3.} \textit{The remaining cases $q=4,8$ also satisfy the assertion.}

It remains to treat the non-involutory graph--field groups over
$\F_8$ and $\F_4$.  In both cases $q_0=2$, so $r=5$.
Every maximal overgroup $H$ of $x$ satisfies $X=SH$, and therefore, for
$b\in S$,
\begin{equation*}
\fpr(b,X/H)=\fpr(b,S/(H\cap S)).
\tag{\textup{GF-6}}
\end{equation*}

Let~$q=8$.  Here $e=3$.  Table~11 of
\cite{Harper2017UniformSpread}, with its stated multiplicities, gives
five subgroups of each of the types $H_+=O_2^+(8)\wr S_2, H_-=O_2^-(8)\wr S_2, H_0=O_2^-(8^2), Sz(8),$
and three subfield subgroups $Sp_4(2)$.  Their relevant orders factor as $|H_+|=14^2\cdot2=2^3\cdot7^2, |H_-|=18^2\cdot2=2^3\cdot3^4,$
$|H_0|=2(8^2+1)=2\cdot5\cdot13, |Sz(8)|=8^2(8^2+1)(8-1)=2^6\cdot5\cdot7\cdot13,$ $|Sp_4(2)|=720=2^4\cdot3^2\cdot5.$
Hence an odd prime occurring in one of these overgroups is one of
$3,5,7,13$, with the incidences encoded by the four rows below.
Proposition~3.6 of the same paper gives the bounds $\fpr(b,S/H_+),\ \fpr(b,S/H_-),\ \fpr(b,S/Sp_4(2))\leq\frac1{14},$
$\fpr(b,S/H_0)\leq\frac1{56}, \fpr(b,S/Sz(8))\leq\frac1{64}.$
Consequently
$$
\begin{array}{c|c}
 |b|&\eta_b^X(R)\\ \hline
 3&\displaystyle \leq\frac5{14}+\frac3{14}=\frac47,\\[2mm]
 5&\displaystyle \leq\frac5{56}+\frac3{14}+\frac5{64},\\[2mm]
 7&\displaystyle \leq\frac5{14}+\frac5{64},\\[2mm]
 13&\displaystyle \leq\frac5{56}+\frac5{64}.
 \end{array}
$$
Every displayed value is at most $4/7$; for all other odd primes the
probability is zero.

There are three involution classes in $S=PSp_4(8)$: two classes of size
$q^4-1=4095$ and one class $c_2$ of size
$(q^2-1)(q^4-1)=257985$.  Since
$O_2^+(8)\simeq D_{14}$ and $O_2^-(8)\simeq D_{18}$, the wreath products
$H_+$ and $H_-$ contain respectively $7^2+4\cdot7=77, 9^2+4\cdot9=117$
involutions.  The group $Sp_4(2)$ has order $720$.  Moreover,
\cite[proof of Proposition~3.6]{Harper2017UniformSpread} records that
$H_0$ contains no involutions of either small class and that $Sz(8)$
contains only $c_2$-involutions.  Thus, for either small involution class, $\eta_b^X(R) \leq\frac{5\cdot77+5\cdot117+3\cdot720}{4095} =\frac{626}{819}.$
For~$b$ in the $c_2$-class, \cite[proof of Proposition~3.6]{Harper2017UniformSpread} bounds the combined contribution of the first three displayed maximal-overgroup families by~$1/80$; Proposition~3.6 gives the additional contributions
$5/56$ and $5/64$ from $H_0$ and $Sz(8)$.  Hence $\eta_b^X(R)+\frac16 <\frac1{80}+\frac5{56}+\frac5{64}+\frac16 =\frac{2329}{6720}<1,$
and for either small class
\begin{equation*}
\eta_b^X(R)+\frac16
 \leq\frac{626}{819}+\frac16
 =\frac{1525}{1638}<1.
\tag{\textup{GF-7}}
\end{equation*}
This completes the $q=8$ row.

Finally let~$q=4$, so $X=S.4$, $e=2$ and $r=5$.  Table~11 gives five
subgroups of each of the types
$$
H_+=O_2^+(4)\wr S_2\simeq S_3\wr S_2,
 \quad
 H_-=O_2^-(4)\wr S_2\simeq D_{10}\wr S_2,
 \quad
 H_0=O_2^-(16)\simeq D_{34},
$$
and two subfield subgroups $H_s=Sp_4(2)\simeq S_6$.  There is no Suzuki
subgroup because $4$ is not of the form $2^{2a+1}$.

The official CTblLib tables for~$S_4(4)$ and $S_6$, together with their
stored class fusion, give the following exact data
\cite{CTblLibS44,CTblLibS6}:
\begin{equation*}
\begin{array}{c|c}
 \text{prime order in }S&\text{least class size}\\ \hline
 2&255,\ 255,\ 3825\text{ for the three classes},\\
 3&5440,\\
 5&3264,\\
 17&57600.
 \end{array}
\tag{\textup{GF-8}}
\end{equation*}
The three involution classes of $S_6$, of cycle types
$2\,1^4$, $2^3$ and $2^2 1^2$, have sizes $15,15,45$ and fuse to the
two size-$255$ classes and the size-$3825$ class, respectively.

The odd-prime counts in the four subgroup types are as follows.  An element
of odd prime order in a wreath product $A\wr S_2=(A\times A)\semidirect S_2$
has trivial image in the quotient $S_2$.  Since $S_3$ has exactly two
elements of order three, $\#\{x\in S_3\wr S_2:|x|=3\}=(1+2)^2-1=8.$
Since $D_{10}$ has four non-identity elements in its subgroup $C_5$, $\#\{x\in D_{10}\wr S_2:|x|=5\}=(1+4)^2-1=24.$
The cyclic rotation subgroup of $D_{34}$ contributes all its non-identity
elements of order $17$, so their number is $17-1=16$.  In $S_6$, the
order-three elements have cycle type $3\,1^3$ or $3^2$, and hence their
number is $\binom63(3-1)!+\frac{6!}{3^2\,2!} =40+40=80.$
The order-five elements have cycle type $5\,1$, so their number is $6(5-1)!=6\cdot24=144.$
Therefore
\begin{equation*}
\begin{aligned}
 |b|=3:&\quad
 \eta_b^X(R)\leq\frac{5\cdot8+2\cdot80}{5440}
 =\frac5{136},\\
 |b|=5:&\quad
 \eta_b^X(R)\leq\frac{5\cdot24+2\cdot144}{3264}
 =\frac18,\\
 |b|=17:&\quad
 \eta_b^X(R)\leq\frac{5\cdot16}{57600}
 =\frac1{720}.
 \end{aligned}
\tag{\textup{GF-9}}
\end{equation*}
No other odd prime divides the order of a maximal overgroup in the list.

We now count involutions.  Let~$u$ be an involution on the natural
symplectic space and put~$N=u-1$.  For~$\operatorname{rank}N=2$, the two
symplectic classes are distinguished by whether the conjugacy invariant
quadratic map $Q_u(v)=\gen{Nv,v}$
is identically zero; this is the standard $b_1/c_2$ distinction in the
classification of unipotent involutions
\cite[Chapter~3 and Appendix~B]{KleidmanLiebeck1990}.  In
$D_{2n}\wr S_2=(D_{2n}\times D_{2n})\rtimes\gen{\tau}$, with~$n$ odd and $\tau$ interchanging the two factors, the dihedral group $D_{2n}=C_n\rtimes C_2$ contains exactly $n$ involutions. Thus the base group contains $2n$ involutions with one non-trivial coordinate and $n^2$ with both coordinates non-trivial. An involution in the other coset has the form $(g,g^{-1})\tau$, with $g\in D_{2n}$ arbitrary, because $((g,h)\tau)^2=(gh,hg)$. These $2n$ involutions are conjugate to $\tau$ inside the wreath product.

Each non-identity involution $j$ on a two-dimensional summand in characteristic two has $N=j-I$ of rank one. Its image and kernel are the same one-dimensional subspace, say $\gen{w}$. Since the alternating form on the summand is non-degenerate, $N(v)=c\gen{v,w}w$ for some non-zero scalar $c$. Hence $\gen{Nv,v}=c\gen{v,w}^2$ is not identically zero. It follows that the $2n$ involutions with one non-trivial coordinate have rank one, while the $n^2$ with both non-trivial coordinates have rank two and $Q_u\not\equiv0$. On the other hand $\tau(x,y)=(y,x)$ in the identification of the two symplectic summands, so its fixed space has dimension two and $Q_\tau(x,y)=\gen{x+y,x}+\gen{x+y,y}=0$. The two rank-two classes therefore receive $n^2$ and $2n$ elements, in some order.

Substituting $n=3$ for~$H_+\simeq D_6\wr S_2$ and $n=5$ for
$H_-\simeq D_{10}\wr S_2$ in the three counts $2n, n^2, 2n$
gives $H_+:\ (6,9,6), H_-:\ (10,25,10),$
where the first entry is the rank-one contribution and the last two are
the two rank-two contributions.  Each
$H_s\simeq S_6$ contributes $15$ elements to each size-$255$ class and
$45$ to the size-$3825$ class by \textup{(GF-8)}.  Finally, $H_0$ has
$17$ involutions, all in the large class, because it contains no
$a_2$- or $b_1$-involution
\cite[proof of Proposition~3.6]{Harper2017UniformSpread}.  Hence the
three involution classes satisfy, respectively, $\eta_b^X(R) \leq\frac{5\cdot6+5\cdot10+2\cdot15}{255} =\frac{22}{51},$
$\eta_b^X(R) \leq\frac{5\cdot9+5\cdot25+2\cdot15}{255} =\frac{40}{51},$
and $\eta_b^X(R) \leq\frac{5\cdot9+5\cdot25+5\cdot17+2\cdot45}{3825} =\frac{23}{255}.$
The largest value is $40/51$, so
\begin{equation*}
\eta_b^X(R)+\fpr(z,S/M)
 \leq\frac{40}{51}+\frac16
 =\frac{97}{102}<1.
\tag{\textup{GF-10}}
\end{equation*}
Together, \textup{(GF-4)}--\textup{(GF-10)} establish the strict
hypothesis of
Lemma~\ref{lem:local-counting}\textup{(iv)} in every graph--field
row.  That lemma supplies $s\in S$ such that $E=R^s$ satisfies $ES=X, \{1\}\neq E\cap S, E\cap J=\{1\}, \gen{B,E}=X.$
\end{proof}

The cases over the field of order four not covered by the preceding field estimates can be handled directly using the maximal subgroups containing the Shintani representatives.

\begin{proposition}
\label{sa:prop:bc-even-q4-endpoints}
Let $S=\PSp_{2m}(4)$, with $m\in\{2,3\}$, and let $X$ be its extension by the field automorphism of order two. If $\{1\}\ne B\le J<S$, then there exists $E\le X$ with $E\cap J=\{1\}$ and $\gen{B,E}=X$.
\end{proposition}
\begin{proof}
Choose $b\in B$ of prime order and a maximal subgroup $M<S$ containing $J$. We use the element $x$ of \cite[Table~10]{Harper2017UniformSpread}, with $q_0=2$ and $e=2$. Its Shintani image is $A_4$ for $m=2$, and the direct sum of $A_2$ and $A_4$ for $m=3$, where the notation is that of Definition~4.3 of the same paper. The blocks $A_2,A_4$ have orders three and five, respectively, and act irreducibly over $\F_2$. Put $R=\gen{x}$ and $K=R\cap S=\gen{x^2}$. Then $RS=X$, and $|K|=5$ or $15$ according as $m=2$ or $m=3$. The matrix $x^2$ is conjugate over the algebraic closure to its Shintani image.

Suppose first that $m=2$, so $K$ has order five. By \cite[Proposition~4.6 and Table~11]{Harper2017UniformSpread}, the maximal subgroups $H$ of $X$ containing $x$ have intersections with $S$ of the following types: at most one $Sp_2(4)\wr S_2$, at most one full orthogonal group of degree four, and at most two subfield subgroups $Sp_4(2)\simeq S_6$. The extension-field type requires odd $e$, and the Suzuki type requires $q$ to be an odd power of two, so neither occurs. Since $xS$ generates $X/S$, we have $X=SH$ for each such $H$, so Lemma~\ref{lem:normal-subgroup-orbits} identifies the fixed-point ratios at $b$ on $X/H$ and $S/(S\cap H)$. The intersections are maximal in $S$, by the maximal-subgroup list in \cite{CTblLibS44}. For the first two types the bound $1/(|b|+1)\le1/3$ follows from \cite[Theorem~1 and Proposition~5.16]{BurnessGuralnick2022}, since no exceptional row applies to $Sp_4(4)$ in these actions.

For $L\simeq Sp_4(2)\simeq S_6$, the class sizes and fusion in \cite{CTblLibS44,CTblLibS6} give $\fpr(b,S/L)\le1/17$. Indeed the three involution classes of $L$, of sizes $15,15,45$, fuse into distinct classes of $S$ of sizes $255,255,3825$, respectively, in a suitable order. The numbers of elements of orders three and five in $S_6$ are $80$ and $144$, obtained by counting the cycle types $3$, $3^2$ and $5$, and the smallest corresponding class sizes in $S$ are $5440$ and $3264$. The ratios $15/255$, $45/3825$, $80/5440$ and $144/3264$ are all at most $1/17$. There is no element of order seventeen in $S_6$, and the order of $S$ has no further prime divisors. Thus Lemma~\ref{lem:local-counting}(ii) gives $\eta_b(R)\le2/3+2/17$. For a generator $z_5$ of $K$, the bound $\fpr(z_5,S/M)\le1/6$ follows from \cite[Theorem~1 and Proposition~5.16]{BurnessGuralnick2022}. Since $2/3+2/17+1/6=97/102<1$, part (iv) of the lemma gives the required conjugate of $R$.

Now suppose that $m=3$. The four eigenvalues of $A_4$ are the four primitive fifth roots of unity. Over $\F_4$ they fall into two pairs under the fourth-power map, each pair consisting of mutually inverse roots. The corresponding irreducible two-dimensional subspaces are perpendicular and non-degenerate: the alternating product of eigenvectors with eigenvalues $\lambda,\mu$ is zero unless $\lambda\mu=1$, and the entire form is non-degenerate. Let $z_3,z_5$ generate the subgroups of $K$ of orders three and five, respectively. For $z_3$, \cite[Theorem~1 and Proposition~5.16]{BurnessGuralnick2022} gives $\fpr(z_3,S/M)\le1/4$. We claim that $\fpr(z_5,S/M)<1/8$ for every maximal subgroup $M$ of $S$. For $z_5$, the two irreducible summands are accompanied by a two-dimensional non-degenerate fixed summand. Any invariant subspace is the direct sum of its intersection with this summand and a selection of the other two summands: the three distinct irreducible factors of the minimal polynomial give the projections onto these summands by the Chinese remainder theorem in $\F_4[t]$. Hence precisely five one-dimensional subspaces are fixed and no totally isotropic subspace of dimension at least two is fixed. The proportion of fixed one-dimensional subspaces is $5/((4^6-1)/3)<1/8$. The stabilizers of non-degenerate proper subspaces are the stabilizers of two-dimensional subspaces, possibly after passing to the perpendicular subspace. By \cite[Proposition~3.5]{Harper2017UniformSpread}, with $\nu(z_5)=4$, their fixed-point ratios are at most $4^{-8}+4^{-10}+4^{-4}+4^{-5}<1/8$.

For a maximal subgroup of orthogonal type, \cite[Proposition~3.4(iv)]{Harper2017UniformSpread} gives the bound $4^{-2}+4^{-3}<1/8$. For all remaining maximal subgroups, use \cite[Proposition~3.2(iii) and Tables~5--6]{Harper2017UniformSpread}. Here $m=3$, $\nu(z_5)=4$, and the parameter $\ell$ in Table~5 is one: the exceptions of type $Sp_m(q)\wr S_2$ and $Sp_m(q^2)$ require $m$ even, and the exceptional group of degree six listed there occurs over $\F_2$. The bound in Table~6 is $10^{1/3}/4^3<1/8$. This proves the claim. By the estimates in the proof of \cite[Proposition~4.20]{Harper2017UniformSpread}, applied to this very element $x$ of Table~10, we have $\eta_b(R)<601/1000$ for every prime-order $b\in S$. Thus the sum of the two failure probabilities is less than $601/1000+1/4+1/8=122/125<1$. Apply Lemma~\ref{lem:local-counting}(iv).
\end{proof}

\section{Linear and unitary groups}\label{sec:type-a-uniform}

For linear and unitary groups we construct supplements using multiplication in finite extension fields. The main task is to bound the number of subspaces invariant under the elements of these supplements. We use generation estimates from the literature and treat separately the small dimensions and fields not covered by the general estimates.
\subsection{Linear groups}
We use the invariant-subspace count of Lemma~\ref{lem:invariant-subspaces-semisimple} to estimate intersections with subspace stabilizers. For the other maximal subgroups of $S=\PSL_n(q)$, with $n\ge5$, we shall repeatedly use the following bound for a prime-order element $z\in S$. By \cite[Corollary~2.9 and (5)]{BurnessGuest2013},
\begin{equation}\label{eq:linear-nonsubspace}
\fpr(z,S/M)<\left(\frac{(q^{n-1}-1)(q^n-1)}{q-1}\right)^{-1/2+1/n}<q^{3-n-2/n}.
\end{equation}
Indeed, the product $(q^{n-1}-1)(q^n-1)$ is greater than $(q-1)q^{2n-2}$: after division by $q^{2n-1}$ this follows from $q^{-(n-1)}+q^{-n}<q^{-1}$. The exponent $-1/2+1/n$ is negative. The dimension restriction in that corollary for symplectic subgroups is satisfied, since these can occur only in even dimension.

We first determine when a field automorphism extends to an automorphism of the same order on a multiplication group over a larger field.

\begin{lemma}
\label{sa:lem:type-a-field-graph-stability}
Let~$q=p^f$, let~$e\mid f$, put~$d=f/e$, and let~$L=\F_{q^a}$ be
viewed as an $a$-dimensional space over $\F_q$. There is an additive
map $F:L\to L$ of the form $F(v)=v^{p^t}$ which induces the generator
$a\mapsto a^{p^d}$ on the scalar field and has order $e$ if and only
if~$(a,e)=1$. In that case $F$ normalizes the entire multiplication
torus, and it can be written as the coordinate field map after choosing
a basis fixed by $F$. The same assertion holds for a direct sum
of such blocks provided the degree of every block is coprime to $e$.
\end{lemma}
\begin{proof}
The restriction to $\F_q$ is the prescribed map precisely when
$t\equiv d\pmod f$. The order of $F$ divides $e$ precisely when
$fa\mid et$, equivalently $a\mid t/d$ once $t=d(1+ej)$.
Thus the required congruence is $1+ej\equiv0\pmod a$, which is soluble
exactly when $(a,e)=1$. Its restriction to the scalar field already has
order $e$, so the resulting map has exact order $e$. It conjugates
multiplication by~$\lambda$ to multiplication by~$\lambda^{p^t}$.
The fixed field of $F$ in $L$ has order $p^{da}$, since $|F|=e$ and $f=de$. Choose a generator $\alpha$ of its multiplicative group. The degree of $\alpha$ over $\mathbb F_q$ is the least positive integer $j$ such that $da\mid fj$, or equivalently $a\mid ej$. Since $(a,e)=1$, this degree is $a$. Hence $1,\alpha,\ldots,\alpha^{a-1}$ is an $\mathbb F_q$-basis of $L$ whose vectors are fixed by $F$. In this basis $F$ acts by raising the coordinates to the $p^d$-power. Taking the union of such bases for the summands proves the final assertion.
\end{proof}

\smallskip
\indent\emph{Construction of supplements.}

We first use the powers of the semilinear representatives constructed in the literature to obtain invariant abelian subgroups. When the preceding lemma applies, we can instead use the entire multiplication group and its normalizer. We then treat the remaining small fields and dimensions.

The next construction adjoins the diagonal image to a representative obtained by Shintani descent, without requiring the resulting outer quotient to be cyclic.

\begin{proposition}
\label{rev:prop:linear-noncyclic-shintani-kernel}
Let~$S=\PSL_n(q)$, where~$q=q_0^e$, $e>1$, and let~$S<X\leq\Aut(S)$.
Suppose that the image of $X/S$ modulo the diagonal outer subgroup is
cyclic, generated by the $q_0$-power field automorphism, or by its product
with the graph involution. In the latter case assume $e$ even. The
following assertion holds in each of the ranges listed below, without requiring $X/S$ to be cyclic: if $\{1\}\ne B\le J<S$ and $X=SN_X(J)$, then there exists $E\le X$ with $E\cap J=\{1\}$ and $\gen{B,E}=X$.
\begin{enumerate}[label=\textup{(\roman*)}]
\item $n\geq5$ odd, $q\geq8$ in the field case, and $q\geq9$ in the
 graph--field case;
\item $n=3$, $q\geq64$, in the field case;
\item $n=4$, $q\geq16$, in the field case, or in the graph--field
 case with~$q\ne25$.
\end{enumerate}
\end{proposition}
\begin{proof}
Write $D_0=\operatorname{PGL}_n(q)/S$, $D=(X/S)\cap D_0$, and choose a coset
in $X/S$ mapping to the specified generator of the field or graph--field
projection. Put~$X_1=S\gen{x}$, where~$x$ is the representative in that
coset given by the proof of Proposition~4.4, 4.7, 4.6, 5.4 or 5.5 of
\cite{BurnessGuest2013}, as appropriate: Propositions~4.4 and~5.4 in (i), Proposition~4.7 in (ii), and Propositions~4.6 and~5.5 in (iii). In the stated ranges their proofs give $\Pr_s(\gen{b,x^s}\ne X_1)<\tfrac12$ for each prime-order $b\in S$, for these particular representatives.
Set $k=x^e\in\operatorname{PGL}_n(q)$. The norm representative in (i)
has a two-dimensional non-trivial unipotent block and an $(n-2)$-dimensional
irreducible torus block over the smaller field in the linear or unitary construction.
In (ii)--(iii) it has a one-dimensional block and an irreducible torus
block of dimension $n-1$. In (i) the eigenvalue on the non-trivial unipotent block is the unique repeated eigenvalue: the other eigenvalues are distinct and none is one before projective scaling, by the irreducibility over the smaller linear or unitary field in the cited constructions. Since $x$ commutes with its power $k$, Lemma~\ref{lem:linear-distinguished-block} gives the required decomposition $V=U\oplus W$ over $\mathbb F_q$, with $\dim U=2$, and the normalization of the relative scalars by $x$.

In (ii)--(iii) use the correspondence of \cite[Theorem~2.14 and Corollary~2.15]{BurnessGuest2013} for the algebraic subgroup which is the image of $\operatorname{GL}_1\times\operatorname{GL}_{n-1}$. This subgroup is connected and is preserved by the Frobenius map in the cited construction. Its correspondence agrees with the ambient correspondence, so a preimage in its semilinear extension is ambient-conjugate to $x$. Transporting the decomposition by that conjugation gives $V=U\oplus W$ over $\mathbb F_q$ with $\dim U=1$, the stated eigenvalues of $k$ up to a common scalar, and normalization of the subgroup preserving both summands. In the graph--field case inverse transpose on the two blocks preserves the relative scalars as well.

Let~$H$ be the cyclic subgroup of $\operatorname{PGL}_n(q)$ consisting of
$[t I_U,I_W]$, with~$t\in\mathbb F_q^*$. Then~$|H|=q-1$, $[H,k]=1$ and
$x$ normalizes $H$. Its image in $D_0$ is all of $D_0$, since the
exponent $\dim U$ of the determinant is coprime to $(n,q-1)$ in all the
stated cases. Let~$H_D$ be the Hall $\pi(|D|)$-subgroup of the inverse
image of $D$ in $H$; for~$D=\{1\}$ take $H_D=\{1\}$. Then~$H_D$ maps onto $D$,
is normalized by~$x$, and has no prime divisor outside $\pi(|D|)$.
Apply Lemma~\ref{lem:abelian-enlargement} with~$G=X$, $N=X\cap\operatorname{PGL}_n(q)$ and the subgroup $H_D$ in place of its $L$. It gives $R=\gen{x,H_D}$, $RS=X$ and $K=R\cap S=L\cap S$, where~$L=\gen{k,H_D}$ is abelian and generated by two cyclic groups.
Moreover, $\gen{b,x^s}=X_1$ implies $\gen{b,R^s}=X$, since the latter
subgroup contains $S$ and maps onto $X/S$.

It remains to bound the subgroups of prime order of $K$ (we may count subgroups of prime order
of $L$ that lie in $S$). Fix a maximal subgroup $M<S$. By
\cite[Theorem~1]{LiebeckSaxl1991}, every prime-order element of $S$
has fixed-point ratio at most $4/(3q)$ on $S/M$ in the present ranges.

In (i) put~$a=n-2$, $p=\operatorname{char}\mathbb F_q$, and
$\epsilon=1$ in the field case or $\epsilon=-1$ in the graph--field case.
Here $a$ is odd. The semisimple part of the norm on the large block
has eigenvalues $\lambda^{(\epsilon q_0)^j}$ ($0\leq j<a$), with
$\lambda$ of order dividing $q_0^a-\epsilon^a$; the small block is
unipotent. In particular the order of $k$ divides $p(q_0^a-\epsilon^a)$.
Call a prime divisor of $|L|$ low if it is $p$ or divides $q_0-\epsilon$,
or if it occurs only in $H_D$ and not in $\gen{k}$. All low primes other
than $p$ divide $q-1$ (in the graph--field case $e$ is even).
There is at most one subgroup of order $r$ for each low prime $r$. To check the only possible
overlap, let~$r\mid |H_D|$ and $r\mid q_0-\epsilon$. Then~$r\mid n$, so
$r$ is odd and $r\nmid a$. The lifting-the-exponent identity gives $v_r(q_0^a-\epsilon^a)=v_r(q_0-\epsilon).$
Thus the entire $r$-part of the norm is scalar on the large block, and
projectively belongs to $H$. The $r$-part of $L$ is cyclic. The low
contribution is consequently at most
$L_1=\frac{4(1+\omega(q-1))}{3q}.$

For every other prime $r$, put $d_r=\operatorname{ord}_r(\epsilon q_0)$.
Then~$d_r\mid a$ and $d_r\geq3$. The $r$-primary subgroup of $\gen{k}$
intersects $H$ trivially: a non-trivial intersection would contain its
unique subgroup of order $r$, whereas the corresponding eigenvalues on
$W$ are not all equal. Thus the $r$-part of $L$ is a direct product of
at most two cyclic groups. If~$r\mid |H_D|$, its subgroup of order $r$ in $H$ contributes
at most $4/(3q)$ and has already been counted by~$L_1$, which allows
one such subgroup for each prime divisor of $q-1$. The other subgroups of order $r$ have
non-trivial norm component and there are at most $r$ of them. If
$r\nmid |H_D|$, there is just one such subgroup. In either case, on $W$ each
eigenvalue has multiplicity $a/d_r\leq a/3$. When $r\mid |H_D|$, the
scalar on $U$ can add at most two to this multiplicity; but in this case
$r\mid n$ and $d_r\mid(r-1,a)$. For~$n\in\{5,7,9,11,13\}$ the latter
common divisor is one for every prime $r\mid n$, so no overlap occurs.
For~$n\geq15$ we have $\lfloor a/3\rfloor+2\leq\lfloor a/2\rfloor$.
Consequently every subgroup of prime order with non-trivial norm component at one of these
other primes has a semisimple generator whose largest algebraic
eigenspace has dimension at most $h=\max(2,\lfloor(n-2)/2\rfloor)$.

For such a generator $z\in S$ we have $\fpr(z,S/M)\leq q^{1-n/2}.$
For non-subspace subgroups this follows from \eqref{eq:linear-nonsubspace}, since $q^{3-n-2/n}\leq q^{1-n/2}$. For a subspace action, the annihilator bijection above allows us to take $j\leq n/2$. For~$j=1$,
the sum over rational eigenspaces of dimensions $c_i\leq h$ is at most
$n(q^h-1)/(h(q^n-1))<4q^{h-n}\leq q^{1-n/2}$.
For~$j\geq2$, \eqref{eq:linear-invariant-count} gives the bound $\binom nj(q/(q-1))^j q^{-j(n-j-h+1)} \leq 2^n(q/(q-1))^{n/2}q^{1-n} \leq q^{1-n/2}.$
The middle inequality uses $j(n-j-h+1)\geq n-1$ at both endpoints of
$2\leq j\leq\lfloor n/2\rfloor$ and concavity. The last uses $q\geq8$.
This establishes the bound for all maximal subgroups.

There are at most $a\log_2 q_0+\mathbf{1}_{\epsilon=-1}$ other primes.
For~$n\leq13$ each gives at most one subgroup of prime order with non-trivial norm component.
For~$n\geq15$ each gives at most $n+1$, since an overlap requires $r\mid n$.
In both ranges their contribution is at most $L_2=(3\log_2 q_0+\mathbf{1}_{\epsilon=-1})q^{-3/2}.$
Indeed $(n-2)q^{(5-n)/2}$ and $q^{(5-n)/2}$ decrease from $n=5$;
for~$n\geq15$ we also have $(n+1)(n-2)q^{(5-n)/2}\leq3$ and
$(n+1)q^{(5-n)/2}\leq1$, as is seen at $n=15$, $q=8$, and by
monotonicity in both parameters.
For~$q=8$ (field only) this gives $L_1+L_2\leq1/3+3/8^{3/2}<1/2$.
For~$q=9$ the field case gives $L_1+L_2<13/27<1/2$. In the graph--field
case $q_0=3$, $D_0=\{1\}$ because $n$ is odd, and if~$n=5$ the only
non-low prime is $7$ since $3^3+1=28$; its contribution is at most $1/27$.
For~$n\geq7$ the contribution is at most
$(5\log_2 3+1)/9^{5/2}<11/243$. Thus the joint avoidance bound is also
less than $1/2$ at $q=9$. For~$q=16$ use $\omega(15)=2$, $q_0\leq4$,
which gives $L_1+L_2\leq1/4+7/64<1/2$.
For the remaining prime powers $q\geq25$, using $q_0\leq\sqrt q$ gives $L_1+L_2\leq\frac{4(1+\log_2 q)}{3q} +\frac{(3/2)\log_2 q+1}{q^{3/2}}<\tfrac12.$
Both terms decrease for~$q\geq25$, and at $25$ their sum is less than
$24/75+(17/2)/125<1/2$.

In (ii), $|k|$ divides $q_0^2-1$ and $H_D$ is a $3$-group.
Since $L$ is generated by two cyclic groups, the $3$-part contains at most
four subgroups of order three, and all other Sylow subgroups are cyclic. The total
number of subgroups of prime order is at most $\omega(q_0^2-1)+4<\log_2 q+4$.
Thus the avoidance bound is less than $4(\log_2 q+4)/(3q)<1/2$ for
$q\geq64$, by monotonicity.

In (iii), $|k|$ divides $q_0^3-\epsilon$ and $H_D$ is a $2$-group.
For odd $q_0$ the identity
$v_2(q_0^3-\epsilon)=v_2(q_0-\epsilon)$ shows that the norm's $2$-part
is scalar on the irreducible block (the scalar group of the linear or
unitary block has precisely that $2$-part). For even $q_0$ there is no
$2$-part. Thus the $2$-part of $L$ is cyclic, and the total number
of subgroups of prime order is at most $\omega(q_0^3-\epsilon)+1$.
At $q=16$, $q_0\in\{2,4\}$ and the integers $q_0^3-\epsilon$ are
$7,9,63,65$, so this is at most three subgroups of prime order. In the field case $q\geq25$
otherwise, and $4((3/2)\log_2 q+1)/(3q)<1/2$ at $25$ and thereafter.
In the graph--field case the remaining parameters have $q\geq32$
(the excluded $25$ is not used), and
$4((3/2)\log_2 q+2)/(3q)<1/2$ at $32$ and thereafter.
These estimates follow from $q_0\leq\sqrt q$ and monotonicity.

We have therefore bounded the sum of fixed-point ratios for the
subgroups of prime order of $K$ by a number strictly less than $1/2$ in every
stated case. For~$\{1\}\ne B\leq J<S$, choose a prime-order element $b\in B$
and a maximal subgroup $M$ containing $J$. The avoidance event for~$K$
and the generation event for~$x$ have total bad probability less than
one, giving $s\in S$ with~$K^s\cap J=\{1\}$ and $\gen{b,R^s}=X$.
Taking $E=R^s$ proves the assertion.
\end{proof}

For the intersection estimate it will be useful to distinguish elements with bounded eigenspace dimensions from those acting irreducibly on a large summand.

\begin{lemma}
\label{rev:lem:linear-even-block-avoidance}
Let~$S=\PSL_n(q)$, $n\ge6$, $q\ge4$, and let~$M<S$ be maximal.
\begin{enumerate}[label=\textup{(\roman*)}]
\item If a semisimple prime-order element $z\in S$ has largest algebraic
 eigenspace of dimension at most $n-2$, then
 $\fpr(z,S/M)<2/q^2$.
\item If~$z$ is semisimple of prime order and its largest algebraic eigenspace has
 dimension at most $n/2+1$, and $nq^{1-n/4}/(q-1)\le1$, then $\fpr(z,S/M)\le \frac{nq}{q-1}q^{-n/4}.$
\end{enumerate}
\end{lemma}
\begin{proof}
For a non-subspace action, \eqref{eq:linear-nonsubspace} gives the strict bound $q^{3-n}$.
Otherwise $M$ stabilizes a subspace; by the annihilator bijection above we may assume its dimension $j$ is at most $n/2$. In (i), when $j=1$ the number of
fixed lines is the sum of the numbers of lines in the rational
eigenspaces. If the non-zero eigenspace dimensions are $a_i$, then $a_i\le n-2$ and $\sum_i a_i\le n$. For integers $1\le b\le a<n-2$ we have $(q^{a+1}-1)+(q^{b-1}-1)-(q^a-1)-(q^b-1)=(q-1)(q^a-q^{b-1})\ge0$. Moving dimensions from the smaller summands to the largest one therefore cannot decrease the sum of the numbers $q^{a_i}-1$. Repeating, and increasing the total to $n$ if necessary, bounds the sum by $q^{n-2}+q^2-2$. Division by $q^n-1$ gives $(q^{n-2}+q^2-2)/(q^n-1)<2/q^2$ in the stated range.
For~$j\ge2$, \cite[Theorem~2.7]{BurnessGuest2013} gives $\fpr(z,S/M)<2q^{-j}\le2q^{-2}$.

For (ii), when $j\ge n/4$ we have $j\ge2$, and the same theorem gives $\fpr(z,S/M)<2q^{-j}\le2q^{-n/4}$.
When $j<n/4$, let~$h\le n/2+1$ be the maximum eigenspace dimension.
Since $\binom nj\le n^j$, \eqref{eq:linear-invariant-count} bounds the fixed-point ratio by
$$
\left(\frac{nq}{q-1}\right)^j q^{-j(n-j-h+1)}
 \le\left(\frac{nq}{q-1}q^{-n/4}\right)^j.
$$
The base is at most one by hypothesis. This proves (ii), since
$nq/(q-1)>2$ and $q^{3-n}\le q^{-n/4}$ for~$n\ge6$.
\end{proof}

We next apply the eigenspace estimates to even-dimensional linear groups whose field and graph images generate a cyclic group.

\begin{proposition}
\label{rev:prop:linear-even-field-kernel}
Let~$S=\PSL_n(q)$, $n\ge6$ even, $q=Q^e\ge8$, $e>1$, and
$S<X\le\Aut(S)$. Let $D=(X/S)\cap\operatorname{Outdiag}(S)$.
Assume that the image modulo the diagonal subgroup is cyclic, generated
by the standard $Q$-power field direction, or by its product with the
graph direction with~$e$ even. Then~$(S,X)$ satisfies the
normalizer--complement condition, with arbitrary $D$ and without an
assumption on splitting.
\end{proposition}
\begin{proof}
Choose $x$ in a coset of $X/S$ over this generator, using the original
representative in Proposition~4.4 or Proposition~5.4 of
\cite{BurnessGuest2013}, respectively, and put~$X_1=S\gen{x}$.
We use the elements whose norms act as a transvection on a two-dimensional summand, not the alternative elements for $q=4$.
Their proofs give $\Pr_s(\gen{b,x^s}\ne X_1)<1/2$ for every
prime-order $b\in S$. Write $a=n-2$, $p=\operatorname{char}\mathbb F_q$,
and $\epsilon=1$ or $-1$ in the two cases. The norm $k=x^e$ has,
up to projective conjugacy, a two-dimensional invariant subspace $U$ on which the action is non-trivial and unipotent with
semisimple eigenvalue $1$, and a regular semisimple block $W$ of size
$a$, with eigenvalues a single orbit under $t\mapsto t^{\epsilon Q}$.
Its order on $W$ divides $Q^a-1$ (since $a$ is even).
The unitary case is understood over the algebraic closure, so the
orbit need not be irreducible over $\mathbb F_q$.

In the cited construction the eigenvalue one on the small block is the only repeated eigenvalue. The others form an orbit of length $a>1$, so none is one. As $x$ commutes with $k$, Lemma~\ref{lem:linear-distinguished-block} gives the decomposition over $\mathbb F_q$ and shows that $x$ normalizes both the relative scalars and the projective image $T_W$ of the centralizer on $W$ extended by the identity on $U$. Normalize the matrix representative of $k$ by its distinguished eigenvalue, so that its restriction to $U$ is unipotent. The number of cyclic factors of $T_W$ is $g=(a,e)$: the $q$-power map acts on the orbit of length $a$ as the $e$-th power of $t\mapsto t^{\epsilon Q}$, also when $\epsilon=-1$ because $e$ is even. Each cycle gives one irreducible factor over $\mathbb F_q$. By the lemma, the determinant map on the lifted centralizer is onto $\mathbb F_q^*$ and $[k,T_W]=1$.
Let $H=\{[tI_U,I_W]:t\in\mathbb F_q^*\}$. This cyclic group is normalized by $x$ and centralizes $k$. Its determinant image contains
the odd part of the diagonal quotient, since its determinant is $t^2$.

Write $D=D_2\times D_{2'}$. In $H$ take the Hall
$\pi(|D_{2'}|)$-subgroup of the inverse image of $D_{2'}$, denoted by
$H_o$, with~$H_o=\{1\}$ if~$D_{2'}=\{1\}$. In the Sylow $2$-subgroup of $T_W$
take the inverse image of $D_2$, denoted by~$T_2$ (take $T_2=\{1\}$ if
$q$ is even). Both groups are normalized by~$x$ because $D$ is normal
in $X/S$ and its primary factors are characteristic. They map onto
$D_{2'}$ and $D_2$. Put $R=\gen{x,H_o,T_2}, L=\gen{k,H_o,T_2}, K=R\cap S=L\cap S.$
Here $L$ is abelian, and the last equality follows by projection to
the cyclic field--graph direction of order $e$. The subgroup $R$ maps
onto $X/S$. The $p$-part of the norm is a transvection, so belongs to
$S$ and $K\ne\{1\}$. Generation by~$b$ and $x^s$ in $X_1$ implies
generation by~$b$ and $R^s$ in $X$.

Fix $M<S$ maximal. We bound the sum of fixed-point ratios of the
subgroups of prime order of $K$. Write $\omega_o(t)$ for the number of distinct
odd prime divisors of $t$. If~$p$ is odd, the $2$-part of $k$ lies in
$T_W$, so the $2$-part of $L$ has rank at most $g$. If~$p=2$, there is
just one subgroup of order two, generated by the transvection. For an odd prime dividing
$Q-\epsilon$ that also divides $|H_o|$, the prime divides $n$ but not
$a=n-2$. Lifting the exponent gives
$v_r(Q^a-1)=v_r(Q-\epsilon)$; consequently the norm's $r$-part is
scalar on $W$ and belongs projectively to $H$. There is just one such
subgroup, even after adjoining $H_o$. Thus the subgroup generated by the transvection, the
other subgroups of the specified prime orders (those dividing $Q-\epsilon$, or
arising solely from $H_o$), and all the subgroups of order two have total
contribution at most
$$
L_0=\frac4{3q}\big(1+\omega_o(q-1)+I\big),\qquad
 I=\begin{cases}2^g-1,&p\ne2,\\0,&p=2.\end{cases}
$$
The bound includes a subgroup of order $r$ in $H_o$ at any remaining prime dividing
$|H_o|$; counting extra subgroups only increases the bound. Here we use
Liebeck--Saxl's bound \cite[Theorem~1]{LiebeckSaxl1991} in this range.

For each remaining odd prime $r\mid Q^a-1$, with~$r\nmid Q-\epsilon$,
there is one subgroup of prime order with non-trivial norm component, or at most $r$ subgroups of order $r$ with non-trivial norm
component if~$r\mid |H_o|$. Indeed the corresponding $r$-part of
$\gen{k}$ intersects $H$ trivially, since its order-$r$ subgroup is
not scalar on $W$; the two cyclic $r$-groups give at most $r+1$ subgroups of order $r$,
one of which lies in $H$. The normalized generators of these
subgroups are semisimple. On $W$ their eigenvalue multiplicities are at
most $a/2$, because $\operatorname{ord}_r(\epsilon Q)\ge2$; a relative
scalar on $U$ adds at most two to the maximum. Hence their largest
algebraic eigenspace has dimension at most $n/2+1\le n-2$.
The number of these subgroups is at most
$$
(n-2)\log_3 Q+\sum_{\substack{r\mid |D|\\r\text{ odd prime}}}(r-1)
 \le (n-2)\log_3 Q+n.
$$
The last inequality follows from $\sum_{r\mid m}(r-1)\le m$ for
$m\ge1$ and $|D|\le n$. Call the contribution of these subgroups $L_1$.
By Lemma~\ref{rev:lem:linear-even-block-avoidance}, $L_1\le \big((n-2)\log_3 Q+n\big) \min\left(\frac2{q^2},\frac{nq}{q-1}q^{-n/4}\right),$
where the second alternative is used only when its base is at most one.
In particular for~$n\ge8$ and $q\ge16$ it is available and gives $L_1\le H(n,q,Q):=n^2(1+\log_3 Q)\frac{q}{q-1}q^{-n/4}.$
We give the parameter checks explicitly.

For~$q\ge64$, $n\ge8$, the bound with~$\log_3 Q\le\tfrac12\log_3 q$
decreases in both $q$ and $n$ on this range (differentiate the
logarithms, or compare successive even $n$). At $(n,q)=(8,64)$ it is
less than $3/63$. If~$p$ is odd, $2^g/q\le 2^e/q\le16/81$: for
$Q=3$ we have $e\ge4$, and for~$Q\ge5$ use $(2/5)^2$. If~$p=2$ there
is no $I$ term. In either case $L_0+L_1<\frac43\left(\frac{16}{81}+\frac5{64}\right)+\frac3{63}<\frac12,$
using $(1+\log_3 q)/q\le(1+\log_3 64)/64<5/64$.
For~$n=6$ and $q\ge64$ count all subgroups of prime order directly. The odd norm primes
number at most $4\log_3 Q$, and adjoining $H_o$ can add at most three
subgroups of order three (only the odd prime $3$ can divide $D$). The transvection adds
one subgroup of order $p$. Thus for~$p$ odd the total is at most $2^e+2\log_3 q+3$;
for~$p=2$ it is at most $2\log_3 q+4$. By the uniform fixed-point-ratio
bound, the first case has sum less than
$\frac43(16/81+11/64)<1/2$, and the second is smaller than $1/2$.

For~$16\le q<64$ the possible fields are $16,25,27,32,49$.
At $q=16$, $L_0\le1/4$. For~$6\le n\le10$ use the first alternative
for~$L_1$ with~$\log_3 Q\le\log_3 4<4/3$; for~$n\ge12$ use
$H(12,16,4)<1/10$ and monotonicity in $n$.
At $q=25$, $Q=5$, $L_0\le4/15$. For~$n\ge10$ use
$H(10,25,5)<1/12$ (the weak inequality $\le1/12$ would suffice).
For~$n=8$ the odd part of $D$ is trivial, giving
$L_1\le6\log_3(5)\cdot(8\cdot25/24)25^{-2}<3/25$.
For~$n=6$, $Q^4-1=624$ has two odd prime divisors, giving at most
$3+1+2+3=9$ lines in all and sum at most $12/25$.
At $q=27$, $Q=3$, $e=3$. If~$n=6$, $g=1$ and $D_{2'}=\{1\}$, and
$Q^4-1=80$ gives at most three subgroups of prime order. If~$n=8$, $D_{2'}=\{1\}$ and
$Q^6-1=728=2^3\cdot7\cdot13$, so there are at most ten lines and sum
at most $40/81$. For~$n\ge10$ with~$g=1$ use $L_0\le4/27$ and
$H(10,27,3)<1/16$; if~$g=3$ and $n\ge10$, then~$n\ge14$ and
$L_0\le4/9$, $H(14,27,3)<1/100$.
At $q=32$, $Q=2$, $L_0\le1/12$ and for~$n\ge8$ use
$H(8,32,2)<1/8$. For~$n=6$, $D=\{1\}$ and $Q^4-1=15$, giving at most
three subgroups of prime order. At $q=49$, $Q=7$, $L_0\le20/147$ and for~$n\ge8$ use
$H(8,49,7)<1/10$. For~$n=6$, $Q^4-1=2400$ has two odd prime divisors,
giving at most nine lines. All these estimates give sum less than $1/2$.

For~$q=8$ we have $Q=2$ and $e=3$ (the pure field case). If~$D=\{1\}$
there is just one subgroup of order $p$ generated by the transvection, of contribution at
most $1/6$. The high lines number at most $(n-2)\log_3 2$. For
$n\le14$ use $2/64$ for each, giving at most $1/4$ in total for the
high lines; for~$n\ge16$ the second alternative is available, and
its product with~$(n-2)\log_3 2$ is decreasing and less than $1/6$
at $n=16$. Otherwise $14\mid n$, $D$ has order seven, and $L_0\le1/3$.
In the bound for~$L_1$ use $(n-2)\log_3 2+7$ instead of
$(n-2)\log_3 Q+n$. Using $\log_3 2<2/3$, the second alternative is
maximal at $n=14$ and less than $15\cdot16\cdot8^{-7/2}<1/6$.
At $q=9$ we have $Q=3$, $e=2$, and $D_{2'}=\{1\}$. Here $g=2$ and each
of the at most three subgroups of order two lies in $T_W$, whose two field
factors have dimension $(n-2)/2\ge2$; the involutions have largest
eigenspace at most $n-2$, since they are the identity on the
two-dimensional summand. Thus use $2/81$ for each instead of $4/27$.
The transvection contributes at most $4/27$, and the remaining odd
norm primes number at most $n-2$. If~$6\le n\le12$ their contribution
is at most $20/81$; for~$n\ge14$ the second alternative gives at
most $189/2187$, attained as an upper bound at $n=14$.
Both sums are less than $1/2$.

Thus in all cases the avoidance sum is less than $1/2$. Combining
with the original generation bound and the union bound gives the
required conjugate of $R$.
\end{proof}

When the intersection of the supplement with the simple linear group is cyclic, a uniform bound avoids treating its prime divisors separately in each extension.

\begin{lemma}
\label{rev:lem:linear-cyclic-avoidance}
Let~$S=\PSL_n(q)$, where either $n\ge5$ and $q\ge4$, or $n\in\{3,4\}$ and $q\ge8$. If~$K\le S$ is cyclic and $M<S$ is maximal, then $\Pr_{s\in S}(K^s\cap M\ne\{1\})\le\tfrac12.$
For~$n\ge5$ the inequality is strict. No bound on the dimension in terms of the field is needed.
\end{lemma}
\begin{proof}
Write $p=\operatorname{char}\mathbb F_q$. There is one subgroup of order $r$ in $K$ for each prime $r\mid |K|$; let~$z_r$ be a generator. The event in question is the union of the events $z_r^s\in M$. We first treat $n\ge5$.

For non-subspace actions, \eqref{eq:linear-nonsubspace} gives $\fpr(z_r,S/M)<q^{3-n}$. By Subsection~\ref{subsec:matrix-orders}, the prime-to-$p$ part of the order of a linear lift of a generator of $K$ is less than $q^n$. Thus $\omega(|K|)<1+n\log_2q$, with~$\log_3q$ instead of $\log_2q$ when $p=2$. For~$q=4$, $n=5$, there are at most seven primes, so the sum of the fixed-point ratios is less than $7/16$; for~$q=4$, $n\ge6$ use $(1+4n/3)4^{3-n}\le9/64$. For~$q=5$, $n=5$, there are at most twelve primes, giving a sum less than $12/25$. For~$q\ge5$, $n\ge6$, or $q\ge7$, $n\ge5$, the bound $(1+n\log_2q)q^{3-n}$ decreases with both parameters and is less than $1/2$ at the respective endpoints $(n,q)=(6,5),(5,7)$.

For subspace actions we can use the annihilator bijection above to take $j\le n/2$. Separate the primes dividing $p(q-1)$, of which there are at most $1+\omega(q-1)$, from the remaining primes. For a remaining prime $r$, put $d_r=\operatorname{ord}_r(q)\ge2$. The element $z_r$ has a linear lift of order $r$, since $r$ does not divide the scalar group order. Its non-trivial irreducible constituents have degree $d_r$. An invariant $j$-space with~$j<d_r$ therefore lies in the fixed space, which has codimension at least $d_r$. Its fixed-point ratio is at most $\gbinom{n-d_r}{j}_q/\gbinom{n}{j}_q\le q^{-jd_r},$
with numerator zero if~$j>n-d_r$. If~$j\ge d_r$, Theorem~2.7 of \cite{BurnessGuest2013} gives $\fpr(z_r,S/M)<2q^{-j}\le2q^{-d_r}$. For~$j=1$ the first bound always applies. For each integer $d\ge2$ the distinct primes of multiplicative order $d$ divide $q^d-1$ and are odd, so there are at most $d\log_3q$ of them. Consequently, setting
$$
H_q=\sum_{\substack{r\mid |K|\\ r\nmid p(q-1)}}q^{-d_r},\qquad
 H_q\le (\log_3q)\sum_{d\ge2}d q^{-d}
       =(\log_3q)\frac{2q-1}{q(q-1)^2},
$$
the remaining-prime contribution is at most $H_q$ for lines, and at most $2H_q$ otherwise. By the same Theorem~2.7 the low-prime contribution is at most $(1+\omega(q-1))(q^{-1}+q^{1-n})$ for lines, and at most $(1+\omega(q-1))2q^{-2}$ otherwise.

For~$q\in\{8,9,11,13\}$ the low-prime contribution in either case is at most $3(1/11+1/11^4)$ (at $q=8,9$ use $\omega(q-1)=1$). The quantity $H_q$ decreases in $q$ in the displayed bound, term by term, and is less than $30/392$ on this range. Their sum with~$2H_q$ is less than $1/2$. For~$q\ge16$ the sum is at most $5(1/16+1/16^4)+\frac{6\cdot31}{16\cdot15^2}<\tfrac12,$
by replacing $\omega(q-1)$ with~$\log_2 q$, noting that $(1+\log_2 q)(q^{-1}+q^{-4})$ decreases for~$q\ge16$, and using $\log_3 16<3$ in the decreasing bound for~$H_q$.
For~$q=5$, exactly one prime of degree two is possible, namely $3$; for~$q=7$ none is possible. Hence, respectively, $H_5<\frac1{25}+\frac32\frac{13}{25\cdot16}, H_7<2\frac{19}{49\cdot36}.$
Using these bounds, the line sums are less than $2(1/5+1/5^4)+H_5<1/2$ and $3(1/7+1/7^4)+H_7<1/2$; the sums for~$j\ge2$ are also less than $1/2$, using $4/25+2H_5$ and $6/49+2H_7$.

It remains to consider $q=4$. The primes of degrees two, three and four are respectively $5,7,17$. Using $\log_3 4<4/3$, we get $H_4<H_*:=\frac1{16}+\frac1{64}+\frac1{256}+\frac{4}{3}\frac1{144}.$
Here the tail formula is $\sum_{d\ge5}d4^{-d}=1/144$. For~$j\ge2$ the sum is at most $1/4+2H_*<1/2$. For lines the only low primes are $2,3$. If one is absent the sum is less than $1/4+1/256+H_*<1/2$. Suppose both occur, and let~$u=z_2$, $v=z_3$. A linear lift of $u$ is a unipotent involution. If its fixed space has codimension at least two, use $\fpr(u)\le1/16$ and $\fpr(v)<1/4+1/256$. If~$v$ has no rational eigenspace of dimension $n-1$, its fixed-line ratio is at most $(4^{n-2}+4^2-2)/(4^n-1)<1/8$: the bound follows by maximizing the sum of $4^a-1$ over rational eigenspace dimensions with sum at most $n$ and each at most $n-2$. In either case adding $H_*$ still gives less than $1/2$.

In the remaining case $v$ is represented by a semisimple matrix with distinct eigenspaces $W,L$ of dimensions $n-1,1$, and $u$ is a transvection. All the elements of $K$ preserve $W,L$ because they commute projectively with~$v$ and its large eigenspace is unique. The unipotent lift of $u$ is trivial on $L$, and its fixed hyperplane $U$ is distinct from $W$, with~$\dim(U\cap W)=n-2$. Thus the union of the sets of lines fixed by~$u,v$ is the set of lines in $U$ or $W$, whose proportion is $\frac{2(4^{n-1}-1)-(4^{n-2}-1)}{4^n-1}<\frac7{16}.$
For a remaining prime $r$, its order-$r$ lift is trivial on $L$ (since $r\nmid3$), and its fixed space in $W$ has dimension at most $n-1-d_r$. Every line outside $W$ has a unique representative $\ell+w$, where~$\ell$ is a fixed non-zero vector in $L$ and $w\in W$. Such a line is fixed by~$z_r$ only if~$w$ is fixed by its lift. To be outside $U$ as well requires $w\notin U\cap W$. The number of these vectors is at most $(1-1/4)4^{n-1-d_r}$, whether or not the fixed space in $W$ lies in $U\cap W$. Dividing by the number $(4^n-1)/3$ of lines, the additional contribution is at most $(9/16)4^{-d_r}/(1-4^{-n})$. Therefore the actual union has proportion strictly less than $\frac7{16}+\frac{9/16}{1-4^{-5}}H_*<\tfrac12.$
This last case estimates the union itself rather than the uncorrected sum. All assertions for~$n\ge5$ follow.

Now take $n=3,4$ and $q\ge8$. By Liebeck--Saxl's bound \cite[Theorem~1]{LiebeckSaxl1991}, it suffices to show $\omega(|K|)\le\lfloor3q/8\rfloor$. For~$q\ge25$ put~$m=\lfloor3q/8\rfloor\ge9$. If~$\omega(|K|)\ge m+1$, at least $m$ distinct primes divide the prime-to-$p$ part of a linear lift of its generator, giving $(m+1)!<q^n\le q^4$. But $(m+1)!>(8(m+1)/3)^4>q^4$: the first inequality holds at $m=9$ and is preserved on increasing $m$, since $m+2>((m+2)/(m+1))^4$. This is a contradiction.
For~$8\le q<25$ an irreducible semisimple generator in dimension $n$ has order dividing $N_n=(q^n-1)/((q-1)(n,q-1))$ in $S$. A semisimple part with an orbit of degree three and a remaining line in dimension four has order dividing $q^3-1$ and no non-trivial commuting unipotent part. In all other cases, the orbit degrees are at most two and the semisimple order divides $q^2-1$, with at most one additional prime from the unipotent part. The following table lists the four upper bounds; each entry is at most $\lfloor3q/8\rfloor$.
$$
\begin{array}{c|c|cccc}
q&\lfloor3q/8\rfloor&\omega(N_3)&\omega(N_4)&\omega(q^3-1)&1+\omega(q^2-1)\\\hline
8&3&1&3&2&3\\9&3&2&2&3&3\\11&4&2&3&4&4\\13&4&1&3&3&4\\
16&6&2&2&4&4\\17&6&1&3&2&3\\19&7&1&3&3&4\\23&8&2&4&4&4
\end{array}
$$
The sum of fixed-point ratios is consequently at most $1/2$. This proves the lemma.
\end{proof}

In odd linear dimension the cyclic-quotient case follows from the generation representatives and the cyclic intersection estimate.

\begin{proposition}
\label{rev:prop:linear-all-cyclic}
Let~$S=\PSL_n(q)$ with either $n\ge5$ odd and $q\ge4$, or $n=3$ and $q\ge8$, and let~$S<X\le\Aut(S)$. Suppose that $X/S$ is cyclic. If $\{1\}\ne B\le J<S$ and $X=SN_X(J)$, then there exists $E\le X$ such that $E\cap J=\{1\}$ and $\gen{B,E}=X$.
\end{proposition}
\begin{proof}
By \cite[Theorem~3]{BurnessGuest2013} (the exceptional parameters and the omitted even-dimensional graph--field cases described in \cite[Remark~6.2.8]{HarperMonograph2021} do not occur here), choose $x\in X$ with~$S\gen{x}=X$ and $\Pr_s(\gen{b,x^s}\ne X)<1/2$ for every $1\ne b\in S$. The $X$-class of $x$ is its $S$-class, since $X=S\gen{x}$. Put~$a=|X:S|$ and $R=\gen{x}$. Then~$RS=X$ and $K=R\cap S=\gen{x^a}$ is cyclic, possibly trivial. Given $\{1\}\ne B\le J<S$, take a prime-order element $b\in B$ and a maximal subgroup $M<S$ containing $J$. By Lemma~\ref{rev:lem:linear-cyclic-avoidance} the probability of non-trivial intersection is at most $1/2$, while the generation-failure probability is strictly less than $1/2$. Taking a conjugate outside the union of these two exceptional sets gives the required subgroup. No restriction on the field degree or the choice of diagonal or graph coset is used.
\end{proof}

To include non-cyclic outer images, we construct multiplication groups normalized by commuting lifts of the field and graph directions.

\begin{proposition}
\label{rev:prop:linear-compatible-full-tori}
Let~$S=\PSL_n(q)$, with either $n\ge5$, or $n\in\{3,4\}$ and $q\ge8$, and let~$S<X\le\Aut(S)$. Write $q=p^f$, where $p$ is prime, and let~$e$ be the order of the image of $X/S$ under the homomorphism $\rho_F:\Out(S)\to C_f$ defined above (the field component). For all $\{1\}\ne B\le J<S$ with $X=SN_X(J)$ there exists $E\le X$ such that $E\cap J=\{1\}$ and $\gen{B,E}=X$, in each of the following situations:
\begin{enumerate}[label=\textup{(\roman*)}]
\item $(n,e)=1$;
\item $n=6$, $q\ge4$ and $(5,e)=1$;
\item $n\ge8$, $n\ne11$, and $(ac,e)=1$, where~$a+c=n$ and
$$
a=\begin{cases}(n+1)/2& n\text{ odd},\\ n/2+2& n\equiv2\pmod4,\\ n/2+1& n\equiv0\pmod4.\end{cases}
$$
\end{enumerate}
There is no assumption on the diagonal image, on splitting, or on cyclicity of $X/S$. In particular, if~$e$ is a prime power (or $1$), all $n\ge8$ with~$n\ne11$ are covered; for~$n=6$ this also holds.
\end{proposition}
\begin{proof}
If (i) holds we use that case, even if another condition also holds. In (i) use the multiplication group on a single summand of dimension $n$; in (ii) use blocks of degrees $5,1$; in (iii) use blocks of degrees $a,c$. Write $T$ for the image of the product of the multiplication groups in $\operatorname{PGL}_n(q)$. The one-block case is cyclic. In the cases with two summands we have $(a,c)=1$ (including $a=5,c=1$), and the quotient of $C_{q^a-1}\times C_{q^c-1}$ by the diagonal scalars of order $q-1$ is cyclic: at every prime, the smaller primary cyclic factor has the same order as the scalar primary subgroup, which projects isomorphically to that factor. In all cases the determinant map $T\to\operatorname{PGL}_n(q)/S$ is onto, by surjectivity of the finite-field norms.

Write $q=p^f$, $Q=p^{f/e}$. Each block degree $b$ is coprime to $e$. On that block, modeled by~$\mathbb F_{q^b}$, choose $t_b\equiv f/e\pmod f$ with~$bf\mid e t_b$, as in Lemma~\ref{sa:lem:type-a-field-graph-stability}. The direct sum $F$ of the maps $v\mapsto v^{p^{t_b}}$ is a semilinear map of order $e$, inducing the $Q$-power field map on scalars. For~$e=1$ take $F=1$. The inverse-adjoint automorphism $\gamma$ associated with the orthogonal direct sum of the non-degenerate symmetric trace pairings on these blocks is an involutory graph automorphism. The trace pairing is compatible with~$F$ because every block satisfies $\operatorname{Tr}(v^{p^{t_b}}w^{p^{t_b}})=\operatorname{Tr}(vw)^Q$. Hence $F$ and $\gamma$ commute as automorphisms, and both normalize $T$ ($\gamma$ inverts the multiplication groups). The group $H=\gen{T,F,\gamma}$ has intersection with~$S$ equal to $T\cap S$: in the field--graph quotient the images of $F,\gamma$ generate the direct product $C_e\times C_2$ with the same orders as these commuting lifts. Its image in $\Out(S)$ contains the full diagonal subgroup and all preimages of this field--graph subgroup. This reasoning does not require either lift individually to have trivial diagonal component.

Put~$R=H\cap X$. Then~$RS=X$ and $K=R\cap S=T\cap S$ is cyclic and non-trivial. We show that $K$ contains an element $w$ with~$\Pr_s(\gen{b,w^s}\ne S)<1/2$ for every prime-order $b\in S$. In case (ii) with $q=4$, the order of $K$ is $(4^5-1)/3=341=11\cdot31$. Let $w$ generate $K$. By Tables~8.24--8.25 of \cite{BrayHoltRoneyDougal2013}, the only maximal overgroups of a generator of the kernel are its unique line and hyperplane stabilizers: every non-parabolic entry at $q=4$ lacks at least one of the primes $11,31$ in its order (in particular the unitary subgroup over $2$ lacks $31$, the linear subfield subgroup over $2$ lacks $11$). The projective image of a semisimple matrix with eigenspaces of dimensions five and one cannot lie in $S$, since its determinant ratio is a non-trivial element of $\mathbb F_4^*$ and sixth powers are trivial in that group. Thus a prime-order element of $S$ has fixed-line ratio less than $1/4$: for a unipotent element use at most $4^5-1$ non-zero eigenvectors, and for a semisimple element use at most $4^4+4^2-2$, out of $4^6-1$. The same bound holds on subspaces of codimension one by the annihilator bijection above. The sum of the two fixed-point ratios is strictly less than $1/2$. In the other instances of (ii) we may assume $q\ge7$: when $q=5$, (i) holds because $e=1$. For those instances and for (iii), use the elements acting separately on these two summands in \cite[Propositions~5.25 and~5.23]{BGK2008}, respectively, in their stated parameter ranges. Their projective images lie in $K$, and their generation-failure estimates are less than $1/3$ and $1/4$, respectively. 

For (i), take $w$ to be a generator of $K$, the image in $S$ of the multiplication maps on $\mathbb F_{q^n}$ with determinant one. When $n=3,4$, the claim is \cite[Proposition~5.24]{BGK2008} in the present range. For~$n\ge5$, Bereczky's maximal-overgroup theorem \cite{Bereczky2000} says that every maximal subgroup containing $w$ is of extension-field type, with extension degree a prime divisor $r$ of $n$; there are no exceptions for these parameters. There is at most one such overgroup for each $r$: lift $w$ to a generator $\widehat w$ of the determinant-one Singer torus of order $(q^n-1)/(q-1)$ in $\mathrm{SL}_n(q)$. If an extension-field subgroup contains this generator, then~$\widehat w^r$ centralizes its field of scalars of order $q^r$, since its field-normalizer quotient has order dividing $r$. The element $\widehat w^r$ is irreducible: its order is at least $(q^n-1)/(r(q-1))>q^{n/2}-1$, because $r\le n$ and $(q^{n/2}+1)/(q-1)>n$ for $n\ge5$, $q\ge2$. For $q=2$ this follows from $2^{n/2}>n$ (check $n=5$ and use $\sqrt2>(n+1)/n$); for $q\ge3$ use $q^{n/2-1}\ge3^{n/2-1}>n$, proved in the same way. An element of the multiplication field of degree smaller than $n$ over $\mathbb F_q$ would lie in a proper subfield of degree at most $n/2$. Thus the centralizer algebra of $\widehat w^r$ is the multiplication field of order $q^n$, with a unique subfield of order $q^r$. The extension-field normalizer is consequently uniquely determined. By \eqref{eq:linear-nonsubspace}, each of these non-subspace actions has fixed-point ratio less than $q^{3-n}$ on prime-order elements of $S$. The sum is bounded by $\omega(n)q^{3-n}<1/2$: for $n=5,6$ use $\omega(5)=1$, $\omega(6)=2$, and for $n\ge7$ use the decreasing bound $(\log_2 n)2^{3-n}$. This proves the claim for (i) in all dimensions stated.

Generation of $S$ by $b$ and $w^s$ implies generation of $X$ by $b$ and $R^s$. When $q\ge4$, Lemma~\ref{rev:lem:linear-cyclic-avoidance} gives the required bound on intersection with any maximal subgroup $M<S$ containing $J$. For $q=2,3$ only (i) is needed, and $K$ consists of projective multiplication maps on $\mathbb F_{q^n}$. We give the remaining intersection estimates.

For non-subspace maximal subgroups use the bound $q^{3-n}$ from \eqref{eq:linear-nonsubspace}. The kernel is cyclic; for~$q=2,n=5,6$ its order is $31,63$, and for~$q=3,n=5$ its order is $121$. These give sums less than $1/2$. For~$q=2,n\ge7$ use $\omega(|K|)\le n\log_3 2$, and for~$q=3,n\ge6$ use $\omega(|K|)\le n\log_2 3$; multiplying by~$q^{3-n}$ gives decreasing bounds less than $1/2$. For a subspace stabilizer of dimension $j\le n/2$, a non-identity element of $K$ fixes a subspace only if that subspace is linear over a proper extension of $\mathbb F_q$ in the multiplication field. It is then linear over the unique subfield $\mathbb F_{q^r}$ for some prime $r\mid(n,j)$. In particular $j\ge2$. The ratio of the numbers of subspaces is
$$
\frac{\gbinom{n/r}{j/r}_{q^r}}{\gbinom{n}{j}_q}
 \le \frac{q^r-1}{q^r-2}q^{-j(n-j)(1-1/r)}
 \le \frac32q^{-(n-2)}.
$$
Summing over at most $\log_2 n$ primes gives a bound less than $1/2$ for~$n\ge5,q\ge2$.  The sum of the two bad-event probabilities is strictly less than one, proving the local condition. Finally, if~$e$ is a power of a prime $r$ and $(n,e)\ne1$, then~$r\mid n$ and neither of the coprime block degrees in (iii) is divisible by~$r$. For~$n=6$ the degrees $5,1$ likewise avoid both possible primes dividing $n$. This gives the last assertion.
\end{proof}

If both the field and graph directions occur independently, a commutative algebra of multiplication maps gives another way to construct the required supplement.

\begin{proposition}
\label{rev:prop:linear-norm-algebra}
Let~$S=\PSL_n(q)$, $q=Q^e$, $e\ge2$, and $S<X\le\Aut(S)$. Let the image of $X/S$ modulo the diagonal subgroup be contained in $\gen{\bar\sigma,\bar\gamma}\simeq C_e\times C_2$ and contain $\bar\sigma$, where~$\sigma$ is the $Q$-power field map and $\gamma$ denotes the graph direction. Assume either that $n\ge3$ and $q\ge64$, or that $n=4$, $q\ge16$ and $(3,e)=1$. If $\{1\}\ne B\le J<S$ and $X=SN_X(J)$, then there exists $E\le X$ such that $E\cap J=\{1\}$ and $\gen{B,E}=X$.
\end{proposition}
\begin{proof}
Choose a prime-order element $b\in B$ and a maximal subgroup $M<S$ containing $J$. Choose a coset of $S$ in $X$ over $\bar\sigma$. Use the conjugacy class of the element in \cite[Propositions~4.4, 4.6 and 4.7]{BurnessGuest2013}, according to the dimension. Its norm has a representative $y$ over $\mathbb F_Q$: for~$n\ge5$ it is $J_2(1)\oplus A$, with~$A$ irreducible of degree $m=n-2$; for~$n=3,4$ it is $1\oplus A$, with~$m=n-1$ (divide the representative in the cited proof by its scalar on the one-dimensional block). The small block has dimension $u=n-m$. In the latter case the order of $A$ is divisible by~$(Q^m-1)/(Q-1)$, because before scalar normalization it is a Singer generator. The generation-failure probability for the chosen element is strictly less than $1/2$ for every prime-order element of $S$, by the cited proofs. 

Write $\mathcal A_0=\mathbb F_Q[y]$ and $\mathcal A=\mathbb F_q[y]$ for the rings of polynomials in the matrix $y$ with coefficients in the indicated fields. The units are the invertible matrices in these rings, and commute with one another. Let $f(t)$ be the irreducible polynomial of the large block over $\mathbb F_Q$. Its roots are permuted in a single cycle of length $m$ by the $Q$-power map. The $q$-power map is its $e$th power and has $g=(m,e)$ cycles of length $m/g$. Consequently over $\mathbb F_q$ the polynomial $f$ factors into $g$ irreducible polynomials of degree $m/g$. The minimal polynomial on the small block is $(t-1)^u$, coprime to $f(t)$. The Chinese remainder theorem for polynomials gives the large-block algebra as a product of $g$ fields of order $q^{m/g}$. Its group of units is therefore $C\simeq(C_{q^{m/g}-1})^g$.
The algebra on the small summand is $\{aI+b(J_2(1)-I):a,b\in\mathbb F_q\}$ if $u=2$, and $\mathbb F_q$ if $u=1$. The norm $N_\sigma(u)=u\sigma(u)\ldots\sigma^{e-1}(u)$ on the abelian group $\mathcal A^*$ is onto $\mathcal A_0^*$. On small-block scalars it is the surjective norm of $\mathbb F_q/\mathbb F_Q$. On the factor $1+c(J_2(1)-1)$ the product corresponds to addition of coefficients, since $(J_2(1)-1)^2=0$, so the norm is the surjective trace of this finite separable field extension. On $C$ the automorphism $\sigma$ permutes the $g$ field factors transitively: the $Q$-power map permutes transitively the $g$ sets of roots of the irreducible factors. Equivalently, the fixed ring is the field $\mathbb F_{Q^m}$, since each element has a unique polynomial representative of degree less than $m$ and is fixed exactly when its coefficients lie in $\mathbb F_Q$. Fix one factor. The restriction of $\sigma^g$ to that factor has fixed field of order $Q^m$, since projecting the fixed algebra onto this factor is an isomorphism onto its $\sigma^g$-fixed subfield. Its order is $e/g$, by the degree of the field extension. Given a prescribed fixed unit, choose a preimage of its coordinate in this factor under the surjective finite-field norm for~$\sigma^g$, and put the other coordinates equal to $1$. The projection of the product $N_\sigma$ is the required coordinate, and the product is $\sigma$-fixed. Thus all its coordinates are the prescribed ones. This proves surjectivity on $C$ as well. Choose $h$ with~$N_\sigma(h)=y$, with small-block scalar equal to $1$. For every prime $r\nmid e$ in the large-block component we may take the $r$-part of $h$ in the fixed group $\mathbb F_{Q^m}^*$: take an $e$-th root of the $r$-part of $A$ there. For~$r\mid e$ choose an $r$-primary norm preimage in $C$. Thus no other primes are needed in $h$.

We can identify the class of $x=h\sigma$ by a finite calculation. Let $x_1$ be the generation representative from the cited propositions of Burness and Guest. By their class correspondence (\cite[Lemma~2.13]{BurnessGuest2013}), its projective norm class over $\mathbb F_Q$ is the class of $y$. Apply the correspondence of Section~\ref{sec:shintani} to the general linear group, choosing any lift of $x_1$. Its norm representative over $\mathbb F_Q$ projects to the prescribed class of $y$, since the defining conjugation and power equations commute with passage to the projective quotient. After conjugation over $\mathbb F_Q$ it is therefore $cy$ for some $c\in\mathbb F_Q^*$. Multiplying the lift of $x_1$ by a scalar of field norm $c^{-1}$ gives a lift whose $e$th power is conjugate to $y$ over the algebraic closure, and hence over $\mathbb F_q$: two matrices over a field with the same Jordan form over its algebraic closure have the same elementary divisors over the field. Thus, after conjugation by a matrix over $\mathbb F_q$, write this lift as $h_1\sigma$ with $(h_1\sigma)^e=y$. Since $\sigma(y)=y$ and $h_1\sigma$ commutes with its own power, $h_1$ commutes with $y$. The minimal and characteristic polynomials of $y$ coincide, so $h_1\in C_{\operatorname{GL}_n(q)}(y)=\mathcal A^*$ by Lemma~\ref{lem:cyclic-linear-map}.

Now $N_\sigma(h_1)=y=N_\sigma(h)$. On the finite abelian group $\mathcal A^*$ the map $t\mapsto t^{-1}\sigma(t)$ is a homomorphism with kernel $\mathcal A_0^*$, and its image is in the kernel of $N_\sigma$. The norm is onto $\mathcal A_0^*$ by the preceding calculation, so the two subgroups have the same order and are equal. Hence $h_1h^{-1}=t^{-1}\sigma(t)$ for some $t\in\mathcal A^*$, giving $t^{-1}(h\sigma)t=h_1\sigma$. Passing to projective images proves that $x$ is conjugate to $x_1$ by an element of $\operatorname{PGL}_n(q)$. Replacing $X,B,J,M,b$ simultaneously by their conjugates under a suitable projective transformation, we may assume that $x\in X$ and that the generation estimate for $x_1$ holds for $x$. This replacement preserves the hypotheses and the required conclusion. No calculation over the algebraic closure is needed to compare the two semilinear transformations once their norm powers have been identified.

On the small block take the symmetric form with matrix $\left(\begin{smallmatrix}0&1\\1&0\end{smallmatrix}\right)$ for the Jordan block, or the ordinary one-dimensional pairing. On the large block take the scalar extension of the symmetric trace pairing of $\mathbb F_{Q^m}/\mathbb F_Q$. These are non-degenerate, also in characteristic two. Multiplication in the algebra is self-adjoint. The inverse-adjoint graph involution $\gamma$ thus inverts its units and commutes with~$\sigma$. Put~$d=(n,q-1)$, and take $C_d$ to be the product of the primary subgroups of $C$ for primes dividing $d$ (here the subscript denotes the selected set of primes, not the order). The determinant of $C$ on the large block is a product of surjective field norms, so $C_d$ maps onto the entire diagonal quotient of order $d$. Let~$L$ be the projective image of the group generated by~$h$, its field conjugates and $C_d$. Then~$L$ is abelian, normalized by both $\sigma$ and $\gamma$, and its elements have small-block scalar $1$. The group $H=\gen{L,\sigma,\gamma}$ has $H\cap\operatorname{PGL}_n(q)=L$ and covers the full inverse image of $\gen{\bar\sigma,\bar\gamma}$ in the outer group. By the modular law, $R=H\cap X$ satisfies $RS=X$, contains $x$, and $K=R\cap S\le L$.

If~$n\ge5$, the transvection part of $x^e=y$ survives taking the additional power $|S\gen{x}:S|/e$, which divides $d$ and is prime to the characteristic. For~$n=3,4$ the order bound on $A$ shows that the same power is non-trivial, since $(Q^m-1)/(Q-1)>d$, except possibly $n=3,Q=2,d=3$. In this exception $y$ has order three and determinant one, so $y\in S$ and again $K\ne\{1\}$. Generation of $S\gen{x}$ by~$b$ and $x^s$ implies generation of $X$ by~$b$ and $R^s$. It remains to show that the probability of non-trivial intersection of $K^s$ with a maximal subgroup $M<S$ is at most $1/2$.

Suppose first $n\ge5$. For a subspace stabilizer, use the annihilator bijection above to take $1\le j\le n/2$. All non-trivial elements of the subgroup $\{I+tN:t\in\mathbb F_q\}$ on the two-dimensional summand, with $N=J_2(1)-I$ have the same invariant subspaces; their total contribution is at most $2/q$ by \cite[Theorem~2.7]{BurnessGuest2013}. For any non-identity semisimple element of $L$, its minimal polynomial on each of the $g$ field factors is irreducible (it is a multiplication map), and it is the identity on the small summand. Group the summands according to whether the minimal polynomial is $t-1$ or different from $t-1$. Both groups of summands are non-empty. The two resulting summands have relatively prime minimal polynomials. By Lemma~\ref{lem:primary-decomposition}, every invariant subspace is the direct sum of its intersections with the fixed space and with the sum of the other primary summands. For any such decomposition of dimensions $a\le b=n-a$, the probability of such a decomposition is $\sum_i \gbinom{a}{i}_q\gbinom{b}{j-i}_q/\gbinom{n}{j}_q<3q^{-a}.$
Indeed, the deficit in the exponents of $q$ in the subspace counts is $D=i(b-j+i)+(j-i)(a-i)\ge a$ for feasible $i$: at the endpoints $i=0,j$ this is immediate, and otherwise $D\ge n-j\ge a$. Each integer value of the quadratic $D$ occurs at most twice. The upper factor in the subspace-counting product is at most $(q-1)/(q-2)$ and the lower factor is at least one, so the sum is at most $2((q-1)/(q-2))^2q^{-a}/(1-q^{-1})<3q^{-a}$ for~$q\ge64$. Sum over the possible decompositions, selecting the summand of smaller dimension (at most all non-empty subsets of the original summands). Including the contribution $2/q$ of this subgroup gives
$$
\Pr_s(K^s\cap M\ne\{1\})\le \frac2q+3\{(1+q^{-2})(1+q^{-m/g})^g-1\}
 \le\frac1{32}+3\left\{\frac{1+1/4096}{1-6/64}-1\right\}<\frac12.
$$
Here $g\le e\le\log_2 q$, $e/q\le6/64$, and $(1+1/q)^e\le(1-e/q)^{-1}$ by the binomial theorem. 

For a non-subspace maximal subgroup, \eqref{eq:linear-nonsubspace} gives the strict fixed-point ratio bound $q^{3-n}$. The additive subgroup on the two-dimensional summand contributes at most $q$ prime-order subgroups. The large-block primary subgroups at primes not dividing $ed$ are cyclic, contained in the fixed-field multiplication group; they contribute at most $m\log_2 Q$ distinct primes. For~$r\mid ed$, $r$ prime, the rank is at most $g$, and the number of order-$r$ subgroups is at most $2r^{g-1}$. With $j_0=\max(1,g-1)\le\min(n-3,e-1)$ the total for these primes is at most $2(e^{j_0}+d^{j_0})$, using the elementary inequality that the sum of positive powers of distinct primes dividing an integer is at most that power of the integer. We obtain
$$
\begin{aligned}
\Pr_s(K^s\cap M\ne\{1\})&<q^{3-n}\{q+(n-2)\log_2 Q+2(e^{j_0}+d^{j_0})\}\\
&\le\frac1{64}+\frac{18}{4096}+2\left\{(6/64)^2+(8/64)^2\right\}<\frac12.
\end{aligned}
$$
For the last inequality, $e^{j_0}q^{3-n}\le(e/q)^{n-3}$ and $d\le n$. For~$n\le e+2$, use $n^{j_0}q^{3-n}\le((e+2)/q)^{n-3}$; for~$n\ge e+2$ use $n^{e-1}q^{3-n}$, decreasing in $n\ge\max(5,e+2)$ by the ratio bound $\exp((e-1)/n)/q<1$. Also $(e+2)/q\le8/64$ and $(n-2)\log_2 Q\,q^{3-n}\le18/4096$. This proves the claimed avoidance bound in arbitrary dimension $n\ge5$.

For~$n=3,4$ the small summand has dimension one and there is no such additive subgroup. If~$g=1$, $K$ is cyclic and Lemma~\ref{rev:lem:linear-cyclic-avoidance} applies, including the additional range $n=4,q\ge16,(3,e)=1$. Otherwise $g=m=2$ or $3$. Use the prime-order bound $4/(3q)$ of \cite[Theorem~1]{LiebeckSaxl1991}, as in that lemma. If~$m=2$, the primes dividing $e$ contribute at most $2e$ order-prime subgroups, the diagonal prime at most four, and the remaining primes at most $2\log_2Q\le\log_2q$. The resulting bound is $4(3\log_2q+4)/(3q)\le11/24$. If~$m=3$, $3\mid e$ and the only possible diagonal prime is $2$. For~$e=3$ or $6$ the primes dividing $ed$ contribute at most $13+7=20$ subgroups; for~$e=3,q=64$ there is no diagonal prime and the bound is $13$. The other primes contribute at most $(3/e)\log_2q$. For~$e=3,q>64$ one has $q\ge125$, so the bound is less than $1/2$; for~$e=6$ its maximum is at $q=64$ and is at most $23/48$. For~$e\ge9$, the bad-prime contribution is at most $e^2+2e+7$, and the other contribution is at most $(\log_2q)/3$. Using $q\ge2^e$ and monotonicity of $(e^2+2e+7)/2^e$ for~$e\ge9$, the bound is at most $4(106+3)/(3\cdot512)<1/2$. 

Combining avoidance with the strict generation bound of the original element, choose $s\in S$ outside the two bad events. Then~$E=R^s$ satisfies $E\cap J=\{1\}$ and $\gen{B,E}=X$.
\end{proof}

The graph--field case of dimension three with field degree divisible by six requires a separate choice of representative.

\begin{proposition}
\label{rev:prop:linear-three-graph-field}
Let~$S=\PSL_3(q)$ with~$q=Q^e$, $6\mid e$, and let $S<X\le\Aut(S)$. Suppose that the image of $X/S$ modulo the diagonal subgroup is generated by the product of the graph direction and the $Q$-power field direction. If $\{1\}\ne B\le J<S$ and $X=SN_X(J)$, then there exists $E\le X$ such that $E\cap J=\{1\}$ and $\gen{B,E}=X$.
\end{proposition}
\begin{proof}
If the outer image is cyclic use Proposition~\ref{rev:prop:linear-all-cyclic}; otherwise its intersection with the diagonal subgroup of order three is non-trivial, hence is the full diagonal subgroup. Use the actual element $x$ of \cite[Proposition~5.6]{BurnessGuest2013} for any coset above the generator. Its norm $k=x^e$ is regular semisimple, corresponding to the irreducible unitary element of order divisible by~$Q^2-Q+1$. The connected algebraic centralizer of $k$ is a maximal torus; its rational points $T$ are normalized by~$x$ and map onto the diagonal quotient (the product of field norms is onto). Put~$R=\gen{x,T_3}$, where~$T_3$ is its Sylow $3$-subgroup. Then~$RS=X$ and $K=\gen{k,T_3}\cap S$ is abelian. If~$T$ is cyclic we may instead use $R=\gen{x,T}$ with non-trivial cyclic kernel $T\cap S$, and apply Lemma~\ref{rev:lem:linear-cyclic-avoidance}. Otherwise the rational torus has type $(2,1)$ or $(1,1,1)$. For~$Q>2$ the order of $k$ is at least $Q^2-Q+1>3$, and for~$Q=2$ one has $q\equiv1\pmod9$; in both torus types $|T_3|\ge9$, so $T_3\cap S\ne\{1\}$. Hence $K\ne\{1\}$ in all cases. The rank of $T_3$ is at most two and $\omega(|k|)\le3\log_2(Q+1)$ by the eigenvalue-order bound on the unitary norm. Thus $K$ has at most $4+3\log_2(Q+1)$ subgroups of prime order. The Liebeck--Saxl bound gives an avoidance probability at most $4(4+3\log_2(Q+1))/(3q)<1/2$, using $Q\le\sqrt q$ and $q\ge64$. The original element has strict generation-failure bound $1/2$ by the cited proposition. Combining the events proves the claim.
\end{proof}

In dimension two a multiplication subgroup together with field automorphisms already maps onto the outer group, and Dickson's classification bounds generation.

\begin{proposition}
\label{rev:prop:linear-rank-one-split-torus}
Let~$S=\PSL_2(q)$ be non-abelian simple and let~$S<X\leq\Aut(S)$.
If~$\{1\}\ne B\leq J<S$ and $X=SN_X(J)$, there exists a subgroup $E\leq X$ such that $E\cap J=\{1\}$ and $\gen{B,E}=X$.
\end{proposition}
\begin{proof}
Choose an element $b\in B$ of prime order. For~$q=4,5,9$ the assertion follows from Proposition~\ref{sa:prop:alternating}, since $\PSL_2(4)\simeq\PSL_2(5)\simeq A_5$ and $\PSL_2(9)\simeq A_6$. We use Dickson's classification of the maximal subgroups of $S$, in the form of \cite[Theorems~2.1--2.2]{Giudici2007} (see also \cite[Hauptsatz~II.8.27]{Huppert1967}). No classification of maximal subgroups of $X$ is needed.

Write $q=p^f$, with~$p$ prime. The group $\operatorname{PGL}_2(q)$ acts on the set $\mathbb F_q\cup\{\infty\}$ of size $q+1$ by fractional linear transformations, and $S$ consists of the transformations represented by matrices of square determinant. Let~$D$ be the cyclic subgroup of transformations $z\mapsto az$, $a\in\mathbb F_q^*$. Put~$\phi:z\mapsto z^p$ (with~$\infty$ fixed). By the description of $\Aut(S)$ in \cite[Section~2]{Giudici2007}, $H=\gen{D,\phi}$ maps onto $\Aut(S)/S$, since $D$ supplies the diagonal image and $\phi$ the field image. Also $H\cap S=D\cap S$, since $\phi$ has order $f$ modulo $\operatorname{PGL}_2(q)$ and normalizes $D$. Thus $R=H\cap X$ satisfies
$RS=X, K=R\cap S=D\cap S\simeq C_k, k=(q-1)/(2,q-1).$

First suppose $q\ge8$ is even or $q\ge13$ is odd. Then~$k>5$ and $k>\sqrt q+1$. If~$w$ generates $K$, the maximal subgroups of $S$ containing $w$ are among the stabilizers of $0$ and $\infty$ and the stabilizer of the unordered pair $\{0,\infty\}$, which is the dihedral normalizer of $K$. Indeed, by Dickson's list, the remaining possibilities are a non-split dihedral group (whose cyclic subgroup has order $(q+1)/(2,q-1)$, coprime to $k$), a proper subfield subgroup contained in $\operatorname{PGL}_2(q_0)$ with~$q_0\le\sqrt q$, or $A_4,S_4,A_5$. In a subfield group every element has order at most $q_0+1$ (a projective matrix is either unipotent of order $p$, or has eigenvalue ratio of order dividing $q_0-1$ or $q_0+1$). The exceptional groups have no element of order greater than five. The only two fixed points of $w$ are $0$ and $\infty$, and a split cyclic subgroup of order $k$ containing $w$ must equal $K$. These observations also justify the asserted bound on the number, rather than only the types, of maximal subgroups containing $w$.

A non-identity fractional linear transformation fixes at most two points (the equation $z=(az+b)/(cz+d)$ is quadratic, interpreted also at $\infty$). Its fixed-point ratio on the cosets of either point stabilizer is therefore at most $2/(q+1)$. For the dihedral normalizer the ratio for a prime-order element is at most $1/q$. Here are the details. An odd-order semisimple class meets the cyclic subgroup of the normalizer in at most two elements, since a projective eigenvalue ratio determines a semisimple class up to inversion. Such a class in $S$ has size at least $q(q-1)$: the centralizer of an element of order greater than two is the cyclic subgroup fixing each eigenline, of order $(q\pm1)/(2,q-1)$. An odd-order unipotent element has order $p$ and cannot belong to this normalizer. By \cite[Lemma~A.3]{GuralnickZieve2010}, the involutions of $S$ form a single class, of size $q^2-1$ for even $q$, and of size $q(q+1)/2$ or $q(q-1)/2$ for odd $q$ according as $q\equiv1$ or $3\pmod4$. The dihedral normalizer of $K$ has $k$ involutions outside its cyclic subgroup of order $k$, and one more inside if~$k$ is even. These numbers are respectively $q-1$, $(q+1)/2$ and $(q-1)/2$ in the three cases. The asserted bound follows in all cases. Consequently the proportion of $s\in S$ with~$\gen{b,K^s}<S$ is at most $g(q)=\frac4{q+1}+\frac1q$
by Lemma~\ref{lem:local-counting}\textup{(ii)} with~$D=K$ and $Y=S$.

If~$k$ is prime, $g(q)<1$ already suffices by Lemma~\ref{lem:local-counting}\textup{(v)}. In particular this covers $q=8$. We may henceforth suppose $k$ composite. Choose a maximal subgroup $M<S$ containing $J$. We bound the proportion of $s$ with~$K^s\cap M\ne\{1\}$. If~$M$ is a point stabilizer, this proportion is $2/(q+1)$, since every non-identity element of $K$ fixes exactly the same two points. For a dihedral normalizer, each odd prime divisor of $k$ contributes at most $2/[q(q-1)]$, by the same eigenvalue-ratio argument. An involution of $K$ exists only if~$q\equiv1\pmod4$; in either dihedral normalizer there are then at most $(q+1)/2$ involutions, so its contribution is at most $1/q$.

For a proper subfield subgroup contained in $\operatorname{PGL}_2(q_0)$, $q_0\le\sqrt q$, each odd-order semisimple projective class meets the subfield group in at most one projective conjugacy class: the unordered eigenvalue ratio determines that class, including the split or non-split alternative over $\mathbb F_{q_0}$. Its size is at most $q_0(q_0+1)$, by the centralizer orders $q_0\pm1$ in the projective group. In odd characteristic the two projective involution classes in the subfield group have total size $q_0^2$ by \cite[Lemma~A.3]{GuralnickZieve2010}. Hence each prime-order subgroup of $K$ contributes at most $2(q+\sqrt q)/[q(q-1)]$, since every non-trivial semisimple class of $S$ has size at least $q(q-1)/2$. Finally the groups $A_4,S_4,A_5$ contain at most 24 elements of any one prime order, so the contribution for each prime is at most $48/[q(q-1)]$.

For~$q\ge25$, the bound for a subfield subgroup dominates the last bound and both dihedral bounds. Since $\omega(k)\le\log_2 k\le\log_2 q$, the avoidance probability is at most $\max\left\{\frac2{q+1},\frac{2(1+q^{-1/2})\log_2(q)}{q-1}\right\}<\frac12.$
Indeed $\log(q)/(q-1)$ is decreasing for~$q>1$, since $1-1/q<\log q$, and at $25$ we use $\log_2(25)<5$. Also $g(q)\le4/26+1/25<1/5$. For~$q=16$, $k=15$ and the two relevant prime-order classes have size $16\cdot17=272$ (both are split). The proper subfield groups are contained in $\operatorname{PGL}_2(4)\simeq A_5$ or $\operatorname{PGL}_2(2)\simeq S_3$, so the contributions together are at most $(20+24)/272=11/68$; the point and dihedral bounds are smaller. Thus the sum with~$g(16)$ is less than one. For~$q=13,17,19,23$ there is no proper subfield; $k$ has at most two distinct primes. The exceptional-group bound is at most $96/(13\cdot12)=8/13$, and the point and dihedral bounds are smaller. The sum with~$g(q)$ is at most $8/13+2/7+1/13=89/91<1$. These exhaust the non-prime-kernel cases in this range. By the union bound there is an $s\in S$ with~$K^s\cap J=\{1\}$ and $\gen{b,K^s}=S$. Then~$E=R^s$ satisfies the conclusion because $R^sS=X$ and $E\cap J=K^s\cap J$.

It remains to consider $q=7,11$. Let~$P$ be the subgroup of translations $z\mapsto z+a$, $a\in\mathbb F_q$, and let~$u:z\mapsto -z$. Then~$P$ has prime order $q$, $u$ normalizes $P$, and $u$ has non-square determinant since $q\equiv3\pmod4$. Thus $R=\gen{P,u}\cap X$ has $RS=X$ and $R\cap S=P$. By Dickson's list, the only maximal subgroup of $S$ containing $P$ is the stabilizer of $\infty$ (the unique fixed point of a non-identity translation). Lemma~\ref{sa:lem:unique-maximal-mate} gives a conjugate $P^s$ generating $S$ together with~$b$. Lemma~\ref{lem:local-counting}\textup{(v)} now proves the assertion.
\end{proof}

The remaining small fields in dimensions three and four are treated using the particular generation elements for these groups.

\begin{proposition}
\label{rev:prop:linear-small-three-four}
Let $S=\PSL_3(q)$ with $q=2,3,4,5,7$, or $S=\PSL_4(q)$ with $q=3,4,5,7,9,25$, and let $S<X\le\Aut(S)$. If $\{1\}\ne B\le J<S$ and $X=SN_X(J)$, then there exists $E\le X$ such that $E\cap J=\{1\}$ and $\gen{B,E}=X$.
\end{proposition}
\begin{proof}
In dimension three use the full Singer multiplication group $T$ in $\operatorname{PGL}_3(q)$. The field degree is coprime to three, so the compatible trace construction in the proof of Proposition~\ref{rev:prop:linear-compatible-full-tori} gives $R=\gen{T,F,\gamma}\cap X$, with~$RS=X$ and $K=T\cap S$. In the listed order of fields, $K$ has prime order $7,13,7,31,19$. For~$q\ne4$, generation with a Singer generator follows from \cite[Proposition~5.24]{BGK2008} or the Singer-overgroup theorem \cite{Bereczky2000}; for~$q=4$ the explicit entry $\sigma(L_3(4),7A)=1/5$ in \cite[Section~11.4-4]{BreuerProbGen2012} bounds the failure probability for a generator of $K$ by~$1/5$. In each case generation with this prime kernel implies avoidance, proving the assertion.

For dimension four and $q=3,5,7$, the same Singer construction has no field direction. The kernel orders are respectively $20,39,200$, each with two prime divisors. The generation bound is less than $1/3$ by \cite[Proposition~5.24]{BGK2008}. For non-subspace maximal subgroups, \cite[Lemma~4.12]{BurnessGuralnick2022} gives $\fpr(z,S/M)\leq 1/(r+1)$ for each element $z\in S$ of prime order $r$: the exceptions concern $U_4(2)$ or an outer graph involution of $L_4(3)$, neither of which occurs here. The two prime divisors therefore contribute at most $1/2$. For subspace stabilizers, every non-identity projective multiplication element has degree two or four; the degree-four elements stabilize no proper subspace, and all degree-two elements have the same invariant subspaces, those over the unique quadratic subfield. Thus the only non-zero avoidance probability is on two-dimensional subspaces, where it is $(q^2+1)/\gbinom{4}{2}_q=1/(q^2+q+1)$. This proves the claim.

For~$q=4,9,25$ use the full multiplication torus of type $(3,1)$, with projective socle kernel of order $(q^3-1)/(4,q-1)$, respectively $63,182,3906$. The block degrees are coprime to the field degree two, so the trace construction again gives full outer image. A generator of $K$ has just its one invariant line and its invariant three-dimensional subspace. Tables~8.8--8.9 of \cite{BrayHoltRoneyDougal2013} show that the only maximal overgroups of this generator are the two corresponding parabolics. In particular for~$q=4$ the non-parabolic entries have no element of order $63$; for~$q=9$ the linear subfield subgroup lacks the prime seven and the unitary subgroup lacks thirteen, and for~$q=25$ the linear subfield subgroup lacks seven and the unitary subgroup lacks thirty-one; the other non-parabolic entries lack the required prime $r$ with $\operatorname{ord}_r(q)=3$. For~$q=9,25$ the sum of the two fixed-point ratios is at most $2(q^{-1}+q^{-3})<1/2$, and Lemma~\ref{rev:lem:linear-cyclic-avoidance} gives avoidance at most $1/2$.

For~$q=4$ a prime-order element other than a semisimple element with eigenspaces of dimensions three and one has fixed-line and fixed-hyperplane ratios each less than $1/4$: a unipotent has at most $4^3-1$ fixed non-zero vectors, and for a semisimple element with all rational eigenspaces of dimension at most two the maximum is $2(4^2-1)$, with denominator $4^4-1$. An element with eigenspaces of dimensions three and one has ratio $22/85$ on each action. In this case count the overlap: among the $85\cdot64$ ordered complementary line--hyperplane pairs, exactly $21\cdot16+1$ are invariant under this element. These pairs form one $S$-orbit. Thus the generation-failure probability is at most $44/85-337/5440<1/2$. For avoidance on non-subspace actions, the two subgroups of prime order (orders three and seven) contribute at most $1/4+1/8$ by \cite[Lemma~4.12]{BurnessGuralnick2022}. On lines or hyperplanes the respective bounds are $22/85$ and $1/85$; on two-dimensional subspaces they are $42/357$ and zero, by the decomposition into the three-dimensional subspace and the line. All sums are less than $1/2$. This gives the required conjugate also for~$q=4$.
\end{proof}

We now collect the linear cases, checking the possible images in the quotient by the diagonal subgroup.

\begin{corollary}
\label{rev:cor:linear-all}
Let~$S=\PSL_n(q)$ be non-abelian simple and let~$S<X\leq\Aut(S)$.
If $\{1\}\ne B\le J<S$ and $X=SN_X(J)$, then there exists $E\le X$ such that $E\cap J=\{1\}$ and $\gen{B,E}=X$.
\end{corollary}
\begin{proof}
Proposition~\ref{rev:prop:linear-rank-one-split-torus} treats $n=2$. Assume $n\ge3$ and write $q=p^f$. The group $\Delta=\operatorname{PGL}_n(q)/S$ is the diagonal subgroup of $\Out(S)$, of order $(n,q-1)$. Modulo $\Delta$, the outer automorphism group is $C_f\times C_2$ (field and graph directions, respectively; see \cite[Section~2.1]{BurnessGuest2013}). Let~$A$ be the image of $X/S$ in this product, and let~$e$ be the order of its image in the field automorphism group. Write $\sigma$ for the generator induced by the $p^{f/e}$-power map on the scalar field and $\gamma$ for the graph direction.

If~$e>1$, either $A$ contains $\sigma$ or $A=\langle\sigma\gamma\rangle$ with~$e$ even. Indeed, some element of $A$ projects to $\sigma$, so is either $\sigma$ or $\sigma\gamma$. If~$\sigma\notin A$, then~$\gamma\notin A$, since otherwise their product would give $\sigma$. Thus the restriction to $A$ of the map $(f,g)\mapsto f$ is injective, $A$ is generated by~$\sigma\gamma$, and its order is $e$. This forces $e$ even. 

First suppose $q\ge64$. If~$(n,e)=1$, Proposition~\ref{rev:prop:linear-compatible-full-tori}(i) applies. In particular this covers $e=1$. Otherwise, if~$\sigma\in A$, Proposition~\ref{rev:prop:linear-norm-algebra} applies. In the remaining situation $A=\langle\sigma\gamma\rangle$ and $2\mid e$. For odd $n\ge5$ use Proposition~\ref{rev:prop:linear-noncyclic-shintani-kernel}(i), for even $n\ge6$ use Proposition~\ref{rev:prop:linear-even-field-kernel}, and for~$n=4$ use Proposition~\ref{rev:prop:linear-noncyclic-shintani-kernel}(iii). If~$n=3$, the condition $(n,e)\ne1$ gives $6\mid e$, so Proposition~\ref{rev:prop:linear-three-graph-field} applies.

Now let~$q<64$. For~$n\ge5$ and $q=2,3$, as well as for $(n,q)=(6,4)$, Proposition~\ref{rev:prop:linear-compatible-full-tori} applies. If~$q$ is prime then~$e=1$. The non-prime prime powers below $64$ are $4,8,9,16,25,27,32,49.$
Their field degrees are respectively $2,3,2,4,2,3,5,2$; hence $e=1$ or a prime power. For~$n\ge8$, $n\ne11$, and for~$n=6$, $q\ge7$, apply the final assertion of Proposition~\ref{rev:prop:linear-compatible-full-tori}. For~$n=6$, $q=5$ the field degree is one. The remaining dimensions $5,7,11$ satisfy $(n,e)=1$ except when $(n,q,e)=(5,32,5)$. In this case $(5,31)=1$, so $\Delta=1$ and $X/S$ is a subgroup of the cyclic group $C_5\times C_2$; Proposition~\ref{rev:prop:linear-all-cyclic} applies.

For~$n=3$ and $q\in\{2,3,4,5,7\}$ use Proposition~\ref{rev:prop:linear-small-three-four}. For the remaining $q<64$, either $(3,e)=1$ and Proposition~\ref{rev:prop:linear-compatible-full-tori}(i) applies, or $q=8,27$ and $e=3$. In the latter cases $(3,q-1)=1$, so $X/S\le C_3\times C_2$ is cyclic and Proposition~\ref{rev:prop:linear-all-cyclic} applies. For~$n=4$, the isomorphism $\PSL_4(2)\simeq A_8$ gives the alternating case, and Proposition~\ref{rev:prop:linear-small-three-four} treats $q\in\{3,4,5,7,9,25\}$. Among the remaining prime powers below $64$, the only possibilities for~$(4,e)\ne1$ are $q=16,49$. Here $(3,e)=1$. If~$\sigma\in A$, use the second range of Proposition~\ref{rev:prop:linear-norm-algebra}; otherwise use Proposition~\ref{rev:prop:linear-noncyclic-shintani-kernel}(iii). In all other cases use Proposition~\ref{rev:prop:linear-compatible-full-tori}(i).

These cases exhaust the linear groups, and none of the constructions invoked requires a complement to $S$ in $X$.
\end{proof}

\subsection{Unitary groups}
We use the eigenvalue and order calculations in Subsection~\ref{subsec:matrix-orders} for the unitary group. The supplement will be constructed from multiplication maps on a finite field; we first give the two small cases where the maximal subgroups can be counted directly.

In the two groups of the following lemma, the subgroups of order seven are Sylow subgroups; the maximal-subgroup lists determine their overgroups.

\begin{lemma}\label{sa:lem:unitary-seven}
Let~$S=\PSU_3(3)$ or $\PSU_3(5)$, and let~$P$ be a subgroup of order $7$ of $S$. For every $1\ne b\in S$ there is $s\in S$ such that $\gen{b,P^s}=S$.
\end{lemma}
\begin{proof}
For~$S=\PSU_3(3)$ the maximal-subgroup list in \cite{AtlasU33} (see also \cite{CTblLibU33U35}) has just one conjugacy class with order divisible by~$7$, represented by~$H\simeq L_2(7)$. The orders $|S|=6048$ and $|N_S(P)|=21$ are given in the same sources. In $H$ a Sylow $7$-subgroup has normalizer of order $21$. Lemma~\ref{lem:fixed-cosets-subgroups} therefore gives $[N_S(P):N_H(P)]=1$ conjugate of $H$ containing $P$.
Lemma~\ref{sa:lem:unique-maximal-mate} proves the assertion.

For $S=\PSU_3(5)$ the character table and maximal-subgroup list in \cite[p.~34]{Atlas1985} (see also \cite{CTblLibU33U35}) give $|S|=126000$, two classes of elements of order seven of size $18000$ and exactly three classes of maximal subgroups containing elements of order seven, all isomorphic to $A_7$. Hence $|N_S(P)|=21$. The Sylow $7$-normalizers in $A_7$ have order $21$ (see the \href{https://www.math.rwth-aachen.de/~Thomas.Breuer/ctbllib/ctbltoc/data/A7.html}{Character Table Library, $A_7$}). The formula in Section~\ref{sec:local} therefore gives one subgroup of each of the three classes containing $P$.

For $b$ of prime order, the following bounds hold in each such subgroup $H$:
$$
\begin{array}{c|rrrr}
|b|&2&3&5&7\\\hline
|b^S\cap H|\text{ at most}&105&350&504&720\\
|b^S|\text{ at least (when }b^S\cap H\ne\varnothing\text{)}&525&3500&5040&18000
\end{array}
$$
The upper bounds are the counts of permutations of the respective orders in $A_7$; the lower bounds follow from the class sizes in the ATLAS. For order five there is also a class of size $504$ in $S$, but it cannot meet $H$: all $504$ elements of order five in $H$ form one $H$-class, and containment of the entire $S$-class would contradict simplicity. Thus each ratio is at most $1/5$. Lemma~\ref{lem:local-counting}\textup{(ii)} bounds the probability of failure by $3/5$, proving the result. For arbitrary non-identity $b$ apply this to a prime-order power of $b$.
\end{proof}

\paragraph{The unitary multiplication construction.}\label{rev:unitary-multiplication} Let~$S=\PSU_n(q)$, with~$q=p^f$, and let~$m=n$ for odd $n$ and $m=n-1$ for even $n$. Put~$L=\mathbb F_{q^{2m}}$, and equip $L$ with the hermitian form $\operatorname{Tr}_{L/\mathbb F_{q^2}}(v w^{q^m})$. If~$n$ is even, adjoin an orthogonal one-dimensional space with the hermitian form with Gram entry one. Let~$T$ be the projective image of the norm-one multiplication group on $L$, together with the independent norm-one scalars on the line when present. Its order is $(q^m+1)/(q+1)$ for~$n$ odd and $q^m+1$ for~$n$ even, and it is cyclic. In the even case every projective element of $T$ has a unique representative acting identically on the line. In either case $T$ maps onto the diagonal outer group: on the odd-dimensional block the determinant is the field norm to $\mathbb F_{q^2}$, which maps the group of order $q^m+1$ onto the group of order $q+1$ (the norm exponent is $(q^m+1)/(q+1)$ times $(q^m-1)/(q-1)$, the latter factor being congruent to one modulo $q+1$). 

For completeness, write $h(v,w)=\operatorname{Tr}_{L/\mathbb F_{q^2}}(vw^{q^m})$. Since $m$ is odd, $a^{q^m}=a^q$ for $a\in\mathbb F_{q^2}$. This gives the required scalar rule for $h$. Also the trace commutes with the $q^m$-power map, so
$$h(v,w)^q=\operatorname{Tr}_{L/\mathbb F_{q^2}}(v^{q^m}w^{q^{2m}})=h(w,v).$$
As $w^{q^m}$ runs through $L$ with $w$, non-degeneracy follows from the trace-pairing calculation above. Multiplication by $a$ with $a^{q^m+1}=1$ preserves $h$, because $(av)(aw)^{q^m}=vw^{q^m}$. The prime-field map $F:v\mapsto v^p$ on $L$ and the same map on the extra coordinate (if present) applies the $p$-power map to the values of the pairing. Thus it induces an automorphism of the projective special unitary group, normalizes $T$, and induces a generator of the cyclic quotient of order $2f$ modulo the inner-diagonal group. Its order as a map on $L$ is $2fm$. 

In particular, if~$e\mid 2f$ and $(m,e)=1$, the map $F^{2fm/e}$ has order $e$ and induces a generator of the subgroup of order $e$ of this quotient. The preimage of that subgroup of the outer group is covered by~$\langle T,F^{2fm/e}\rangle$ since $T$ covers the diagonal subgroup. Intersecting with any intermediate group $X$ having that image gives a supplement $R$ with~$R\cap S=T\cap S$. In the absence of coprimality we may instead use $\langle T,F\rangle$ and estimate its intersection with~$S$ directly.

The next estimate bounds the intersection of a cyclic subgroup with an arbitrary proper subgroup of the simple unitary group.

\begin{lemma}
\label{rev:lem:unitary-uniform-avoidance}
Let~$S=\PSU_n(q)$, where~$n\ge8$ and $q\ge4$, and let~$M<S$ be maximal. If~$K\le S$ is cyclic, then $\Pr_{s\in S}(K^s\cap M\ne\{1\})<1/2.$
The same conclusion holds if~$q\ge7$ and $K$ is abelian, with at most one subgroup of order $r$ for each prime $r$, except possibly for primes dividing an integer $D\mid q+1$, for which there are at most $r+1$ such subgroups.
\end{lemma}
\begin{proof}
Write $\nu_r(K)$ for the number of subgroups of order $r$ in $K$. For each of these subgroups we may use the fixed-point ratio of one generator in the action on $S/M$. We first consider the cyclic case.

For non-subspace actions, Proposition~4.2.3 of \cite{HarperMonograph2021} gives the bound $2q^{3-n}$. By Subsection~\ref{subsec:matrix-orders}, the prime-to-characteristic part of the order of a unitary lift of a generator of $K$ is at most $(q+1)^n$. Thus there are at most $1+n\log_2(q+1)$ primes to sum over. The resulting bound is less than $50/1024$ for~$n\ge8$, $q\ge4$ (the bound decreases with both parameters).

For subspace actions put~$u=3/(2q^2)$. The prime-order fixed-point ratio is at most $u$. Indeed, for totally singular $k$-spaces with~$k\ge2$, and non-degenerate $k$-spaces with~$2\le k<n/2$, respectively, the bounds of \cite[Lemmas~5.13 and~5.15]{BurnessGuralnick2022} are
$$
q^{-(n-1)/2}+2q^{-(n-2)}+q^{-2k},\qquad
 2q^{-(n-4)}+q^{-(n-1)}+q^{-2\lfloor k/2\rfloor}+q^{-2(n-k)}.
$$
Each is at most $u$. Orthogonal complementation permits the restriction on $k$; the stabilizer of a non-degenerate half-dimensional subspace is contained in the stabilizer of the unordered pair of complementary subspaces and is not maximal. For lines, the total number of fixed lines of a non-scalar projective lift is at most $(q^{2(n-1)}+q^2-2)/(q^2-1)$, by the eigenspace dimensions. By Lemma~\ref{rev:lem:unitary-subspace-counts}, there are $q^{n-1}(q^n-(-1)^n)/(q+1)$ non-degenerate lines. For the number of norm-zero lines in a non-degenerate space of dimension $a$ write $I(a)=(q^a-(-1)^a)(q^{a-1}-(-1)^{a-1})/(q^2-1)$.
If the largest rational eigenspace has dimension at most $n-2$, there are at most $(q^{2(n-2)}+q^4-2)/(q^2-1)$ fixed lines. Otherwise an eigenspace $W$ of dimension $n-1$ has radical of dimension at most one, since $\dim W^\perp=1$. If its radical is zero it contains $I(n-1)$ norm-zero lines. If the radical $R$ has dimension one, $W/R$ is non-degenerate of dimension $n-2$. Every norm-zero line of $W/R$ has a two-dimensional preimage with $q^2+1$ lines, exactly one of which is $R$. Hence $W$ contains $1+q^2 I(n-2)$ norm-zero lines. At most one further line is fixed. For $a\ge6$ and $q\ge4$, the formula for $I(a)$ gives $(99/100)q^{2a-3}<I(a)<(11/10)q^{2a-3}$: divide by $q^{2a-3}$ and use the two factors $1-(-q)^{-a}$ and $1-(-q)^{-(a-1)}$ and the denominator $1-q^{-2}$. Thus in the three cases the proportion is at most
$$\frac{(q^{2(n-2)}+q^4-2)/(q^2-1)}{I(n)},\qquad \frac{I(n-1)+1}{I(n)},\qquad \frac{q^2I(n-2)+2}{I(n)}.$$
Each is less than $3/(2q^2)$: for the first use $q^{2(n-2)}+q^4\le(1+q^{-8})q^{2n-4}$ for $n\ge8$; for the last two use $(11/10)q^{2n-5}+2$ as a common numerator. For non-degenerate lines, division of the preceding fixed-line bound by the line count gives at most
$$q^{-2}\frac{q}{q-1}\frac{1+q^{4-2n}}{1-q^{-n}}\le q^{-2}\frac43\frac{1+4^{-12}}{1-4^{-8}}<\frac{3}{2q^2}.$$ The bound $1/(r+1)$ for an element of prime order $r$ also applies in the present range by \cite[Proposition~5.11]{BurnessGuralnick2022}.

For~$r\nmid q(q+1)$ set $d=\operatorname{ord}_r(-q)$, $j=d/(d,2)$. An order-$r$ projective element has a unitary lift $z$ of order $r$: if a representative has $r$th power $aI$, choose a norm-one scalar $b$ with $b^r=a^{-1}$, which exists since $(r,q+1)=1$, and multiply the representative by $b$. Since $r\ne p$, $z$ is diagonalizable. Each non-identity eigenvalue has order $r$ and hence orbit length $d$ under the $(-q)$-power map and length $j=d/(d,2)$ under the $q^2$-power map. Thus the fixed space $\ker(z-I)$ has codimension at least $d$. It is non-degenerate: the operator $P=r^{-1}(I+z+\cdots+z^{r-1})$ has image $\ker(z-I)$ and acts identically there, while $h(Pu,v)=h(u,Pv)$ since the powers of $z^{-1}$ are the same as the powers of $z$. Therefore its kernel is perpendicular to its image and the image is non-degenerate. If $z$ preserves a non-degenerate $k$-space, the restriction is again unitary, so its non-identity eigenvalues, if any, occur in orbits of length $d$. For a totally isotropic invariant $k$-space we may use the characteristic polynomial of the restriction over $\mathbb F_{q^2}$, which contains the full orbit of length $j$ of every non-identity eigenvalue. Consequently if $k<d$ in the non-degenerate case, or $k<j$ in the totally isotropic case, every invariant $k$-space of that kind lies in $\ker(z-I)$. When $k$ is below the indicated threshold, put $a=\dim\ker(z-I)\le n-d$. If no subspace of the required kind exists in $\ker(z-I)$, the ratio is zero. Otherwise the bounds of Lemma~\ref{rev:lem:unitary-subspace-counts} apply in dimensions $a$ and $n$: the exact non-degenerate-subspace count is symmetric in $k$ and $a-k$, so its upper bound holds also if $k>a/2$ (and if $k=a$ the count is one). The ratio is at most $64q^{-2dk}$ for non-degenerate subspaces and $8q^{-2dk}$ for totally isotropic subspaces. When $k$ is at least the indicated threshold, use the two displayed subspace estimates with $n\ge 2d$ or $n\ge\max(2j,d)$, respectively. More explicitly, for~$d\ge4$, put $N=\max(8,2d), H=\max(8,2j,d),$
\begin{equation*}
\begin{split}
 a_d&=2q^{-(N-4)}+q^{-(N-1)}+q^{-2\lfloor d/2\rfloor}+q^{-2d},\\
 b_d&=q^{-\lfloor(H-1)/2\rfloor}+2q^{-(H-2)}+q^{-2j},\\
 A_d&=\max(a_d,b_d,64q^{-2d}).
 \end{split}
\end{equation*}
For~$d\ge4$ and $k=1$ the fixed-space estimate applies since $j\ge2$. For the other $k$, the displayed subspace estimates apply whenever non-trivial eigenvalues occur. In particular the contribution of the unique subgroup of prime order of order $r$ is at most $\min(u,1/(r+1),A_d)$. For~$d\ge6$ we have $A_d\le5q^{1-\lfloor d/2\rfloor}$ directly from the three expressions.

All low primes (the characteristic, the divisors of $q+1$, and those with~$d\le3$) divide $p(q-1)(q+1)(q^2-q+1)$, where~$p$ is the characteristic. Their number is at most $2+4\log_3(q+1)$. For each $d\ge4$ the primes of degree $d$ divide $q^d-(-1)^d$ and hence number at most $d\log_3(q+1)$. For~$q\ge32$ the sum of the low contributions and the contributions for~$d=4,5,6$ is at most $u(2+19\log_3(q+1))$. The contribution for~$d=7$ is at most $35\log_3(q+1)q^{-2}$; the sum for~$d\ge8$ is bounded by $5\log_3(q+1)q^{-3}\left(\frac{17}{1-1/q}+\frac{4/q}{(1-1/q)^2}\right).$
Each of these bounds decreases for~$q\ge32$, as follows from the monotonicity of $q^{-a}\log(q+1)$ for~$a\ge2$. Using $\log_3(33)<4$ gives a total at most $257597/984064<3/10$.

For~$4\le q<32$ we sum over the actual prime divisors, for~$d\le15$ if~$q=4,5$ and $d\le9$ otherwise. For an odd cutoff $2k_0-1$, the remaining tail is at most
$$
5\lceil\log_3(q+1)\rceil q^{1-k_0}
 \left(\frac{4k_0+1}{1-1/q}+\frac{4/q}{(1-1/q)^2}\right).
$$
Write $\mathcal T(q,k_0)$ for the displayed tail bound. The finite sum
\begin{equation*}
\begin{split}
 L(q)={}&\sum_{\substack{r\mid p(q-1)(q+1)(q^2-q+1)\\r\ \mathrm{prime}}}
 \min\{u,1/(r+1)\}\\
 &+\sum_{d=4}^{2k_0-1}
 \sum_{\substack{r\mid q^d-(-1)^d,\ r\ \mathrm{prime}\\
                   \operatorname{ord}_r(-q)=d}}
 \min\{u,1/(r+1),A_d\}+\mathcal T(q,k_0)
\end{split}
\end{equation*}
uses $k_0=8$ for~$q=4,5$ and $k_0=5$ otherwise. Substitution and integer
factorization give the following rational upper bounds, with the entries
in the second row of each array bounding $1000L(q)$ from above:
$$
\begin{array}{c|rrrrrrrr}
 q&4&5&7&8&9&11&13&16\\ \hline
 1000L(q)\le&436&272&228&165&132&89&56&34
\end{array}
$$
$$
\begin{array}{c|rrrrrrr}
 q&17&19&23&25&27&29&31\\ \hline
 1000L(q)\le&31&24&16&13&14&12&11
\end{array}
$$
All entries are strictly less than $500$, as required.
For abelian $K$, the distinct primes dividing its order occur together in the order of some element of $K$. The bounds for the cyclic case therefore still apply to one subgroup of order $r$ for each prime $r$. The remaining subgroups of prime order contribute at most $u\sum_{r\mid D}r\le u(q+1)$ in subspace actions, and at most $2q^{3-n}(q+1)$ in non-subspace actions. Here the sums are over distinct primes and are zero when $D=1$. The large-field bound plus $3\cdot33/(2\cdot32^2)$ is less than $1/2$. For~$7\le q<32$, the two arrays give $L(q)\le228/1000$, while $u(q+1)\le12/49$; their sum is strictly less than $1/2$. For non-subspace actions the original bound $50/1024$ plus the extra term $2q^{3-n}(q+1)\le16/7^5$ is also less than $1/2$ for~$n\ge8$, $q\ge7$. This proves both assertions.
\end{proof}

\begin{lemma}\label{rev:lem:unitary-small-dimension-avoidance}
Let~$S=\PSU_n(q)$, where~$3\le n\le7$ and $q\ge16$, and let~$K\le S$ be cyclic. Then $\omega(|K|)\le\lfloor3q/8\rfloor$, and for every maximal subgroup $M<S$ we have $\Pr_{s\in S}(K^s\cap M\ne\{1\})\le1/2$.
\end{lemma}
\begin{proof}
Put~$m=\lfloor3q/8\rfloor$. By Subsection~\ref{subsec:matrix-orders}, for a unitary lift of a generator of $K$ there is a partition $(a_1,\ldots,a_v)$ of $n$ such that the prime-to-characteristic part of the order divides $\operatorname{lcm}_i(q^{a_i}-(-1)^{a_i})$; the characteristic can contribute one further prime only if the partition has a repeated part. Padding the partition with ones gives an upper bound using partitions of seven.

For the prime powers $16\le q<32$, factoring the integers in this finite partition formula gives the following maxima, where the characteristic is included as just described:
$$
\begin{array}{c|rrrrrrrr}
q&16&17&19&23&25&27&29&31\\ \hline
\text{upper bound}&6&6&5&6&6&7&7&7\\
\lfloor3q/8\rfloor&6&6&7&8&9&10&10&11
\end{array}
$$

For~$q\ge32$, let~$P_m$ be the product of the first $m$ primes. Then~$m\ge12$ and $P_m>(q+1)^7$. Indeed $P_{12}=7420738134810>(8\cdot13/3+1)^7$, and the quotient of successive thresholds $(8(m+1)/3+1)^7$ is less than two for~$m\ge12$, whereas each additional prime is greater than two. The product of the distinct primes of the prime-to-characteristic part is at most $(q+1)^7$, so there are at most $m-1$ such primes. This proves the claimed bound including the characteristic.
By Cauchy's theorem a non-trivial intersection $K^s\cap M$ contains a subgroup of prime order. Since $K$ is cyclic, for each prime $r$ dividing $|K|$ we need only test whether a generator of its unique subgroup of order $r$ has its conjugate in $M$. The bound $4/(3q)$ of \cite{LiebeckSaxl1991} (none of its exceptions occurs in these ranges) therefore gives an intersection probability at most $4\omega(|K|)/(3q)\le1/2$.
\end{proof}

When the field degree and the multiplication degree are coprime, the field action can be lifted on the multiplication group itself.

\begin{proposition}
\label{rev:prop:unitary-full-tori-even}
Let~$S=\PSU_n(q)$ be non-abelian simple, with~$n\geq3$, let~$S<X\le\Aut(S)$, put~$m=n$ if~$n$ is odd and $m=n-1$ if~$n$ is even, and let~$e$ be the order of the image of $X/S$ modulo the diagonal group. If~$(m,e)=1$ and $(n,q)\notin\{(3,3),(3,5)\}$, then~$(S,X)$ satisfies the normalizer--complement condition.
\end{proposition}
\begin{proof}
Write $q=p^f$. In the unitary multiplication construction, $(m,e)=1$ implies that $R=\gen{T,F^{2fm/e}}\cap X$ satisfies $RS=X$ and $K=R\cap S=T\cap S$ is cyclic, with
$$|K|=\begin{cases}(q^n+1)/((q+1)(n,q+1)),&n\text{ odd},\\ (q^{n-1}+1)/(n,q+1),&n\text{ even}.\end{cases}$$
A generator of $K$ is the projective image of the corresponding element of \cite[Propositions~5.21--5.22, pp.~484--485]{BGK2008}; in even dimension use the inverse determinant of the multiplication on the additional one-dimensional summand. Generation in the special unitary group implies generation in its projective quotient. These propositions give generation-failure probability less than $1/3$ with every non-identity element of $S$, except in the rows $(n,q)=(5,2),(6,2),(4,3),(4,2)$, where the bounds in Section~4.4 and Table~4 of that paper (pp.~463, 466) are $1/54$, $5/21$, $43/135$ and $2/5$, respectively (in the last two rows these are bounds for actual failure probabilities). Thus the generation-failure bound is less than $1/3$ except at $(4,2)$, where it is at most $2/5$. Since $R$ supplements $S$ and contains $K$, the same bounds apply to generation of $X$ with~$R$.

If~$n\ge8$ and $q\ge4$, Lemma~\ref{rev:lem:unitary-uniform-avoidance} gives an intersection probability less than $1/2$. If~$3\le n\le7$ and $q\ge16$, Lemma~\ref{rev:lem:unitary-small-dimension-avoidance} gives the bound $1/2$. In either case Lemma~\ref{lem:local-counting}\textup{(iii)} proves the assertion. It remains to treat $q=2,3$ or $3\le n\le7$ and $q<16$.

For a maximal subgroup $M<S$, Theorem~1 and Table~6 of
\cite{BurnessGuralnick2022} give $\fpr(z,S/M)\leq 1/(r+1)$ for
$z\in S$ of prime order $r$ in the unitary rows under consideration,
except that when $q=2$ and $r=3$ we use $1/3$. The exceptions in Table~6
at $n=4$ involving graph automorphisms do not concern $z\in S$.
The exceptional order-three ratios in that table are at most $1/3$;
the isomorphism $\PSU_4(2)\simeq\operatorname{PSp}_4(3)$ gives the same
bound in its alternative classical description. Write
$$
w_q(r)=\begin{cases}1/3,&q=2,\ r=3,\\1/(r+1),&\text{otherwise}.\end{cases}
$$

For~$n\leq16$ the sum of these weights over the distinct prime divisors
of $|K|$ is bounded as follows. In dimensions $3$ through $7$ take all
prime powers $q<16$ for which the proposition is stated, even allowing
$(m,e)>1$ in the numerical calculation. In dimensions $8$ through $16$
take $q=2,3$. Factoring the displayed orders gives the row maxima
$$
\begin{array}{c|rrrrrrr}
 n&3&4&5&6&7&8&9\\\hline
 \lceil1000\max\sum w_q(r)\rceil&72&375&89&422&43&357&384
\end{array}
$$
$$
\begin{array}{c|rrrrrrr}
 n&10&11&12&13&14&15&16\\\hline
 \lceil1000\max\sum w_q(r)\rceil&535&17&17&1&334&177&420
\end{array}
$$
All entries are strictly less than $1000(2/3)$. At $(4,2)$ the sum is $1/3$,
so the weaker generation bound $2/5$ also suffices. This proves these
rows by Lemma~\ref{lem:local-counting}.

It remains to consider $n\geq17$ and $q=2,3$. In a non-subspace action,
\cite[Proposition~4.2.3]{HarperMonograph2021} gives the bound $2q^{3-n}$
for each subgroup of prime order of $K$. There are at most $2n+1$ such subgroups, since
$|K|\leq q^n+1$ and $q\leq3$. Hence the avoidance probability is less
than $2(2n+1)q^{3-n}<2/3$.

For the subspace actions, a non-identity projective multiplication on
the odd-dimensional block is either non-scalar on that block, or, in
even dimension only, scalar on that summand but not on the whole space. The subgroup of $K$ acting as scalars on both summands has order dividing $(q+1)/(n,q+1)$, by the determinant condition. For even $n$ and $q=2,3$ there is at most one subgroup of prime order in this cyclic subgroup,
and it contributes at most $1/3$ by the preceding bounds.

If the multiplication is non-scalar on the block $L$, its degree over
$\mathbb F_{q^2}$ is an odd divisor $d>1$ of $m$. Every invariant
subspace in $L$ is linear over $\mathbb F_{q^{2d}}$. In even dimension
the extra line is a separate primary component, so every invariant
subspace is the direct sum of its intersection with~$L$ and either zero
or the extra line. Consequently an invariant $k$-space, with~$1\leq k\leq n/2$
(by orthogonal complementation for non-degenerate spaces), has a component
in $L$ of dimension $l=k$ or $k-1$, linear over $\mathbb F_{q^{2r}}$
for some prime $r\mid m$ with~$r\mid l$. For odd $n$ only $l=k$ occurs;
for totally singular spaces the non-degenerate extra line cannot occur.
If~$k=1$ the only possibility is the extra line (and no such possibility
in odd dimension). Its probability, in the non-degenerate-line action,
is at most $8q^{-2(n-1)}$.

For~$k\geq2$, a positive $l$ divisible by~$r\geq3$ requires $k\geq3$.
For each $r$ at most one of $k,k-1$ is divisible by~$r$. The number of the $l$-dimensional subspaces over the extension field is at most
$2q^{2l(m-l)/r}\leq2q^{2k(n-k)/3}$. The numbers of non-degenerate and totally singular $k$-spaces are at least $q^{2k(n-k)}/8$ and $q^{k(2n-3k)}/2$, respectively, by Lemma~\ref{rev:lem:unitary-subspace-counts}.
The exponent differences are at least $2kn/3$ and $kn/6$, respectively.
Thus the entire contribution from non-scalar multiplication on $L$,
without summing over individual elements of $K$, is at most $16\omega(m)q^{-n/2}\leq(16n/3)2^{-n/2}<1/3 \; (n\geq17),$
where~$\omega(m)$ is the number of distinct prime divisors of $m$ and
$\omega(m)\leq\log_2 n\leq n/3$. The last function decreases for
$n\geq17$, and the inequality at $17$ follows by squaring. For the
line action, $8q^{-2(n-1)}<1/3$ instead. Adding the contribution from elements acting as scalars on both summands
shows that the avoidance probability is strictly less than $2/3$.
Together with generation this proves the proposition.
\end{proof}

We now treat all unitary groups of dimension at least five. Only the case in which the multiplication degree and the order of the outer image modulo the diagonal group are not coprime requires a further construction.

\begin{proposition}
\label{rev:prop:unitary-large-all-outer}
Let~$S=\PSU_n(q)$ be non-abelian simple with~$n\geq5$. Let $S<X\le\Aut(S)$. If $\{1\}\ne B\le J<S$ and $X=SN_X(J)$, then there exists $E\le X$ such that $E\cap J=\{1\}$ and $\gen{B,E}=X$.
\end{proposition}
\begin{proof}
Write $q=p^f$, let~$m=n-\epsilon$, with~$\epsilon=0$ for odd $n$ and
$\epsilon=1$ for even $n$, and let~$e$ be the order of the image of $X/S$ in $\operatorname{Out}(S)/\Delta\simeq C_{2f}$, where $\Delta=\operatorname{Inndiag}(S)/S$. If~$(m,e)=1$, use
Proposition~\ref{rev:prop:unitary-full-tori-even}. Otherwise every prime dividing
$(m,e)$ is odd, and $q\geq8$. Choose $b\in B$ of prime order and a maximal subgroup $M<S$ containing $J$.

Use the unitary multiplication construction on $L=\mathbb F_{q^{2m}}$ (with the additional hermitian coordinate when $\epsilon=1$). Thus $T$ is the cyclic projective multiplication group and $F$ is induced by the map $v\mapsto v^p$, acting in the same way on the additional coordinate.
Let~$m_0$ be the product of the full prime powers in $m$ whose primes
divide $e$. Put~$t=(2f/e)(m/m_0)$ and $H=\gen{T,F^t}$.
The image of $F^t$ generates the prescribed field--graph subgroup since
$(m/m_0,e)=1$. As $T$ maps onto the diagonal group, $SH/S$ is the full inverse image of the subgroup of order $e$ in $\operatorname{Out}(S)/\Delta$. In particular $X\le SH$, so the modular law gives $RS=X$ for $R=H\cap X$. Set $K_0=T\cap S$ and $K=R\cap S$; in particular $K_0\le K$.
Then~$K/K_0$ is cyclic of order dividing $m_0$, since it embeds in the kernel of
the homomorphism $H/T\to\operatorname{Out}(S)/\Delta$, $hT\mapsto(hS)\Delta$, which has order $m_0$. Indeed $F^t$ has order $em_0$, and no non-identity power of $F^t$ is a multiplication on $L$: such a power fixes $1\in L$, so the multiplier would have to be one. Thus $F^tT$ has order $em_0$, whereas its image has order $e$.
The subgroup $K_0$ is non-trivial and contains the generating element
of \cite[Propositions~5.21--5.22]{BGK2008}, giving failure probability
less than $1/3$. Its own avoidance contribution is less than $1/2$
by Lemma~\ref{rev:lem:unitary-uniform-avoidance} when $n\ge8$. If $5\le n\le7$, then $m$ is either five or seven. Since $m\mid e\mid2f$ in the non-coprime case and $m$ is odd, $m\mid f$ and $q\ge2^m\ge32$. Lemma~\ref{rev:lem:unitary-small-dimension-avoidance} therefore gives an avoidance contribution at most $1/2$.

We bound the extra subgroups of prime order in $K$. Fix a prime $r$ dividing
$|K/K_0|$; each subgroup of order $r$ outside $K_0$ has exactly one
 generator above a fixed generator of the unique subgroup of order $r$
in the quotient. Here $r\mid e$, hence $r\mid f$ and $q\geq2^r$.
Write $h=m/r$ and denote by $z$ the generator above the chosen quotient element. Each such $z$ has a lift acting on $L$ as $M_a u$,
where $a^{q^m+1}=1$ and $u$ is a field automorphism of order $r$ over $E=\mathbb F_{q^{2h}}$. The image of $\gen{u}$ in the quotient by the multiplication group is the subgroup of order $r$ chosen above. In even dimension the multiplications act identically on the extra line, so no non-identity scalar on the full space is among them. In odd dimension their scalar subgroup is the norm-one group of order $q+1$ in $\mathbb F_{q^2}^*$. Applying Lemma~\ref{lem:norm-one-prime-subgroups}, with $Z=1$ or this scalar subgroup, respectively, bounds the number of these subgroups by $(q^m+1)/(q^h+1)<q^{m-h}$. By Lemma~\ref{lem:field-multiplication-characteristic}, $M_a u$ has minimal and characteristic polynomial $Y^r-c$ over $E$, where $c=N_{L/E}(a)\in\mathbb F_{q^2}^*$ since the projective image has order $r$.
On restricting scalars to $\mathbb F_{q^2}$ its module is a sum of
$h$ copies of the cyclic module with that polynomial. When $\epsilon=1$
there is also a one-dimensional summand on the extra line, on which the
lift acts as the identity, so $c=1$ in this case.

We give a bound for the number of invariant $k$-spaces of this operator.
Put~$Q=q^2$. If~$r\ne p$, factor $Y^r-c$ into distinct irreducible
polynomials of degrees $d_i$ over $\mathbb F_Q$. The ambient primary
multiplicities $a_i$ are $h$, with at most one additional dimension
from the extra line. For a tuple $(b_i)$ with
$\sum_i d_i b_i=k$ there are at most
$2^r Q^{\sum_i d_i b_i(a_i-b_i)}$ invariant subspaces, by Lemma~\ref{lem:invariant-subspaces-semisimple}. If~$r=p$, $Y^r-c$ is the $r$th power of a linear factor, since the finite field has characteristic $p$. Subtracting its root gives a nilpotent transformation $N$. Put $a_i=\dim\ker N^i-\dim\ker N^{i-1}$; thus $a_i=h$ except $a_1=h+\epsilon$. For an invariant subspace of dimension $k$ use the corresponding integers $b_i$ of Lemma~\ref{lem:nilpotent-subspaces}, so that $\sum_i b_i=k$. That lemma, with field size $Q=q^2$, gives at most
$$\left(\frac{Q-1}{Q-2}\right)^r Q^{\sum_i b_i(a_i-b_i)}\le 2^r Q^{\sum_i b_i(a_i-b_i)}$$
subspaces with these counts.
In either case Cauchy--Schwarz, using $\sum d_i=r$ in the semisimple
case and $r$ indices in the unipotent case, bounds the exponent of $Q$
by~$(h+\epsilon)k-k^2/r$. There are at most $(k+1)^r$ possible types.
Hence the number of invariant $k$-spaces is at most
$(2(k+1))^r q^{2(h+\epsilon)k-2k^2/r}.$

For small dimensions we use the more precise count from the same two lemmas. Put $a_1=h+\epsilon$, $a_2=\cdots=a_r=h$ and $D(q)=(q^2-1)/(q^2-2)$. The number of invariant $k$-spaces is at most
$$
 D(q)^r\sum_{\substack{0\le j_i\le a_i\\j_1+\cdots+j_r=k}}
 q^{2\sum_{i=1}^r j_i(a_i-j_i)}.
$$
Indeed, by \eqref{eq:subspace-sharp-bound}, each subspace-count factor in the two lemmas, after its leading power of the field size is removed, is at most $D(q)$, since the field sizes are at least $q^2$. In the semisimple case a primary factor of degree $d$ contributes $d$ entries with the same multiplicity and the same subspace dimension; forgetting the equalities among these entries can only increase the sum. The additional line, when present, contributes to a linear primary factor, so its entry may be taken to be the first. In the unipotent case we forget the inequalities $b_1\ge b_2\ge\cdots\ge b_r$. In both cases the remaining sum runs over the displayed tuples.

For an action on non-degenerate or totally isotropic subspaces of dimension $k$, take $1\leq k\leq n/2$ (use orthogonal complementation for larger non-degenerate subspaces). Both orbit sizes are
at least $q^{k(2n-3k)}/8$, by Lemma~\ref{rev:lem:unitary-subspace-counts}. Put $E_r(k)=2mk(1-1/r)-(3-2/r)k^2.$
The contribution of all subgroups of prime order outside $K_0$ of order $r$ is
therefore less than $8(2(k+1))^r q^{m-h-E_r(k)}$.
For~$n\geq20$ we use $q\geq2^r$ to bound $(2(k+1))^r$ by
$q^{1+\log_2(k+1)}$. The expression $E_r(k)-m+h$ is increasing in
$r\ge3$, because $(2k-1)m\ge2k^2$ for~$1\le k\le n/2$.
The function $E_3(k)-2m/3-1-\log_2(k+1)$ is concave on $[1,n/2]$.
At $k=1$ it is $2m/3-13/3$, and at $k=n/2$ it is at least
$n^2/12-4n/3-1/3-\log_2(n/2+1)$. Both are at least $n/3-4$ for
$n\ge20$ (at $20$, use $11^3<2^{11}$, and then differentiate the
second difference). There are at most $\log_2 n\le n/4$ possible primes.
Thus the extra contribution for~$n\ge20$ is less than $2n q^{4-n/3}\le40\cdot8^{-8/3}=5/32<1/6,$
where the upper bound decreases as $n$ increases from $20$.

For $5\le n\le19$ use the more precise sum. For each prime $r\mid m$ put $q_r=2^r$ and define
$$
 E(j_1,\ldots,j_r)=m-h-k(2n-3k)+2\sum_{i=1}^r j_i(a_i-j_i),
 \qquad k=\sum_{i=1}^r j_i.
$$
For each $1\le k\le\lfloor n/2\rfloor$, we must bound the sum of
$8D(q)^r q^{E(j_1,\ldots,j_r)}$ over the tuples and the primes $r$ dividing $m$ and $e$. The following table gives, for each dimension, the largest exponent over all such tuples even allowing every prime divisor of $m$, and an upper bound for $1000$ times the largest sum over $k$ with $q$ replaced by $q_r$ for each prime. The negative exponents justify this replacement, since $q\ge q_r$ and $D(q)$ is decreasing.
$$
\begin{array}{c|rrrrrrrr}
 n&5&6&7&8&9&10&11&12\\\hline
 \max E&-3&-3&-5&-5&-5&-3&-9&-9\\
 1000\text{ bound}\le&2&2&1&1&1&34&1&1
\end{array}
$$
$$
\begin{array}{c|rrrrrrr}
 n&13&14&15&16&17&18&19\\\hline
 \max E&-11&-11&-9&-9&-15&-15&-17\\
 1000\text{ bound}\le&1&1&1&1&1&1&1
\end{array}
$$
Here are explicit rules to obtain the entries, using only sums of integers and rational numbers. For each $r$ start with $A_0(0)=1$, $A_0(k)=0$ for $k>0$, and successively calculate
$$A_i(k)=\sum_{j=0}^{\min(a_i,k)}q_r^{2j(a_i-j)}A_{i-1}(k-j)\quad(1\le i\le r).$$
Then sum $8D(q_r)^r q_r^{m-h-k(2n-3k)}A_r(k)$ over the prime divisors $r$ of $m$, take the maximum over $k$, and round up after multiplying by $1000$. To obtain the first row of bounds instead start with $B_0(0)=0$, $B_0(k)=-\infty$ for $k>0$ (meaning that no tuple is available), and replace the recurrence by
$$B_i(k)=\max_{0\le j\le\min(a_i,k)}\bigl(2j(a_i-j)+B_{i-1}(k-j)\bigr).$$
Add $m-h-k(2n-3k)$ to $B_r(k)$ before taking the maximum over $r,k$. For example, when $n=5$ we have $r=5$, $h=1$, $\epsilon=0$ and all $a_i=1$. The sums for $k=1,2$ are respectively $8D(32)^5\cdot5/32^3$ and $8D(32)^5\cdot10/32^4$; the corresponding exponents are $-3,-4$. This gives the first column. In all dimensions the extra contribution is less than $1/20$, hence less than $1/6$.

For a non-subspace action we estimate the dimension of the space of all linear endomorphisms commuting with the lift, over $\mathbb F_{q^2}$. In the semisimple case the $r$ eigenvalues on the large summand each have multiplicity $h$, and the extra line, if present, increases at most one multiplicity by one. In the unipotent case the large summand has $h$ blocks of size $r$, and the extra line, if present, increases the number of blocks of size at least one by one. In both cases Lemma~\ref{lem:matrix-centralizers} gives dimension at most $rh^2+2h\epsilon+\epsilon\le n^2/r+1$, since $n=rh+\epsilon$ and $\epsilon\in\{0,1\}$. By the unitary centralizer order formula
\cite{Wall1963} (see also \cite[proof of Theorem~6.7, p.~3056]{FulmanGuralnick2012}), the order of the centralizer is $q$ to the dimension
of this algebra times a product of factors of the form
$\prod_{j=1}^v(1-(-q)^{-dj})$, with at most $r$ such products:
in the semisimple case there are at most $r$ primary factors (paired
factors count as one), and in the unipotent case at most two distinct
Jordan block sizes. Each product is at most two, by the scaled order
estimates above (the general linear factors only decrease the bound).
Hence the unitary centralizer has order at most $2^r q^{n^2/r+1}$.
The special unitary group has index $q+1$ in the full unitary group (the determinant maps onto the norm-one scalars, by acting on one non-degenerate line), and its scalar centre has order at most $q+1$. Since $z\in S$, the chosen unitary lift differs from a special unitary lift by a norm-one scalar, which does not change its full unitary centralizer. Thus Lemma~\ref{lem:class-central-quotient} shows that passage to the projective special unitary class decreases the class-size lower bound by at most a factor $(q+1)^2$. Since $q\ge2^r\ge8$, $|z^S|>\frac{q^{n^2}}{2(q+1)^2 2^r q^{n^2/r+1}} \ge q^{n^2(1-1/r)-5}.$
Theorem~4.4 and Lemma~4.7 of \cite{BurnessGuralnick2022} give a
fixed-point ratio less than $|z^S|^{-1/2+2/n}$. For~$n\ge20$ we may
weaken the class bound to $q^{n^2/3-5}$ and use
$(n^2/3-5)(1/2-2/n)\ge n^2/8$, so the total extra contribution is
less than $(2n/3)q^{m-n^2/8}<1/6$.
For $7\le n\le19$ put
$B_r=\lfloor(n^2(1-1/r)-5)(1/2-2/n)\rfloor$.
Direct substitution for the primes dividing $m$ gives
$B_r>m-h$ and $\sum_{r\mid m,\ r\ \mathrm{prime}}(2^r)^{m-h-B_r}<1/100.$
For $n=7$ the only prime is seven, $h=1$, $B_7=7$ and the sum is $1/128$; for $8\le n\le19$ the sum is in fact less than $1/1000$. This bounds the extra contribution in these dimensions.

In dimension five the only possible prime is $r=5$, so $h=1$, $\epsilon=0$ and $q\ge32$. The commuting algebra has dimension five. The centralizer formula above gives order at most $2^5q^5\le q^6$. Since $2(q+1)^2\le q^3$, the projective class has size greater than $q^{16}$. For this dimension the sharper fixed-point-ratio exponent $-1/2+1/5=-3/10$ holds, by \cite[Theorem~1 and Table~1]{BurnessFPR2007I} (see also the proof of Lemma~4.7 in \cite{BurnessGuralnick2022}). There are fewer than $q^4$ additional subgroups of order five, so their total contribution is less than $q^{4-48/10}=q^{-4/5}\le1/16<1/6$.

In dimension six the only possible prime is $r=5$ and $q\ge32$.
The lift acts identically on the extra non-degenerate line and its
space of commuting endomorphisms has dimension at most eight, by Lemma~\ref{lem:matrix-centralizers} with $r=5,h=1,\epsilon=1$. In the semisimple case its eigenvalue $1$ is the unique eigenvalue of multiplicity two; in the unipotent case all eigenvalues are $1$. Thus no non-identity scalar multiple of the lift is conjugate to it. Moreover the determinant map on its full unitary centralizer is onto, since the norm-one scalars on the extra line commute with the lift. By the equality case of Lemma~\ref{lem:class-central-quotient}, the projective special unitary class has the same size as the full unitary class.
There are at most five scaled order products in the centralizer formula,
each at most $\exp(q/(q^2-1))$, so their product is less than two for
$q\ge32$. Consequently $|z^S|>q^{28}/4$. Even with the exponent
$-1/2+2/6=-1/6$, the total extra contribution is less than
$4^{1/6}q^{4-28/6}\le4^{1/6}32^{-2/3}<1/6$ (raise to the sixth power).
In both types of action the avoidance probability for~$K$ is less than
$2/3$.
The generation estimate and Lemma~\ref{lem:local-counting} complete
the proof.
\end{proof}

Dimensions three and four require distinct choices of multiplication groups; their small parameters are included below.

\begin{proposition}
\label{rev:prop:unitary-low-all-outer}
Let~$S=\PSU_n(q)$ be non-abelian simple, where~$n\in\{3,4\}$.
Let $S<X\le\Aut(S)$. If $\{1\}\ne B\le J<S$ and $X=SN_X(J)$, then there exists $E\le X$ such that $E\cap J=\{1\}$ and $\gen{B,E}=X$.
\end{proposition}
\begin{proof}
Put~$q=p^f$, $e=| (X/S)\Delta/\Delta|$, where
$\Delta=\operatorname{PGU}_n(q)/S$, and put~$d=(n,q+1)$.
Use the unitary multiplication construction with~$m=3$.
Write $D=q^2-q+1$. Its socle kernel $K_0=T\cap S$ has order
$D/d$ if~$n=3$ and $(q^3+1)/d$ if~$n=4$.
If~$(3,e)=1$, Proposition~\ref{rev:prop:unitary-full-tori-even} applies, except at
$(n,q)=(3,3),(3,5)$. In these two cases the same coprime Frobenius
section and multiplication torus give a supplement $R$ with
$R\cap S=K_0\simeq C_7$. By Lemma~\ref{sa:lem:unitary-seven}, every non-identity $b\in S$ generates $S$ with some conjugate of $K_0$. The prime-kernel
argument of Lemma~\ref{lem:local-counting}\textup{(v)} completes these two rows.

Suppose henceforth that $3\mid e$. Then~$3\mid f$, so $q=8$ or $q\geq27$.
Put~$H=\gen{T,F}$, where~$F$ is the prime-field Frobenius on the
three-dimensional multiplication block and, for~$n=4$, on the extra
line. Set $R=H\cap X$ and $K=R\cap S$. We have $RS=X$, $\{1\}\ne K_0\le K$,
and $K/K_0$ embeds in the group of order three generated by the image
of $u=F^{2f}$ in $H/T$. By \cite[Propositions~5.21--5.22]{BGK2008}, a generator of $K_0$ has generation-failure probability strictly less than $1/3$ with every non-identity element of $S$. More precisely, those propositions concern $\operatorname{SU}_3(q)$ and $\operatorname{SU}_4(q)$ and the generators of the cyclic subgroups of orders $q^2-q+1$ and $q^3+1$, respectively, before passage to the projective quotient. These subgroups contain the centre of order $d$, so their images generate $K_0$. Every maximal subgroup containing such a generator contains the centre, and the coset actions and proportions of fixed cosets agree in the central quotient. Thus the same generation bound holds in $S$. The excluded parameters in the cited propositions do not occur when $3\mid e$. We prove that, for
any maximal subgroup $M<S$, the probability that $K^s\cap M\ne\{1\}$
for uniform $s\in S$ is at most $2/3$.

The contribution of the prime-order subgroups in $K_0$ is at most $1/3$
when $q\ge27$. Indeed, if~$a=\lfloor q/4\rfloor\ge6$, the product of
the first $a+1$ primes exceeds $(4(a+1))^3+1>q^3+1\ge |K_0|$.
For~$a=6$ this is $510510>28^3+1$, and the ratio of successive cubic
thresholds is less than two while each additional prime is greater than
two. Thus $\omega(|K_0|)\le a$, and the bound $4/(3q)$ of
\cite[Theorem~1]{LiebeckSaxl1991} gives the assertion. At $q=8$ the
orders of $K_0$ in dimensions three and four are $19$ and $513=3^3\cdot19$.
By \cite[Theorem~1]{BurnessGuralnick2022}, with no relevant exception
for these socles and inner elements, the respective contributions are
at most $1/20$ and $1/4+1/20=3/10$.

We next bound the contribution from prime-order subgroups outside $K_0$.
There is nothing to do if~$K=K_0$. Otherwise all such subgroups have order three. In dimension three their number is at most $|K_0|=D/d$, by Lemma~\ref{lem:prime-subgroups-quotient}. In dimension four Lemma~\ref{lem:norm-one-prime-subgroups}, with $m=r=3$, $h=1$ and $Z=1$ (the extra line is fixed pointwise), gives the bound $(q^3+1)/(q+1)=D$.

On the three-dimensional block a representative acts as $M_bu$. By Lemma~\ref{lem:field-multiplication-characteristic}, its minimal and characteristic polynomial over $\mathbb F_{q^2}$ is $Y^3-c$, where $c=N_{\mathbb F_{q^6}/\mathbb F_{q^2}}(b)$. In dimension three we may choose a special unitary lift because $z\in S$; its determinant is $c$, so $c=1$. In dimension four the representative fixing the extra line pointwise has cube one because its projective image has order three, and hence $c=1$ there as well.
Consequently in characteristic different from three the three-dimensional
block has the distinct eigenvalues $1,\zeta,\zeta^2$, with~$\zeta$ a
primitive cube root of unity; in characteristic three it has Jordan
form $J_3$. In dimension four there is in addition a one-dimensional
summand with eigenvalue one.

\emph{Dimension three.} On either of the subspace actions (isotropic or
non-degenerate lines), there are at most three fixed lines for each of the
extra generators. The orbit sizes are $q^3+1$ and $q^2D$, respectively,
and the latter is greater than the former for~$q\ge8$. Thus the total
extra contribution is at most $3/(d(q+1))\le1/3$.
For a non-subspace maximal subgroup, the classification in
\cite[Tables~8.5--8.6]{BrayHoltRoneyDougal2013} gives $|M|\le q^3$
for the present values of $q$. To see the bound, the monomial and
irreducible torus-normalizer orders are at most $6(q+1)^2/d$ and $3D/d$;
the orthogonal case has order at most $q(q^2-1)$; the proper unitary
subfield case has order at most $|\operatorname{PGU}_3(q_0)|$
with~$q_0\le q^{1/3}$, hence less than $2q^{8/3}$.
The exceptional orders are at most $2520$ for~$q\ge27$; at $q=8$ the
subfield and exceptional orders are at most $216$ (and $d=3$); the maximal-subgroup orders $10752,1512,216,162,57$ are also given in \cite[p.~66]{Atlas1985} (\href{https://www.math.rwth-aachen.de/~Thomas.Breuer/ctbllib/ctbltoc/data/U3(8).html}{CTblLib maximal-subgroup list for~$U_3(8)$}), with the first two corresponding to the subspace stabilizers.
These bounds are all at most $q^3$.
The full unitary centralizer of the indicated lift has order at most
$(q+1)^3$ (the regular unipotent order is $(q+1)q^2$).
Its determinant map is onto: use the non-singular $1$-eigenspace in the
semisimple case, and the scalar group in characteristic three, when
$(3,q+1)=1$. Passage to $S$ therefore loses at most the factor $d$
in class size, so
$$
|z^S|\ge\frac{|\operatorname{GU}_3(q)|}{d(q+1)^3}
 =\frac{q^3(q^2-1)(q^3+1)}{d(q+1)^2}.
$$
Using $\fpr(z,S/M)=|z^S\cap M|/|z^S|$, the extra contribution is at most
$(D/d)q^3/|z^S|\le1/(q-1)<1/3$, using the displayed lower bound uniformly
for all the extra generators. Combining with the bound for~$K_0$ proves the required avoidance estimate in dimension three. In particular at $q=8$, $d=3$ and $|K_0|=19$, the contribution from $K_0$ is at most $1/20$, and the extra contribution is at most $1/9$ on either subspace action and at most $1/7$ on the other actions. The sum is less than $2/3$. Thus this same construction covers all outer images for~$\PSU_3(8)$, including the non-split ones; no separate computation of maximal subgroups of an almost simple extension is required.

\emph{Dimension four: subspace actions.} If~$p\ne3$, the eigenspace of
$1$ is a non-degenerate two-space. The other eigenspaces are either two
non-degenerate lines or a paired pair of isotropic lines. Thus there are
at most $q^2+3$ invariant lines, at most $q+3$ isotropic invariant lines,
and at most $2q^2+4$ invariant two-dimensional subspaces (choose the dimensions in the
three eigenspaces). A totally isotropic invariant two-space must, if the
other two eigenspaces are isotropic, be the sum of an isotropic line of
the $1$-eigenspace and one of those two lines. There are at most $2(q+1)$
such two-dimensional subspaces. If~$p=3$, write $N=z-1$ on the natural module, using
the indicated lift. Its Jordan form is $(3,1)$. The invariant lines are
in the two-dimensional kernel, so there are at most $q^2+1$ lines and at
most $q+1$ isotropic lines (the kernel contains the extra non-singular line).
An invariant two-space is either the kernel or a cyclic module of length
two, generated by a vector of $\ker N^2\setminus\ker N$. There are at
most $(q^6-q^4)/(q^4-q^2)=q^2$ such cyclic modules. Each contains the
isotropic line $\operatorname{im} N^2$; a two-dimensional totally isotropic subspace
containing this line corresponds to an isotropic line in its non-degenerate
two-dimensional quotient with the induced hermitian form. There are $q+1$ of
these. The kernel itself is not totally isotropic. Hence the same four
upper bounds apply in both characteristics.

The orbit sizes for the non-degenerate lines, isotropic lines,
non-degenerate two-dimensional subspaces and totally isotropic two-dimensional subspaces, respectively,
are $\frac{q^3(q^4-1)}{q+1}, (q^2+1)(q^3+1), q^4D(q^2+1), (q^3+1)(q+1).$
These follow from the unitary order formula and the isotropic flag count.
Orthogonal complementation also handles the non-degenerate three-dimensional subspaces.
Multiplying each of the four fixed-space bounds by~$D$ and dividing by
the corresponding orbit size gives at most $2/(q+1)$ in all four cases
(by direct cancellation and $q\ge8$). Thus the extra contribution in a
subspace action is at most $2/9<1/3$.

\emph{Dimension four: non-subspace actions.} In the full unitary group
the centralizer of each indicated lift has order at most
$q(q+1)^3(q^2-1)$: the semisimple cases have centralizers
$\operatorname{GU}_2(q)\times\operatorname{GU}_1(q)^2$ or
$\operatorname{GU}_2(q)\times\operatorname{GL}_1(q^2)$, and the
unipotent centralizer has order $q^4(q+1)^2$ by the centralizer formula
of \cite{Wall1963}. Its determinant map is onto, using scalars on the
extra line. No distinct scalar multiple of the lift is conjugate to it:
in the semisimple case the eigenvalue one is the unique eigenvalue of
multiplicity two, and in the unipotent case all eigenvalues are one.
Consequently $|z^S|\ge C(q):=\frac{q^5(q^3+1)(q^4-1)}{(q+1)^2}>\frac34 q^{10}.$
By \cite[Theorem~4.4 and the proof of Lemma~4.12]{BurnessGuralnick2022},
for a non-subspace maximal subgroup not of symplectic type,
$\fpr(z,S/M)<|z^S|^{-1/4}$. The exceptional exponent for symplectic type
is addressed separately below. Thus the extra contribution for the
other types is less than $D C(q)^{-1/4}$. For~$q\ge27$ it is less than
$(4/3)^{1/4}q^{-1/2}<1/3$. For~$q=8$, it is less than $11/30$ since
$C(8)=849838080$ and $(30\cdot57)^4<11^4 C(8)$. Adding the bound
$3/10$ for~$K_0$ gives strictly less than $2/3$.

Finally let~$M$ have symplectic type. Its projective symplectic socle
has index at most two in the inner-diagonal normalizer (and hence in
$M$). Every element of order three of $M$ therefore belongs to that
socle. In characteristic three no element of type $(3,1)$ preserves a
non-degenerate alternating form: odd Jordan block sizes in a symplectic
unipotent partition have even multiplicity in odd characteristic
\cite{Wall1963}. In other characteristics an element in the indicated
projective unitary class has, in the symplectic group after choosing its
order-three lift, eigenvalues $1,1,\zeta,\zeta^{-1}$. These determine
one semisimple symplectic class, with centralizer of order at least
$q(q^2-1)(q-1)$ (the fixed symplectic plane and the other torus).
Consequently $|z^S\cap M|\le q^3(q^4-1)/(q-1)$, by the symplectic order
formula, and the entire extra contribution is at most $\frac{Dq^3(q^4-1)}{(q-1)C(q)} =\frac{q+1}{q^2(q-1)}<\frac13.$
Adding the contribution of $K_0$ gives the required bound also here.

Choose a prime-order element $b\in B$ and a maximal subgroup containing
$J$. The strict generation bound and the avoidance bound just proved
have sum less than one. Lemma~\ref{lem:local-counting} supplies the
required conjugate of $R$ and completes the proof.
\end{proof}

The following corollary collects the unitary constructions. It does not
require $X/S$ to be cyclic, nor does it assume the existence of a
complement to $S$ in $X$.

The unitary case is complete once the remaining parameter choices are assigned to the preceding propositions.

\begin{corollary}
\label{rev:cor:unitary-all}
Let $S=\PSU_n(q)$ be non-abelian simple and $S<X\le\Aut(S)$. If $\{1\}\ne B\le J<S$ and $X=SN_X(J)$, then there exists $E\le X$ such that $E\cap J=\{1\}$ and $\gen{B,E}=X$.
\end{corollary}
\begin{proof}
For~$n=3,4$ apply Proposition~\ref{rev:prop:unitary-low-all-outer}.
For $n\ge5$ apply Proposition~\ref{rev:prop:unitary-large-all-outer}.
\end{proof}

\section{Even-dimensional orthogonal groups}\label{sec:orthogonal-extensions}

We now consider $S=\POmega_{2m}^{\varepsilon}(q)$, $m\ge4$. We first treat the extensions by graph automorphisms over $\mathbb F_2$, then those involving triality in dimension eight. The remaining cases are divided according to whether the quotient of $X$ by its inner-diagonal part involves a field automorphism. The separate calculations in dimension eight over $\mathbb F_3$ and $\mathbb F_4$ come last. The constructions use the cyclic multiplication groups and the dihedral groups described in Section~\ref{sec:lie-tools}. The intersections with $S$ are determined by the homomorphisms described there; subspace counts are used to estimate fixed-point ratios.
\subsection{Graph extensions over the field of order two}
\label{sa:sec:D-split-completion}
For these extensions we use the same construction of a cyclic supplement in every dimension. To estimate the intersections of conjugacy classes with maximal subgroups, we first bound the dimensions of the eigenspaces of elements of prime order.

\begin{lemma}
\label{sa:lem:D-graph-socle-support}
Let $S=\POmega_{2m}^{\varepsilon}(q)$, with~$m\geq4$,
and let~$1\neq b\in S$ have prime order.  With~$\nu(b)$ denoting the
codimension of the largest eigenspace of a linear preimage, as in
\cite[Notation~4.1.2]{HarperMonograph2021}, one has $\nu(b)\in\{2\}\cup\{4,5,\ldots\}.$
In particular, $\nu(b)\neq1,3$.
\end{lemma}

\begin{proof}
The invariant $\nu$ is unchanged on multiplying a preimage by a scalar. If~$b$ has prime order $l$ and $A$ is a preimage in $\Omega(V)$, then~$A^l$ is central and scalar, of order dividing two (trivial in characteristic two). If~$l$ is the characteristic, we may choose a representative of order $l$ by taking the $l$-part of the cyclic group $\gen A$ and choosing the appropriate generator; it is unipotent since $t^l-1=(t-1)^l$ in that characteristic. Otherwise $A$ has order prime to the characteristic and is semisimple. Thus we may work over the algebraic closure with a representative preserving the quadratic form, which is either semisimple or unipotent. Suppose first that the representative is semisimple.  Its
eigenvalues occur in inverse pairs, with equal multiplicities.  If a largest
eigenspace has eigenvalue $\lambda\notin\{1,-1\}$, then the
$\lambda^{-1}$-eigenspace has the same dimension and $\nu(b)\geq m\geq4.$
If a largest eigenspace has eigenvalue $1$ or $-1$, its codimension is even:
in characteristic two the eigenvalues other than $1$ occur in inverse pairs. In odd characteristic the non-$\{1,-1\}$ eigenvalues occur in inverse pairs, and the multiplicity
of $-1$ is even because the representative has determinant one.  Hence in
the semisimple case a positive value of $\nu(b)$ is either $2$ or at least
$4$.

Now suppose that the representative is unipotent.  In odd characteristic let~$A$ be the unipotent representative and let~$A^*$ denote its adjoint with respect to the non-degenerate symmetric bilinear form. Since $A^*=A^{-1}$ and $A+I$ is invertible, the transformation $T=(A-I)(A+I)^{-1}$ satisfies $T^*=-T$. In fact, taking adjoints gives $(A^{-1}+I)^{-1}(A^{-1}-I)=-(A-I)(A+I)^{-1}$. Thus the bilinear form $(u,v)\mapsto (Tu,v)$ is alternating, and its rank is even (successively split off non-degenerate two-dimensional subspaces). By non-degeneracy of the original form this rank is $\operatorname{rank}T=\operatorname{rank}(A-I)=\nu(b)$. In characteristic two the homomorphism from the orthogonal group to the additive group of order two given by $A\mapsto\operatorname{rank}(A-I)\bmod 2$ is the Dickson invariant, with kernel $\Omega(V)$ (see \cite[Chapter~11]{Taylor1992}). Thus $\nu(b)$ is again even.  This excludes
$1$ and $3$ in all cases.
\end{proof}

Over the field of order two a graph involution and a cyclic odd-order subgroup suffice to construct the supplement.

\begin{proposition}
\label{sa:prop:D-pure-graph-q2-highrank-closure}
Let $S=\POmega_{2m}^{\varepsilon}(2)$, with~$m\ge4$ and $\varepsilon\in\{+,-\}$, let~$X=\gen{S,r}$ for a graph involution $r$ induced by an isometry of the natural space, and let~$\{1\}\ne B\le J<S$. Then there exists a cyclic subgroup $E\le X$ of order $2(2^{m-1}+1)$ such that $|E\cap S|=2^{m-1}+1$, $E\cap J=\{1\}$ and $\gen{B,E}=X$.
\end{proposition}
\begin{proof}
Use the orthogonal decomposition $V=U\perp W$, where~$\dim U=2$, $U$ has type $-\varepsilon$ and $W$ has minus type, and take a generator $a$ of the norm-one multiplication group on $W$ (acting trivially on $U$). Its order is $N=2^{m-1}+1$. On $U$ take the involution $j$ in the dihedral description of $O(U)$ in Section~\ref{sec:lie-tools}, extended by the identity on $W$. Its rank difference from the identity is one, so it lies in $X\setminus S$ by the Dickson invariant. Since $|X:S|=2$, we may use it as $r$. Since $a$ has odd order and commutes with~$r$, the element $y=ar$ has order $2N$, $y^N=r$, and $R=\gen{y}$ satisfies $RS=X$ and $K=R\cap S=\gen{a}$. The multiplication by a generator of the norm-one group is irreducible on $W$: the least $i>0$ with~$N\mid 2^i-1$ is $2m-2$. Indeed, it divides $2m-2$, whereas any proper divisor of $2m-2$ is at most $m-1$ and $2^{m-1}-1< N$.

Choose a prime-order element $b\in B$ and a maximal subgroup $M<S$ containing $J$. We estimate the two probabilities in Lemma~\ref{lem:local-counting}. 

\smallskip
\par\medskip\indent\textbf{Claim 1.} \textit{The probability that $K^s\cap J\ne\{1\}$ is at most $1/4$, $1/18$ and $1/3$ for $m=4,5,6$, respectively, and is less than $1/2$ for $m\ge7$.}

For each prime $l$ dividing $N$, let~$z_l$ generate the subgroup of order $l$ in $K$. Its only rational eigenvalue over $\mathbb F_2$ is $1$, with eigenspace $U$: a non-identity multiplication on the field underlying $W$ fixes no non-zero vector. In ranks $4,5,6$, the theorem of \cite[Theorem~1 and Table~6]{BurnessGuralnick2022} therefore gives $\fpr(z_l,S/M)\le1/(l+1)$. To check the exceptions, $l$ is odd; the only characteristic-two even-orthogonal rows of Table~6 for odd $l$ have $l=3$ and an eigenspace of dimension $2m-2$ for the eigenvalue one. This is not our element. The exception described in Remark~4.3 for~$\POmega_8^+(2)$ and a subgroup $Sp_6(2)$ has an order-three element with no non-zero fixed vector, and is likewise excluded. This also accounts for the actions related by triality. The sums for~$m=4,5,6$ are therefore bounded by~$1/4$, $1/18$ and $1/4+1/12=1/3$, respectively, since $N=9,17,33$.

For~$m\ge7$, \cite[Proposition~4.2.2]{HarperMonograph2021} gives $\fpr(z_l,S/M)<2^{3-m}$ in the non-subspace actions. In a subspace action we have a totally singular subspace, a non-singular line or a non-degenerate subspace; in the last case we may take the perpendicular subspace, so in all cases its dimension $k$ is at most $m$. The full isometry group contains $S$ with index two. As the only rational eigenspace of $z_l$ is the two-dimensional space $U$, there are at most three non-zero eigenvectors. Lemma~\ref{rev:lem:quadratic-subspace-count} with $N=2m$, $q=2$ and $e_t\le3$ bounds the full-group ratio by $3\cdot2^{2-2m}+2^{3-m}$. Multiplying by at most two for the passage to an $S$-orbit gives $\fpr(z_l,S/M)\le 2(2^{4-2m}+2^{3-m})$. The same bound thus applies in all the maximal actions. For~$m=7$, $2^{m-1}+1=65$ has two distinct prime divisors. For~$m\ge8$, the inequality $3^{m-1}>2^{m-1}+1$ gives $\omega(N)\le m-1$. Hence the sum over primes is at most $4(2^{-10}+2^{-4})$ for~$m=7$, and $2(m-1)(2^{4-2m}+2^{3-m})$ for~$m\ge8$. The second bound decreases for~$m\ge8$ (each summand decreases on incrementing $m$), and both bounds are less than $1/2$.

\smallskip
\par\medskip\indent\textbf{Claim 2.} \textit{The probability of failure of generation is at most $6187/8400$, $7067/14880$ and $96073/249984$ for $m=4,5,6$, respectively, and is less than $7/20$ for $m\ge7$.}

When the only maximal subgroups containing $y$ are one of type $O_2^{-\varepsilon}(2)\times O_{2m-2}^-(2)$ and one of type $Sp_{2m-2}(2)$, the calculation in the proof of \cite[Proposition~5.5.8]{HarperMonograph2021} bounds their combined contribution by
$$g(m)=\frac14+\frac1{16}+\frac1{2^{m-1}-1}+\frac2{2^m-1}+\frac4{2^{2m-3}}.$$
Indeed Lemma~\ref{sa:lem:D-graph-socle-support} shows that $\nu(b)=2$ or $\nu(b)>3$, and the displayed expression is the larger of the two bounds for these values of $\nu(b)$ in that proof. For~$m\ge7$, Harper's Theorem~5.5.4 gives exactly the required upper bounds on the multiplicities, and $g(m)\le g(7)<7/20$. For~$m=4,5,6$ we verify separately the required information about the maximal subgroups, since these ranks are excluded in Remark~5.5.2 of the same reference.

For~$m=4,5,6$ the reducible calculation can be performed uniformly. On $U$ the element $y$ has a single non-trivial Jordan block of size two with eigenvalue one. Its only invariant one-dimensional subspace $L_0$ is non-singular: in the plus-type model the coordinate interchange fixes $(1,1)$, of quadratic value one, and in the minus-type model the field automorphism fixes $1$, also of quadratic value one. On $W$ the action of $y$ is irreducible and has no eigenvalue one. Since the minimal polynomials on $U$ and $W$ are coprime, polynomial projections in $y$ onto these two spaces show that every invariant subspace splits as the sum of its intersections with them. Thus the only non-zero proper invariant subspaces are $L_0,U,W,W+L_0$. Stabilizing $W$ is equivalent to stabilizing $U$, and stabilizing $W+L_0=L_0^\perp$ is equivalent to stabilizing $L_0$. The two stabilizers have types $O_2^{-\varepsilon}(2)\times O_{2m-2}^-(2)$ and $Sp_{2m-2}(2)$ (the non-singular one-dimensional subspace stabilizer; see \cite[Section~2.3 and Proposition~5.5.5]{HarperMonograph2021}). Consequently every reducible maximal subgroup containing $y$ is one of these two specific stabilizers. This proves the required multiplicity bounds, without applying the full statement of Harper's theorem outside its range.

\emph{Ranks five and six.} For irreducible overgroups, the proof of
\cite[Proposition~5.5.6]{HarperMonograph2021} applies after the following
finite checks.  When $m=5$, the prime $17$ is a primitive prime divisor of
$2^8-1$; when $m=6$, the prime $11$ is a primitive prime divisor of
$2^{10}-1$.  Thus a power of $y$ supplies the required
element whose order is divisible by a prime $r$ with $\operatorname{ord}_r(2)=2m-2$.  There are no proper subfield groups,
the imprimitive possibility in the primitive-divisor classification
requires $q>3$, and a field-extension subgroup is excluded by the power
$y^N=r$ with~$\nu(r)=1$.  The fully deleted permutation-module subgroup is
also impossible: $S_{12}$ has no element of order $34$, while $S_{14}$ has
no element of order $66$.  For the latter assertion, an element whose order
is divisible by~$2$, $3$ and $11$ requires disjoint cycle support at least
$2+3+11=16$.  After the fully deleted module is removed, apply
\cite[Theorem~7.1]{GuralnickSaxl2003}.  In dimensions greater than eight,
the only additional tensor-indecomposable primitive exception relevant to
a bireflection is the degree-ten group with generalized Fitting subgroup
$\PSU_5(2)$.  This can arise only when $m=5$, and it does not contain our
element because $|\PSU_5(2)|=2^{10}3^5\mathbin{\cdot}5\mathbin{\cdot}11$
is not divisible by~$17$.  The natural classical alternatives in the cited theorem belong to the matrix-group cases already excluded above.  Hence no irreducible maximal
overgroup occurs.

Thus $g(m)$ bounds the generation failure in ranks five and six. Its values are $7067/14880$ and $96073/249984$, respectively.

\emph{For~$m=4$, $\varepsilon=-$.} The maximal subgroups of $O_8^-(2){:}2=X$ are listed in
\cite{Atlas1985,AtlasO8m2}.  Apart from the normal subgroup $S$, the
list is
$$
\begin{gathered}
 2^6{:}U_4(2){:}2,
 \quad Sp_6(2)\times2,
 \quad 2^{3+6}{:}(L_3(2)\times S_3),
 \quad 2^{1+8}{:}(S_3\times S_5),\\
 S_3\times S_8,
 \quad L_2(16){:}4,
 \quad (S_3\times S_3){:}2\times S_5,
 \quad L_2(7){:}2.
\end{gathered}
$$
None of the last six types contains an element of order $9$.  For the two
types with a normal $2$-subgroup, every odd-order subgroup injects into the
quotient, and neither $L_3(2)\times S_3$ nor $S_3\times S_5$ has an
element of order $9$.  Also $S_8$ has no $9$-cycle,
$9\nmid |L_2(16){:}4|$, the Sylow $3$-subgroups of
$(S_3\times S_3){:}2\times S_5$ have exponent $3$, and
$9\nmid |L_2(7){:}2|$.  Since $y^2$ has order $9$, none of these six
types contains $y$.

The two remaining types give at most the two stabilizers just described. The ATLAS list is exhaustive, so the generation contribution is at most $g(4)=1199/1680$.

\emph{For~$m=4$, $\varepsilon=+$.} The ATLAS maximal-subgroup list for~$X$, together with the triality fusion
recorded in the character-table data
\cite{Atlas1985,AtlasO8p2,CTblLibO8p2Graph}, gives the following complete list of
possibilities for a maximal subgroup $H<X$ not equal to $S$:
$$
\begin{array}{c|c}
 [X:H] & H\cap S\\ \hline
 120   & Sp_6(2)\\
 135   & 2^6{:}A_8\\
 960   & A_9\\
 1120  & (3\times U_4(2)){:}2\\
 1575  & 2^{1+8}_+{:}(S_3\times S_3\times S_3)\\
 2025  & 2^{3+6}{:}L_3(2)\\
 11200 & 3^4{:}2^3.S_4\\
 12096 & (A_5\times A_5){:}2^2.
\end{array}
$$
We eliminate five of these rows directly by using $a\in\gen{y^2}\le H\cap S$.
For the rows of indices $135$ and $1575$, factor out the normal $2$-group.
The resulting quotients $A_8$ and $S_3^3$ have no element of order $9$.
In the index-$12096$ row, the Sylow $3$-subgroups of
$(A_5\times A_5){:}2^2$ have exponent $3$, so this row also contains no
element of order $9$.  In the index-$2025$ row, $|H\cap S|=86016=2^{12}\cdot3\cdot7,$
so again $9\nmid |H\cap S|$.

For the index-$960$ row one has $H\simeq S_9$ and $H\cap S\simeq A_9$ in the
deleted permutation-module embedding over $\F_2$.  Every element of
order $9$ in $A_9$ is a $9$-cycle, and on the deleted $8$-dimensional
module its characteristic polynomial is $\frac{t^9-1}{t-1}=\Phi_3(t)\Phi_9(t).$
By construction, however, $a$ is the identity on $U$ and is irreducible of
order $9$ on $W$, whence $\chi_a(t)=(t-1)^2\Phi_9(t).$
The two polynomials are different.  Thus $a$, and therefore $y$, is not
contained in a maximal subgroup from the index-$960$ row.

The stabilizers of $L_0$ and $U$ account for the rows of indices $120$ and $1120$; their combined contribution is at most $g(4)=1199/1680$.

It remains to verify the index-$11200$ row.  Put~$H_0=S_3\wr S_4.$
Section~8.11 of \cite{BreuerPermChars1999} constructs exactly the
permutation character $\pi=1_{H_0}^{X}$
of degree $11200$.  The computation uses the CTblLib table
\texttt{O8+(2).2} and the constructed wreath-product table
\texttt{Sym(3)wrS4}.  The class orders in this table have a unique entry equal to $18$, at position $64$ (this entry can be retrieved by applying \texttt{Positions} to the list given by \texttt{OrdersClassRepresentatives}, with second argument $18$).  Thus $X$ has a unique conjugacy
class of elements of order $18$; the displayed
character in that computation has $\pi(64)=1.$
Since $|y|=18$, the element $y$ belongs to class $64$.  The value
$\pi(y)=1$ counts the fixed cosets in $X/H_0$, and fixed cosets are in
bijection with the $X$-conjugates of $H_0$ that contain $y$.  Hence $y$
lies in exactly one such conjugate.

The restriction of $\pi$ to $S$ is displayed in the same computation.  Its
largest value away from the identity is $256$.  Hence, for every
$1\neq b\in S$ and in particular for every prime-order $b$, $\fpr(b,X/H_0)=\frac{\pi(b)}{11200} \leq\frac{256}{11200}=\frac4{175}.$
The full bound for generation failure in the plus case is therefore $g(4)+4/175=6187/8400$.

\smallskip
\indent\emph{Conclusion.} In rank four the sum of the two failure bounds is at most $6187/8400+1/4=8287/8400<1$. In ranks five and six it is at most $7067/14880+1/18<1$ and $96073/249984+1/3<1$, respectively. In all higher ranks it is less than $7/20+1/2<1$. By Lemma~\ref{lem:local-counting}, there is a conjugate $E=R^s$ satisfying the conclusion.
\end{proof}

\subsection{Extensions of $\POmega_8^+(q)$ involving the graph automorphism of order three}
In dimension eight the outer automorphism group contains the graph group $S_3$, so the constructions for the other even-dimensional orthogonal groups do not suffice. We first treat the field of order two. For larger fields we use the normalizer of a cyclic subgroup of $C_S(\tau)\simeq G_2(q)$ when a pure triality $\tau$ occurs, and a generation representative from the literature otherwise. In the pure triality case the diagonal part of the supplement will be obtained by taking a centralizer in the finite inner-diagonal group, without a calculation in a root lattice.

For the field of order two the centralizer of a Sylow subgroup of order seven gives a supplement even when the outer quotient is not cyclic.

\begin{proposition}\label{rev:prop:d4-binary-triality}
Let~$S=\POmega_8^+(2)$ and let~$S<X\leq\Aut(S)$ with~$X/S\simeq C_3$ or $S_3$. If~$\{1\}\ne B\le J<S$, then there exists $E\le X$ with~$E\cap J=\{1\}$ and $\gen{B,E}=X$.
\end{proposition}
\begin{proof}
Let~$Y/S$ be the subgroup of order three of $X/S$. The order of $S$ is $2^{12}3^5 5^2 7$; by \cite{CTblLibO8p2}, a Sylow $7$-subgroup $P$ has normalizer $7{:}6$, the faithful semidirect product of $P$ by a cyclic group of order six. Hence $C_S(P)=P$. By Lemma~\ref{rev:lem:sylow-prime-centralizer}, $R=C_X(P)$ supplements $S$ and $R\cap S=P$. The subgroup $C_Y(P)=R\cap Y$ has order $21$: indeed its image in $X/S$ is $Y/S$ and its kernel is $P$. It is abelian, being generated by the central subgroup $P$ and a lift of a generator of $Y/S$. Since its order is square-free, it is cyclic. Let~$y$ generate it.

The list of maximal subgroups of $Y=S.3$ in \cite[p.~85]{Atlas1985} (entry $O_8^+(2).3$) has just one conjugacy class, apart from $S$, whose members have order divisible by seven. A representative is $M\simeq (U_3(3){:}2)\times C_3$, of index $14400$. We may take $P\le M$ by Sylow conjugacy. The subgroup $U_3(3){:}2$ contains $L_3(2){:}2$ (see \cite{CTblLibU33outer}), whose Sylow $7$-normalizer is $7{:}6$ (see \cite{CTblLibL32outer}). It follows by Sylow conjugacy inside $M$ that $|N_M(P)|\ge126$. On the other hand $Y=SN_Y(P)$ gives $|N_Y(P)|=3|N_S(P)|=126$. Thus $N_Y(P)=N_M(P)$. Lemma~\ref{lem:fixed-cosets-subgroups} gives $[N_Y(P):N_M(P)]=1$ conjugate of $M$ containing $P$. As $y\in C_Y(P)\le M$, $y\notin S$ and $P\le\gen{y}$, it follows that $M$ is the unique maximal subgroup of $Y$ containing $y$.

Choose $b\in B$ of prime order and a maximal subgroup $M_J$ of $S$ containing $J$. The actions of $Y$ on the cosets of $M$ and of $S$ on the cosets of $M_J$ are faithful and primitive: maximality gives primitivity, and a non-trivial normal subgroup of an almost simple group contains its simple normal subgroup, which is not contained in the stabilizer. By \cite[Theorem~1 and Table~6]{BurnessGuralnick2022}, $\fpr(b,Y/M)\le 1/3$ and $\fpr(t,S/M_J)\le1/8$ for a generator $t$ of $P$. Indeed the exceptional actions for this simple normal subgroup in that table have degrees $120$ or $135$, and none of their exceptional elements have order seven. The sum of the two failure probabilities in Lemma~\ref{lem:local-counting}(iii), with $C=R$ and $D=\gen{y}$, is at most $1/3+1/8<1$ by (i) and (ii).
\end{proof}

For the remaining triality extensions there are two cases, according as the projection of $X/S$ on the graph and field group contains a pure triality or not. In the first case we use the cyclic subgroup of order $q^2-q+1$ in the fixed group $G_2(q)$ and its normalizer. We give the normalizer and fixed-point calculations before treating the two cases in a single proposition.

We record the normalizer information used in the triality arguments. Let $G=G_2(q)$ with $q>2$. There is a cyclic rational torus $T$ of order $N=q^2-q+1$, and $N_G(T)/T\simeq C_6$ acts on $T$ by powers of the $q$-power automorphism. The $G$-class of $T$ is invariant under field automorphisms. Here are details of the normalizer assertion, including the distinction between the finite and algebraic normalizers.

By \cite[Propositions~2.1--2.3 and Table~1, row~6]{GaltStaroletov2023}, in the split algebraic group $\mathbf G$ of type $G_2$ this torus is obtained from a split maximal torus by replacing the split Frobenius by its product with conjugation by a representative of a Weyl group element $w_0$ of order six. In these coordinates the fixed-point equation on the torus is $w_0(v^q)=v$ (or the inverse convention). Thus $w_0$ acts as the inverse of the $q$-power map on $T$. The algebraic normalizer in $G$ has quotient $\gen{w_0}\simeq C_6$. The split field automorphisms preserve the Weyl group class and hence preserve the $G$-class of the torus by the same correspondence.

Since $q>2$, the normalizer equality in Corollary~1.5 of \cite{Baykalov2024} gives precisely the full finite normalizer. By Zsigmondy's theorem there is a primitive prime divisor $r$ of $q^6-1$, which divides $N$. The $q$-power map on the subgroup of order $r$ has order six, so the action of $N_G(T)/T$ on $T$ is faithful and $C_G(T)=T$.

We next record the action of a primitive prime-order subgroup on the natural eight-dimensional space. The assertion is independent of the particular normalizer or supplement in which that subgroup occurs.

\begin{lemma}\label{lem:d4-primitive-eigenvalues}
Let $q>2$ be a prime power, let $S=\POmega_8^+(q)$, and let $\tau$ be a standard triality automorphism. Identify $C_S(\tau)\simeq G_2(q)$ with its faithful group of isometries on the natural eight-dimensional quadratic space $V$. If $r$ is a primitive prime divisor of $q^6-1$ and $u\in C_S(\tau)$ has order $r$, then $V=U\perp W$, where $W=\ker(u-I)$ has dimension two and $u$ acts irreducibly on $U$ of dimension six. The eigenvalues on $U$ are $\lambda,\lambda^q,\ldots,\lambda^{q^5}$ for an element $\lambda$ of order $r$. Both summands have minus type. Moreover $C_S(\tau)$ fixes a vector $a$ of norm one, which belongs to $W$.
\end{lemma}
\begin{proof}
The faithful action and the fixed vector follow from the realization of $G_2(q)$ as the automorphism group of the split octonion algebra, with identity $a$ and multiplicative quadratic norm $Q$ (\cite[Section~4.7.2]{Wilson2009}). We use only this fact about that algebra. Since $r$ is prime to the characteristic, $u$ is diagonalizable. A non-identity eigenvalue has order $r$, and its six field conjugates are distinct. Every further non-identity eigenvalue would require a further orbit of length six, counted with multiplicity. Thus the remaining two eigenvalues are one. This proves the assertion about the irreducible summand. The two summands are perpendicular: for eigenvectors $v,w$ with eigenvalues $\alpha,\beta$, preservation of the polar form gives $B(v,w)=\alpha\beta B(v,w)$. The eigenvalue one therefore pairs to zero with every other eigenvalue, so both summands are non-degenerate. The order of $q$ modulo $r$ is six, whence $q^3\equiv-1\pmod r$. On $U\simeq\mathbb F_{q^6}$ the adjoint of multiplication by $\lambda$ is multiplication by $\lambda^{-1}=\lambda^{q^3}$. Thus its polar form is $B(v,w)=\operatorname{Tr}_{\mathbb F_{q^6}/\mathbb F_q}(c v w^{q^3})$ for some $c\in\mathbb F_{q^3}^*$. Indeed the non-degenerate trace pairing writes the form as $\operatorname{Tr}(vL(w))$ for a linear map $L$; the adjoint identity gives $L(\lambda w)=\lambda^{-1}L(w)$, and symmetry gives $c^{q^3}=c$ when $c=L(1)$. The norm form $Q_0(v)=\operatorname{Tr}_{\mathbb F_{q^3}/\mathbb F_q}(c v^{q^3+1})$ has this polar form. If $q$ is odd, $Q_0=Q|_U$ by polarization. In characteristic two their difference is the square of a linear functional (take square roots using perfection of the field); this functional is fixed by $u$, since both forms are preserved by $u$. As $u-I$ is invertible on $U$, the functional is zero. Surjectivity of the norm $\mathbb F_{q^6}^*\to\mathbb F_{q^3}^*$ permits rescaling to $c=1$. The norm construction in Section~\ref{sec:lie-tools} has minus type, and the orthogonal sum has plus type, so $W$ also has minus type. Finally $a\in W$ since $u$ fixes $a$.
\end{proof}

The following calculation takes place entirely in finite matrix groups. In odd characteristic a proper similitude of a quadratic space of dimension $2m$ is a linear map $g$ with $Q(gv)=\mu(g)Q(v)$ and $\det g=\mu(g)^m$. This is a subgroup of the similitude group (taking determinants in the polar-form identity gives $\det g=\pm\mu(g)^m$). Over the algebraic closure, multiplying a proper similitude by a scalar whose square is $\mu(g)^{-1}$ gives an isometry of determinant one. Hence its projective image is in the adjoint orthogonal group, and conversely. A projective matrix fixed by the $q$-power map has a representative over $\mathbb F_q$: divide its entries by any one non-zero entry, so that the common scalar introduced by the $q$-power map cancels. Consequently the finite fixed-point group is precisely the projective image of the proper similitude group. In plus type the automorphism theorem identifies it with the inner-diagonal group of $\POmega_{2m}^+(q)$ (\cite[Theorem~2.5.12]{GLS1998}; see also \cite[Section~5.2]{HarperMonograph2021}).

\begin{lemma}\label{lem:d4-finite-centralizer}
Let $q>2$ be odd, $S=\POmega_8^+(q)$, $G=\operatorname{Inndiag}(S)$, and let $u\in S$ have prime order $r$ with $\operatorname{ord}_r(q)=6$. Suppose that its order-$r$ lift to $\Omega_8^+(q)$ has a fixed space of dimension two and acts irreducibly on a complementary six-dimensional space. Put $C=C_G(u)$ and let $A$ be its Sylow $2$-subgroup. Then $C$ is abelian, $CS=G$, and
$$A\simeq C_{(q+1)_2}\times C_{(q+1)_2},$$
where $(q+1)_2$ denotes the largest power of two dividing $q+1$. Every subgroup of odd order of $N_G(\gen{u})$ centralizes $A$. In particular, if $T$ is a cyclic subgroup of $S$ containing $u$, then $C_G(T)=C$ and every automorphism of $S$ normalizing $T$ normalizes $A$.
\end{lemma}
\begin{proof}
Write $V=U\perp W$ for the two summands, with $\dim U=6$ and $\dim W=2$. As in the preceding eigenvalue calculation, $U$ can be identified with $\mathbb F_{q^6}$ with form $\operatorname{Tr}_{\mathbb F_{q^3}/\mathbb F_q}(v^{q^3+1})$. Both summands have minus type, so we may identify $W$ with $\mathbb F_{q^2}$ with form $w^{q+1}$. A projective similitude centralizing $u$ has a representative centralizing the order-$r$ lift: conjugation could change that lift only by a scalar, whose square and $r$th power must both be one. As $r$ is odd, the scalar is one. Such a representative preserves the two summands. On $U$ its matrix is multiplication by $a\in\mathbb F_{q^6}^*$, by irreducibility and the description of commuting matrices as polynomials in the irreducible matrix. It has multiplier $a^{q^3+1}=\mu\in\mathbb F_q^*$, since the trace pairing is non-degenerate. On $W$ every similitude is multiplication by $b$ with $b^{q+1}=\mu$, possibly followed by the $q$-power map: after division by one such multiplication map this is the description of the isometries of a minus-type plane in Section~\ref{sec:lie-tools}. The latter alternative has determinant $-\mu$ on $W$, while multiplication on $U$ has determinant $N_{\mathbb F_{q^6}/\mathbb F_q}(a)=\mu^3$. Properness therefore excludes the $q$-power map. Consequently
$$ C\simeq \{(a,b):a\in\mathbb F_{q^6}^*,\ b\in\mathbb F_{q^2}^*,\ a^{q^3+1}=b^{q+1}\in\mathbb F_q^*\}/\{(c,c):c\in\mathbb F_q^*\}.$$
This is an abelian quotient of a subgroup of a product of two cyclic groups, and hence is generated by at most two elements. For each of the $q-1$ multipliers the two norm equations have respectively $q^3+1$ and $q+1$ solutions; division by the scalars gives $|C|=(q^3+1)(q+1)$. The multiplier can be any non-square, so the image of $C$ in $G$ is not contained in the projective special orthogonal group. Its norm-one multipliers on $W$, extended by the identity on $U$, have both spinor norms by Lemma~\ref{lem:spinor-multiplication}. The scalar $-I$ on $V$ has trivial spinor norm, since the involutions on the two summands have the same spinor norm ($q^3+1$ and $q+1$ have the same $2$-part). Hence $C$ maps onto the quotient of the projective special orthogonal group by $S$ as well. These two quotients each have order two, which proves $CS=G$.

Set $N=q^2-q+1$, an odd integer. For a pair $(a,b)$ of common multiplier $\mu$, its $(q+1)$st power modulo scalars is represented by $(a^{q+1}/\mu,1)$. The $N$th power of this pair is $(1,1)$, since $a^{(q+1)N}=\mu$ and $N\equiv1\pmod{q-1}$. Thus the exponent of $A$ divides $(q+1)_2$. Since $|A|=(q+1)_2^2$ and $A$ has at most two generators, the structure theorem for finite abelian groups proves the displayed isomorphism.

A representative of an element of $N_G(\gen{u})$ normalizes the order-$r$ lift subgroup, since its generator of odd prime order cannot acquire a non-trivial scalar factor. It preserves $U,W$ and normalizes the algebra of multiplication maps on $U$. Its conjugation action on that algebra fixes $\mathbb F_q$, hence is a $q^i$-power map with $i$ taken modulo six. On the cyclic multiplication group on $W$ its action is the identity or the $q$-power map. If the element has odd order, its action on the first algebra has odd order, so $i$ is even; its action on the second group is the identity. The $2$-part of $q^6-1$ divides $q^2-1$, because $q^4+q^2+1$ is odd. Thus the $q^i$-power map fixes the $2$-part of the first multiplication group. Every member of $A$ is represented by a pair of $2$-power order (use the Sylow subgroup of the abelian group of pairs before taking the quotient). It follows that the element centralizes $A$. Finally, $C$ is abelian and contains $T$, so $C_G(T)=C_G(u)=C$. The group $G$ is normal in $\Aut(S)$; an automorphism normalizing $T$ normalizes this centralizer and its characteristic Sylow $2$-subgroup.
\end{proof}

The next estimate concerns prime-order elements of the normalizer in the fixed group $G_2(q)$.

\begin{lemma}
\label{rev:lem:d4-inverting-involutions}
Let~$S=\POmega_8^+(q)$, $q\geq4$, let~$\tau$ be standard triality,
and let~$T$ be a torus of order $q^2-q+1$ in $C_S(\tau)=G_2(q)$.
If~$w\in N_{G_2(q)}(T)$ has prime order and non-trivial image in $N_{G_2(q)}(T)/T$, then for every
maximal subgroup $M<S$, $\operatorname{fpr}(w,S/M)<\frac{3}{2q^{5/2}}.$
\end{lemma}
\begin{proof}
Choose a primitive prime divisor $r$ of $q^6-1$, which exists by Zsigmondy's theorem for $q>2$, and let $u\in T$ have order $r$. Lemma~\ref{lem:d4-primitive-eigenvalues} gives six distinct non-identity eigenvalues $\lambda,\lambda^q,\ldots,\lambda^{q^5}$, a two-dimensional fixed space $W$, and a vector $a\in W$ of norm one fixed by the whole group $G_2(q)$.

Write $wuw^{-1}=u^j$. The prime order $\ell$ of $w$ is two or three. By the normalizer calculation above, $j$ has order $\ell$ modulo $r$. If $uv=\lambda^i v$, then $u(wv)=w u^{j^{-1}}v=\lambda^{ij^{-1}}wv$, with the exponents read modulo $r$. Consequently $w$ permutes the six one-dimensional eigenspaces in $6/\ell$ cycles of length $\ell$.

If $\ell=2$, each pair of interchanged lines gives one eigenvalue $1$ and one $-1$ in odd characteristic, since $w^2=1$. The determinant condition in $\Omega_8^+(q)$ forces multiplicities $4,4$. In characteristic two, $w-I$ has rank at least three, and $(w-I)^2=0$ gives rank at most four. The Dickson invariant forces even rank, so its Jordan form is $J_2^4$. Thus $\nu(w)=4$ in both characteristics.

If $\ell=3$, each cycle of three lines has a basis $v,wv,w^2v$. Its matrix is a cyclic permutation matrix, with characteristic polynomial $t^3-1$. The space $W$ is non-degenerate by Lemma~\ref{lem:d4-primitive-eigenvalues}. The vector $a$ lies in $W$ and is fixed by $w$. Choose $c\in W$ with $B(a,c)\ne0$. In odd characteristic $W=\gen{a}\perp(a^\perp\cap W)$ and an isometry fixing $a$ acts as $1$ or $-1$ on the one-dimensional second summand. In characteristic two $a^\perp\cap W=\gen{a}$, so preservation of $B(a,c)$ implies that $c$ is sent to $c+da$ for some $d\in\mathbb F_q$. The equation $Q(c+da)=Q(c)$ then gives $d^2+dB(a,c)=0$, which has at most two solutions. In both cases the stabilizer of $a$ in the isometry group of $W$ has order at most two. Hence $w$ acts trivially on $W$. If the characteristic is not three, the eigenvalue multiplicities of $w$ over the algebraic closure are $4,2,2$; in characteristic three the Jordan form is $J_3^2\oplus J_1^2$. In either case $\nu(w)=4$.

For non-subspace maximal subgroups other than triality conjugates of
non-singular line stabilizers (the $\Omega_7(q)$ or $\operatorname{Sp}_6(q)$ type), apply Theorem~4.2.1 of
\cite{HarperMonograph2021}. For~$q\ge4$ the exceptional correction in dimension eight
is at most $1/6$ after excluding that type (which is a line action
up to triality), and the class-size estimate for~$\nu\geq3$ used in the
proof of Proposition~4.2.2 there gives
$|w^S|>\frac14\frac{q}{q+1}q^{12}\geq q^{12}/5$. Consequently
$\operatorname{fpr}(w,S/M) < |w^S|^{-1/2+1/8+1/6} < 5^{5/24}q^{-5/2}<\frac32q^{-5/2}.$

We check the subspace actions directly. By the reduction using the radical of the restricted polar form at the end of Section~\ref{sec:lie-tools}, a reducible maximal subgroup is a stabilizer of a totally singular subspace, a non-singular line or a non-degenerate subspace. Taking perpendicular subspaces where necessary, the maximal stabilizers arise from singular lines, singular two-dimensional subspaces,
the two families of maximal singular four-dimensional subspaces, non-singular lines,
and non-degenerate two-, three- or four-dimensional subspaces (the three-dimensional subspace case
only in odd characteristic). A singular three-dimensional subspace has a
unique containing maximal singular space in each family, so its
stabilizer is not maximal. Triality permutes the singular line action
and the two maximal singular four-dimensional subspace actions. Since $w$ is fixed by
triality, it suffices to check singular lines in those three actions. The exceptional
$\Omega_7(q)$ (or $\operatorname{Sp}_6(q)$) actions are also covered by the
non-singular line count below, since they are triality conjugates of
line stabilizers and $w$ is fixed by triality. Here we use the maximal
subgroup list in \cite[Table~8.50]{BrayHoltRoneyDougal2013}.

By Lemma~\ref{lem:eight-dimensional-invariant-counts}, all the matrix types obtained above satisfy the same bounds on invariant subspaces. There are at most $2[4,1]_q$ fixed lines, and the numbers of invariant subspaces of dimensions two, three and four are less than $2q^6$, $4q^7$ and $3q^8$, respectively. The singular line orbit has size $(q^3+1)[4,1]_q$, and each non-singular line orbit has size at least $q^3(q^4-1)/2$. The resulting ratios are at most $2/q^3$ for $q\ge4$ (for the second ratio use $[4,1]_q=(q^4-1)/(q-1)$ and $q-1\ge3$).
The orbit of a non-degenerate three-dimensional subspace in odd characteristic has size $\frac{q^7(q^4-1)(q^4+q^2+1)}2>\frac{q^{15}}4.$
The full orthogonal group and $\Omega$ have the same orbits here by Lemma~\ref{lem:orthogonal-orbits}, applied in dimension eight.
The resulting ratio is less than $16/q^8\le2/q^3$.
The number of singular two-dimensional subspaces is
$(q^3+1)(q^2+1)^2(q^2+q+1)>q^9$, by counting flags. The orthogonal group
order formulas give the orbit sizes for non-degenerate two- and
four-dimensional subspaces of sign $\epsilon$, respectively,
$$
\frac{q^6(q^4-1)(q^3+\epsilon)}{2(q-\epsilon)}>q^{12}/4,
 \qquad
 \frac{q^8(q^2+\epsilon)^2(q^4+q^2+1)}2>q^{16}/4.
$$
By Lemma~\ref{lem:orthogonal-orbits}, the orbit sizes are unchanged on passing to $\Omega$. Thus the ratios are bounded by~$2/q^3$,
$8/q^6$, and $12/q^8$, respectively, all at most $2/q^3$ for~$q\geq4$.
Since $2/q^3\leq q^{-5/2}$, the assertion follows.
\end{proof}

The same supplement construction works for all subgroups of the graph--field group containing a pure triality, regardless of the order of the field projection. We state it separately from the numerical estimates.

\begin{lemma}\label{lem:d4-triality-supplement}
Let $S=\POmega_8^+(q)$, $q>2$. Let $\Gamma\simeq S_3$ and $\Phi$ be the standard graph and cyclic field automorphism groups of $S$, respectively. Let $H\le\Gamma\times\Phi$ contain an element $\tau\in\Gamma$ of order three and put $X=SH$. Write $e$ for the order of the projection of $H$ on $\Phi$, and put $G=C_S(\tau)\simeq G_2(q)$. Let $T=\gen{t}$ be a cyclic rational torus of order $N=q^2-q+1$ in $G$. Then there is a subgroup $R\le X$ with $RS=X$, containing $T$ and $\tau$, such that $K=R\cap S\le N_G(T)$ and $K/T\simeq C_{(6,e)}$. For each prime $\ell$ dividing $(6,e)$ there are at most $N$ subgroups of order $\ell$ in $K$ not contained in $T$, and there are no other prime-order subgroups of $K$ outside $T$.
\end{lemma}
\begin{proof}
The standard graph group centralizes $G$ pointwise: the three outer simple roots are permuted and their commuting root groups in $G$ have the same parameter, whereas the central simple root is fixed. The resulting positive and negative root groups generate $G$. The graph group commutes with the standard field group. If $\psi$ generates the projection of $H$ on $\Phi$, put $L=G\rtimes\gen{\psi}$. By the normalizer data above, $N_G(T)/T\simeq C_6$ and field automorphisms preserve the $G$-class of $T$. Thus $L=GN_L(T)$. Let $\Pi$ be the set of primes dividing $e$. Apply Lemma~\ref{lem:sylow-hall-supplement} with $X=L$, $S=G$, $P=T$. It gives $L_0\le N_L(T)$ containing $T$, with $GL_0=L$ and $(L_0\cap G)/T$ a Hall $\Pi$-subgroup of $C_6$, hence cyclic of order $(6,e)$.

The map $\Gamma\times L_0\to\Gamma\times\gen{\psi}$ induced by the quotient map $L\to L/G$ is onto. Its inverse image $R$ of $H$ is contained in $X=SH$ and maps onto $H$ modulo $S$. Also $T$ and $\tau$ belong to $R$ and $R\cap S=L_0\cap G$. The final assertions follow from Lemma~\ref{lem:prime-subgroups-quotient}. This argument does not require the field automorphism $\psi$ itself to normalize $T$.
\end{proof}

\begin{lemma}\label{lem:d4-triality-generation}
Let $S=\POmega_8^+(q)$, $q>2$, let $\tau$ be a standard graph automorphism of order three, and let $t\in C_S(\tau)\simeq G_2(q)$ have order $q^2-q+1$. Put $Y=S\gen{\tau}$. For every prime-order element $b\in S$ the proportion of $s\in S$ with $\gen{b,(t\tau)^s}\ne Y$ is strictly less than $1/2$ and is at most
\begin{equation}\label{eq:d4-triality-F}
 F(q)=\frac2{q^{12/5}}+\frac{2\min\{(q^2-q)/6,16\}(q+1)^2}{q^{9/2}}
       +\mathbf 1_{q\equiv2\ (3)}\frac{2(q^3-q)}{3q^{9/2}},
\end{equation}
where the indicator is one if $q\equiv2\pmod3$ and zero otherwise. For $q\ge16$ we have $F(q)<1/8$.
\end{lemma}
\begin{proof}
The estimate is the one in the proof of \cite[Proposition~5.6.5]{HarperMonograph2021}, for the element $t\tau$ of $Y$. The conjugacy class of $t\tau$ in $Y$ equals its $S$-class, since $\tau$ commutes with $t$. The estimates in that proof involve only $q>2$, not the field degree. In the first maximal-subgroup case of the cited proof, the relevant element is $z=(t\tau)^3=t^3$: it is $|z|=(q^2-q+1)/(3,q^2-q+1)$ that is relatively prime to $q+1$. Indeed $q^2-q+1=(q+1)(q-2)+3$, and if $q=3k-1$ then $q^2-q+1=3(3k^2-3k+1)$ is not divisible by nine. Thus the assertion about the order on the six-dimensional summand in that proof follows also when $q\equiv2\pmod3$. For the last bound, when $q\ge16$,
$$F(q)\le\frac2{16^2}+\frac{32(17/16)^2}{16^{5/2}}+\frac{2}{3\cdot16^{3/2}}<\frac18,$$
using $q^{-12/5}\le q^{-2}$, $(q+1)^2/q^2\le(17/16)^2$ and $q^3-q<q^3$.
\end{proof}

The subgroup of the outer automorphism group generated by the graph and field automorphisms determines which generation estimate is needed. We treat all its possible subgroups in one proposition, including the case in which the diagonal automorphisms must be adjoined.

\begin{proposition}\label{rev:cor:d4-triality-all}
Let $S=\POmega_8^+(q)$ and $S<X\le\Aut(S)$. Suppose that the image of $X/S$ in the graph automorphism group $S_3$ contains an element of order three. If $\{1\}\ne B\le J<S$ and $X=SN_X(J)$, then there exists $E\le X$ such that $E\cap J=\{1\}$ and $\gen{B,E}=X$.
\end{proposition}
\begin{proof}
For $q=2$ the outer group is $S_3$, so Proposition~\ref{rev:prop:d4-binary-triality} applies. Assume $q>2$. Write $H=X/S$ and use the standard description
$\Out(S)=D\rtimes(\Gamma\times\Phi)$, where $D$ is the diagonal subgroup (trivial for even $q$, elementary abelian of order four for odd $q$), $\Gamma\simeq S_3$ is the graph group and $\Phi$ is the cyclic field group. Let $\overline H$ denote the projection of $H$ to $\Gamma\times\Phi$. A graph automorphism of order three permutes the three non-identity elements of $D$ when $D\ne\{1\}$. Therefore either $H\cap D=\{1\}$ or $D\le H$; in the latter case $H$ is the full inverse image of $\overline H$.

Choose a prime-order element $b\in B$ and a maximal subgroup $M<S$ containing $J$. Let $e$ be the order of the field projection of $\overline H$; thus $q=q_0^e$ for some prime power $q_0$. The intersection $\overline H\cap\Gamma$ is normal in the graph projection of $\overline H$, which is $C_3$ or $S_3$. It is either trivial or contains the subgroup of order three of $\Gamma$. These are the only two cases we need.

\par\medskip\indent\textbf{Claim 1.} \textit{The assertion holds if $\overline H\cap\Gamma$ contains an element $\tau$ of order three.}
If $H\cap D=\{1\}$, the inverse image of $\gen{\tau}$ in $H$ is normal of order three. For $D\ne\{1\}$ the map $d\mapsto d^{-1}d^\tau$ on $D$ is bijective, since $C_D(\tau)=\{1\}$. Conjugating by an element of $D$ therefore brings this inverse image to $\gen{\tau}$. Its normalizer in $\Out(S)$ is $\Gamma\times\Phi$: every element of that group normalizes $\gen{\tau}$, and an element of $D$ normalizing it must centralize it. Conjugating $X,B,J,M$ and $b$ simultaneously by the corresponding automorphism of $S$, we may assume $H=\overline H$ in this case. If $D\le H$ no conjugation is needed.

Put $G=C_S(\tau)\simeq G_2(q)$ and take the cyclic torus $T=\gen{t}$ of order $N=q^2-q+1$. Apply Lemma~\ref{lem:d4-triality-supplement} to $S\overline H$ in the standard graph--field extension, obtaining $R_0$ containing $T$ and $\tau$ with $R_0S=S\overline H$ and $K_0=R_0\cap S\le N_G(T)$, $K_0/T\simeq C_{(6,e)}$.

If $H\cap D=\{1\}$, put $R=R_0$ and $P=\{1\}$. Otherwise we enlarge $R_0$ as follows.

Choose a primitive prime divisor $r$ of $q^6-1$ and let $u\in T$ have order $r$. Here $q$ is odd. Put $G_1=\operatorname{Inndiag}(S)$ and let $A$ be the Sylow $2$-subgroup of $C_{G_1}(T)$. By Lemmas~\ref{lem:d4-primitive-eigenvalues} and~\ref{lem:d4-finite-centralizer}, $A$ is abelian, maps onto $G_1/S=D$, and is normalized by $R_0$. It is a product of two cyclic groups of order $(q+1)_2$. Put $P=A\cap S$ and $R=AR_0$. Then $RS=X$ and $R\cap S=PK_0$. Since $A\cap G\le C_G(T)=T$ has odd order and is a $2$-group, $P\cap K_0=\{1\}$.

If $q\equiv1\pmod4$, then $|A|=4$, so $P=\{1\}$. If $q\equiv3\pmod4$, the field degree and therefore $e$ are odd. Hence $K_0$, of order $N(6,e)$, is of odd order. It normalizes $\gen{u}$ because this subgroup is characteristic in the cyclic group $T\trianglelefteq K_0$. Lemma~\ref{lem:d4-finite-centralizer} gives $[K_0,P]=\{1\}$. Thus in both cases $R\cap S=P\times K_0$, with factors of coprime orders and with $P$ having at most three subgroups of prime order (all of order two). Its prime-order subgroups are therefore precisely those of the two factors.

The subgroup $R$ supplements $S$ in $X$ and contains $t\tau$. Thus generation of $S\gen{\tau}$ by $b$ and $(t\tau)^s$ suffices for generation of $X$ by $B$ and $R^s$. By Lemma~\ref{lem:d4-triality-generation} the probability of failure of the first generation condition is less than $1/2$ and at most $F(q)$.

We now bound the probability that $(R\cap S)^s\cap J\ne\{1\}$. Every prime divisor of $N$ other than three is $1$ modulo six, since $q$ has order six modulo that prime. The factor three has valuation at most one. By \cite{LiebeckSaxl1991} the contribution of the subgroups of $T$ is at most $4\omega(N)/(3q)\le4(1+2\log_7 q)/(3q)$. If $e$ is even, $q$ is a square, so $3\nmid N$ and this improves to $8\log_7 q/(3q)$. For each of the primes dividing $(6,e)$ there are at most $N<q^2$ subgroups of that order in $K_0$ outside $T$, by Lemma~\ref{lem:prime-subgroups-quotient}. If such a prime occurs, $q\ge4$ and Lemma~\ref{rev:lem:d4-inverting-involutions} bounds the corresponding contribution by $3/(2\sqrt q)$. Finally, $P$ contributes nothing if trivial and at most $4/q$ otherwise. We combine these three bounds with $F(q)$, using the uniform estimate $F(q)<1/2$ where it is sufficient.

Suppose first $q\ge11$.
\begin{enumerate}[label=\textup{(\roman*)}]
\item If $e$ is odd and $3\nmid e$, the sum of the contributions of $T$ and $P$ is at most $4/q+4(1+2\log_7 q)/(3q)$. Both terms decrease, and at $q=11$ their sum is less than $4/11+14/33$ by $11^4<7^5$. There is no contribution from $K_0\setminus T$. The decreasing upper bound $2/q^2+32(1+1/q)^2/q^{5/2}+2/(3q^{3/2})$ for $F(q)$ is less than $1/5$ at $q=11$ (use $\sqrt{11}>3$). The total is less than one.
\item If $e$ is odd and $3\mid e$, then $q\ge27$ (the only smaller prime power with this field projection is $8$). The contribution of $T$ is less than $1/4$, since $\log_7 27<2$ and the bound decreases. The contribution from outside $T$ in $K_0$ is less than $3/10$, and $F(q)<1/8$. Including $P$, the total is less than $1/4+3/10+1/8+4/27<1$.
\item If $e$ is even, then $q\ge16$ and $P=\{1\}$. The toral bound $8\log_7 q/(3q)$ is less than $1/4$ at $q=16$ (use $16^2<7^3$) and decreases. If $3\nmid e$, the contribution from outside $T$ is at most $3/8$. If $3\mid e$, then $6\mid e$ and $q\ge64$, giving a contribution at most $3/\sqrt q\le3/8$. Since $F(q)<1/8$, the total is less than one.
\end{enumerate}

For the remaining values $q=3,4,5,7,8,9$, we use the following bounds. The following table gives bounds for the same four contributions; the case $q=3$, $P\ne\{1\}$ is considered separately. In a row allowing several field projection orders we use the largest of the bounds needed in that row.
\[
\begin{array}{c|c|c|c|c}
q & T & K_0\setminus T & P & \text{generation} \\ \hline
3\ (P=1)&4/9&0&0&1/2\\
4&1/14&39/64&0&9/32\\
5&4/15+1/8&0&0&1/2\\
7&4/21&0&4/7&1/5\\
8&1/3&19/40&0&7/40\\
9&4/27&1/2&0&1/4
\end{array}
\]
Each row has sum less than one. Here the prime divisors of $N$ are respectively $7$; $13$; $3,7$; $43$; $3,19$; and $73$. The improved bounds $1/14$ for order $13$ at $q=4$ and $1/8$ for order $7$ at $q=5$ follow from \cite[Theorem~1 and Table~6]{BurnessGuralnick2022}. The contribution from outside $T$ at $q=4$ is less than $13\cdot3/(2\cdot4^{5/2})=39/64$; at $q=8$ it is less than $171/(128\sqrt8)<19/40$ since $\sqrt8>45/16$. At $q=9$ it is less than $3/(2\sqrt9)=1/2$. For the generation column, in addition to the general bound $1/2$, use
\begin{align*}
 F(4)&<2/24+100/512<9/32,\\
 F(7)&<2/49+896/(2401\cdot(5/2))<1/5,\\
 F(8)&<1/72+1848\cdot16/(4096\cdot45)<7/40,\\
 F(9)&<2/81+2400/19683<1/4.
\end{align*}
These follow from \eqref{eq:d4-triality-F}, using $4^{12/5}>24$, $\sqrt7>5/2$, $8^{12}>144^5$ and $\sqrt8>45/16$.

Finally, if $q=3$ and $P\ne\{1\}$, then $e=1$, $K_0=T\simeq C_7$,
$A\simeq C_4^2$ and $P=2A\simeq C_2^2$. Triality permutes the three
non-identity elements of $P$ transitively: multiplication by two
identifies $A/2A$ with~$2A$, equivariantly, and $A/2A\simeq D$.
We claim that for every $u\in P\setminus\{1\}$, $\operatorname{fpr}(u,S/J)<1/6.$
Because $X=SN_X(J)$, the $S$-class of $J$ is invariant under every
automorphism in $X$. Thus the three ratios are equal, and it suffices
to use the involution $u_0$ given by the unique involution in the cyclic factor of order $3+1=4$ on the two-dimensional fixed summand of $T$ (the other summand is of minus type and dimension six, so the fixed summand is of minus type too). By Lemma~\ref{lem:spinor-multiplication}, the involution belongs to $\Omega_8^+(3)$ because four is divisible by four. It acts as $-I$ on the two-dimensional summand and as $I$ on the other. Its projective image is an involution in the abelian group $C_{G_1}(u)=C_{G_1}(T)$ of Lemma~\ref{lem:d4-finite-centralizer}, and belongs to $S$, so it lies in $P$.

Choose a maximal $M<S$ with~$J\le M$; the ratio on $S/J$ is no larger
than on $S/M$. For non-subspace maximal subgroups use
\cite[Corollary~2]{BurnessFPR2007I}, giving $2\cdot3^{-12/5}<1/6$.
For subspace maximal subgroups we use the subspace types listed in
Lemma~\ref{rev:lem:d4-inverting-involutions}. The two maximal singular
four-dimensional subspace actions are triality conjugate to the singular line action;
we may replace $M,J$ by simultaneous graph conjugates, since the
$S$-class of $J$ is invariant and the ratio for the fixed $u_0$ is
unchanged on that class. On singular lines the numerator and denominator
are $112$ and $1120$. On non-singular lines of either norm type they are
at most $128$ and $1080$, respectively: the six-space has $126$ lines
of each norm type and the two-space has two. A fixed totally singular
two-space is contained in the six-space, giving $280$ out of $36400$.
For non-degenerate spaces of dimensions $k=2,3,4$, the number of fixed
subspaces is at most $\sum_{j=0}^2[2,j]_3[6,k-j]_3$, since a fixed
subspace decomposes along the two eigenspaces. With the convention
that  $\gbinom{d}{j}_q=0$ for $j<0$ or $j>d$, these bounds are
$12468,78288,157542$, respectively; the smallest orbit sizes in the
respective dimensions are $189540,7960680,19105632$ by the orthogonal
order formula. All these ratios are less than $1/6$. This proves the claim.
The order-seven subgroup contributes at most $1/8$ by
\cite[Theorem~1 and Table~6]{BurnessGuralnick2022}. Finally
$3^{12/5}>55/4$ and $\sqrt3>19/11$, so $F(3)<\frac8{55}+\frac{352}{1539}<\frac38.$
The sum of the two bad probabilities is strictly less than $3/8+3/6+1/8=1$.

Thus in every case of Claim 1 the two bad probabilities have sum less than one. Lemma~\ref{lem:local-counting}(iii), with $C=R$ and $D=\gen{t\tau}$, gives the required subgroup.

\par\medskip\indent\textbf{Claim 2.} \textit{The assertion holds if $\overline H\cap\Gamma=\{1\}$.}
The field projection is now injective on $\overline H$, so $\overline H$ is cyclic of order $e$. Its graph image has order three, and $3\mid e$. Hence $q=q_0^e\ge8$. If $H\cap D=\{1\}$ then $H$ is cyclic. By \cite[Table~5.1 and Proposition~5.2.15]{HarperMonograph2021}, its triality generator is conjugate to the generator in Case III(a). We may use the conjugate extension, conjugating $B$ and $J$ as well, or transport the constructed element back to $X$. If $D\le H$ we take instead the standard cyclic graph--field subgroup corresponding to $\overline H$. In either case let $Y$ be the cyclic extension of $S$ so obtained (with $Y=X$ in the first case).

The construction preceding \cite[Proposition~5.6.1]{HarperMonograph2021} supplies $x\in Y$ with $Y=S\gen{x}$ and $k=x^e\in S$ of order $N_0=q_0^4-q_0^2+1$. By the Shintani correspondence, $k$ is algebraically conjugate to the norm representative $y$ in ${}^3D_4(q_0)$. For every prime $r\mid N_0$, the multiplicative order of $q_0$ modulo $r$ is twelve: the polynomial $q_0^4-q_0^2+1$ is coprime to six and $(q_0^2+1)(q_0^4-q_0^2+1)=q_0^6+1$. If $q_0^2\equiv-1\pmod r$ the polynomial is congruent to three, so the order cannot be four; the relation $q_0^6\equiv-1\pmod r$ leaves only four or twelve. Thus $r\ge13$ and $\omega(N_0)\le(4/3)\log_{13}q$, since $N_0<q_0^4\le q^{4/3}$.

The generation-failure probability for $b$ and $x^s$ in $Y$ is bounded strictly above by
$$ (10+\log_2\log_2 q)N_0\frac3{q^{15/4}},$$
by the proof of the cited proposition. This is less than $1/2$ also at the endpoint $e=3$: for all $e\ge3$ it is at most $3(10+\log_2\log_2 q)q^{-29/12}$, which is at most $6q^{-17/12}<1/2$ for $q\ge8$: indeed $\log_2\log_2 q\le q/2$, $10\le3q/2$ and $8^{17/12}>12$. If $H\cap D=\{1\}$, take $R=\gen{x}$. Its intersection with $S$ has $\omega(N_0)$ subgroups of prime order. Since $2\log_7 q\le3q/8$ for $q\ge8$ (check at $8$, then use monotonicity of $\log(q)/q$), the avoidance probability is at most $4\omega(N_0)/(3q)\le1/2$. Lemma~\ref{lem:local-counting}(iv) proves the assertion in this case.

Suppose finally $D\le H$ with $D\ne\{1\}$. Then $q$ is odd, $q\ge27$. We must enlarge $\gen{x}$ to include the diagonal image.

Work in the adjoint algebraic group $\mathbf G$ of type $D_4$, with split Frobenius $F$ defining $q$. We need the fact that $k$ is regular semisimple. In ${}^3D_4(q_0)$ every element of order $N_0$ generates a maximal torus of the same conjugacy class: such an element belongs to a rational maximal torus, and the seven classes in \cite[Lemma~2.4 and Table~2]{LiuDaiGong2006} have orders $(q_0^3-1)(q_0-1)$, $(q_0^3-1)(q_0+1)$, $(q_0^3+1)(q_0-1)$, $(q_0^2+q_0+1)^2$, $(q_0^2-q_0+1)^2$, $N_0$, and $(q_0^3+1)(q_0+1)$. Since every prime divisor of $N_0$ has multiplicative order twelve for $q_0$, only the sixth order is divisible by such a prime. Here $q_0\ge3$ since $q$ is odd. The cyclic torus is generated by $y$, so Corollary~1.5 of \cite{Baykalov2024} gives regularity, as explained in Section~\ref{sec:shintani}. The algebraic conjugacy of $k$ and $y$ supplied by the cited construction gives the required regularity of $k$.

Now $\mathbf U=C_{\mathbf G}^{\circ}(k)$ is an $F$-stable maximal torus in the adjoint algebraic group, normalized by $x$ since $x$ centralizes its own power. By Lemma~\ref{rev:lem:d-rational-torus}, $A=O_2(\mathbf U^F)$ maps onto $D$. Apply Lemma~\ref{lem:abelian-enlargement} with $G=X$, $N=\operatorname{Inndiag}(S)$, and the abelian subgroup $\mathbf U^F$ (whose Sylow $2$-subgroup is $A$). Thus $R=A\gen{x}$ supplements $S$ and $R\cap S=P\times\gen{k}$, where $P=A\cap S$; the two factors commute and have coprime orders. The abelian $2$-group $P$ has rank at most four, since the algebraic torus has rank four, and hence at most fifteen subgroups of order two. Therefore the avoidance probability is at most $20/q+16\log_{13}q/(9q)$. The preceding generation bound is less than $3/q$, because $N_0<q^{4/3}$, $10+\log_2\log_2 q\le q$ and $q\ge27$. The sum of the two bad probabilities is less than $23/q+16\log_{13}q/(9q)\le23/27+64/729<1$, using monotonicity and $27^3<13^4$. Lemma~\ref{lem:local-counting}(iii), with $C=R$ and $D=\gen{x}$, finishes the proof.
\end{proof}

\subsection{Orthogonal extensions without triality}

For a positive integer $a$, write $a_{2'}$ for its largest odd divisor. We use the $2$-rank of finite abelian groups as defined in Section~\ref{sec:finite-reduction}.

For the other orthogonal extensions we use an abelian enlargement of the supplement to obtain its prescribed diagonal image.

\begin{lemma}
\label{rev:lem:d-diagonal-torus-enlargement}
Let $S=\POmega^\varepsilon_{2m}(q)$, where~$q$ is odd and $m\geq4$,
let $G=\operatorname{Inndiag}(S)=\mathbf G^F$ for the adjoint group
$\mathbf G$ of type $D_m$, and let~$S<X\leq\Aut(S)$. Suppose that
$XG/G$ is cyclic of order $d>1$, generated by~$xG$ with~$x\in X$.
Suppose that $z=x^d$ is contained in an $F$-stable maximal torus
$\mathbf T$ normalized by~$x$, and that its odd part is non-trivial.
Write $T=\mathbf T^F$, let~$k$ be the $2$-rank of $T\cap S$, and
put~$v=\omega(|z|_{2'})$. If, for every prime-order $b\in S$, the probability
$\Pr_s(\gen{b,x^s}\ne S\gen{x})$ is at most $P$ (with~$s$ chosen
uniformly in $S$), then, for every $\{1\}\ne B\le J<S$, there is a subgroup $E\le X$ with $E\cap J=\{1\}$ and $\gen{B,E}=X$, provided $P+4(2^k-1+v)/(3q)<1$. The same conclusion holds if the generation bound is strict for every $b$ and $P+4(2^k-1+v)/(3q)=1$.
Moreover, write $d=2^a u$ with~$u$ odd and let~$\ell$ be the minimum
number of generators of $(X\cap G)/S$. If conjugation by~$x^{2^a}$
acts trivially on $(X\cap G)/S$, the same criteria hold with~$k$
replaced by~$\min(k,\ell 2^a+1)$.
\end{lemma}
\begin{proof}
By Lemma~\ref{rev:lem:d-rational-torus}, $TS=G$, so $(T\cap X)S=X\cap G$. Apply Lemma~\ref{lem:abelian-enlargement} with ambient group $X$, $N=X\cap G$, $A=T\cap X$ and $p=2$. It gives $R=\gen{x,L}$, where $L=T_2\cap X$ and $T_2$ is the Sylow $2$-subgroup of $T$, or a smaller $x$-invariant subgroup of $T_2\cap X$ under the additional hypothesis. In both cases $RS=X$, $R\cap G=L\gen{z}$, and $K=R\cap S$ has at most $2^k-1+v$ subgroups of prime order (with the improved value of $k$ when applicable). The odd part of $\gen{z}$ belongs to $K$ since $G/S$ is a $2$-group.

Fix $\{1\}\ne B\le J<S$, a prime-order element $b\in B$ and a maximal
subgroup $M<S$ containing $J$. Since $RS=X$, the equality
$\gen{b,x^s}=S\gen{x}$ implies $\gen{b,R^s}=X$. The fixed-point-ratio
bound of \cite{LiebeckSaxl1991} gives
$$
\sum_{P\le K,\ |P|\text{ prime}}\fpr(z_P,S/M)
 \le 4(2^k-1+v)/(3q),
$$
where~$z_P$ generates $P$. Apply Lemma~\ref{lem:local-counting}(iii) with $C=R$ and $D=\gen{x}$. Under either numerical hypothesis the sum of the two failure probabilities is strictly less than one.
\end{proof}

The following bound translates eigenspace information into a bound for the proportion of a conjugacy class in a maximal subgroup.

\begin{lemma}
\label{rev:lem:d-negative-torus-fpr}
Let $S=\POmega^\varepsilon_{2m}(q)$, where $m\ge5$, and let~$z\in S$ have prime order and admit a semisimple lift $A\in\Omega^\varepsilon_{2m}(q)$. Put $h=2m-\max_\alpha\dim E_\alpha(A)$, where $E_\alpha(A)=\ker(A-\alpha I)$ is taken over an algebraic closure, and put~$c_-=1$, $c_+=2$. For every maximal subgroup $M<S$ the following bounds hold\textnormal:
\begin{enumerate}[label=\textup{(\roman*)}]
\item If $A$ has no eigenvalue in $\mathbb F_q$, then $\fpr(z,S/M)\le 2c_\varepsilon q^{2-m}$. If $q$ is odd and the eigenvalues of $A$ in $\mathbb F_q$ are contained in $\{1,-1\}$, then $\fpr(z,S/M)\le c_\varepsilon(6q^{-h}+2q^{2-m})$.
\item If~$\varepsilon=+$, $q$ is an odd square and $A^2=-I$, then $\fpr(z,S/M)\le 2(3q^{1-m}+2q^{2-m})$.
\end{enumerate}
\end{lemma}
\begin{proof}
For a non-subspace action, \cite[Proposition~4.2.2]{HarperMonograph2021}
gives the upper bound $2q^{-(m-2+2/(m+1))}$ for~$\fpr(z,S/M)$, which is smaller than each asserted bound. Consider therefore the action on an orbit of totally singular or non-degenerate subspaces of dimension $k\le m$, or on non-singular lines if $q$ is even (replace non-degenerate subspaces by their perpendicular spaces if necessary).
Write $V$ for the natural $2m$-dimensional quadratic space, $Q$ for its
quadratic form and $O(V)$ for its full orthogonal group. By Lemma~\ref{lem:orthogonal-orbits}, the number of $\Omega(V)$-orbits in the full $O(V)$-orbit is one except possibly for maximal totally singular subspaces in plus type, where it is at most two. The scalar kernel acts trivially on subspaces, so the same holds for $S$. Consequently the proportion fixed on an $S$-orbit is at most $c_\varepsilon$ times the proportion fixed on the full $O(V)$-orbit.

If $A$ has no eigenvalue in $\mathbb F_q$, then $e_t=0$ for every $t$ in Lemma~\ref{rev:lem:quadratic-subspace-count}. Apply that lemma with $N=2m$ and $a=k\le m$: the only remaining term is at most $q^{3-m}/(q-1)\le2q^{2-m}$. This proves the first assertion of (i), also in characteristic two.

For the second assertion of (i), the eigenspaces for~$1$ and $-1$ are non-degenerate: each is perpendicular to all other eigenspaces. By Lemma~\ref{lem:quadratic-vector-count}, each of these eigenspaces of positive dimension $d$ contains at most $2q^{d-1}$ vectors of value $t$. Since $d\le2m-h$, we have $e_t\le4q^{2m-h-1}$. In Lemma~\ref{rev:lem:quadratic-subspace-count} the first term is then at most $6q^{-h}$, because $q/(q-1)\le3/2$, and the second at most $2q^{2-m}$. Multiplication by $c_\varepsilon$ proves the assertion.

In (ii), as $q\equiv1\pmod4$, the two possible eigenvalues $i,-i$ belong to $\mathbb F_q$, with~$i^2=-1$. Both eigenspaces are totally singular, since $Q(Av)=Q(v)$ but $Q(iv)=-Q(v)$. The polar form pairs them non-degenerately, so both have dimension $m$. Therefore $e_t=0$ for~$t\ne0$ and $e_0\le2(q^m-1)$. Applying the same lemma and multiplying by~$c_+=2$ gives $2(3q^{1-m}+2q^{2-m})$, again using $q/(q-1)\le3/2$.
\end{proof}

\paragraph{Extensions with no field part.}
For diagonal and graph extensions we use the cyclic multiplication groups from Section~\ref{sec:lie-tools} to construct the supplement. In particular, the dimensions of the summands often give a stronger bound on the intersection probability than counting all prime divisors with the same bound. The calculations for dimension eight over the fields of orders three and four are collected separately in Subsection~\ref{app:orthogonal-small}.

\subsubsection{Diagonal extensions}
For a purely diagonal extension the generation element may be taken in the simple group, and a suitable abelian overgroup supplies the required diagonal image.

\begin{proposition}
\label{rev:prop:d-diagonal-all}
Let $S=\POmega^\varepsilon_{2m}(q)$ with~$m\ge4$ and
$S<X\le\operatorname{Inndiag}(S)$. If $\{1\}\ne B\le J<S$ and $X=SN_X(J)$, then there exists $E\le X$ such that $E\cap J=\{1\}$ and $\gen{B,E}=X$.
\end{proposition}
\begin{proof}
The diagonal quotient is trivial in even characteristic, so assume
$q$ odd. Write $G=\operatorname{Inndiag}(S)$ and fix $\{1\}\ne B\le J<S$,
a prime-order element $b\in B$ and a maximal subgroup $M$ containing $J$.
We use the elements of $S$ obtained by projecting the elements in
\cite[Propositions~5.13--5.14, Lemma~5.15 and Propositions~5.16--5.18]{BGK2008}.
Except for~$(m,q,\varepsilon)=(4,3,+)$, they give an element $u\in S$
with~$\Pr_s(\gen{b,u^s}\ne S)<1/3$. In the exceptional case Table~1
of the same paper gives an element of projective order $20$ with
probability at most $194/455$.

Let~$\widetilde T$ be a rational maximal torus of the special
orthogonal group containing a lift of $u$, and let~$T$ be the
rational adjoint torus corresponding to it. Lemma~\ref{rev:lem:d-rational-torus} gives $TS=G$ and identifies
$T\cap S$ with the projective image of
$\widetilde T\cap\Omega^\varepsilon_{2m}(q)$. Set $R=\gen{u,T_2\cap X}$, where~$T_2$
is the Sylow $2$-subgroup of $T$, and $K=R\cap S$. Then~$RS=X$,
$u\in K$, and $K$ is abelian with cyclic odd part generated by the
odd part of $u$. If~$\gen{b,u^s}=S$ then~$\gen{b,R^s}=X$. By
Lemma~\ref{lem:local-counting}, it remains to bound
$$
A_M=\sum_{P\le K,\ |P|\text{ prime}}\fpr(z_P,S/M),
$$
where~$z_P$ generates $P$. The bound $A_M\le2/3$ suffices outside
the exceptional case. We will also use the two bounds
\begin{equation}\label{eq:d-prime-fpr-two-bounds}
 \fpr(z_P,S/M)\le\min\{4/(3q),1/(|P|+1)\}.
\end{equation}
The first follows from \cite{LiebeckSaxl1991}; the second follows
from \cite[Theorem~1 and Table~6]{BurnessGuralnick2022}. The
odd-characteristic exception for reflections in orthogonal groups
does not occur in $S$, since a reflection and its negative both
have determinant $-1$ in even dimension.

For clarity, a negative toral factor of exponent $a$ is the cyclic
norm-one group of order $q^a+1$, acting on a non-degenerate minus
space of dimension $2a$ by multiplication in $\mathbb F_{q^{2a}}$.
All its eigenvalues in $\mathbb F_q$ are $1$ or $-1$; if one of
these occurs, the action on the entire factor is scalar. Every
other eigenvalue has multiplicity at most $a$, since its Frobenius
orbit has length at least two. Consequently for a non-central
semisimple element in a product of negative factors of exponents
$a_1,\ldots,a_l$, the parameter $h$ in
Lemma~\ref{rev:lem:d-negative-torus-fpr} is at least
$\min\{m,2a_1,\ldots,2a_l\}$. In fact, a non-rational eigenvalue
has total multiplicity at most $m$, and a rational eigenvalue
misses at least one entire factor.

\emph{Plus type, $m\ge7$.} Propositions~5.13 and~5.14 of
\cite{BGK2008} give two negative factors of dimensions $m-1,m+1$
if~$m$ is odd, and $m-2,m+2$ if~$m$ is even. The $2$-rank of $K$
is at most two. Its odd part has at most $mq/2$ distinct prime divisors by \eqref{eq:odd-prime-count}. Thus for~$m\ge8$,
Lemma~\ref{rev:lem:d-negative-torus-fpr} gives $A_M\le(3+mq/2)16q^{2-m}\le240/729<2/3.$
The expression decreases with both $m$ and $q$ in this range. For
$m=7$ we have $h\ge6$ and the sharper bound is
$A_M\le (3+7q/2)(12q^{-6}+4q^{-5})\le4/9.$

\emph{Minus type, $m\ge11$.} Proposition~5.16 of \cite{BGK2008}
uses three negative factors of exponents $m-5,3,2$. Its proof gives
the stronger generation-failure bound $1/8$. The factor of order $q^2+1$ has Sylow $2$-subgroup of order two, since $q$ is odd. Lemma~\ref{lem:spinor-multiplication} gives $2$-rank at most two for the projective intersection with $S$.
All prime-order subgroups of $K$ have lifts with~$h\ge4$. For an odd
prime-order subgroup whose odd-order lift acts non-trivially on the
large factor, $h\ge m$: a rational eigenvalue is absent from that
factor, whose dimension $2m-10$ is greater than $m$, and any
non-rational eigenvalue has multiplicity at most $m$. The remaining
odd primes divide $(q^3+1)(q^2+1)$, so there are at most $5q/2$
of them. It follows that
\begin{align*}
 A_M&\le 6q^{-4}(3+5q/2)+6q^{-m}mq/2
       +2q^{2-m}(3+mq/2)\\
 &\le 6\cdot3^{-4}(3+15/2)+6\cdot3^{-11}\cdot33/2
       +2\cdot3^{-9}(3+33/2)<7/8.
\end{align*}
Each summand decreases with~$q\ge3$ and, where it depends on $m$,
with~$m\ge11$. This suffices with the bound $1/8$.

\emph{Minus type, $m=9$.} Proposition~5.17(i) of \cite{BGK2008}
uses negative factors of exponents $5,2,2$. The spinor-norm argument
just given again gives $2$-rank at most two, and $h\ge4$. If~$q=3$
the only possible odd primes are $5$ and $61$, so
$A_M\le5(6/81+2/2187)<2/3$. If~$q\ge5$, then
$A_M\le(3+9q/2)(6q^{-4}+2q^{-7})<2/3$, by evaluating at $5$
and monotonicity.

\emph{Remaining ranks.} We use the count of odd primes following \eqref{eq:odd-prime-count}. In all cases below $K$ has at most one involution, as we show.

For minus type with~$m\in\{4,5,6,8,10\}$, Proposition~5.18 of \cite{BGK2008} uses an irreducible element in the cyclic norm-one group of order $q^m+1$. The spinor norm on this group is onto by Lemma~\ref{lem:spinor-multiplication}. After passing to the projective image the intersection $T\cap S$ is cyclic of order $(q^m+1)/\gcd(4,q^m+1)$, since the scalar kernel in $\Omega$ has order $\gcd(4,q^m+1)/2$. For $m\ge5$, each non-identity projective element of this group has a lift without any eigenvalue in $\mathbb F_q$: multiplication by $a$ on $\mathbb F_{q^{2m}}$ has eigenvalues the conjugates of $a$, and if one lies in $\mathbb F_q$ then $a\in\mathbb F_q$ and $a^{q^m+1}=a^2=1$. The lift would be scalar. Consequently Lemma~\ref{rev:lem:d-negative-torus-fpr}(i) and the preceding prime count give
$$A_M\le (1+mq/2)2q^{2-m}\le17/27<2/3.$$
Indeed $2q^{2-m}+mq^{3-m}$ decreases as $q$ or $m$ increases for $q\ge3$ and $m\ge5$.
For $m=4$, every odd prime divisor of $q^4+1$ satisfies $\operatorname{ord}_r(q)=8$ (writing $r$ for the prime) and is therefore at least $17$. The projective kernel is cyclic of odd order $(q^4+1)/2$. For $q\ge5$ we have $17^{(q+1)/2}>q^4+1$: it holds at five, and the factor of increase of the right side when $q$ increases by two is less than $(7/5)^4<17$. Hence there are at most $(q-1)/2$ such primes. The bound $4/(3q)$ gives $A_M<2/3$. For $q=3$ the order is $41$, so the bound is $1/42$ by \eqref{eq:d-prime-fpr-two-bounds}.

For minus type with $m=7$, Proposition~5.17(i) of \cite{BGK2008} uses exponents $4,1,2$. We first bound the number of involutions in $K$. If $q\equiv3\pmod4$, the Sylow $2$-subgroup of $\widetilde T$ has form $C_2\times C_{2^v}\times C_2$, where $2^v$ is the $2$-part of $q+1$. The spinor norm is non-trivial on the first factor, so its kernel projects isomorphically onto the last two factors. Minus the identity is the product of the three cyclic involutions; precisely the first and third have non-trivial image under the spinor norm because their orders $q^4+1$ and $q^2+1$ are twice odd integers, whereas $q+1$ is divisible by four. Thus $-I\in\Omega$ and projects non-trivially onto the last factor. Quotienting by this scalar gives a cyclic $2$-group. If $q\equiv1\pmod4$, the element $u$ has odd order by Proposition~5.17(i) and $G/S$ has order two. In this case take $R=\gen{u,t}$ with a single $2$-element $t\in T\cap X$ mapping onto $X/S$. Then $RS=X$ and the $2$-part of $K=R\cap S$ is cyclic, generated by $t^2$. Thus there is at most one involution in either case.

If $q=3$, the only possible odd primes divide $(3^4+1)(3+1)(3^2+1)$ and are $5$ and $41$. Hence $A_M\le1/3+1/6+1/42<2/3$. Suppose $q\ge5$. There are at most $(q-3)/2$ odd prime divisors of $q+1$, since their product divides $(q+1)/2<3^{(q-1)/2}$. These primes and the possible involution contribute at most $2/3-2/(3q)$. Each remaining prime $r$ divides $(q^4+1)(q^2+1)$ and does not divide $q+1$. Its order-$r$ lift is the identity on the plane and acts non-trivially on at least one of the larger summands. A rational eigenvalue cannot occur on that summand, and a non-rational eigenvalue has multiplicity at most seven. Thus $h\ge4$. There are at most $3(q-1)$ such primes, by the prime count for exponents four and two. By Lemma~\ref{rev:lem:d-negative-torus-fpr}(i) their total contribution is at most
$$3(q-1)(6q^{-4}+2q^{-5})<\frac{2}{3q}.$$
At $q=5$ this is $384/3125<2/15$; for $q\ge7$ the left side is less than $18/q^3<2/(3q)$. Therefore $A_M<2/3$.

For plus type and $m=4,5,6$, use exponents $(2,2),(2,3),(2,4)$, respectively, from Lemma~5.15 and Propositions~5.13--5.14 of \cite{BGK2008}, excluding $(m,q)=(4,3)$ for the moment. The factor of order $q^2+1$ has Sylow $2$-subgroup of order two. Lemma~\ref{lem:spinor-multiplication} shows that the Sylow $2$-subgroup of the kernel is cyclic. For $m=4,6$ both Sylow $2$-subgroups have order two, so their spinor-norm kernel is generated by minus the identity; its projective image is trivial. Hence $K$ has at most one involution, and none when $m=4,6$.

If $m=4$, all odd primes divide $q^2+1$ and satisfy $\operatorname{ord}_r(q)=4$ (for each such prime $r$), so are at least five. For $q\ge5$, $5^{(q+1)/2}>q^2+1$ (check at five and increase $q$ by two, using $(7/5)^2<5$). Thus $A_M\le 4((q-1)/2)/(3q)<2/3$.
For $m=5,6$ and $q\ge5$, all prime-order lifts have $h\ge4$ by the negative-factor observation above. Since there are at most $1+m(q-1)/2$ prime-order subgroups, Lemma~\ref{rev:lem:d-negative-torus-fpr}(i) gives
$$A_M\le (1+m(q-1)/2)(12q^{-4}+4q^{2-m}).$$
For $m=5$ this is at most $11(12/5^4+4/5^3)=352/625<2/3$; for $m=6$, the bound is at most $13\cdot16/5^4=208/625<2/3$. Both bounds decrease with $q$, since $q^{-j}$ and $(q-1)q^{-j}$ decrease for $q\ge5$ and $j\ge3$. If $q=3$ and $m=5$, the possible primes are $2,5,7$, giving $A_M\le1/3+1/6+1/8=5/8$. If $q=3$ and $m=6$, only $5,41$ are possible, giving $A_M\le1/6+1/42$.

Finally let~$(m,q,\varepsilon)=(4,3,+)$. Use the element of
projective order $20$ supplied by Table~1 of \cite{BGK2008}.
Its lift to $\Omega^+_8(3)$ is semisimple and has order divisible
by~$20$. By the description of orthogonal maximal tori by signed
partitions of $4$, a special orthogonal torus containing it has
order factors either $80$ or $10,4,2$. Indeed the factor divisible
by~$5$ is either the positive factor of exponent four or the
negative factor of exponent two. In the latter case the remaining
exponents sum to two and must supply a factor divisible by four,
with an even total number of negative factors. This leaves only
one negative plane and one positive plane. In the first case
$T\cap S$ is cyclic. In the second case the spinor-norm kernel on
the Sylow $2$-subgroup projects isomorphically onto $C_4\times C_2$,
since the involution of the factor of order ten has non-square
spinor norm. Minus the identity is in the kernel and projects to
$(2,1)$ in additive notation, giving a cyclic projective $2$-part.
In both cases $K$ has at most one involution and one subgroup of
order five. Thus $A_M\le1/3+1/6=1/2$, and the published generation
bound $194/455$ gives $194/455+1/2<1$. This completes the proof.
\end{proof}

\subsubsection{Graph extensions without field automorphisms}
We next consider the graph extensions in odd characteristic, allowing an arbitrary diagonal image but no field component.

\begin{proposition}
\label{rev:prop:d-graph-diagonal-no-field}
Let $S=\POmega^\varepsilon_{2m}(q)$, $m\ge4$, with~$q\ge7$ odd.
Let~$S<X\le\Aut(S)$ have no field component, and suppose that its
image modulo $G=\operatorname{Inndiag}(S)$ is generated by a graph
involution. Then~$(S,X)$ satisfies the normalizer--complement
condition, with no restriction on $(X\cap G)/S$.
\end{proposition}
\begin{proof}
Choose an element of $X$ inducing the non-trivial image modulo $G$.
Up to automorphism conjugacy use Case II(b) of
\cite[Proposition~5.2.15 and Section~5.5.2]{HarperMonograph2021},
with the element $x$ in its coset modulo $S$ given by
Proposition~5.5.3 there. The odd part $u$ of $x^2$ has prime order
$r$ with $\operatorname{ord}_r(q)=2m-2$: it is irreducible on a
non-degenerate minus space of dimension $2m-2$ and is the identity
on the complementary plane. For the multiplier variant this follows
by taking the odd part in Definitions~5.3.13 and~5.3.19--5.3.21
of the cited work. The reciprocal pairs of eigenvalues on the large
block are distinct and none is $1$ or $-1$. There is just one
remaining reciprocal pair on the plane. Thus the root criterion for
regular semisimplicity in type $D_m$ gives
$C_{\mathbf G}(u)^\circ=\mathbf T$, a maximal torus. This torus is
$F$-stable and normalized by~$x$, and contains $x^2$: that element
is semisimple and any maximal torus containing it contains $u$.

The rational torus in the special orthogonal group above
$\mathbf T$ has two cyclic factors, of orders $q^{m-1}+1$ and
$q+1$ or $q-1$. The inverse image of an algebraic maximal torus
under the central isogeny from the special orthogonal group is a
maximal torus, so $T\cap S$ is a quotient of a subgroup of this
rational special orthogonal torus (lift its elements to $\Omega$).
Consequently $k\le2$ in Lemma~\ref{rev:lem:d-diagonal-torus-enlargement},
and there is just one odd prime-order subgroup of the kernel.

For clarity we use the sharper prime-order bound for that subgroup.
Theorem~1 and Table~6 of \cite{BurnessGuralnick2022} give an
upper bound $1/(r+1)$ for its fixed-point ratio on maximal coset
spaces of $S$ in this range; none of the orthogonal exceptions
with~$q\ge7$ and $r\ge7$ applies. The involutions contribute at
most $4/q$. If~$q=7$ and $m=4$, then~$r=43$, since the primitive
prime divisors divide $7^2-7+1=43$; if~$m\ge5$, then~$r\ge11$.
Thus the sum of fixed-point ratios is at most $4/7+1/12=55/84<2/3$ at $q=7$,
and for~$q\ge9$ it is at most $4/9+1/8=41/72<2/3$.

The two estimates in the proof of
\cite[Proposition~5.5.8]{HarperMonograph2021}, for the graph
representative and its diagonal variant respectively, are bounded by
\begin{align*}
 &2/q+q^{-2}+q^{-(2m-2)}+2q^{-(2m-1)}
       +(q^{m-1}-1)^{-1}+4(q^m-1)^{-1}+4q^{-(2m-3)},\\
 &q^{-2}+(q^{m-1}-1)^{-1}+4q^{-(2m-3)}
       +q^{-(2m-2)}+8q^{-(m-2)}.
\end{align*}
Both are decreasing in $m$ and $q$, and each is less than $1/3$
at $(m,q)=(4,7)$. Hence the probability of non-generation is
less than $1/3$. The construction and union bound of
Lemma~\ref{rev:lem:d-diagonal-torus-enlargement}, with the sharper
sum of fixed-point ratios just proved, give the assertion.
\end{proof}

The fields excluded from the preceding proposition require sharper generation or intersection estimates.

\begin{corollary}
\label{rev:cor:d-graph-small-field}
Let $S=\POmega^\varepsilon_{2m}(q)$, $m\ge4$, where $q$ is even with $q\ge4$, $q=5$, or $q=3$ and $m\ge5$. Let $S<X\le\Aut(S)$ have no field component, and suppose its image modulo $\operatorname{Inndiag}(S)$ is generated by a graph involution. Then $(S,X)$ satisfies the normalizer--complement condition.
\end{corollary}
\begin{proof}
For even $q\ge4$, the diagonal group is trivial. The graph representative of
\cite[Section~5.5.2]{HarperMonograph2021} has square of odd prime
order, and the bound in Proposition~5.5.8 there is $q^{-1}+q^{-2}+(q^{m-1}-1)^{-1}+2(q^m-1)^{-1}+4q^{-(2m-3)}<1/2,$
by evaluation at $(m,q)=(4,4)$ and monotonicity. As the kernel has prime order, the bound $4/(3q)$ of \cite{LiebeckSaxl1991} gives an intersection probability at most $1/3$. Apply Lemma~\ref{lem:local-counting}\textup{(iv)}.

For odd $q$, choose the graph representative $x$ of Harper's
Proposition~5.5.3, in the prescribed coset modulo $S$. Its square
has non-trivial odd part $u$, and except for~$(m,q)=(4,5)$ this has
prime order $r$ with~$\operatorname{ord}_r(q)=2m-2$. The odd part
is regular semisimple in the adjoint group; its connected centralizer
is the $F$-stable maximal torus $\mathbf T$ normalized by~$x$.
Write $T=\mathbf T^F$, $R=\gen{x,T_2\cap X}$ and $K=R\cap S$,
where~$T_2$ is the Sylow $2$-subgroup of $T$. Lemma~\ref{rev:lem:d-diagonal-torus-enlargement}
shows that $R$ supplements $S$ and $K$ is abelian with non-trivial odd
part contained in $\gen{u}$. For~$(m,q)=(4,5)$
use instead the special representatives specified immediately before
Proposition~5.5.3 of \cite{HarperMonograph2021}; their squares have
odd part of order $63$ on the six-dimensional minus space and trivial
odd part on the plane. The large block is still irreducible, since
$7$ is a primitive prime divisor of $5^6-1$. Regularity and the
two-factor description of the rational special orthogonal torus
therefore hold for these representatives too.

For~$q=5$, or for~$q=3$ with~$m$ odd or $\varepsilon=-$, the
$2$-rank of $T\cap S$ is at most one. For $q=5$, $q^{m-1}+1\equiv2\pmod4$, and the same congruence holds for $q=3$ when $m$ is odd. If $q=3$ and $\varepsilon=-$, the complementary split factor has order $q-1=2$. Thus in every listed case one of the two cyclic factors has order twice an odd integer. Lemma~\ref{lem:spinor-multiplication} gives the claimed rank bound for the projective intersection.

For~$q=5$ and $m\ge5$, the prime $r$ is at least eleven.
There is at most one involution and one odd prime-order subgroup in
the kernel, with total sum of fixed-point ratios at most
$4/15+1/12=7/20$. The strict generation bound $1/2$ of
\cite[Proposition~5.5.8]{HarperMonograph2021} suffices.

For~$(m,q)=(4,5)$ the two odd primes are $3$ and $7$. For the
diagonal graph representative the sum of fixed-point ratios is at most
$3\cdot4/(3q)=4/5$, while its generation bound in
Proposition~5.5.8 of \cite{HarperMonograph2021} is at most
$q^{-2}+(q^{m-1}-1)^{-1}+4q^{-(2m-3)}+q^{-(2m-2)}<1/5$.
For the ordinary graph representative in plus type, both cyclic factors
of the rational special orthogonal torus have $2$-part of order two.
The spinor-norm kernel on their product has order two and is
generated by minus the identity on the whole space; its projective
image is trivial. Hence $T\cap S$ has odd order. In minus type the
diagonal quotient has order two. If~$X$ contains that diagonal
quotient, we may choose the diagonal graph coset instead and use the
preceding bound. Otherwise take $R=\gen{x}$ for the ordinary graph
element; its kernel has odd order, since $x$ is the product of the
odd-order element of order $63$ and a commuting reflection.
In either ordinary graph case the sum of fixed-point ratios is at most
$1/4+1/8=3/8$ by Theorem~1 and Table~6 of
\cite{BurnessGuralnick2022}, which has no exception for these two
odd primes at $q=5$. The strict generation bound $1/2$ suffices.

Finally let~$q=3$ and $m\ge5$. Every prime-order
$b\in S$ has $\nu(b)\ge2$ by Lemma~\ref{sa:lem:D-graph-socle-support}. The support-dependent estimates in the proof of
Proposition~5.5.8 of \cite{HarperMonograph2021} are
\begin{align*}
 &2q^{-2}+q^{-4}+q^{-(2m-4)}+2q^{-(2m-2)}+P_1(m,q)
       &&(\nu(b)=2),\\
 &2q^{-3}+q^{-6}+q^{-(2m-6)}+2q^{-(2m-3)}+P_1(m,q)
       &&(\nu(b)\ge3),
\end{align*}
where $P_1(m,q)=(q^{m-1}-1)^{-1}+4(q^m-1)^{-1}+4q^{-(2m-3)}$.
The two support-dependent generation bounds are less than $9/20$
at $(m,q)=(5,3)$, as is the bound for the diagonal graph representative
in \cite[Proposition~5.5.8]{HarperMonograph2021}. Each decreases with~$m$.
The odd prime $r$ is at least eleven. When $m$ is odd or $\varepsilon=-$,
there is at most one involution in $K$, and the sum of fixed-point ratios
is at most $4/9+1/12=19/36$.

It remains to consider $\varepsilon=+$ and even $m\ge6$. The Sylow
$2$-subgroup of the rational special orthogonal torus is $C_4\times C_4$,
since $3^{m-1}+1$ and $3+1$ both have $2$-part four. The spinor norm
is onto on each cyclic factor by Lemma~\ref{lem:spinor-multiplication}.
In additive notation the spinor-norm kernel is the set of pairs
whose coordinates have even sum. The scalar minus the identity is
$(2,2)$, so the projective image is elementary abelian of order four.
Of its three involutions, at most one lifts to an involution in
$\Omega$; the other two lift to elements whose square is minus the
identity. For such a lift there is no eigenvalue in $\mathbb F_3$,
because $-1$ is not a square. Lemma~\ref{rev:lem:d-negative-torus-fpr}
therefore bounds the fixed-point ratio of each of these two projective
involutions by~$4\cdot3^{2-m}\le4/81$. The remaining involution contributes
at most $1/3$, by \eqref{eq:d-prime-fpr-two-bounds}. Consequently the sum
of fixed-point ratios is at most $1/3+8/81+1/12$. Both bounds, on adding
$9/20$, are strictly less than one. The subgroup $R$ constructed in
Lemma~\ref{rev:lem:d-diagonal-torus-enlargement} is a supplement with
non-trivial kernel, and Lemma~\ref{lem:local-counting} gives the required
conjugate. This proves the assertion for all the stated parameters.
\end{proof}

For rank four over $\F_3$, Proposition~\ref{rev:prop:d-graph-three-eight} in Subsection~\ref{app:orthogonal-small} treats both signs.

\paragraph{Extensions with a non-trivial field part.}
For these extensions we must take account of how powers of a semilinear
map act on the natural module. We start with the small field of order four,
then use the representatives furnished by Shintani descent for the general
case. The estimates below refer to the intersection of the constructed
supplement with~$S$, including any extra factors introduced when the
diagonal or graph part is adjoined.

\subsubsection{Cyclic extensions involving field automorphisms}
For the field of order four we need a separate bound for the cyclic intersections arising from the semilinear representatives.

\begin{lemma}
\label{rev:lem:d-field-four}
Let $S=\POmega_{2m}^{\varepsilon}(4)$, $m\ge5$, and let~$Y=S\gen{x}$
be a cyclic semilinear extension, with~$x$ chosen by
\cite[Propositions~5.4.7 and~5.4.19]{HarperMonograph2021} in Case I of
Table~5.1. Put~$a=|Y:S|$. Suppose that $S\le Y\le X\le\Aut(S)$ and
$R\le X$ contains $x$, satisfies $RS=X$, and has cyclic intersection
$K=R\cap S=\gen{x^a}$ (possibly trivial). Then~$(S,X)$ satisfies the
normalizer--complement condition.
\end{lemma}
\begin{proof}
There is no diagonal outer group in characteristic two. In the notation
of \cite[Section~5.4]{HarperMonograph2021}, $q_0=e=2$. In Case I(a)
we have $a=e$ and the element in Table~5.3 has odd order with at most
three distinct prime divisors. In Case I(b) we have $a=2e$; the norm
in Table~5.5 has a reflection and at most two toral blocks of odd
order, so $x^a$ has odd order with at most two distinct prime divisors.
These facts follow from the prime-order and prime-power choices in
Definitions~5.3.7 and~5.3.9 of that reference.

Fix $b$ of prime order in $B$ and a maximal subgroup $M$ of $S$
containing $J$, where~$\{1\}\ne B\le J<S$. Since $Y=S\gen{x}$, the
$Y$-class of $x$ equals its $S$-class. Put
$P=\Pr_{s\in S}(\gen{b,x^s}\ne Y)$. For the sum of fixed-point ratios in
Lemma~\ref{lem:local-counting}, write
$F_M=\sum_{r\mid |K|,\ r\text{ prime}}\fpr(v_r,S/M)$,
where~$v_r$ generates the subgroup of order $r$ in $K$. We use \cite[Theorem~1 and Table~6]{BurnessGuralnick2022}:
for any element $v\in S$ of prime order $r$,
$\fpr(v,S/M)\le1/(r+1)$. The exceptional row over $\mathbb F_4$
in that table has dimension eight, not at least ten. Consequently
$$
F_M\le\sum_{r\mid |K|,\ r\text{ prime}}\frac1{r+1}.
$$
If~$K=\{1\}$, the sum is zero. For odd-order intersections with at most two distinct primes it is at
most $1/4+1/6$. For three distinct odd primes other than $\{3,5,7\}$
it is at most $1/4+1/6+1/12=1/2$.

The generation estimates for these representatives are in the proofs
of Propositions~5.4.15, 5.4.24 and~5.4.25 of
\cite{HarperMonograph2021}. We use their strict bound $P<1/2$ except
in the following two cases, for which it is useful to retain numerical
upper bounds instead of the stated strict inequality.

First, in Case I(b) with~$m=5$, $q=4$, the two four-dimensional
negative blocks over $\mathbb F_2$ have order five, and the last
plane has a reflection. Hence $|x^a|=5$. The displayed upper bound
in the last even-characteristic subcase of the proof of
Proposition~5.4.25 gives
$$
P\le \frac14+\frac3{4^2}+\frac9{4^3}+\frac7{4^4}+\frac2{4^3}
   =\frac{163}{256},\qquad
 \frac{163}{256}+\frac16<1.
$$
This is sufficient for our purpose without requiring that this
particular upper bound be less than $1/2$.

Second, the only way in which the three primes $3,5,7$ occur in
Case I(a) is the three-block row of Table~5.3 with block dimensions
$2,4,6$ and orders $3,5,7$. Indeed the primitive exponents of $5$ and
$7$ over $\mathbb F_2$ are four and three, respectively, and the
plane contributes order three. Thus $m=6$, with plus sign. The norm
is regular semisimple with twelve distinct eigenvalues and has
centralizer of order $(2+1)(2^2+1)(2^3-1)=105$ in the rational adjoint
group over $\mathbb F_2$. In the proof of Proposition~5.4.15 the
maximal overgroups of types $\operatorname{GL}_6(4)$ and
$\operatorname{GU}_6(4)$ are excluded for this row. Keeping all the
subspace terms and replacing the centralizer bound by~$105$ in the
remaining non-subspace terms gives $P\le\frac1{4^2}+\frac3{4^2}+\frac{14}{4^4} +(1+1+2\cdot5)\cdot105\frac3{4^7}.$
Here $5$ is an upper bound on the number of proper divisors of $12$.
We improve the estimate for the subgroup of order seven. Its generator $v$ acts trivially on a six-dimensional space and has no eigenvalue in $\mathbb F_4$ on the other six dimensions: the eigenvalues there have order seven, which does not divide $4-1$. Thus there are at most $4^6-1$ non-zero eigenvectors over $\mathbb F_4$. By Lemma~\ref{rev:lem:quadratic-subspace-count}, with $N=12$, every orbit of the full orthogonal group on the relevant subspaces of dimension $k\le6$ has fixed-point ratio at most
$$\frac{4^6-1}{3\cdot4^{10}}+\frac{4^6}{3\cdot4^9}.$$
In using this bound for $S$, the orbit can split into at most two orbits, since $[O_{12}^+(4):S]=2$. This includes the action on non-singular lines. Hence the fixed-point ratio on any of the subspace actions is less than $1/64$, since
$$2\left(\frac{4^6-1}{3\cdot4^{10}}+\frac{4^6}{3\cdot4^9}\right)<\frac1{64}.$$
For a non-subspace action, \cite[Proposition~4.2.2]{HarperMonograph2021} gives the bound $2\cdot4^{-(6-2+2/7)}<1/64$. We can therefore use $1/64$ in all actions. With the estimates for the primes three and five this gives
$$
P+F_M\le\frac1{16}+\frac3{16}+\frac{14}{256}
+\frac{12\cdot105\cdot3}{4^7}+\frac14+\frac16+\frac1{64}
=\frac{11891}{12288}<1.
$$
In every case $P+F_M<1$. Lemma~\ref{lem:local-counting}
therefore gives the required conjugate of $R$.
\end{proof}

The rank-four cases over $\F_4$ are treated in Propositions~\ref{rev:prop:d-semilinear-four-eight} and~\ref{rev:prop:d4-four-field} in Subsection~\ref{app:orthogonal-small}.

For cyclic semilinear extensions we can use the representatives of Harper without enlarging their intersections with the simple group.

\begin{proposition}
\label{rev:prop:d-cyclic-semilinear-kernel}
Let $S=\POmega^\varepsilon_{2m}(q)$, $m\geq4$, and suppose that $q\ge8$ or that $q=4$ and $m\ge5$. Let
$S<X\leq\Aut(S)$ have cyclic outer image. Suppose that a generator of
the outer image has normal form in Case I of Table~5.1 of
\cite{HarperMonograph2021}. Assume that if $m=5$ and the normal form is in Case I(b), then it has a diagonal multiplier. Then~$(S,X)$ satisfies the normalizer--complement condition, for both signs and without a splitting hypothesis.
\end{proposition}
\begin{proof}
Use the actual representatives $x$ of the outer generators in
Chapter~5 of \cite{HarperMonograph2021}, after the automorphism
conjugacy permitted by Proposition~5.2.15 there. Put~$a=|X:S|$.
If~$q=4$, apply Lemma~\ref{rev:lem:d-field-four} with~$Y=X$ and
$R=\gen{x}$. Henceforth
assume $q\ge8$.
The generation estimates in Propositions~5.4.15--5.4.16 (Case I(a))
and 5.4.24--5.4.25 (Case I(b)) give a strict bound $1/2$ for these
representatives in the stated range. Since $X=S\gen{x}$, their
$X$-classes are also their $S$-classes.

Write $q=q_0^e$ in the normal forms. Here $e\mid a$. We bound the
prime support of the actual kernel $\gen{x^a}$, rather than choosing a
separate field-stable prime-order subgroup. In Case I(a), Proposition~5.4.7
and Table~5.3 identify $x^e$, up to algebraic conjugacy, with the
listed norm element. The table has at most three orthogonal toral
blocks. The prime-order choices of Definitions~5.3.7 and~5.3.9,
including the exceptional prime-power blocks, contribute at most one
prime per block. The multipliers in the $\Delta$ and $\Sigma$
constructions of Section~5.3 have $2$-power order. Consequently the
norm has at most four distinct prime divisors. In even characteristic
the multipliers are trivial, and there are at most three primes.
For~$q=9$ one has $q_0=3$; every two-dimensional block in the
three-block rows has $2$-power order, so there are at most three primes
also in this case.

In Case I(b), Proposition~5.4.19 and Table~5.5 have at most two
toral blocks together with a reflection (possibly with a $2$-power
multiplier). The special block in Remark~5.4.20(ii) is built from a
prime-order element and a $2$-power multiplier, and does not increase
the bound of three distinct primes. Thus, in both cases,
$$
\max\{1,\omega(|x^a|)\}\leq
 \begin{cases}3,&q=8,9,\\4,&q\geq11.\end{cases}
$$
Indeed $|x^a|$ divides $|x^e|$, and algebraic conjugacy preserves
order. The prime-order fixed-point-ratio theorem of
\cite{LiebeckSaxl1991} applies to these simple orthogonal socles.
For~$q=8,9$ the avoidance bound is at most $4/q\leq1/2$; for
$q\geq11$ it is at most $16/(3q)<1/2$. Together with the strict generation bound, Lemma~\ref{lem:local-counting}\textup{(iv)} gives the conclusion.
\end{proof}

\subsubsection{The contribution of the diagonal subgroup}
For non-cyclic extensions we must count the involutions in the enlarged abelian subgroup; the following estimate gives the required bound on its $2$-rank.

\begin{lemma}
\label{rev:lem:d-field-torus-rank}
Consider a torus containing a norm of Table~5.3 of
\cite{HarperMonograph2021}, chosen over $\mathbb F_{q_0}$ as the product
of the toral factors on the orthogonal blocks in that table. Let
$q=q_0^e$, let $S=\POmega^\varepsilon_{2m}(q)$, and let $T$ be the corresponding rational torus in the adjoint orthogonal group over $\mathbb F_q$, or the rational torus obtained from it by algebraic conjugation with the Frobenius action transported as in Shintani descent (so that the rational cyclic factors are unchanged). Then the $2$-rank of
$T\cap S$ is at most $\min(m,e+2)$. If~$q_0$ is odd and $e=4$, it is
at most $\min(m,4)$. If~$q_0$ is odd and $e=2$, the following sharper
statements hold: the special orthogonal torus has at most three
cyclic factors unless it has two negative factors of equal exponent
and at most two other factors; in the latter case $T\cap S$ has
$2$-rank at most two.
\end{lemma}
\begin{proof}
\leavevmode We use the cycle calculation leading to \eqref{eq:signed-cycle-factors}. Here the coordinates are the multipliers on the pairs of reciprocal basis vectors, rather than the eigenvalues of the chosen element, so they are available even if that element has repeated eigenvalues. On a multiplication factor of order $q_0^a-\epsilon$, the defining $q_0$-power map permutes the $a$ coordinates cyclically, raises them to the $q_0$th power and inverts a coordinate on completing a circuit if $\epsilon=-1$. Compare \cite[Lemma~5.3.17]{HarperMonograph2021} for the corresponding decomposition of elements of the types specified there. Its $e$th power has $g=(a,e)$ cycles. On each, a fixed tuple is specified by its first coordinate $t$ satisfying $t^{q^{a/g}-\epsilon^{e/g}}=1$; the other coordinates are forced by the fixed-point equations. Thus the rational factors are exactly those in \eqref{eq:signed-cycle-factors}.

In Table~5.3 there are at most two factors of exponent greater than
one, with possibly one additional plane. If two exponents $a,b$ are
greater than one, they are coprime: in the even-rank rows they are
consecutive, in the odd minus-type rows they are odd integers differing
by two or four, and in the special rank-five row they are three and two.
Hence $(a,e)$ and $(b,e)$ are coprime divisors of $e$. Since $i+j\le ij+1$
for positive integers $i,j$, their sum is at most $e+1$. The extra plane
adds at most one. In the minus-type row for~$m=7$, there is one factor
of exponent five and two planes, giving $(5,e)+2\le e+2$ factors.
Thus in every case the total number $l$ of cyclic factors is at most
$\min(m,e+2)$. The projective image of the spinor-norm kernel of this
torus is $T\cap S$ by Lemma~\ref{rev:lem:d-rational-torus}, and its
$2$-rank cannot exceed $l$.

For~$e=4$, if~$l>4$, one original negative factor must contribute
four factors (all positive factors in the table have odd exponent).
For~$e=2$, if~$l=4$, one original negative factor must contribute
two factors, by the same inspection of the exponents. The resulting
factors are negative because $e/(a,e)=1$ in each situation. In both
situations $q$ is an odd square, hence $q\equiv1\pmod4$, and each such
negative factor has Sylow $2$-subgroup of order two. By Lemma~\ref{lem:spinor-multiplication}, the $2$-rank of the kernel on the full torus is $l-1$, since its Sylow $2$-subgroup is isomorphic to the product of the remaining $l-1$ factors' Sylow $2$-subgroups.
The scalar $-I$ belongs to this kernel (the ambient space has plus
type because $e$ is even), and it is not a square in the kernel,
by its non-trivial projection onto any such negative factor. For a
finite abelian $2$-group $A$, its $2$-rank is $\dim_{\mathbb F_2} A/A^2$;
quotienting by such an involution decreases this dimension by one.
We obtain the bound $l-2$, which is at most four for~$e=4$ and at
most two for~$e=2,l=4$.
\end{proof}

The quadratic extensions of the fields of orders three and five require sharper estimates than those given by counting cyclic factors alone.

\begin{lemma}
\label{rev:lem:d-quadratic-avoidance}
Let~$q=q_0^2$, $q_0\in\{3,5\}$, $S=\POmega^+_{2m}(q)$, $m\ge5$.
Let~$T$ be a rational adjoint torus obtained by extending the field from $\F_{q_0}$ to $\F_q$ in a product of the cyclic multiplication groups on the orthogonal summands of Table~5.3 of \cite{HarperMonograph2021}. Let~$K\le T\cap S$ have cyclic
odd part. If~$q=9$, assume that the odd part has at most two distinct
prime divisors, each at least five; in the exceptional rank-seven row of the smaller-field table with minus type assume that its only possible odd prime divisor is $61$.
If~$q=25$, assume that there are at most three odd prime divisors.
Then, for every maximal subgroup $M<S$,
$$
\sum_{\substack{P\le K\\ |P|\text{ prime}}}\fpr(v_P,S/M)<1/2,
$$
where~$v_P$ is any generator of $P$.
\end{lemma}
\begin{proof}
Since $q$ is a square, $q\equiv1\pmod4$. We count the involutions in
$T\cap S$, which also bounds those in $K$.
A projective involution has a lift in the special orthogonal torus
whose square is $I$ or $-I$. In the first case its action on each
cyclic toral factor is scalar $1$ or $-1$: a cyclic group of even
order has exactly one involution. Two sign patterns differing by
$-I$ define the same projective element. In the second case Lemma~\ref{rev:lem:d-negative-torus-fpr}\textup{(ii)} bounds the fixed-point ratio by~$H_4=2(3q^{1-m}+2q^{2-m}).$
If such a lift exists, its projective coset modulo the subgroup of
sign changes has size at most $2^{l-1}$, where~$l$ is the number
of factors. For a sign change whose smaller non-trivial block has
dimension at least four, Lemma~\ref{rev:lem:d-negative-torus-fpr} gives $H_2=2(6q^{-4}+2q^{2-m});$
for the other sign changes use the uniform bound $4/(3q)$.

Here are the possible shapes after extending the field, read from
Table~5.3 and the preceding factor count. If a negative factor over
$\mathbb F_{q_0}$ splits into two negative factors over $\mathbb F_q$,
their Sylow $2$-subgroups have order two, so no lift with square
$-I$ exists. The spinor-norm condition forces the two signs on
these factors to agree. All other factors are positive and their orders $q^a-1$ are divisible by four, since $q$ is an odd square. Their involutions therefore belong to the spinor-norm kernel by Lemma~\ref{lem:spinor-multiplication}.
Modulo simultaneous reversal of all signs, a sign pattern is
therefore determined by the at most two other factors. At most
one of the resulting involutions is supported on a plane, since
there is at most one separate plane in these rows. There are at
most two other involutions, and their support and its complement
have dimension at least four. Thus the sum of fixed-point ratios
of involutions is at most $4/(3q)+2H_2$. If there is no separate plane, this bound remains valid.

Otherwise, all factors are positive and there are at most three
factors. For two factors there is at most one non-identity sign
pattern, which contributes at most $4/(3q)$, and at most two
projective involutions whose lifts square to $-I$. For three
factors there are three non-identity sign patterns modulo $-I$,
represented by the individual factors. There is one plane,
except in the minus-type row of rank seven, where there are two
planes. Hence the involution contribution is bounded by
$4/(3q)+2H_2+4H_4$ in the ordinary three-factor rows, and by
$8/(3q)+H_2+4H_4$ in the rank-seven exceptional row.
These descriptions also cover the one-factor case by overestimates.

For~$q=9$, the assumptions and \cite[Theorem~1 and Table~6]{BurnessGuralnick2022}
bound the contribution of the odd prime-order subgroups by~$1/6+1/8$,
and by~$1/62$ in the exceptional rank-seven row. The estimates decrease as $m$ increases. Since
$m\ge5$, in all ordinary rows the sum is at most $\frac4{27}+2\cdot2(6/9^4+2/9^3) +4\cdot2(3/9^4+2/9^3)+\frac16+\frac18<\frac12.$
In the exceptional row $m=7$, the sum is at most $\frac8{27}+2(6/9^4+2/9^5) +4\cdot2(3/9^6+2/9^5)+\frac1{62}<\frac12.$
For~$q=25$ there are at most three odd primes. Their sum is bounded
by~$3\cdot4/(3q)$, by the theorem of Liebeck and Saxl. Including the
largest of the preceding bounds for involutions, and using $m\ge5$,
we obtain at most $\frac8{75}+2\cdot2(6/25^4+2/25^3) +4\cdot2(3/25^4+2/25^3)+\frac{12}{75}<\frac12.$
In every case the sum over the prime-order subgroups of $K$ is less than $1/2$.
\end{proof}

In the first semilinear case of Harper we enlarge the cyclic supplement by a subgroup of the centralizer of its power in the simple group.

\begin{proposition}
\label{rev:prop:d-semilinear-diagonal-regular}
Let $S=\POmega^\varepsilon_{2m}(q)$, $m\ge4$, $q\ge9$ odd, and
$S<X\le\Aut(S)$. Suppose that $XG/G$, for~$G=\operatorname{Inndiag}(S)$,
is cyclic of order $e>1$ and that a lift of its generator in $X$ has
Case I(a) normal form in Table~5.1 of \cite{HarperMonograph2021},
with~$q=q_0^e$.
If $\{1\}\ne B\le J<S$ and $X=SN_X(J)$, then there exists $E\le X$ with $E\cap J=\{1\}$ and $\gen{B,E}=X$.
\end{proposition}
\begin{proof}
Choose the representative $x$ in the given coset modulo $S$ using
\cite[Notation~5.4.1, Remark~5.4.2, Proposition~5.4.7 and Table~5.3]{HarperMonograph2021}.
In Case I(a), the endomorphism denoted by~$\sigma$ there satisfies
$\mathbf G^F=G$ for~$F=\sigma^e$. The norm $z=x^e$ corresponds to the
semisimple element $y$ of Table~5.3. In the smaller field choose the
maximal torus $\mathbf T_0$ as the product of the tori on the indicated
orthogonal blocks. Each factor is stable under $\sigma$, and contains
the corresponding component of $y$. For the multiplier constructions
$\Delta$ and $\Sigma$ of Section~5.3 of the cited reference, the
multipliers are diagonal on the same algebraic torus; hence the
projective norm belongs to it as well. This choice also works for the
two planes of the minus-type rank-seven row, without requiring their
eigenvalues to be distinct. Lemma~\ref{rev:lem:shintani-torus-transport}
yields an $F$-stable torus normalized by~$x$ and containing $z$.
The odd part of $z$ has at most three prime divisors and is non-trivial,
by the prime-order choices in Definitions~5.3.7 and~5.3.9 of the cited
reference (the multipliers have $2$-power order). Put~$T=\mathbf T^F$.
Lemma~\ref{rev:lem:d-field-torus-rank} bounds the $2$-rank of
$T\cap S$ by~$\min(m,e+2)$, with the improved bound four at $e=4$.
Write $e=2^a u$ with~$u$ odd and put~$k_* = \min(m,e+2,2^{a+1}+1),$
replacing $e+2$ by~$4$ if~$e=4$. Moreover $(X\cap G)/S$ is generated by at most two elements, since
$G/S$ is cyclic of order at most four or elementary abelian of order
four. The action of the non-triality graph and field automorphisms
on $G/S$ has order at most two (see
\cite[Section~5.2.2]{HarperMonograph2021}). Consequently conjugation
by~$x^{2^a}$ on $(X\cap G)/S$ has order dividing both $u$ and two,
so it is trivial. The improved form of
Lemma~\ref{rev:lem:d-diagonal-torus-enlargement} now gives the bound
$2^{k_*}-1$ for the number of involutions in the kernel.

For the fields not covered by the resulting bound, we use the
original supplement $R=\gen{x,T_2\cap X}$ from that lemma, where
$T_2$ is the Sylow $2$-subgroup of $T$, and write $K=R\cap S$.
Fix a prime-order $b\in S$ and a maximal subgroup $M<S$, and put $P=\Pr_{s\in S}(\gen{b,x^s}\ne S\gen{x}), v=\omega(|z|_{2'}).$
Here $|z|_{2'}$ is the odd part of $|z|$.
The generation estimates in
\cite[Propositions~5.4.15--5.4.16]{HarperMonograph2021} are strictly
less than $1/2$ for the representative in $S\gen{x}$ when $q\ge9$.
Since $v\le3$, the inequality $2^{k_*}+2\le3q/8$ gives a sum of fixed-point
ratios at most $1/2$ in Lemma~\ref{rev:lem:d-diagonal-torus-enlargement}.
We first verify the parameter ranges where this numerical condition suffices. If~$u\ge3$, put~$t=2^a$.
Then~$e\ge3t$ and $q\ge3^{3t}$. The inequality
$2^{2t+1}+2\le3\cdot3^{3t}/8$ holds for~$t=1$ and remains true
as $t$ increases by one, since the left side grows by less than
four and the right side by~$27$. If~$e$ is a power of two and
$e\ge8$, the inequality $2^{e+2}+2\le3\cdot3^e/8$ holds at $e=8$
and persists since the two sides grow by factors less than two
and equal to three respectively. If~$e=4$, use $k_*\le4$ and
$18\le3\cdot81/8$. Finally for~$e=2$ and $q_0\ge7$, use
$k_*\le4$ and $18\le3\cdot49/8$.

For completeness consider $e=2$ and $q_0=3$ or $5$, so $q=9$ or $25$.
First suppose that $m\ge5$.
Here $S$ has plus type. If~$q=9$, the plane norms have odd part one,
since their orders divide $q_0+1=4$. The large blocks give at most two
distinct odd primes, each at least five. In the exceptional minus-type
rank-seven row the only possible odd prime is $61$, the primitive
prime divisor of $3^{10}-1$. For~$q=25$ the bound of three primes was
established above. Thus Lemma~\ref{rev:lem:d-quadratic-avoidance}
applies to $K$. The generation estimate is strictly less than $1/2$,
so Lemma~\ref{lem:local-counting} gives the assertion.

It remains to consider $m=4,e=2$ for the two small fields. Table~5.3 has either one negative block of
half-dimension four or a negative block of half-dimension three
and a plane. In both cases the rational special orthogonal torus
has at most two cyclic factors, by the orbit argument above.
There are at most two odd prime divisors, so $q\ge25$ suffices,
since $(3+2)4/(3\cdot25)<1/2$.
For~$q=9$, if the norm has minus type, its odd part has order
$41$ and the fixed-point-ratio sum is at most $4/9+1/42<1/2$,
using \cite[Theorem~1 and Table~6]{BurnessGuralnick2022} for the
order-$41$ element. If the norm has plus type, its odd part has
order seven. The same theorem bounds the order-seven contribution
by~$1/8$, so the sum is at most $4/9+1/8$. The explicit $q=9$
calculation at the end of the proof of
\cite[Proposition~5.4.16]{HarperMonograph2021} gives $P<\frac4{81}+\frac1{729}+\frac{1020}{9^{15/4}} +\frac4{9^{12/5}}<\frac38.$
For the last inequality, $9^{15/4}>3645$ and $9^{12/5}>162$;
substituting these lower bounds in the denominators gives a rational
number less than $3/8$. Thus $P+4/9+1/8<1$, and the supplement
constructed in Lemma~\ref{rev:lem:d-diagonal-torus-enlargement}
again gives the required conjugate. This covers all remaining fields and ranks.
\end{proof}

The second semilinear case requires an additional argument because the power of the chosen representative need not be regular semisimple.

\begin{proposition}
\label{rev:prop:d-semilinear-diagonal-ib}
Let $S=\POmega_{2m}^\varepsilon(q)$, where~$q=q_0^e$ is odd,
$e>1$ and $m\ge4$. Put
$G=\operatorname{Inndiag}(S)$. Suppose $S<X\le\Aut(S)$,
$XG/G$ is cyclic and its generator has a lift with Case I(b)
normal form in Table~5.1 of \cite{HarperMonograph2021}. Assume that if $m=5$, then this normal form has a diagonal multiplier. Then~$(S,X)$
satisfies the normalizer--complement condition.
\end{proposition}
\begin{proof}
Use the representative $x$ of \cite[Proposition~5.4.19 and
Table~5.5]{HarperMonograph2021} in the prescribed coset modulo $S$.
In this normal form $d=|XG:G|=2e$. Write $z=x^{2e}$.
First consider $m\in\{5,7\}$ and the normal forms with a diagonal
multiplier. We explain why the torus can be chosen without assuming
that the odd part of $z=x^{2e}$ is regular in the whole orthogonal
group. In the construction of \cite[Notation~5.4.17, Remark~5.4.18,
Proposition~5.4.19 and Remark~5.4.20(ii)]{HarperMonograph2021}, write
the natural space as $(E\oplus E^*)\perp W$, where~$E$ and $E^*$
are paired totally singular spaces of dimension $m-1$, and $W$ is a
non-degenerate plane. The representative $x$ preserves each of these
spaces: the group denoted by~$Z_2$ in that construction acts on
$E\oplus E^*$ as $B\oplus B^{-\mathrm T}$, while the automorphism
$\theta$ acts on each of $E,E^*$ by a field map and a scalar, and
preserves $W$. Here $B^{-\mathrm T}$ denotes the inverse transpose
of $B$ with respect to dual bases of $E$ and $E^*$.
The restriction of a matrix representative of $z$ to $E$ has, up to
an algebraic change of basis and multiplication by a scalar, the
eigenvalues of $A^2$, where~$A$ is the irreducible matrix of dimension
$m-1$ over $\mathbb F_{q_0}$ specified in Remark~5.4.20(ii). Its
order is a primitive prime divisor $r$ of $q_0^{m-1}-1$. This prime
is odd; Lemma~\ref{sa:lem:bang-zsigmondy} has no exception for
exponents four and six in odd characteristic. Squaring preserves
the multiplicative order $r$, so the eigenvalues on $E$ are distinct.

Let~$C$ be the centralizer of this restriction in the algebraic
linear group on $E$. In an eigenbasis $C$ is exactly the group of
invertible diagonal matrices. It is defined over $\mathbb F_q$,
and $x$ normalizes it: conjugation by~$x$ on the projective group fixes
$z$, so on $E$ the corresponding semilinear map carries the matrix
of $z$ to a scalar multiple of itself. The centralizer is unchanged
by multiplication by a scalar. On $E\oplus E^*$ embed $C$ by
$B\mapsto B\oplus B^{-\mathrm T}$. This embedding is preserved by
$x$, since $x$ preserves the two paired spaces and their form up to
a scalar and a field automorphism. On $W$ take the connected
special orthogonal group of the plane. It is a one-dimensional
torus, normalized by every semilinear similarity of $W$, because
such a similarity preserves the isometry group and its connected
component. The product of these two tori is a rational maximal torus
of the special orthogonal group; its image $\mathbf T$ in the
adjoint group is normalized by~$x$. Also $z\in\mathbf T^F$: its
restriction to $E$ is in $C$, and on $W$ it preserves each of the
two singular lines over the algebraic closure, since it is in the
inner-diagonal group and preserves $E$ and $E^*$. A similarity
preserving all these spaces is in the image of the indicated
special orthogonal torus after scalar multiplication over the
algebraic closure. This proves the claimed torus membership, including
when the projective element has no special orthogonal lift over
$\mathbb F_q$.

There are $l=1+(m-1,e)$ cyclic factors in the special orthogonal
torus over $\mathbb F_q$. Indeed the Frobenius orbits of the
irreducible $A$ on $E$ split into $(m-1,e)$ orbits under the $e$-th
power of the smaller-field Frobenius. The scalar in the matrix of
$z$ does not change this count: ratios of its eigenvalues are
$r$-th roots, and Frobenius acts on their exponents by multiplication
by~$q$ up to a common translation. More directly, in the proof of
Harper's Lemma~3.4.1(i), used in Proposition~5.4.19, the algebraic
change of basis lies in $Z_2$; the rational Frobenius on the
centralizer of $A$ is transported to the smaller-field Frobenius
raised to the $e$-th power, followed by conjugation by the norm and
by~$\rho$. Both act trivially on the torus (on $Z_2$ the latter
acts trivially by Remark~5.4.18). Hence the orbit lengths are
precisely those of $A$ over $\mathbb F_{q_0^e}$. Each of these
factors corresponds to a positive orthogonal space of dimension
$2(m-1)/(m-1,e)$; the remaining factor is the plane of sign
$\varepsilon$. The odd part of $z$ has order $r$, since the
other factors in the chosen norm are of $2$-power order.

The generation estimate is strictly less than $1/2$ by Case~1 of
\cite[Proposition~5.4.25]{HarperMonograph2021}. We apply
Lemma~\ref{rev:lem:d-diagonal-torus-enlargement} with~$v=1$. If~$e$
is even, the ambient sign is minus, and $q\equiv1\pmod4$. The negative two-dimensional summand contributes a cyclic group of order $q+1\equiv2\pmod4$. By Lemma~\ref{lem:spinor-multiplication}, the $2$-rank of $T\cap S$ is at most $l-1$; for odd $e$ use $l$. The bound for the
number of prime-order subgroups is thus at most
$2^{(m-1,e)}$ for even $e$ and $2^{1+(m-1,e)}$ for odd $e$.
For~$e=2$ this is at most four, sufficient when $q\ge25$.
For even $e\ge4$ the bound is at most sixteen when $m=5$; when
$m=7$ it is at most four at $e=4$ and at most sixty-four when
$e\ge6$. These numbers are at most $3q/8$ since $q\ge3^e$.
For odd $e\ge3$ the bound is at most four when $m=5$ and at most
sixteen when $m=7$. The latter suffices when $q\ge125$ (and also
when $e\ge5$). Thus only $q=9$ and $(m,q)=(7,27)$ require a
more precise sum.

At $q=9$ there are two positive factors of orders divisible by four and a negative factor of order ten. By Lemma~\ref{lem:spinor-multiplication}, the involutions of the first two factors lie in the kernel of the spinor norm and that of the last factor does not. Thus the kernel has at most three involutions, all represented by sign changes on the positive factors.
There is no lift squaring to $-I$, since the plane factor has order
$q+1=10$. At most one of the three sign changes has an eigenspace
of codimension two; the other two have both eigenspaces of
dimension at least four. By \cite{LiebeckSaxl1991} and
Lemma~\ref{rev:lem:d-negative-torus-fpr}, the avoidance sum, including
the single odd prime, is at most $\frac8{27}+2(6\cdot9^{-4}+2\cdot9^{-3})<\frac12.$
At $(m,q)=(7,27)$ the positive factors have dimension four and the
plane has dimension two. Modulo scalar matrices there are at most
seven non-identity sign changes, at most one with an eigenspace of
codimension two. All other sign changes have both eigenspaces of
dimension at least four. The projective involutions with lift
squaring to $-I$, if any, form at most one coset of the group of
sign changes in the projective special orthogonal torus, so there
are at most eight of them. They have no eigenvalue in the ground
field because $27\equiv3\pmod4$. Using the two bounds in
Lemma~\ref{rev:lem:d-negative-torus-fpr} with~$c_\varepsilon\le2$,
the avoidance sum is at most $\frac8{81}+12(6\cdot27^{-4}+2\cdot27^{-5})+32\cdot27^{-5}<\frac12.$
Together with the strict generation bound, these estimates finish
the two ranks with a diagonal multiplier.

We may now assume either $m\notin\{5,7\}$ or that $m=7$ with no
diagonal multiplier. The norm $x^e$ is algebraically
conjugate to an element with a reflection (possibly with a multiplier)
on a plane. On the perpendicular space there are one or two positive
toral blocks in the generic ranks, and two negative blocks of
half-dimensions two and four for the stated rank-seven forms.
The odd part $u$ of $z$ is non-trivial and is trivial on
the plane. On the other blocks its eigenvalue orders are the primes
specified by Definitions~5.3.7,~5.3.9 and~5.3.13 of that reference.
In the generic ranks the half-dimensions are odd and greater than
one, and any two are distinct. In rank seven the negative blocks
have primitive exponents four and eight. In both situations the
reciprocal eigenvalue pairs
are distinct within each block and disjoint between the blocks,
since the primitive exponents differ. The plane contributes just
one further reciprocal pair. Hence $u$ is regular semisimple,
by the root criterion in type $D_m$, and its connected centralizer
$\mathbf T$ is an $F$-stable maximal torus normalized by~$x$.
Also $z\in\mathbf T$: any algebraic maximal torus containing the
semisimple element $z$ contains its power $u$ and is therefore
contained in $C_{\mathbf G}(u)^\circ=\mathbf T$.

First suppose that $m=7$ and the two large blocks have negative type.
Here the same torus construction gives at most
$l=1+(2,e)+(4,e)$ cyclic factors, including the plane, by the
orbit count of Lemma~\ref{rev:lem:d-field-torus-rank}. There are at
most two odd prime divisors of $|z|$. For odd $e$, $l=3$, and
$2^l-1+2=9<3q/8$ since $q\ge27$. For even $e$ the ambient type is
minus by Table~5.1, and $q\equiv1\pmod4$. The negative two-dimensional factor has order $q+1\equiv2\pmod4$, so Lemma~\ref{lem:spinor-multiplication} gives $2$-rank at most $l-1$ for the kernel. Thus if~$e\equiv2\pmod4$ and $q\ge49$ the number of
prime-order subgroups is at most $17<3q/8$, and if~$4\mid e$ and
$q\ge625$ it is at most $65<3q/8$. The strict generation estimate
for this representative is established in the proof of
\cite[Proposition~5.4.25]{HarperMonograph2021}. In these ranges
Lemma~\ref{rev:lem:d-diagonal-torus-enlargement} applies.

The remaining fields in this rank-seven row are $q=9,25,81$.
Take $R$ as in that lemma and put~$K=R\cap S$. In each field $q\equiv1\pmod4$, and each negative cyclic factor has order twice an odd integer, whereas the positive factors have orders divisible by four. There are an odd number of negative factors because the ambient type is minus. Hence Lemma~\ref{lem:spinor-multiplication} gives $-I\notin\Omega^-_{14}(q)$. Thus every projective
involution in $K$ lifts to a sign change on the cyclic factors.
For~$q=9,25$ the factor dimensions are $2,2,4,4,2$, while for
$q=81$ all seven factors have dimension two. An involution with
an eigenspace of codimension two is determined projectively by one
of the plane factors. There are at most three such involutions for
$q=9,25$, and at most seven for~$q=81$. For these use
$6q^{-2}+2q^{-5}$, and for all other involutions use
$6q^{-4}+2q^{-5}$, by Lemma~\ref{rev:lem:d-negative-torus-fpr}
with~$c_-=1$. The sum of the odd-prime contributions is at most
$1/6+1/42$ for~$q=9$ (the primes are five and forty-one, from
$3^2+1$ and $3^4+1$), by \cite[Theorem~1 and Table~6]{BurnessGuralnick2022},
and at most $8/(3q)$ otherwise. The avoidance sum is consequently
bounded as follows, with~$L_2=6q^{-2}+2q^{-5}$ and
$L_4=6q^{-4}+2q^{-5}$:
$$
\begin{array}{c|l}
q & \text{upper bound}\\ \hline
9 & 3L_2+15L_4+1/6+1/42\\
25 & 3L_2+15L_4+8/75\\
81 & 7L_2+63L_4+8/243
\end{array}
$$
All three rational expressions are less than $1/2$ by substitution.
The subgroup $R$ contains the element $x$ chosen in the proof of \cite[Proposition~5.4.25]{HarperMonograph2021}, whose generation-failure probability is strictly less than $1/2$. Consequently the failure probability for $R$ is also strictly less than $1/2$, and the sum of this bound and the avoidance bound is less than one. Lemma~\ref{lem:local-counting} gives the assertion.
This completes the rank-seven forms without a multiplier.

We now have $m\notin\{5,7\}$. By Table~5.5, in the rows with two large invariant summands
their half-dimensions are odd integers differing by two or four,
hence coprime. The orbit argument
in the proof of Lemma~\ref{rev:lem:d-field-torus-rank} therefore gives
at most $e+2$ cyclic factors over $\mathbb F_q$, including the plane;
in the one-block rows it gives at most $e+1$. In particular the
$2$-rank of $T\cap S$ is at most $\min(m,e+2)$ for~$T=\mathbf T^F$,
and there are at most two odd primes dividing $|z|$.
The generation bound in \cite[Propositions~5.4.24--5.4.25]{HarperMonograph2021}
for~$S\gen{x}$ is strictly less than $1/2$ for the odd fields in
question. Write $l$ for the number of cyclic factors of the corresponding
special orthogonal torus. More explicitly, if~$a_1,\ldots,a_j$ are the
half-dimensions of the large blocks ($j=1$ or $2$), then $l=1+\sum_{i=1}^{j}(a_i,e), j\le2.$
The term $1$ is the torus of the distinguished plane. All the other
factors have positive type: the eigenvalues on each large block have
odd multiplicative exponent over $\mathbb F_{q_0}$, so their two
reciprocal orbits remain distinct over $\mathbb F_q$. This also
explains why the sign of the plane must be $\varepsilon$.
Case I(iii) in Table~5.1 has $\varepsilon=+$ and odd $e$.
Case I(v) has $\varepsilon=-$ and permits either parity of $e$.
In particular, if~$e$ is even then
$q\equiv1\pmod4$ and the negative factor of order $q+1$ has order twice an odd integer. If~$q_0=3$ and $e$ is odd, then $q\equiv3\pmod4$ and every large positive factor has order $q^a-1$ with $a$ odd, also twice an odd integer. In both cases Lemma~\ref{lem:spinor-multiplication} yields the bound $l-1$ for the $2$-rank of $T\cap S$.

For~$e\ge6$, the original bound $2^{e+2}+1\le3q_0^e/8$ follows
at $e=6,q_0=3$ from $257<3\cdot3^6/8$, and persists as $e$ or $q_0$
increases. For~$q_0\ge5,e\ge3$ the same comparison starts at
$e=3,q_0=5$. If~$e=4$, the odd block exponents give $l\le3$, and
$2^l+1\le9<3q/8$. If~$e=2$, then again $l\le3$ and the improved
bound is $k\le2$, so $2^k-1+v\le5$; this suffices for~$q\ge25$.
For~$q_0=3,e=5$ we have $k\le l-1\le6$, hence
$2^k-1+v\le65<3\cdot243/8$. Thus all these cases follow from
Lemma~\ref{rev:lem:d-diagonal-torus-enlargement}.

It remains to consider $q=9$ and $q=27$. Use the supplement $R$
constructed in the proof of that lemma, and put~$K=R\cap S$.
If~$q=9$ and $m$ is even, $l=2$ and $v=1$, so $k\le1$ and the
avoidance sum is at most $8/27<1/2$. Suppose instead that $q=9$
and $m$ is odd, so $m\ge9$. The two positive factors have exponents
at least three. The cyclic negative factor has order $q+1=10$, whereas both positive factors have orders divisible by four. By Lemma~\ref{lem:spinor-multiplication}, the product of their three involutions, namely $-I$, is not in $\Omega$.
Every projective involution in $T\cap S$ therefore lifts to an
involution of the special orthogonal torus in $\Omega$. Its action
on each cyclic factor is multiplication by~$1$ or $-1$.
The sign on the two-dimensional summand must be $+1$, since the involutions of the two positive cyclic factors belong to $\Omega$ and that of the negative factor does not.
Of the three possible non-identity sign patterns, at most one has
an eigenspace of codimension two; each of the other two has both
non-zero eigenspaces of dimension at least six. For the first
pattern and the at most two odd prime-order subgroups use the
bound $4/(3q)$ of \cite{LiebeckSaxl1991}. For the other two patterns,
Lemma~\ref{rev:lem:d-negative-torus-fpr} gives the bound
$6q^{-6}+2q^{2-m}$, since the ambient type is minus. Consequently
$$
\sum_{\substack{P\le K\\ |P|\text{ prime}}}\fpr(v_P,S/M)
 \le \frac{12}{27}+2(6\cdot9^{-6}+2\cdot9^{-7})<\frac12
$$
for every maximal subgroup $M<S$.

Finally let~$q=27$ ($e=3$). If~$m$ is even, $l\le4$, $k\le3$ and
$v=1$, so $2^k-1+v\le8<3q/8$. If~$m$ is odd, $m\ge9$, $l\le5$
and $k\le4$. At least one cyclic factor has order with~$2$-part two. Thus $-I$
is not a square in the special orthogonal torus, whether or not it
belongs to $\Omega$. A lift in $\Omega$ of a projective involution
therefore has square $I$. Such lifts are sign changes, and modulo
scalar matrices a sign change with an eigenspace of codimension two
is determined by a single plane factor. There are at most four
plane factors, because $l\le5$ and the sum of their exponents is
$m\ge9$. Every other non-trivial sign change has both eigenspaces
of dimension at least four. There are at most $15$ involutions in
all and at most two odd prime-order subgroups. We may overestimate
the avoidance sum by counting the four plane contributions, both
odd contributions and fifteen contributions for the other sign
changes. By \cite{LiebeckSaxl1991} and
Lemma~\ref{rev:lem:d-negative-torus-fpr} this is at most $\frac{24}{81}+30(6\cdot27^{-4}+2\cdot27^{-7})<\frac12.$
In each of the two small fields the generation probability of failure
is strictly less than $1/2$ by the cited results of Harper, and
Lemma~\ref{lem:local-counting} gives the desired subgroup.
\end{proof}

\subsubsection{Independent graph and field automorphisms}
When the graph and field directions generate a non-cyclic group we construct lifts of both directions inside the same normalizer.

\begin{proposition}
\label{rev:prop:d-independent-graph-field}
Let~$S=\POmega^+_{2m}(q)$, $m\ge4$, and let~$S<X\le\Aut(S)$
have no triality in its image in the diagram automorphism group. Put
$G=\operatorname{Inndiag}(S)$, and suppose that $XG/G$ is non-cyclic.
Write $q=q_0^e$, where~$e$ is the order of its image in the field automorphism group.
Then~$(S,X)$ satisfies the normalizer--complement condition in each
of the following ranges:
\begin{enumerate}[label=\textup{(\roman*)}]
\item $q$ odd;
\item $q$ even and $q\ge16$, or $q=4$ and $m\ge5$.
\end{enumerate}
\end{proposition}
\begin{proof}
The non-cyclic group $XG/G$ is the direct product of the graph group
of order two and its cyclic image in the field automorphism group of even order $e$.
Indeed its kernel on projection to the field group must have order
two, since otherwise it is cyclic. Thus it contains independent
pure graph and pure field directions. If~$m=4$, first conjugate the image in the diagram automorphism group to the standard graph
involution. This does not impose a restriction on the field coset.
Indeed, by (5.5) and Remark~5.2.4 of \cite{HarperMonograph2021}, in odd
characteristic $\Out(S)\simeq S_4\times C_f$, with diagonal subgroup
of order four and with the standard graph direction having preimage
a dihedral group of order eight in $S_4$. In this dihedral group the
diagonal elements are represented by~$1$, $r_1r_2$, $\delta$ and
$r_1r_2\delta$, where~$r_1,r_2$ are the reflections denoted
$r_\square,r_\boxtimes$ in that reference. The central element
$r_1r_2$ is the product of those reflections and $\delta$ is the
other diagonal generator. Conjugation by~$r_1$ interchanges
$\delta$ and $r_1r_2\delta$, fixes the other two, and preserves the
graph direction. The field group is central in $\Out(S)$ in rank
four, so this gives precisely the three forms in column I(i) of
Table~5.1 while leaving the graph direction unchanged. In even
characteristic the diagonal group is trivial. We can therefore choose
a lift of the field generator in $X$, and use the Case I(i)
representative $x$ of
\cite[Proposition~5.4.7 and Table~5.3]{HarperMonograph2021} in that
coset modulo $S$. For~$m\ge5$ the normal-form conjugacy in
Proposition~5.2.15 preserves the unique graph direction.
For~$m=4$ and even $q$ there is no diagonal ambiguity.
Put~$Y=S\gen{x}$. If~$q\ge8$, the probability of non-generation
in $Y$ is strictly less than $1/2$ by Propositions~5.4.15--5.4.16
of the same reference. The case $q=4$ will use
Lemma~\ref{rev:lem:d-field-four}.

Put~$z=x^e\in G$ and let~$u$ be its odd part. The norm in Table~5.3
has plus type, with one or two large toral blocks and a plane.
The large blocks in the plus-type rows have distinct reciprocal
eigenvalue pairs by the choices of prime orders in Definitions~5.3.7
and~5.3.9 of \cite{HarperMonograph2021}. Different large blocks have
different primitive exponents, and the plane contributes a single
additional reciprocal pair. The root criterion in type $D_m$ therefore
shows that $u$ is non-trivial and regular semisimple. This also applies
for even $q_0$, including the exceptional block
of dimension six and order nine at $q_0=2$: its six eigenvalues
have order nine, distinct from those of the plane of order three.
Let~$T=\mathbf T^F$ for $\mathbf T=C_{\mathbf G}(u)^\circ$ in the
adjoint algebraic group. Thus $z\in T$, and $x$ normalizes $T$.
The distinguished non-degenerate plane $W$ in the norm is also
defined over $\mathbb F_q$ and stabilized by~$x$. To see this,
work with the unique odd-order special orthogonal lift of $u$.
The eigenvalues of its plane have order dividing $q_0+1$, possibly
order one. All the large blocks have eigenvalues of different
orders, with multiplicative exponents greater than two (or the
order-nine exception just described). The sum of the eigenspaces
of the plane is consequently preserved by the $q$-power map and
by the semilinear similitude $x$, since both preserve eigenvalue
orders and $x$ centralizes $u$ projectively. On the odd-order lift
this centralization is exact, by uniqueness of the lift.

Let~$C$ be the image in $T$ of the rational special orthogonal
plane torus $\operatorname{SO}(W)$. Let~$\rho$ be an involution
in the other component of $\operatorname{O}(W)$, acting trivially
on $W^\perp$. It induces the graph direction, normalizes $T$, and
inverts $C$. The semilinear action of $x$ on $C$ is raising to
$\alpha= q_0$ or $-q_0$, according as it preserves or interchanges
the two isotropic lines of $W$ over the algebraic closure.
Moreover $x\rho x^{-1}\rho^{-1}\in C$, since on $W$ it is the product
of two elements of the non-identity component of the orthogonal
group, and it is the identity on the complement.

By the torus surjectivity argument of
Lemma~\ref{rev:lem:d-diagonal-torus-enlargement} (trivial for even
$q$), choose $t\in T_2$ with~$w_0=t\rho\in X$. This is possible
because $XG/G$ contains the graph direction. Here $T_2=\{1\}$ for
even $q$. The commutator $xw_0x^{-1}w_0^{-1}$ belongs to $T_2 C$.
Let~$C_0$ be the subgroup of the odd part of $C$ supported on the
primes dividing $q_0^2-1$. For each odd prime $r$ not dividing
$q_0^2-1$, exponentiation by~$\alpha-1$ is an automorphism of the
Sylow $r$-subgroup of $C$. Hence, multiplying $w_0$ by an appropriate
element of the product of those Sylow subgroups, we obtain
$w\in X$ with~$xwx^{-1}w^{-1}\in T_2 C_0$. The multiplying element
belongs to $S$, because $G/S$ is a $2$-group. It does not change
the fact that $w^2\in T_2$, since $\rho$ inverts the plane torus.

Put~$A=T_2\gen{z}C_0$, an abelian subgroup of $T$, and
$R=\gen{x,w,T_2\cap X}$. The subgroup $A$ is normalized by~$x$ and
$w$. For~$x$ this is immediate; for~$w$, its conjugation on $T$
is that of $\rho$, which is inversion on the plane factor and
identity on the other factors. The odd part of $z$ on the plane
has order dividing $q_0+1$, so $w$ changes it only by an element
of $C_0$; its $2$-part lies in $T_2$. In the quotient of
$\gen{A,x,w}$ by~$A$, the images of $x,w$ commute and have orders
dividing $e,2$, respectively. Their images modulo $G$ generate a
group of order $2e$. Therefore this quotient has order exactly
$2e$ and $\gen{A,x,w}\cap G=A$. In particular $R\cap S\le A\cap S$.
The subgroup $R$ supplements $S$ since its toral $2$-part maps
onto $(X\cap G)/S$ and $x,w$ supply both directions modulo $G$.
Also $R\cap S$ contains $u\ne1$.

If~$q=4$, then~$q_0=e=2$, $T_2=\{1\}$, and the plane of the plus-type
norm in Table~5.3 is negative over $\mathbb F_2$, hence split over
$\mathbb F_4$. Its rational torus $C$ has order three. For~$m\ge5$,
the other blocks in the plus-type rows of Table~5.3 have prime
orders not divisible by three: their primitive exponents exceed
two, and the exceptional block of order nine occurs only for
$m=4$. Thus $C$ is contained in $\gen{z}$, by taking a suitable
power of $z$. Consequently $A=\gen{z}$. As $z=x^e\in R\cap S$,
we have $R\cap S=\gen{z}$. Lemma~\ref{rev:lem:d-field-four}, with
$a=e$, applies to $Y$ and $R$ and proves the assertion. We may
therefore assume $q\ne4$ in the rest of the proof.

For odd $q_0$ the odd part of $A$ is cyclic. Indeed every prime
of the large blocks is primitive of exponent greater than two,
and hence does not divide $q_0^2-1$; the primes dividing that number
occur only on the cyclic plane torus. Thus $A$ has at most
$2+\omega((q_0^2-1)_{2'})$ odd prime-order subgroups. The same
bound applies for even $q_0\ge4$. For~$q_0=2$ the only possible
exception is the large block of order nine; the $3$-rank of $A$
is at most two and all its other odd Sylow subgroups are cyclic.
There are at most four subgroups of order three and at most one
other prime-order subgroup in this exceptional case; without it
there are at most three prime-order subgroups.

For~$q=9,25$ the field degree $e$ is even, and in fact $e=2$.
If~$m=4$, Table~5.3 of \cite{HarperMonograph2021} gives a negative
six-dimensional block and a negative plane over $\mathbb F_{q_0}$.
Their exponents are $3$ and $1$, so over the quadratic field both
become positive factors and the corresponding special orthogonal
torus has exactly two cyclic factors. Its projective subgroup
$T\cap S$ has $2$-rank at most two. If~$q=9$, the plane norm has
order dividing four, its subgroup $C_0$ is trivial, and the large
block contributes only the prime seven. By
\cite{LiebeckSaxl1991} the at most three involutions contribute at
most $4/9$; by \cite[Theorem~1 and Table~6]{BurnessGuralnick2022}
the subgroup of order seven contributes at most $1/8$.
For these representatives, the explicit estimate in the proof
of \cite[Proposition~5.4.16]{HarperMonograph2021} gives $P<\frac4{81}+\frac1{729}+\frac{1020}{9^{15/4}} +\frac4{9^{12/5}}<\frac38.$
Indeed $9^{15/4}>3645$ and $9^{12/5}>162$. Hence
$P+4/9+1/8<1$. If~$q=25$, the large block contributes at most one
odd prime, and the odd part of the plane (including $C_0$) is
supported on the single prime three. The avoidance sum is at most
$5\cdot4/75<1/2$, and the generation bound is strictly less than
$1/2$. This proves both rank-four cases by
Lemma~\ref{lem:local-counting}.
For~$m\ge5$, the preceding description of $A$ shows that its odd part has at most
two prime divisors, each at least five, when $q=9$ (since $q_0^2-1=8$),
and at most three when $q=25$ (since $q_0^2-1=24$). The norm has plus
type over the smaller field, so the exceptional minus-type row is not
involved. Lemma~\ref{rev:lem:d-quadratic-avoidance} applies to $R\cap S$.
With the generation bound strictly less than $1/2$ for~$Y$, Lemma~\ref{lem:local-counting}
proves the result in these two fields. We henceforth exclude them.

When $q$ is odd, Lemma~\ref{rev:lem:d-field-torus-rank}
gives $2$-rank at most $\min(m,e+2)$, or at most $\min(m,4)$ if
$e=4$. When $q$ is even there is no $2$-part. For odd $q$ the total number of prime-order subgroups of $R\cap S$
is at most $2^{\min(m,e+2)}+1+\omega((q_0^2-1)_{2'})$, with the
improvement $\min(m,4)$ at $e=4$. We verify that this is at most
$3q/8$ in the remaining ranges:
$\omega((q_0^2-1)_{2'})\le2\log_3q_0\le 2q_0/3$ for~$q_0\ge3$.
If~$e\ge6$, then~$2^{e+2}+1+2q_0/3\le3q_0^e/8$ at $e=6,q_0=3$;
for~$e=6$ the ratio of the two sides decreases as $q_0$ increases,
and for fixed $q_0$ the left side grows by less than two when $e$
increases by one while the right side grows by~$q_0$. For~$e=4$,
the bound $17+2q_0/3\le3q_0^4/8$ holds at $q_0=3$ and persists
by the same monotonicity. For~$e=2,q_0=7$ the odd part of $q_0^2-1$
is three, giving $16+1+1=18<3\cdot49/8$. For~$e=2,q_0\ge9$,
use $17+2q_0/3\le3q_0^2/8$, first at $q_0=9$ and then by
monotonicity. For even $q_0\ge4$, $e\ge2$ gives
$2+2\log_3q_0\le 3q_0^e/8$ (at $q_0=4$, $e=2$, and then by
monotonicity of the ratio to $q_0^e$). For even $q_0=2$ and $q\ge16$,
the bound of five also suffices. In all cases the avoidance
probability is at most $1/2$ by \cite{LiebeckSaxl1991}. The strict generation bound for~$Y$ also bounds the failure of
$\gen{b,R^s}=X$: generation of $Y$ supplies $S$, and $RS=X$.
The sum of this bound and the avoidance bound is less than one.
Lemma~\ref{lem:local-counting} therefore supplies the required conjugate of $R$.
\end{proof}

\subsubsection{The remaining rank-five constructions}
In rank five the forms without diagonal multiplier need a different multiplication group; we give the construction for both signs.

\begin{proposition}
\label{rev:prop:d-rank-five-semilinear}
Let $S=\POmega_{10}^{\varepsilon}(q)$, $q=q_0^e$, where
$q_0$ is a prime power and $e>1$. Let~$S<X\le\Aut(S)$ have cyclic
image modulo $G=\operatorname{Inndiag}(S)$, with Case I(b) normal
form without a diagonal multiplier in
\cite[Table~5.1]{HarperMonograph2021}. If $\{1\}\ne B\le J<S$ and $X=SN_X(J)$, then there exists $E\le X$ such that $E\cap J=\{1\}$ and $\gen{B,E}=X$.
\end{proposition}
\begin{proof}
In these normal forms $|XG:G|=2e$. Fix $\{1\}\ne B\le J<S$ as in the statement, choose $b\in B$ of prime order and let $M<S$ be a maximal subgroup containing $J$. The two signs are treated using
norm-one multiplication groups, with the larger group $X$ obtained
by intersecting a suitable torus normalizer with~$X$. This avoids
any assumption about primitive divisors over $\mathbb F_{q_0}$.

\par\medskip\indent\textbf{Claim 1.} \textit{The assertion holds for $S$ of plus type.}

Here $e$ is odd, by Table~5.1 (case I(iii)) of
\cite{HarperMonograph2021}, and $q\ge8$. In particular $X$ contains
the ordinary graph coset modulo $S$: the $e$th power of the normal
form $r\varphi^i$ is $r$, where~$\varphi^i$ is the field map of
order $e$ and $r$ the reflection used in that reference. Use the
orthogonal sum of two minus spaces of dimensions eight and two,
represented by~$U=\mathbb F_{q^8}$ and $W=\mathbb F_{q^2}$ with
the norm forms $v\mapsto\operatorname{Tr}_{\mathbb F_{q^d}/\mathbb F_q}(v^{q^d+1})$ for $d=4,1$. Write $T$ for the image in $G$ of the rational
adjoint torus corresponding to their norm-one multiplication
groups. In even characteristic take $T$ to be the product of those
multiplication groups itself. Thus $TS=G$ (by
Lemma~\ref{rev:lem:d-rational-torus} in odd characteristic).
Let~$A$ be the cyclic subgroup of order $r_0$ on $U$ used in
Harper's graph construction, where~$r_0$ is a primitive prime
divisor of $q^8-1$, and $w_0$ the $q$-power map on $W$, extended
by the identity on $U$. In particular $r_0\ge17$ and $A\le S$.
The map $w_0$ is the involution $j$ in the minus-type dihedral group described in Section~\ref{sec:lie-tools}. It acts by inversion on the cyclic multiplication group of $W$, fixes $U$ pointwise and has non-trivial graph image. Thus it normalizes $T$ and $A$.

Since $e$ is odd, choose integers $j_1,j_2$ with
$$
j_1\equiv1\pmod e,\quad j_1\equiv0\pmod8,\qquad
 j_2\equiv1\pmod e,\quad j_2\equiv0\pmod2.
$$
The two congruence systems are soluble because the respective
moduli are coprime. The map $f$ given by the $q_0^{j_1}$-power
map on $U$ and the $q_0^{j_2}$-power map on $W$ is a semilinear
isometry with scalar map $a\mapsto a^{q_0}$ on $\mathbb F_q$.
It has order $e$: its $e$th power is the identity on each of the
two fields and its scalar map has order $e$. It normalizes $T,A$
and commutes with~$w_0$. These assertions follow directly from the
norm and trace formulas for the forms and from the commutativity
of powers of Frobenius. The images of $f,w_0$ generate the group of
order $2e$ modulo $G$, since their images have coprime orders $e,2$.
In particular $\gen{f,w_0}$ maps injectively to this quotient.

Let~$T_2$ be the Sylow $2$-subgroup of $T$, trivial if~$q$ is even,
and put~$D=AT_2\gen{f,w_0}$ and $R=D\cap X$. As $T_2S=G$, the
image of $D$ modulo $S$ contains the entire inverse image of
$XG/G$; consequently $RS=X$. Its kernel is
$K=R\cap S=AT_2\cap S$. In odd characteristic the projective
special orthogonal torus has two cyclic factors before taking the
central quotient, so the $2$-rank of $T_2\cap S$ is at most two.
Hence $K$ has at most three subgroups of order two and precisely
one of odd prime order, namely $A$. In even characteristic $K=A$.

The representative of the ordinary graph coset in
\cite[Proposition~5.5.3(i)]{HarperMonograph2021} is the product of
an element of order $r_0$ on $U$ and an element outside the cyclic subgroup of $O(W)$. By the dihedral description in Section~\ref{sec:lie-tools}, the latter has the form $tw_0$ with $t$ in the norm-one multiplication group. Conjugation by an element of odd order of this cyclic group removes the odd-order component of $t$. This conjugating element lies in $S$, since its image in the diagonal quotient has odd order dividing a power of two. We may therefore
choose the representative $x$ of Harper inside $D$ and inside
$X$, hence inside $R$. For this $x$ the failure probability in
$Y=S\gen{x}$ is strictly less than $1/2$, by the estimates in the
proof of \cite[Proposition~5.5.8]{HarperMonograph2021}; the small
groups excluded in that proposition do not occur for~$m=5$ and
$q\ge8$. For even $q$ the avoidance sum is at most $4/(3q)$.
For odd $q$ we have $q\ge27$, and the avoidance sum is at most
$4/q+1/(r_0+1)\le4/27+1/18<1/2$, using
\cite[Theorem~1]{LiebeckSaxl1991} and
\cite[Theorem~1 and Table~6]{BurnessGuralnick2022}. Apply
Lemma~\ref{lem:local-counting}.

\par\medskip\indent\textbf{Claim 2.} \textit{The assertion holds for $S$ of minus type.}

Model the natural space on $L=\mathbb F_{q^{10}}$
with $Q(v)=\operatorname{Tr}_{\mathbb F_{q^5}/\mathbb F_q}(v^{q^5+1})$.
The norm-one multiplication group has order $q^5+1$. Write $T$ for
the corresponding rational adjoint torus (the multiplication group
itself in characteristic two). Lemma~\ref{rev:lem:d-rational-torus} gives $TS=G$ in odd characteristic, and the equality is immediate in even characteristic because $G=S$. In odd characteristic the determinant-one multiplication group has spinor-norm kernel of index two by Lemma~\ref{lem:spinor-multiplication}; projectivization divides its order by $(2,(q^5+1)/2)$. Thus $T\cap S$ is
cyclic of order $(q^5+1)/(4,q^5+1)$ for odd $q$, and of order $q^5+1$
for even $q$. The image $a$ of a generator of the intersection of
the multiplication group with~$\Omega^-_{10}(q)$ is the element
of \cite[Proposition~5.18]{BGK2008}. In particular $\Pr_s(\gen{b,a^s}\ne S)<1/3$
for every prime-order $b\in S$. This is an estimate in the simple
group, obtained from that proposition by taking the projective
image.

Let~$f_0:v\mapsto v^{q_0}$ on $L$. It is a semilinear isometry,
normalizes $T$, and has order $10e$. Its $e$th power is the
$q$-power map, a linear isometry outside the special orthogonal
group. Indeed, the $q$-power map on $L$ has minimal and characteristic polynomial $t^{10}-1$ over $\mathbb F_q$, by Lemma~\ref{lem:field-multiplication-characteristic} with multiplier one. In odd characteristic its determinant is therefore $-1$. In even characteristic its fixed space is $\mathbb F_q$, of dimension one, so its rank difference from the identity is nine and its Dickson invariant is non-zero. Its image modulo $G$ therefore has order $2e$ and
generates the prescribed field and graph quotient in the minus
normal form (the group of field and graph automorphisms modulo $G$
is cyclic of order twice the field degree, as in
\cite[Section~5.2 and Table~5.1]{HarperMonograph2021}). Its
$2e$th power has order five and belongs to $S$, because it is a
linear isometry of odd order. Take $f=f_0^5$ if~$5\nmid e$ and
$f=f_0$ otherwise. Then~$f$ still generates the quotient of order
$2e$ modulo $G$. Set $D=T\gen{f}$ and $R=D\cap X$. Since $TS=G$,
we have $RS=X$, and $R$ contains $K_0=T\cap S$ and hence $a$.
If~$5\nmid e$, the order of $f$ is $2e$ and $K=R\cap S=K_0$.
If~$5\mid e$, then~$K=K_0\gen{f_0^{2e}}$ and $K/K_0$ has order
five (the non-identity powers of the $q^2$-power map are not
multiplication maps, even projectively).

For the cyclic part $K_0$, every non-identity projective element has a lift without any eigenvalue in $\mathbb F_q$. Indeed the multipliers in the norm-one group that belong to $\mathbb F_q$ satisfy $a^2=1$ and hence give scalar transformations. Lemma~\ref{rev:lem:d-negative-torus-fpr}(i), valid for both characteristics in this situation, bounds the fixed-point ratio of every prime-order element of $K_0$ by $2q^{-3}$. Its number of prime-order subgroups is at most $1+5q/2$, by \eqref{eq:odd-prime-count}. Thus its contribution is at most
$$5/q^2+2/q^3\le 11/32<2/3$$
for $q\ge4$. Together with the generation bound $1/3$, this settles the case $5\nmid e$.

Suppose now that $5\mid e$, so $q\ge32$. Put $u=f_0^{2e}$, the $q^2$-power map of order five. Every prime-order subgroup of $K$ outside $K_0$ has order five. Since $K_0$ is the projective image of a subgroup of the norm-one multiplication group on $L$, the group $K=K_0\gen{u}$ lies in the projective image of the group in Lemma~\ref{lem:norm-one-prime-subgroups} with $m=r=5$, $h=1$ and $Z$ the scalar subgroup (of order at most two). That lemma bounds the number of these subgroups by $(q^5+1)/(q+1)<q^4$.

Let $z$ generate one of these subgroups. We may choose its lift $A$ in the special orthogonal group to have order five, since the scalar kernel has order at most two. It acts as $M_a u^j$ for some norm-one multiplier $a$ and some $1\le j\le4$. Its minimal and characteristic polynomial over $\mathbb F_{q^2}$ is $t^5-1$, by Lemma~\ref{lem:field-multiplication-characteristic}. Thus in characteristic different from five each fifth root of unity has multiplicity two over the algebraic closure of $\mathbb F_q$, while in characteristic five $A$ has two Jordan blocks of size five over $\mathbb F_q$. We bound its fixed-point ratios using these two descriptions.

For a non-subspace maximal subgroup, the centralizer of the lift
in the general linear group has order less than $q^{20}$. In the semisimple case Lemma~\ref{lem:matrix-centralizers} gives a product of groups $\operatorname{GL}_2(q^d)$, where the degrees $d$ sum to five. The dimension of the space of commuting endomorphisms is $\sum_d4d=20$ (counting all the factors), so its group of invertible members has order less than $q^{20}$. In characteristic five the same lemma, with two Jordan blocks of size five, gives $|\operatorname{GL}_2(q)|q^{16}<q^{20}$. The centralizer in the projective simple
group cannot be larger: an element centralizing the projective
image must centralize the order-five lift, since its negative has
even order in odd characteristic. The orthogonal group order
formula gives $|S|>q^{45}/8$, so $|z^S|>q^{25}/8$.
Theorem~1 and Table~1 of \cite{BurnessFPR2007I}, applied in
dimension ten, give $\fpr(z,S/M)<|z^S|^{-11/40}<2q^{-6};$
indeed the largest exceptional exponent correction is $1/8$.
The additional exception $A_{12}$ in that table occurs only over
the field of order two, which is not in this range.

For the subspace actions, we bound the number of invariant $k$-spaces, where $k\le5$. In the semisimple case Lemma~\ref{lem:invariant-subspaces-semisimple} gives products of factors $[2,j_i]_{q^{d_i}}$, where the degrees $d_i$ sum to five, $j_i\in\{0,1,2\}$ and $\sum d_i j_i=k$. Each product is at most $2^5 q^k$, since a factor with $j_i=1$ is $q^{d_i}+1\le2q^{d_i}$ and the other factors are one. There are at most $3^5$ tuples. In characteristic five, use Lemma~\ref{lem:nilpotent-subspaces} with $a_1=\cdots=a_5=2$ for $N=A-I$. Each tuple $(b_i)$ with $\sum b_i=k$ contributes at most $2^5q^{\sum b_i(2-b_i)}\le2^5q^k$ because $q\ge32$ and $0\le b_i\le2$. Again there are at most $3^5$ tuples. Thus a single upper bound $7776q^k$ applies in both characteristics. For lines there is a sharper bound $5(q+1)$, since each rational eigenspace has dimension at most two and there are at most five eigenvalues.

We recall the denominators for these subspace actions. A totally
singular $k$-space in a minus ten-space has $1\le k\le4$. The
number of such spaces is
$$
\prod_{i=0}^{k-1}\frac{(q^{4-i}-1)(q^{5-i}+1)}{q^{k-i}-1}
 \;>\;\tfrac18 q^{k(19-3k)/2}.
$$
The product is obtained by successively choosing singular lines in
the residual minus spaces and dividing by the number of complete
flags in a $k$-space. Each factor is at least $(1-1/q)$ times its
leading power of $q$, and $(1-1/q)^4>1/8$. For a non-degenerate
$k$-space of specified type ($k\le5$, taking its perpendicular
space if necessary), the orbit size is
$|\mathrm O^-_{10}(q)|/(|\mathrm O(D)|\,|\mathrm O(D^\perp)|)$,
where~$D$ is the subspace in question. The usual order formulas
for orthogonal groups, with each order written as a leading
power of $q$ times its factors $1\pm q^{-i}$ and its factor two
where appropriate, give an orbit size greater than
$q^{k(10-k)}/8$. Explicitly the numerator is greater than
$q^{45}$, and the denominator is at most
$4(1+1/q)^2 q^{(k(k-1)+(10-k)(9-k))/2}<8q^{(k(k-1)+(10-k)(9-k))/2}$.
Here the order formulas are those in Chapter~2 of
\cite{KleidmanLiebeck1990}. In characteristic two a non-singular
line has orbit size $q^9+q^4$, by subtracting singular lines from
all lines.
These are all the subspace actions, by the description at the end of Section~\ref{sec:lie-tools}. The full orthogonal-group orbits just described are also $S$-orbits, by Lemma~\ref{lem:orthogonal-orbits}, since the ambient space has minus type. The scalar kernel acts trivially on subspaces.

For $k=1$ the denominator is greater than $q^8/8$, so the ratio is at most $40(q+1)q^{-8}<2q^{-6}$ for $q\ge32$. For $2\le k\le5$, the exponent of $q$ in the relevant denominator exceeds $k$ by at least ten: the two expressions to compare with ten are $k(17-3k)/2$ for $2\le k\le4$ and $k(9-k)$ for $2\le k\le5$. Thus the ratio is at most $62208q^{-10}<2q^{-6}$. Together with the non-subspace bound this gives $\fpr(z,S/M)<2q^{-6}$ for every maximal subgroup $M<S$ in both characteristics.

There are fewer than $q^4$ prime-order subgroups outside $K_0$, so their total contribution is less than $2/q^2$. Adding the bound already proved for the cyclic part and the generation bound, we obtain
$$\frac13+\frac7{q^2}+\frac2{q^3}<1$$
for $q\ge32$. Lemma~\ref{lem:local-counting} now applies.
This completes the proof for the minus sign and
for both signs of the proposition.
\end{proof}

\subsection{Orthogonal groups of dimension eight over small fields}\label{app:orthogonal-small}
The preceding estimates leave several small-field cases. We treat here the graph extensions over $\F_3$ and the semilinear extensions over $\F_4$, using the maximal subgroups and the conjugacy classes in these specific groups.

\subsubsection{Graph extensions over $\F_3$}
In minus type over the field of order three we use an element of order fourteen and determine exactly the maximal subgroups containing it.

\begin{lemma}
\label{sa:lem:D-q3-rank4-minus}
Let~$S=\POmega_8^-(3)$, and let $r$ be the automorphism of $S$ induced by the linear map $(x,y,w)\mapsto(y,x,w)$ on the natural space with quadratic form $Q(x,y,w)=xy+Q_W(w)$, where $W$ has dimension six and minus type. Put $X=\gen{S,r}$. There is an element $a\in C_S(r)$ of order seven such that, with $y=ar$, we have $|y|=14$ and $\gen{y}\cap S=\gen{a}$.
The proper maximal overgroups of $y$ in $X$ are precisely one subgroup
from each of the two conjugacy classes of non-singular one-space
stabilizers.  Both have type $O_7(3){:}2\times2$
and index $1107$ in $X$.  Consequently, for every prime-order element
$1\neq b\in S$,
\begin{equation}
 \Pr_{s\in S}\bigl(\gen{b,y^s}\neq X\bigr)
 \leq \frac{368}{1107}.
 \label{sa:eq:D-q3-rank4-minus-generation}
\end{equation}
Moreover, if~$M<S$ is maximal, then
\begin{equation}
 \Pr_{s\in S}\bigl(\gen{a^s}\leq M\bigr)
 =\fpr(a,S/M)\leq\frac18.
 \label{sa:eq:D-q3-rank4-minus-avoidance}
\end{equation}
\end{lemma}

\begin{proof}
Let~$V$ be the natural eight-dimensional minus-type orthogonal space over
$\F_3$.  Choose an orthogonal decomposition $V=U\perp W, \dim U=2, \dim W=6,$
with~$U$ of plus type and $W$ of minus type.  In coordinates with $Q(x,y,w)=xy+Q_W(w)$, the map inducing $r$ preserves $Q$ and has determinant $-1$.  Its image induces the standard graph
automorphism of $S$; equivalently, the ATLAS natural realization
identifies the resulting extension with~$O_8^-(3){:}2_1$.

Since
$$
\operatorname{ord}_7(3)=6
 \qquad\text{and}\qquad
 7\mid 3^3+1,
$$
the group $\Omega(W)$ contains an irreducible torus element $a$ of order
$7$.  Extend $a$ trivially on $U$.  Then~$a\in S$, $[a,r]=1$, and for
$y=ar$ one has $y^2=a^2, y^7=r.$
Thus $|y|=14$, $yS=rS$, and
$\gen{y}\cap S=\gen{y^2}=\gen{a}\simeq C_7.$

We next determine the maximal overgroups.  The complete low-dimensional
maximal-subgroup tables
\cite[Tables~8.52--8.53]{BrayHoltRoneyDougal2013}, together with the
ATLAS identification of the graph extension
\cite{Atlas1985,AtlasO8m3}, give the following finite list check for maximal subgroups of $X$ containing $y$.  There is no proper subfield row because the field is
prime.  The almost-simple rows in characteristic three are absent, and
the extension-field rows have sections $L_4(3)$ or $L_2(81)$; their
orders are not divisible by~$7$.  Thus they cannot contain $a\in\gen{y^2}$.
For the remaining rows of the maximal-subgroup tables, the minimal polynomial of $a$ on $W$ is irreducible of degree six and is coprime to the two linear factors of the minimal polynomial of $r$ on $U$. The polynomial projections in $y$ show that each invariant subspace is the sum of a selection of $W$ and the two eigenlines of $r$ on $U$. A member of the full orthogonal group stabilizing the decomposition $U\perp W$ must stabilize $U$ and $W$ individually (their dimensions differ). On $U$ the form is $Q(xe+yf)=xy$; over $\mathbb F_3$ its two singular lines are $\gen{e}$ and $\gen{f}$. Hence each isometry of $U$ is one of $I,-I,r,-r$, with $r$ interchanging $e,f$. These four matrices preserve the eigenlines of $r$. The decomposition stabilizer is therefore contained in the line stabilizers and is not an additional maximal overgroup.

The two eigenlines of $r$ are $L_+=\gen{e+f}, L_-=\gen{e-f},$
and $Q(e+f)=1, Q(e-f)=-1.$
They are non-singular and lie in the two different norm classes.  Since
$a$ is irreducible on $W$, it has no eigenline over $\F_3$;
therefore these are exactly the projective lines fixed by~$y$.  In
particular, $y$ fixes no singular line, so the singular one-space
parabolic does not occur.  The preceding elimination of the irreducible matrix-group rows, the decomposition stabilizer and the singular one-dimensional subspace stabilizer therefore leaves exactly the two non-singular one-dimensional subspace stabilizers, one from each class.  Since $y$ fixes
exactly one line in each norm class, each class occurs with multiplicity
one.

The number of singular projective points of an eight-dimensional
minus-type space over $\F_3$ is $\frac{(3^4+1)(3^3-1)}{3-1}=1066.$
There are $(3^8-1)/(3-1)=3280$ projective points in total, and the
remaining $2214$ non-singular points split equally between the two norm
classes.  Hence each of the two actions has degree
$\frac{2214}{2}=1107.$

Let~$1\neq b\in S$ have prime order, and choose a lift $\widehat b$ to
the natural orthogonal group.  A projective line fixed by~$b$ is an
eigenline of $\widehat b$ with eigenvalue in
$\F_3^\times=\{1,-1\}$.  By
\cref{sa:lem:D-graph-socle-support}, one has $\nu(b)=2$ or
$\nu(b)>3$; in particular, every eigenspace of $\widehat b$ has
dimension at most six.  The two possible $\F_3$-eigenspaces are
disjoint and have total dimension at most eight.  Therefore the total
number of projective eigenlines is at most $\frac{3^6-1}{3-1}+\frac{3^2-1}{3-1} =364+4=368.$
The two maximal overgroups of $y$ have multiplicity one, so the standard
maximal-overgroup union bound gives
$$
\Pr_{s\in S}\bigl(\gen{b,y^s}\neq X\bigr)
 \leq
 \fpr(b,X/H_+)+\fpr(b,X/H_-)
 \leq\frac{368}{1107},
$$
which is \eqref{sa:eq:D-q3-rank4-minus-generation}.

Finally, $a$ has prime order seven.  \cite[Theorem~1 and Table~6]{BurnessGuralnick2022} gives, for every maximal $M<S$, $\fpr(a,S/M)\leq\frac1{|a|+1}=\frac18:$
all exceptional even-orthogonal rows involving an inner element have
prime order at most five.  This proves
\eqref{sa:eq:D-q3-rank4-minus-avoidance}.
\end{proof}

We apply these small-field estimates to the graph extensions in dimension eight, allowing the diagonal image when it occurs.

\begin{proposition}
\label{rev:prop:d-graph-three-eight}
Let~$S=\POmega_8^\varepsilon(3)$ and $S<X\leq\Aut(S)$ have graph
projection of order two and no field component. Then~$(S,X)$ satisfies
 the normalizer--complement condition.
\end{proposition}
\begin{proof}
Put~$G=\operatorname{Inndiag}(S)$. The graph direction may be taken to be the one represented by $O(V)$ outside $SO(V)$ (in plus type conjugate the given graph direction by a triality automorphism).
First suppose that $\varepsilon=+$. Choose a decomposition of the
natural space into non-degenerate spaces of dimensions $4,2,2$ and
signs $-,-,+$, respectively. The product of their cyclic norm-one
and split tori in the special orthogonal group is a torus
$\widetilde T\simeq C_{10}\times C_4\times C_2$. Let~$T$ be the
corresponding rational torus in $G$. On each of the three cyclic
factors the spinor norm is surjective by Lemma~\ref{lem:spinor-multiplication}.
In particular the generator of $C_{10}$ and the generator of $C_4$
have the same non-trivial spinor norm. Their product, acting identically
on the last plane, belongs to $\Omega_8^+(3)$ and has projective order
$20$: no power can be minus the identity on the whole space, since it
is the identity on the last plane. Write $z$ for this projective element.

The kernel of the spinor norm on the Sylow $2$-subgroup of
$\widetilde T$ projects isomorphically onto $C_4\times C_2$ by
forgetting its first coordinate, since the involution of $C_{10}$
has non-trivial spinor norm. In additive notation minus the identity
projects to $(2,1)$. The quotient by this element is cyclic of order
four. The odd part has order five. Thus $T\cap S=\gen{z}$.
By \cite[Table~1]{BGK2008} and the calculation for~$O_8^+(3)$ in
\cite[Section~11.5-13, statement~(c)]{BreuerProbGen2012}, the probability that a
prime-order element $b\in S$ and a conjugate of $z$ fail to generate
$S$ is at most $194/455$; the order-$20$ classes are fused under
$\Aut(S)$, so the bound is independent of the chosen class.

Let~$\rho$ interchange the two coordinates on the last two-dimensional summand, as in the plus-type dihedral description in Section~\ref{sec:lie-tools}. It normalizes $T$ and centralizes $z$, which acts trivially there. By Lemma~\ref{rev:lem:d-rational-torus}, the
Sylow $2$-subgroup $T_2$ maps onto $G/S$. Hence there exists $t\in T_2$
such that $w=t\rho\in X$. The group $R=\gen{z,T_2\cap X,w}$ maps
onto $X/S$: its toral part maps onto $(X\cap G)/S$, and $w$ supplies
the graph direction. Moreover $w$ normalizes $\gen{z,T_2}$ and
$w^2\in T_2$. Since $w\notin G$, every element of $R\cap G$ belongs
to $\gen{z,T_2}\le T$. Consequently $R\cap S=\gen{z}$.
For a maximal subgroup $M<S$, the two prime-order subgroups of
$\gen{z}$ have fixed-point ratios at most $1/3$ and $1/6$ by
\cite[Theorem~1 and Table~6]{BurnessGuralnick2022}. Since
$194/455+1/3+1/6<1$, the union bound of
Lemma~\ref{lem:local-counting} applies.

Now suppose that $\varepsilon=-$. The diagonal quotient $G/S$
has order two. If the outer image consists of the ordinary graph
direction alone, the explicit element and the two bounds in
Lemma~\ref{sa:lem:D-q3-rank4-minus} give a cyclic
supplement with kernel of order seven, and
$368/1107+1/8<1$. In every other case the outer image contains
the graph direction multiplied by the non-trivial diagonal element.
Choose its representative $x$ from \cite[Proposition~5.5.3]{HarperMonograph2021}.
The odd part of $x^2$ has order seven and is irreducible on a
six-dimensional minus space, with one further reciprocal pair of
eigenvalues on the complementary split plane. Its connected
centralizer is therefore a maximal torus normalized by~$x$.
The special orthogonal torus has cyclic factors of orders $28$ and
$2$. The second factor has order two, so Lemma~\ref{lem:spinor-multiplication} gives a cyclic Sylow $2$-subgroup of the kernel. Its odd part is cyclic of order seven; hence the kernel, and also its projective image $T\cap S$, are cyclic. Apply Lemma~\ref{rev:lem:d-diagonal-torus-enlargement}
to the representative $x$: its supplement has a cyclic kernel with
at most one involution and one subgroup of order seven. For this
variant of the graph representative, the bound in the proof of
\cite[Proposition~5.5.8]{HarperMonograph2021} is $P\le \frac19+\frac1{26}+\frac4{243}+\frac1{729}<\frac15.$
Together with the avoidance bound $1/3+1/8$, this is sufficient.
\end{proof}

\subsubsection{Semilinear extensions over $\F_4$}
For the field of order four, the two indicated cyclic semilinear extensions are controlled by their particular generation representatives.

\begin{proposition}
\label{rev:prop:d-semilinear-four-eight}
Let~$S=\POmega_8^\varepsilon(4)$ and $S<X\leq\Aut(S)$ have cyclic
outer image with a non-trivial field component and no triality.
Suppose that $\varepsilon=-$, or that $\varepsilon=+$ and the generator
has Case I(a) normal form with minus-type norm in
\cite[Table~5.1 and Proposition~5.4.7]{HarperMonograph2021}.
Then~$(S,X)$ satisfies the normalizer--complement condition.
\end{proposition}
\begin{proof}
In characteristic two there are no diagonal automorphisms. First let
$\varepsilon=+$. Here the generator is the product of a field and a
graph automorphism, and the norm over $\mathbb F_2$ in Table~5.3
has irreducible minus type of dimension eight and order $17$.
Take the element $x$ of Proposition~5.4.7 of the cited reference,
so that $R=\gen{x}$ supplements $S$ and $R\cap S$ has order $17$.
The treatment of $e=f=2$ and $\eta=-$ in the proof of
\cite[Proposition~5.4.16]{HarperMonograph2021} shows that there are
at most five maximal overgroups of $x$ (one imprimitive subgroup
and at most four minus-type subfield subgroups), each contributing
less than $3/4^3$ to the generation-failure probability. This gives
$P<15/64$. The fixed-point-ratio bound for order $17$ is at most
$1/18$ by \cite[Theorem~1 and Table~6]{BurnessGuralnick2022}.
The two estimates have sum less than one.

Let~$\varepsilon=-$. The generator has Case I(b) normal form and
order four modulo $S$. Use the representative $x$ of
\cite[Proposition~5.4.19 and Table~5.5]{HarperMonograph2021}.
Its fourth power has order seven (the norm consists of a positive
six-dimensional block of order seven and a reflection on a plane).
By Theorem~5.4.21 and Table~5.6 of the same reference, together with
the exclusion of non-subspace overgroups at $(m,q)=(4,4)$ in the proof
of Proposition~5.4.25, the maximal overgroups of $x$ consist of at
most one non-degenerate plane stabilizer, one non-singular line
stabilizer and two totally singular three-dimensional subspace stabilizers.
We give the required quantitative estimate rather than use the
uniform-spread conclusion of Proposition~5.2.19.

Let~$b\in S$ have prime order. Every eigenspace of its natural
matrix over $\mathbb F_4$ has dimension at most six. This follows from Lemma~\ref{sa:lem:D-graph-socle-support}, since $\nu(b)\ge2$ even over the algebraic closure.
The number of fixed projective lines is therefore at most $\frac{4^6-1}{3}+\frac{4^2-1}{3}=1370.$
Indeed the dimensions of the rational eigenspaces sum to at most eight,
and for positive integers $i\ge j$ the sum $(4^i-1)+(4^j-1)$ cannot
decrease on replacing $(i,j)$ by~$(i+1,j-1)$ when $j\ge1$ and $i<6$.
There are $16448$ non-singular lines, obtained by subtracting
$(4^4+1)(4^3-1)/3$ singular lines from $(4^8-1)/3$ lines in all.
The non-singular lines form a single $S$-orbit by Lemma~\ref{lem:orthogonal-orbits}. Thus the fixed-point
ratio on this action is at most $1370/16448<1/12$.

For a fixed two-space $U$, either $b$ acts as a scalar on $U$, or
some line $\langle v\rangle\le U$ is not fixed and determines
$U=\langle v,bv\rangle$. There are at most three rational eigenvalues
(the multiplicative group of $\mathbb F_4$ has order three), each with
eigenspace of dimension at most six. The number of all invariant
two-dimensional subspaces is thus at most $3\frac{(4^6-1)(4^5-1)}{(4^2-1)(4-1)}+\frac{4^8-1}{3} =301124.$
Here the first fraction counts two-dimensional subspaces in a six-space, by counting
ordered independent pairs of vectors and dividing by the number of
ordered bases of a two-space. The number of non-degenerate two-dimensional subspaces
of a fixed sign $\delta$ is
$|O_8^-(4)|/(|O_2^\delta(4)||O_6^{-\delta}(4)|)$, by Witt's lemma.
The orthogonal group order formula $|O_{2a}^\xi(q)|=2q^{a(a-1)}(q^a-\xi)\prod_{i=1}^{a-1}(q^{2i}-1)$
gives $6842368$ for~$\delta=-$ and $11053056$ for~$\delta=+$.
These are also the $S$-orbit sizes by Lemma~\ref{lem:orthogonal-orbits}. Both fixed-point ratios are less than
$1/12$, since $12\cdot301124<6842368$.

For the remaining two overgroups use the bound $1/3$ for a prime-order
inner element on the totally singular three-dimensional subspace action, from
\cite[Theorem~1 and Table~6]{BurnessGuralnick2022}; the exceptions
in that table do not include this action. Each of the overgroups
contains $x$ and hence supplements $S$, so its coset action restricts
to the corresponding action of $S$. It follows that the generation
failure probability is at most $1/12+1/12+2/3=5/6$.
The kernel $\gen{x^4}$ has order seven; its fixed-point ratio on any
maximal coset space of $S$ is at most $1/8$ by the same theorem.
Finally $5/6+1/8=23/24<1$, so
Lemma~\ref{lem:local-counting} gives the assertion.
\end{proof}

In the remaining plus-type extensions over the field of order four we construct the supplement using an element of the simple group of order sixty-five.

\begin{proposition}
\label{rev:prop:d4-four-field}
Let~$S=\Omega_8^+(4)$ and $S<X\le\Aut(S)$. Suppose that $X/S$ is generated by a field
involution, or by a field involution and an involutory graph automorphism.
If $\{1\}\ne B\le J<S$ and $X=SN_X(J)$, then there exists $E\le X$ such that $E\cap J=\{1\}$ and $\gen{B,E}=X$.
\end{proposition}
\begin{proof}
We use the generation estimate for an element of the simple group
itself, rather than a generation estimate for a representative of
an outer coset. This is permitted by
Lemma~\ref{lem:local-counting}, with~$Y=S$.

Write $V=U\perp W$, where~$U=\mathbb F_{4^6}$ and $W=\mathbb F_{4^2}$,
with quadratic forms $Q_U(v)=\operatorname{Tr}_{\mathbb F_{4^3}/\mathbb F_4}(v^{4^3+1}), Q_W(v)=v^5.$
Both spaces have minus type, so their sum has plus type. Norm-one
multiplications give a torus $C_{65}\times C_5$ in $S$. Choose $u$
of order $13$ on $U$ and $v$ of order $5$ on $W$, both acting
trivially on the other summand, and put~$a=uv$ and $L=\gen{a}$.
We verify that $a$ is one of the elements to which the estimate in
\cite[Section~11.5-14(a),(b)]{BreuerProbGen2012} applies.

The computation in that reference gives six distinct $S$-classes
of cyclic subgroups of order $65$, corresponding to the six lines
in the elementary abelian group of order $25$ in the centralizer
of $u$. The only maximal overgroups of such subgroups are of types
$\operatorname{Sp}_6(4)$ and $(5\times\Omega^-_6(4)).2$. The three classes of
maximal subgroups of the first type are permuted transitively by
triality (see the classification in \cite{Kleidman1987}, and the
analysis of rows 9--14 in Breuer's computation). Each contains just
one class of cyclic subgroups of order $65$. Therefore the set of
$S$-classes of cyclic subgroups of order $65$ lying in a maximal
subgroup of the first type is an orbit of triality, of size one or
three. It is also invariant under the graph involution $w$ acting as
$v\mapsto v^4$ on $W$ and as the identity on $U$. On the six lines
of the group of order $25$, $w$ fixes exactly the two coordinate
lines, since it is the identity on the first factor and inversion
on the second. Its other orbits have size two. One coordinate line,
the one corresponding to order five on $U$, gives a cyclic subgroup
fixing $W$ pointwise and hence lying in a non-singular line stabilizer
of type $\operatorname{Sp}_6(4)$. Since the set of classes in those maximal
subgroups is $w$-invariant and has odd cardinality, it cannot contain
the other coordinate line as well. The other line is precisely the
choice $L$ above. Thus $L$ is not contained in any of the three
classes of subgroups of type $\operatorname{Sp}_6(4)$. Breuer's calculation then
shows that it has exactly three maximal overgroups, one in each
class of type $(5\times\Omega^-_6(4)).2$. The bound in part (b) of
that computation is obtained by summing the fixed-point ratios for
those three classes and is independent of the choice of $L$ with
these overgroups. Consequently, for every prime-order $b\in S$,
\begin{equation}\label{rev:eq:d4four-gen}
 \Pr_{s\in S}(\gen{b,a^s}\ne S)\le \frac{34817}{1645056}.
\end{equation}

Define a semilinear isometry $f$ on both $U$ and $W$ by the eighth
power map. Here semilinear means that it acts on the scalars in
$\mathbb F_4$ by the square map, and the displayed forms satisfy
$Q(fz)=Q(z)^2$. Its square $c=f^2$ acts as the $64$th power map
on $U$ and as the fourth power map on $W$. Thus $c$ is a linear
involution with fixed space $C=\mathbb F_{4^3}\oplus\mathbb F_4, \dim_{\mathbb F_4}C=4.$
By the Dickson-invariant criterion (see
\cite[Theorems~11.43 and~11.51]{Taylor1992}), $c\in S$, since
$\operatorname{rank}(c-I)=4$ is even, while $w$ induces a graph
automorphism outside $S$, since its rank difference from the identity
is one. Both $f$ and $w$ normalize $L$: the former raises its
multipliers to the eighth power, while the latter inverts the second
multiplier and fixes the first. Moreover $f^4=w^2=1$, $fw=wf$,
and $c$ inverts $a$. The images of $f,w$ generate a group of order
four modulo $S$, since $f$ induces a non-trivial field automorphism
and $w$ a non-trivial graph automorphism. Exactly one of $f,fw$ lies
in the pure field coset; call it $g$. If~$X$ is the pure field
extension put~$R=\gen{L,g}$; if~$X/S$ also contains the graph
direction put~$R=\gen{L,f,w}$. In either case $RS=X$, and $K=R\cap S=\gen{L,c}\simeq C_{65}\rtimes C_2,$
where the involution acts by inversion. Indeed the images of the
specified generators modulo $S$ have kernel generated modulo $L$
by~$c$, which is not in $L$ as $L$ has odd order. There is one
subgroup of each of the orders $5,13$ in $K$ and there are $65$
subgroups of order two, whose generators are all conjugate to $c$
under $L$ (the square map on $L$ is bijective).

We next establish $\fpr(c,S/M)<1/100$ for every maximal subgroup
$M<S$. Let~$B_Q$ be the polar bilinear form of $Q=Q_U+Q_W$ and
$N=c-I$. Then~$\operatorname{im}N=\ker N=C$ and
$B_Q(Nz,Nz')=0$, since $N$ is self-adjoint for~$B_Q$ and $N^2=0$.
The quadratic form on $C$ is not zero, as on the last summand it
is $v\mapsto v^2$. The square root of $Q|_C$ is consequently a
non-zero linear functional on $C$, whose kernel has dimension three.
These facts identify $c$ as the involution of type $c_4$ in the
notation of \cite[Proposition~3.22]{BurnessFPR2007II}. The centralizer
formula in its proof gives $|c^S|=\frac{|\mathrm O_8^+(4)|}{2|\operatorname{Sp}_2(4)|4^9} =4260438000.$
Proposition~3.55(ii) of that reference shows that triality fixes
this class. For non-subspace maximal subgroups, Theorem~1 and
Table~1 of \cite{BurnessFPR2007I} give the bound
$|c^S|^{-5/24}<1/100$, since $4260438000^5>100^{24}$, except for
subgroups of type $\Omega_7(4)\simeq\operatorname{Sp}_6(4)$. The latter are the
non-singular line stabilizers and their images under triality, by
\cite{Kleidman1987}; the non-singular line count below therefore
applies to all three classes.

For the remaining maximal subgroups we count subspaces using the formula of Section~\ref{sec:lie-tools}.
The stabilizers of subspaces that are maximal in $S$ are stabilizers
of totally singular subspaces of dimensions one, two or four,
of non-singular lines, or of non-degenerate even-dimensional
subspaces (it suffices to take dimensions two and four by passing
to the orthogonal complement). Indeed the stabilizer of a degenerate subspace is
contained in the stabilizer of its polar radical, and if the
quadratic form is non-zero on that radical its singular kernel is
also preserved. A totally singular three-dimensional subspace is contained in
exactly one maximal totally singular four-dimensional subspace from each of the
two families, both preserved by~$S$. These descriptions also follow
from the subspace rows of the maximal-subgroup list in
\cite{Kleidman1987}.

There are $5525$ singular lines and $16320$ non-singular lines
(the two numbers can also be found in Section~11.5-14 of Breuer).
The fixed lines all lie in $C$, of which at most $21=\gbinom{3}{1}_4$
are singular and at most $85=\gbinom{4}{1}_4$ are non-singular.
For singular two-dimensional subspaces the total number is
$5525\cdot357/5=394485$: the quotient of the perpendicular space
of a singular line by that line is a split six-space with~$357$
singular lines, and every singular plane contains five lines.
If a $c$-invariant singular two-space is contained in $C$, it
lies in the three-dimensional singular kernel and there are at
most $\gbinom{3}{2}_4=21$ choices. Otherwise its intersection with
$C$ is a singular line $A$, equal to its image under $N$. The
isomorphism $V/C\longrightarrow C$ induced by~$N$ determines the
image of the two-space in $V/C$ from $A$. For each of the $21$
choices of $A$ the lifts are parametrized by maps from that
one-dimensional image to $C/A$, giving at most $4^3$ possibilities.
The resulting bound is $1365/394485<1/100$. By triality, which
permutes the singular line action and the two actions on maximal
singular four-dimensional subspaces and preserves the class of $c$, the singular
line estimate applies also to both of those actions.

For a $c$-invariant non-degenerate $2j$-space $D$ ($j=1,2$), its
orthogonal complement is invariant. Since $c$ on $V$ has four
Jordan blocks of size two and no blocks of size one, the same
absence of size-one blocks holds on both summands. Hence
$\dim(D\cap C)=j$ and $N(D)=D\cap C$. Choosing that intersection
and then lifting the uniquely determined image in $V/C$ gives at
most $\gbinom{4}{j}_4\,4^{j(4-j)}$ invariant subspaces. For each of
the two types $\delta$ of a non-degenerate subspace of dimension
$2j$ the total number is
$|\mathrm O_8^+(4)|/(|\mathrm O_{2j}^\delta(4)|\,|\mathrm O_{8-2j}^\delta(4)|)$,
by Witt's extension theorem and the orthogonal group order formula;
$S$ is also transitive by Lemma~\ref{lem:orthogonal-orbits}. The numerator and the smaller of the two
denominators are
$$
\begin{array}{c|r|r}
j&\text{upper bound for fixed subspaces}&\text{lower bound for all subspaces}\\\hline
1&5440&6580224\\
2&91392&2012774400
\end{array}
$$
Both ratios are less than $1/100$. This finishes the fixed-point
ratio estimate for~$c$.

For the two odd primes $5$ and $13$ the bound $1/(r+1)$ follows
from \cite[Theorem~1 and Table~6]{BurnessGuralnick2022}, with no
exception for these primes and this socle. The sum in
Lemma~\ref{lem:local-counting}, including
\eqref{rev:eq:d4four-gen}, is therefore at most $\frac{34817}{1645056}+\frac{65}{100}+\frac16+\frac1{14} =\frac{7478917}{8225280}<1.$
The lemma proves both assertions.
\end{proof}

We finish the orthogonal case by assigning each subgroup of the outer automorphism group to one of the preceding constructions.

\begin{corollary}
\label{rev:cor:d-all}
Let $S=\POmega_{2m}^{\varepsilon}(q)$ be simple, with~$m\ge4$ and
$\varepsilon\in\{+,-\}$, and let~$S<X\le\Aut(S)$. If $\{1\}\ne B\le J<S$ and $X=SN_X(J)$, then there exists $E\le X$ such that $E\cap J=\{1\}$ and $\gen{B,E}=X$.
\end{corollary}
\begin{proof}
Put~$G=\operatorname{Inndiag}(S)$. Write $q=p^f$, with~$p$ prime.
By the description of the outer groups in \cite[Section~5.2]{HarperMonograph2021},
apart from triality the image of $X$ modulo $G$ is a subgroup of
$C_2\times C_f$ in plus type and of $C_{2f}$ in minus type.
In plus type the map $(g,a)\mapsto a$ has image of order dividing $f$; in minus type use the quotient map $C_{2f}\to C_{2f}/C_2\simeq C_f$. For cyclic extensions the normal
forms are those in Proposition~5.2.15 and Table~5.1 of the same reference.
For other extensions we use these normal forms only for the chosen
cyclic subextensions, and use the separate propositions in this section  to
account for the remaining outer generators. If~$m=4$, $\varepsilon=+$ and the image $\rho_\Gamma(X/S)$ contains an element of order three, the conclusion is given by
Proposition~\ref{rev:cor:d4-triality-all}. In the absence of triality,
if~$X\le G$, Proposition~\ref{rev:prop:d-diagonal-all} applies. If
there is a graph component but no field component, the conclusion
follows from Proposition~\ref{rev:prop:d-graph-diagonal-no-field} and
Corollary~\ref{rev:cor:d-graph-small-field} for their stated ranges,
and Proposition~\ref{rev:prop:d-graph-three-eight} for rank four over
$\mathbb F_3$. For~$q=2$ the diagonal group is trivial and Proposition~\ref{sa:prop:D-pure-graph-q2-highrank-closure} applies in all ranks, for either sign.
If there is a field component and $X/S$ is cyclic,
Proposition~\ref{rev:prop:d-cyclic-semilinear-kernel} applies for~$q\ge8$, and for~$q=4$ when $m\ge5$,
in Case I of Harper's normal forms. In rank four over $\mathbb F_4$,
use Proposition~\ref{rev:prop:d-semilinear-four-eight} for the two
extensions stated there, and Proposition~\ref{rev:prop:d4-four-field}
for the pure field extension and the independent field and graph
directions. For non-cyclic extensions with a cyclic image
modulo $G$, Case I(a) in odd characteristic is covered by
Proposition~\ref{rev:prop:d-semilinear-diagonal-regular}; Case I(b) is covered by
Proposition~\ref{rev:prop:d-semilinear-diagonal-ib} in odd characteristic,
except for the rank-five forms without a diagonal multiplier.
For these rank-five forms use Proposition~\ref{rev:prop:d-rank-five-semilinear}
in either characteristic and for cyclic or non-cyclic extensions. If the image modulo $G$ is non-cyclic, the sign is plus and the
order of the image in the field automorphism group is even. Thus in even characteristic
$q\ge16$ or $q=4$. Proposition~\ref{rev:prop:d-independent-graph-field}
handles these cases and all odd $q$, except for rank four over
$\mathbb F_4$, which was treated in Proposition~\ref{rev:prop:d4-four-field}.
This exhausts the possibilities. No splitting assumption is needed.
\end{proof}

\section{Completion of the proof for almost simple groups}\label{sec:local-assembly}
The classification of finite simple groups gives the alternating and sporadic groups and the groups of Lie type. We use the usual low-rank identifications, in particular $\PSL_4(2)\simeq A_8$, $\PSp_4(2)'\simeq A_6$, $G_2(2)'\simeq\PSU_3(3)$ and ${}^2G_2(3)'\simeq\PSL_2(8)$. The types $B_2$ and $C_2$ agree, and the even-characteristic groups of types $B_m$ and $C_m$ agree. See \cite[Chapter~A, Sections~2, 5 and~7]{GLS1998} for these identifications and the descriptions of the outer automorphism groups. Rank one in the classical families is included in the linear groups of dimension two.

\begin{proof}[Proof of Theorem~\ref{thm:complete-local}]
Fix $\{1\}\neq B\leq J<S$ with~$X=S N_X(J)$. 

For alternating and sporadic groups apply Propositions~\ref{sa:prop:alternating} and~\ref{sa:prop:sporadic}, respectively. The linear and unitary groups are treated by Corollaries~\ref{rev:cor:linear-all} and~\ref{rev:cor:unitary-all}, respectively; the even-dimensional orthogonal groups of rank at least four, including triality, by Corollary~\ref{rev:cor:d-all}.

Consider types $B_m$ and $C_m$, with~$m\ge3$ for~$B_m$ and $m\ge2$ for~$C_m$. In odd characteristic the image in the field factor is either non-trivial, in which case Proposition~\ref{ns:prop:bc-odd-field-projection-closed} applies, or trivial. In the latter case $X\leq\operatorname{Inndiag}(S)$; use Proposition~\ref{sa:prop:bc-innerdiag}. In even characteristic we use the symplectic description. The outer group is the cyclic field group for~$m\ge3$ and is cyclic of order $2f$ for~$m=2$, $q=2^f>2$; in rank two its field subgroup has index two. If the outer image is contained in the field subgroup, it is non-trivial since $X>S$. Proposition~\ref{sa:prop:bc-even-pure-field-complete} applies except for~$\PSp_6(4)$ and rank two with~$q=4,8,16$. These exceptions are treated in Propositions~\ref{sa:prop:bc-even-q4-endpoints} and~\ref{sa:prop:bc-even-rank-two-small-field}. If the outer image is not contained in the field subgroup, then~$m=2$ and a generator has graph--field direction; apply Proposition~\ref{sa:prop:bc-even-rank-two-graph-field-complete}.

For the Suzuki and Ree groups ${}^2B_2(2^f)$, ${}^2G_2(3^f)$ and ${}^2F_4(2^f)$ with odd $f\ge3$, use Proposition~\ref{sa:prop:suzuki-ree-prime-kernel}. The Tits group ${}^2F_4(2)'$ is treated in Proposition~\ref{ns:prop:tits-closed}. The remaining exceptional types are $G_2$ and ${}^3D_4$ (Proposition~\ref{sa:prop:g2-3d4-complete}), $F_4$ (Proposition~\ref{prop:exceptional-cyclic-uniform}), $E_6$ and ${}^2E_6$ (Proposition~\ref{rev:prop:e6-all-cyclic}), and $E_7$ (Proposition~\ref{ns:cor:e7-all-outer-images}). For type $E_8$, apply Proposition~\ref{prop:exceptional-cyclic-uniform}.

This exhausts the parameters and outer images in the classification. Each family result applies to the actual intermediate group $X$; no additional splitting argument is required. 
\end{proof}

\section*{Acknowledgements}
The authors are members of the non-profit association ``AGTA---Advances in
Group Theory and Applications'' (www.advgrouptheory.com) and are supported by GNSAGA (INdAM).

\subsection*{Use of artificial intelligence in the research}
The work on this problem began in 2025. Before introducing artificial intelligence into the project, the authors had developed the original reduction and the probabilistic approach to the finite complementation problem. The main idea was to reduce the finite complementation problem to one concerning the automorphism groups of non-abelian finite simple groups, and to seek a subgroup satisfying the generation and intersection requirements simultaneously. This provided the framework for the subsequent treatment of the simple groups.

In a later stage the authors used OpenAI's GPT-6 to assist in developing and exploring the case-by-case arguments. Its role was to suggest possible constructions and lines of proof, to help locate relevant results on finite simple groups, and to compare the estimates needed in the probabilistic argument. The resulting material formed part of the working manuscript and was subject to further revision; suggestions of the model were not treated as established mathematical results.

OpenAI's GPT-6.2 was subsequently used in the revision of the manuscript. This stage included the comparison of different constructions, the search for more elementary arguments and for published results that could replace lengthy proofs, the examination of hypotheses and citations, the checking of numerical inequalities and the reorganization of the exposition. In particular, the aim was to express as much of the argument as possible in the language of ordinary group theory, leaving the specialized facts about finite simple groups to precise references whenever possible.

The two models thus assisted at different stages of the research and writing process. Their outputs are not independent mathematical verification, and the authors retain responsibility for the statements, proofs, references and final form of the paper.

\end{document}